\documentclass[aos]{imsart}

\RequirePackage{amsthm,amsmath,amsfonts,amssymb}
\RequirePackage[authoryear]{natbib}

\RequirePackage{graphicx}
\RequirePackage{xcolor}
\RequirePackage{multirow}
\RequirePackage{booktabs}
\RequirePackage{comment}
\RequirePackage{dblfloatfix}
\RequirePackage{subcaption}
\usepackage{graphicx}

\RequirePackage[
colorlinks=true,
citecolor=blue,
urlcolor=blue
]{hyperref}

\newcommand{\bGamma}{{\mathbf\Gamma}}
\newcommand{\bLambda}{{\mathbf\Lambda}}
\newcommand{\bSigma}{{\mathbf\Sigma}}

\newcommand{\bPhi}{{\mathbf\Phi}}

\def\u{{\mathbf u}}
\def\v{{\mathbf v}}

\def\x{{\mathbf x}}
\def\y{{\mathbf y}}
\def\z{{\mathbf z}}
\def\0{{\mathbf 0}}

\def\A{{\mathbf A}}
\def\B{{\mathbf B}}

\def\D{{\mathbf D}}
\def\E{{\mathbf E}}

\def\G{{\mathbf G}}

\def\L{{\mathbf L}}

\def\S{{\mathbf S}}
\def\I{{\mathbf I}}

\def\T{{\mathbf T}}
\def\U{{\mathbf U}}
\def\V{{\mathbf V}}

\def\X{{\mathbf X}}
\def\Y{{\mathbf Y}}
\def\Z{{\mathbf Z}}

\def\tr{\mbox{tr}}
\def\Diag{\mbox{Diag}}
\def\cov{\mbox{cov}}

\startlocaldefs

\theoremstyle{plain}

\newtheorem{theorem}{Theorem}[section]
\newtheorem{lemma}[theorem]{Lemma}

\newtheorem{corollary}[theorem]{Corollary}

\theoremstyle{definition}

\newtheorem{assumption}{Assumption}

\theoremstyle{plain}

\theoremstyle{definition}

\endlocaldefs

\begin{document}

\begin{frontmatter}
\title{Generalized PCA and its consistency}
\runtitle{Generalized PCA}

\begin{aug}
\author[A]{\fnms{Jianwei}~\snm{Hu} \ead[label=e1]{jwhu@ccnu.edu.cn}},
\author[A]{\fnms{Hongyuan}~\snm{Zhao}\ead[label=e2]{zhy2024010383@mails.ccnu.edu.cn}}
\and
\author[B]{\fnms{Ji}~\snm{Zhu}\ead[label=e3]{jizhu@umich.edu}}
\address[A]{School of Mathematics and Statistics,
	Central China Normal University, Wuhan 430079, China \printead[presep={,\ }]{e1,e2}}
	
\address[B]{Department of Statistics,
	University of Michigan, Ann Arbor, MI 48109, USA
	\printead[presep={,\ }]{e3}}
\end{aug}

\begin{abstract}
In real-world data analysis, the sample proportion of variance explained (PVE) may be biased and less informative, especially in high-dimensional settings. Motivated by the mechanism of PCA, we introduce a metric, the degree of joint deviation (DJD), which generalizes the sample PVE in classical PCA and is applicable to both low- and high-dimensional settings. To assess estimators of the signal eigenvector matrix and the signal covariance matrix, we further propose two additional metrics: the degree of eigenvector deviation (DED) and the degree of covariance deviation (DCD).

Using the constraint underlying PCA, we develop generalized PCA (GPCA)  to jointly estimate the leading \(k\) signal eigenvectors and the signal covariance matrix. Specifically, by replacing the sample eigenvalues with a consistent estimator of the signal eigenvalues in the leading \(k\)-component spectral decomposition of the sample covariance matrix, and absorbing the scaling factors into the sample eigenvectors, we obtain a weighted eigenvector matrix whose columns are used to estimate the leading \(k\) signal eigenvectors. Substituting this estimated eigenvector matrix into the PCA constraint, with the signal eigenvalues replaced by the same consistent estimator, yields an estimator of the signal covariance matrix.

We establish the consistency of GPCA under high-dimensional asymptotics and that of classical PCA for fixed $p$, and compare the two methods under the spiked covariance model. Compared with many existing methods, GPCA provides a non-iterative, closed-form solution that directly controls the bias of the diagonal entries of projected covariance matrices, thereby avoiding the ill-conditioning and high computational cost associated with iterative updates.

In addition, we develop theoretical tools needed to establish the consistency of GPCA. A key concentration inequality is established under a finite fourth-moment condition, thereby relaxing the twelfth-moment conditions commonly imposed in the literature. This inequality also includes the deviation between the sample covariance matrix and the population covariance matrix as a special case.  We further apply GPCA to matrix denoising and clustering. Simulation studies and applications to two real-world datasets demonstrate the effectiveness of the proposed method.
\end{abstract}

\begin{keyword}[class=MSC]
\kwd[Primary ]{62H25}
\kwd{62H12}
\kwd[; secondary ]{62F12}
\end{keyword}

\begin{keyword}
	\kwd{Generalized PCA (GPCA)}
	\kwd{matrix denoising}
	\kwd{principal component analysis}
	\kwd{random matrix theory}
	\kwd{spiked covariance model}
\end{keyword}

\end{frontmatter}

\section{Introduction}
\label{section:introduction}
Principal component analysis (PCA) is widely used in statistics, econometrics, and machine learning. Its central aim is to recover latent low-rank structure from noisy observations. The spiked covariance model is commonly used as a benchmark for both methodological and theoretical developments in PCA \citep{Bai:Yao:2008, Baik:Arous:Peche:2005, Baik:Silverstein:2006, Johnstone:2001, Paul:2007}.

Consider a sample of size \(n\) denoted as \(\y_1,\ldots,\y_n\) from a \(p\)-dimensional multivariate distribution with mean \(\0\) and covariance \(\tilde{\bSigma}\in\mathbb{R}^{p\times p}\). Let \(\tilde{\lambda}_1\geq\cdots\geq\tilde{\lambda}_{p}\) denote the eigenvalues of \(\tilde{\bSigma}\).
In this work, we focus on the setting with \(\tilde{\lambda}_1\geq\cdots\geq\tilde{\lambda}_k>\tilde{\lambda}_{k+1}\geq\cdots\geq\tilde{\lambda}_{p}\), typically referred to as the general spiked covariance model \citep{Ke:Ma:Lin:2023}. The number, \(k\), is referred to as the number of signals or the number of spikes. This model is a generalization of the standard spiked covariance model \citep{Johnstone:2001} that assumes \(\tilde{\lambda}_1\geq\cdots\geq\tilde{\lambda}_k>\tilde{\lambda}_{k+1}=\cdots=\tilde{\lambda}_{p}\). Let \(\S=\sum_{i=1}^n\y_i\y_i^\top/n\) be the sample covariance matrix and denote its eigenvalues by \(d_1\geq\cdots\geq d_{p}\).
For limiting laws of \(d_1,\ldots, d_{k}\) and \(\tilde{\lambda}_1, \cdots, \tilde{\lambda}_k\), referred to as spiked sample eigenvalues and spiked eigenvalues, we refer to \cite{Bai:Ding:2012}, \cite{Bai:Yao:2008, Bai:Yao:2012}, \cite{Cai:Han:Pan:2020}, \cite{Hu:Zhang:Guo:Zhu:2026}, \cite{Jiang:Bai:2021} and \cite{Zhang:Zheng:Pan:Zhong:2022}. For estimating the number of spikes \(k\), we refer to \cite{Bai:Choi:Fujikoshi:2018}, \cite{ Dobriban:2020}, \cite{Dobriban:Owen:2019}, \cite{Fan:Guo:Zheng:2022}, \cite{Hong:Sheng:Dobriban:2026} and \cite{ Kritchman:Nadler:2009}.

Although substantial progress has been made on the spiked covariance model over the past two decades, statistically efficient PCA for high-dimensional data remains challenging. When \(p\) grows proportionally with \(n\), classical PCA often yields inconsistent estimators of the signal covariance matrix and the leading \(k\) signal eigenvectors, regardless of whether the noise is homoskedastic or heteroskedastic, with the heteroskedastic case being more severe. Classical PCA estimates the signal covariance matrix by the leading \(k\)-component sample covariance matrix, and estimates the leading \(k\) signal eigenvectors by the leading \(k\) sample eigenvectors. In terms of the spectral decomposition, this amounts to using the leading \(k\) sample eigenvalues to estimate the leading \(k\) signal eigenvalues. However, under such high-dimensional asymptotics, the leading \(k\) sample eigenvalues often deviate substantially from their signal counterparts, and the leading \(k\) signal eigenvectors can deviate significantly from the leading \(k\) sample eigenvectors.

To reduce the bias of the leading \(k\) signal eigenvectors relative to the leading \(k\) sample eigenvectors, \citet{Florescu:Perkins:2016} introduced diagonal-deletion PCA, which sets the diagonal entries of the sample covariance matrix to zero before performing eigendecomposition. However, this procedure can substantially distort these eigenvectors.

Instead of setting the diagonal entries of the sample covariance matrix to zero, \citet{Zhang:Cai:Wu:2022} introduced HeteroPCA for heteroskedastic PCA, which iteratively updates the diagonal entries using the off-diagonal entries. However, like diagonal-deletion PCA, HeteroPCA still suffers from ill-conditioning.

To overcome the ill-conditioning problem in diagonal-deletion PCA and HeteroPCA, \citet{Zhou:Chen:2025} introduced Deflated HeteroPCA, which  partitions the spectrum of the matrix into well-conditioned and mutually well-separated subblocks, and applies HeteroPCA successively to each subblock. All three approaches aim to estimate the leading \(k\) signal eigenvectors, while addressing different sources of bias and ill-conditioning.

Closely related to the eigenvector-matrix estimation problem is matrix denoising, which aims to estimate low-rank matrices from noisy observations \citep{Donoho:Gavish:2014, Donoho:Gavish:Johnstone:2018, Gavish:Donoho:2017, Nadakuditi:2017}. In this paper, the low-rank matrix of interest is the signal covariance matrix. To recover the underlying low-rank matrix from such observations, several methods have been proposed and extensively studied in recent years, including singular-value thresholding \citep{Chatterjee:2015, Donoho:Gavish:2014}, singular-value shrinkage \citep{Donoho:Gavish:Johnstone:2018, Gavish:Donoho:2017}, and optimal singular-value shrinkage \citep{Nadakuditi:2017}, as well as its extension to heteroskedastic noise, referred to here as Whiten--Shrink--Recolour (WSC) \citep{leeb2021optimal}. By contrast, nonlinear shrinkage (NLS) \citep{Ledoit:Wolf:2012} was designed to estimate the population covariance matrix rather than the low-rank signal covariance matrix.

In contrast to these matrix-denoising approaches, HeteroPCA and Deflated-HeteroPCA focus on estimating the leading \(k\) signal eigenvectors rather than the entire underlying low-rank matrix. They are competitive with  the two-step approach that first recovers the entire matrix by denoising and then performs a rank-\(k\) singular value decomposition to estimate the leading \(k\) signal eigenvectors.

Unlike classical PCA, these three methods --- diagonal-deletion PCA, HeteroPCA, and Deflated HeteroPCA --- aim to address the bias caused by the diagonal entries of the sample covariance matrix. Although they substantially reduce this bias and achieve more accurate estimation of the leading \(k\) signal eigenvectors, they do not fully eliminate it.

This motivates a careful evaluation of estimators of the leading \(k\) signal eigenvectors. Classical PCA commonly relies on the sample proportion of variance explained (PVE) as a diagnostic. However, in high-dimensional settings, the sample eigenvalues are generally not consistent estimators of the signal eigenvalues, and the sample PVE may be biased and uninformative. In addition to the sample PVE, many other metrics have been proposed for assessing estimators of the leading \(k\) signal eigenvectors and the signal covariance matrix (see, for example, \citealp{Zhang:Cai:Wu:2022, Zhou:Chen:2025}).

As a first focus of this paper, we introduce a metric, the degree of joint deviation (DJD), which generalizes the sample PVE by measuring the relative deviation of the entire projected covariance matrix rather than only the diagonal variance proportions. It thus addresses both the bias and the limited informativeness of the sample PVE, and is applicable to real-world datasets in both low- and high-dimensional settings (see, for example, Section \ref{section:empirical}). We also introduce two additional metrics, the degree of eigenvector deviation (DED) and the degree of covariance deviation (DCD), to evaluate estimators of the signal eigenvector matrix and the signal covariance matrix, respectively.

As a second focus of this paper, we develop a generalized version of classical PCA, termed generalized PCA (GPCA),  for estimating both the leading \(k\) signal eigenvectors and the signal covariance matrix. To avoid directly using sample eigenvalues as estimators of signal eigenvalues, we rewrite the leading \(k\)-component spectral decomposition of the sample covariance matrix by replacing the sample eigenvalues with a consistent estimator of the signal eigenvalues and absorbing the scaling factors into the sample eigenvectors. This yields a weighted eigenvector matrix whose columns are used to estimate the leading \(k\) signal eigenvectors. Substituting this estimated eigenvector matrix into the PCA constraint, with the signal eigenvalues replaced by the same consistent estimator, yields an estimating equation whose natural solution is an estimator of the signal covariance matrix.

As a third focus of this paper, we establish the consistency of GPCA and compare GPCA with classical PCA, establishing the consistency of classical PCA for fixed \(p\). Compared with many existing methods, GPCA can directly control the bias in the diagonal entries of the projected covariance matrix (see, for example, Section \ref{gpca:consistency}). In particular, as \(p\) diverges, we show that GPCA significantly outperforms classical PCA under the standard spiked covariance model.

As a fourth focus of this paper, we develop theoretical tools for establishing the consistency of GPCA. A key concentration inequality is established under a finite fourth-moment condition, thereby relaxing the twelfth-moment conditions commonly imposed in the literature. This inequality also includes the deviation between the sample covariance matrix and the population covariance matrix as a special case. To support the consistency analysis of GPCA and the comparison with classical PCA, we characterize the limiting behavior of the diagonal entries of the projected covariance matrix. We further apply GPCA to matrix denoising and clustering.

\textbf{Main contributions.} In summary, our work makes four key contributions. First, starting from the mechanism of PCA, we introduce the degree of joint deviation (DJD), which generalizes the sample proportion of variance explained (PVE) and is applicable to real-world datasets in both low- and high-dimensional settings. Second, using the PCA constraint, we develop generalized PCA (GPCA) to jointly estimate the leading \(k\) signal eigenvectors and the signal covariance matrix. Third, we establish the consistency of GPCA under high-dimensional asymptotics and that of classical PCA for fixed $p$, and show that, compared with many existing methods, GPCA can directly control the bias in the diagonal entries of the projected covariance matrix. Fourth, we develop the theoretical tools needed to establish the consistency of GPCA, and further apply GPCA to matrix denoising and clustering.

The remainder of the paper is organized as follows. Section \ref{section:background} introduces the model and the motivation for this paper. Using the three proposed metrics, we establish the consistency of classical PCA in Section \ref{classic:pca}. We propose GPCA in Section \ref{generalized:pca}. In Section \ref{gpca:consistency}, we establish the consistency of GPCA and compare GPCA with classical PCA. We consider two applications of GPCA in Section \ref{denoising}. Simulation studies and real-world examples are presented in Sections \ref{section:simulation} and \ref{section:empirical}, respectively. All proofs are relegated to the Supplementary Material.

\section{Background}
\label{section:background}
In this section, we first introduce the model and then present the motivation for this paper.

Throughout this paper, we use $\Vert\A\Vert_{F}$, $\Vert\A\Vert$, and $\tr(\A)$ to denote the Frobenius norm, the spectral norm, and the trace of $\A$, respectively. We use $\Diag\{a_1,\ldots,a_p\}$ to denote a $p\times p$ diagonal matrix with diagonal entries $a_1,\ldots,a_p$.

\subsection{Model}
\label{section:model}

Let $\Y=[\y_1,\ldots,\y_n]^\top\in\mathbb{R}^{n\times p}$ denote a sample of size $n$, where $\y_i=\x_i+\boldsymbol{\epsilon}_i$, $\X=[\x_1,\ldots,\x_n]^\top\in\mathbb{R}^{n\times p}$, and $\E=[\boldsymbol{\epsilon}_1,\ldots,\boldsymbol{\epsilon}_n]^\top\in\mathbb{R}^{n\times p}$; equivalently, $\Y=\X+\E$.

Let the rows $\x_1,\ldots,\x_n$ of $\X$ be independent and identically distributed from a \(p\)-dimensional multivariate distribution with mean \(\0\) and covariance matrix \(\bSigma\in\mathbb{R}^{p\times p}\) of rank \(k\). Let \(\lambda_1\geq\cdots\geq\lambda_k\) denote the nonzero eigenvalues of \(\bSigma\). By the spectral decomposition, we may write
\[
\bSigma=\bGamma\bLambda\bGamma^\top
=(\bGamma_k,\bar{\bGamma}_k)
\begin{pmatrix}
	\bLambda_k & \0 \\
	\0 & \0
\end{pmatrix}
\begin{pmatrix}
	\bGamma_k^\top \\
	\bar{\bGamma}_k^\top
\end{pmatrix}
=\bGamma_k\bLambda_k\bGamma_k^\top,
\]
where \(\bGamma=(\bGamma_k,\bar{\bGamma}_k)\) is a \(p\times p\) orthogonal matrix whose columns are the eigenvectors of \(\bSigma\), \(\bGamma_k=(\boldsymbol{\gamma}_1,\ldots,\boldsymbol{\gamma}_k)\), \(\bar{\bGamma}_k=(\boldsymbol{\gamma}_{k+1},\ldots,\boldsymbol{\gamma}_p)\), \(\bLambda=\Diag\{\lambda_1,\ldots,\lambda_k,0,\ldots,0\}\), and \(\bLambda_k=\Diag\{\lambda_1,\ldots,\lambda_k\}\). Since \(\bSigma\) has rank \(k\), we simply write \(\bSigma=\bGamma_k\bLambda_k\bGamma_k^\top\).

We make the following assumptions.
\begin{assumption}\label{ass1}
	$n,p\to\infty$ such that $c_n=(p-k)/n\to c>0$, where $k$ is fixed.
\end{assumption}
\begin{assumption}\label{ass2}
	$\boldsymbol{\epsilon}_i$ is independent of $\x_i$, with $\mathbb{E}(\boldsymbol{\epsilon}_i)=\0$ and $\cov(\boldsymbol{\epsilon}_i)=\bPhi$.
\end{assumption}
Let $\tilde{\bSigma}=\cov(\y_i)$. Then
\begin{equation*}
	\tilde{\bSigma}=\bSigma+\bPhi.
\end{equation*}
We refer to \(\bSigma\), \(\bPhi\), and \(\tilde{\bSigma}\) as the signal covariance matrix, the noise covariance matrix, and the population covariance matrix, respectively.
To control the influence of \(\bPhi\), we impose the following assumption.
\begin{assumption}\label{ass3}
	\[
	\Vert\bPhi\Vert/\lambda_k=o(1).
	\]
\end{assumption}
By Weyl's inequality (see Lemma \ref{lemma:weyl}),
\[
\max_{1\leq i\leq k}|\tilde{\lambda}_i-\lambda_i|\leq \Vert\bPhi\Vert.
\]
Under Assumption \ref{ass3}, \(\Vert\bPhi\Vert=o(\lambda_k)\). Since \(\lambda_i\geq\lambda_k\) for \(1\leq i\leq k\), it follows that
\[
\max_{1\leq i\leq k}\left|\tilde{\lambda}_i/\lambda_i-1\right|
\leq\Vert\bPhi\Vert/\lambda_k=o(1).
\]
Thus, Assumption \ref{ass3} ensures that the first \(k\) eigenvalues are relatively consistent. In other words, the perturbation is asymptotically negligible relative to the weakest of the first \(k\) signal components.

If \(\bPhi=\phi^2\I\), then Assumption \ref{ass3} reduces to \(\phi^2/\lambda_k=o(1)\), which coincides with the baseline signal-to-noise ratio (SNR) condition for consistency in \cite{Zhang:Cai:Wu:2022}.

\begin{assumption}\label{ass4}
	Let \(\Z=[\z_1,\ldots,\z_n]^\top\in\mathbb{R}^{n\times p}\), where \(\z_i=(Z_{i1},\ldots,Z_{ip})^\top\) and the \(Z_{ij}\) are independent and identically distributed random variables with \(\mathbb{E}(Z_{ij})=0\), \(\mathrm{Var}(Z_{ij})=1\), and \(\mathbb{E}(Z_{ij}^4)=\xi<\infty\). We assume that \(\y_i=\tilde{\bSigma}^{1/2}\z_i\) for \(i=1,\ldots,n\).
\end{assumption}
Assumption \ref{ass4} is standard in the random matrix theory literature \citep{Bai:Silverstein:1998, Bai:Silverstein:2004}. Under this assumption, each \(\y_i\) is a linear transformation of a random vector \(\z_i\) whose entries are independent and identically distributed. Although this distributional assumption is stronger than assuming only that \(\cov(\y_i)=\tilde{\bSigma}\), it is conventional in the literature, as discussed in \cite{Ke:Ma:Lin:2023}.

\begin{assumption}\label{ass5}
$\psi'(\tilde{\lambda}_k)>0$ and \(\tilde{\lambda}_{k+1}\) is uniformly bounded.
\end{assumption}
Assumption \ref{ass5} is standard in the spiked covariance model. The condition \(\psi'(\tilde{\lambda}_k)>0\) requires the \(k\)-th largest population eigenvalue \(\tilde{\lambda}_k\) to be a distant spiked eigenvalue. For the definition of \(\psi(x)\) and further details, we refer to \cite{Bai:Ding:2012}, \cite{ Bai:Yao:2012} and \cite{Zhang:Zheng:Pan:Zhong:2022}. Assumptions \ref{ass3} and \ref{ass5} allow the noise covariance matrix \(\bPhi\) to be singular, a situation common in high-dimensional settings (see, for example, Section \ref{section:empirical} for the PBMC data). This contrasts with the invertibility assumption underlying WSC and NLS.

By spectral decomposition, we may express $\tilde{\bSigma}$ as
\[
\tilde{\bSigma}=\tilde{\bGamma}\tilde{\bLambda}\tilde{\bGamma}^\top,
\]
where $\tilde{\bLambda}=\Diag\{\tilde{\lambda}_1,\ldots,\tilde{\lambda}_p\}$, $\tilde{\bGamma}=(\tilde{\boldsymbol{\gamma}}_1,\ldots,\tilde{\boldsymbol{\gamma}}_p)$ is a $p\times p$ orthogonal matrix whose columns are the eigenvectors of $\tilde{\bSigma}$, and $\tilde{\bLambda}_k=\Diag\{\tilde{\lambda}_1,\ldots,\tilde{\lambda}_k\}$.

Similarly, the sample covariance matrix \(\S\) admits the spectral decomposition
\[
\S=\frac{1}{n}\Y^\top\Y=\U\D\U^\top,
\]
where $\D=\Diag\{d_1,\ldots,d_p\}$, and $\U=(\u_1,\ldots,\u_p)$ is a $p\times p$ orthogonal matrix whose columns are the eigenvectors of $\S$. Let $\S_k=\U_k\D_k\U_k^\top$ and $\bar\S_k=\bar\U_k\bar\D_k\bar\U_k^\top$, where $\D_k=\Diag\{d_1,\ldots,d_k\}$, $\bar\D_k=\Diag\{d_{k+1},\ldots,d_p\}$, $\U_k=(\u_1,\ldots,\u_k)$, and $\bar\U_k=(\u_{k+1},\ldots,\u_p)$. Then
\[
\S=\U\D\U^\top=(\U_k,\bar{\U}_k)
\begin{pmatrix}
	\D_k & \mathbf{0} \\
	\mathbf{0} & \bar{\D}_k
\end{pmatrix}
\begin{pmatrix}
	\U_k^\top \\
	\bar{\U}_k^\top
\end{pmatrix}
=\U_k\D_k\U_k^\top+\bar{\U}_k\bar{\D}_k\bar{\U}_k^\top=\S_k+\bar{\S}_k.
\]
Consequently, \(\U_k^\top\S_k\U_k=\U_k^\top\S\U_k=\D_k\). Throughout this paper, \(\S\) is the sample covariance matrix, \(\S_k\) is the leading \(k\)-component sample covariance matrix, \(\U\) and \(\U_k\) are the sample eigenvectors and the leading \(k\) sample eigenvectors, and \(\bGamma\) and \(\bGamma_k\) are the signal eigenvectors and the leading \(k\) signal eigenvectors.

Since \(\U_k^\top\S_k\U_k=\U_k^\top\S\U_k=\D_k\), the full-rank matrix $\S$ and the low-rank matrix $\S_k$ are equivalent from the perspective of $\U_k$, in the sense that they yield the same projected covariance \(\D_k\). This equivalence also suggests that $\bSigma$ itself may admit a low-rank estimator, which will be the starting point of our analysis in Section \ref{generalized:pca}.

\subsection{Motivation}
\label{motivation}
We begin by reviewing the mechanism of PCA. The projection scores of \(\x\) onto \(\bGamma_k\) are given by \(\x^\top\bGamma_k\), whose covariance is
\[
\cov(\x^\top\bGamma_k)=\bGamma_k^\top\bSigma\bGamma_k=\bLambda_k.
\]

Equivalently, the signal eigenvectors \(\bGamma\) and the signal covariance matrix \(\bSigma\) satisfy the following constraint:
\begin{equation}\label{constraint:condition}
	\bGamma_k^\top\bSigma\bGamma_k=\bLambda_k.
\end{equation}

With \(\bSigma\) denoting the signal covariance matrix, a good estimator of \(\bGamma_k\) should satisfy the constraint \eqref{constraint:condition}. This motivates us to find an estimator \(\hat{\bGamma}_k\) such that
\begin{equation}\label{met1}
	\frac{\Vert\hat{\bGamma}_k^\top\bSigma\hat{\bGamma}_k-\bGamma_k^\top\bSigma\bGamma_k\Vert_{F}}
	{\Vert\bGamma_k^\top\bSigma\bGamma_k\Vert_{F}}
	\xrightarrow{p}0.
\end{equation}
The left-hand side of \eqref{met1} defines the degree of eigenvector deviation (DED):
\[
\mathrm{DED_F}(\hat{\bGamma}_k,\bGamma_k)
=
\frac{\Vert\hat{\bGamma}_k^\top\bSigma\hat{\bGamma}_k-\bGamma_k^\top\bSigma\bGamma_k\Vert_{F}}
{\Vert\bGamma_k^\top\bSigma\bGamma_k\Vert_{F}}.
\tag{a}\label{tag:a}
\]
Thus, \eqref{met1} states that \(\mathrm{DED_F}(\hat{\bGamma}_k,\bGamma_k)\xrightarrow{p}0\). Equivalently, the relative deviation between \(\hat{\bGamma}_k^\top\bSigma\hat{\bGamma}_k\) and \(\bGamma_k^\top\bSigma\bGamma_k=\bLambda_k\) vanishes in probability. Therefore, this quantity measures how well the projected covariance based on \(\hat{\bGamma}_k\) approximates that based on \(\bGamma_k\), and it can be used to evaluate the performance of \(\hat{\bGamma}_k\) as an estimator of the signal eigenvector matrix.

We next consider the reverse direction. With \(\hat{\bGamma}_k\) as the estimated signal eigenvector matrix, we treat it as \(\bGamma_k\) in the constraint \eqref{constraint:condition}, which then becomes \(\hat{\bGamma}_k^\top\bSigma\hat{\bGamma}_k=\bLambda_k\). A good estimator \(\hat{\bSigma}\) of the signal covariance matrix \(\bSigma\) should therefore make \(\hat{\bGamma}_k^\top\hat{\bSigma}\hat{\bGamma}_k\) close to \(\hat{\bGamma}_k^\top\bSigma\hat{\bGamma}_k\). This motivates us to find \(\hat{\bSigma}\) such that
\begin{equation}\label{met2}
	\frac{\Vert\hat{\bGamma}_k^\top(\hat{\bSigma}-\bSigma)\hat{\bGamma}_k\Vert_{F}}
	{\Vert\hat{\bGamma}_k^\top\bSigma\hat{\bGamma}_k\Vert_{F}}
	\xrightarrow{p}0.
\end{equation}
The left-hand side of \eqref{met2} defines the degree of covariance deviation (DCD):
\[
\mathrm{DCD_F}(\hat{\bSigma},\bSigma;\hat{\bGamma}_k)
=
\frac{\Vert\hat{\bGamma}_k^\top(\hat{\bSigma}-\bSigma)\hat{\bGamma}_k\Vert_{F}}
{\Vert\hat{\bGamma}_k^\top\bSigma\hat{\bGamma}_k\Vert_{F}}.
\tag{b}\label{tag:b}
\]
Thus, \eqref{met2} states that \(\mathrm{DCD_F}(\hat{\bSigma},\bSigma)\xrightarrow{p}0\). Equivalently, the relative deviation between \(\hat{\bGamma}_k^\top\hat{\bSigma}\hat{\bGamma}_k\) and \(\hat{\bGamma}_k^\top\bSigma\hat{\bGamma}_k\) vanishes in probability. Therefore, this quantity measures the relative deviation of \(\hat{\bSigma}\) from \(\bSigma\) after projection onto \(\hat{\bGamma}_k\), and it can be used to evaluate the performance of \(\hat{\bSigma}\) as an estimator of the signal covariance matrix.

While DCD evaluates \(\hat{\bSigma}\) with \(\hat{\bGamma}_k\) fixed, it is also natural to evaluate the pair \((\hat{\bGamma}_k,\hat{\bSigma})\) jointly. A good joint estimator \((\hat{\bGamma}_k,\hat{\bSigma})\) should ensure that \(\hat{\bGamma}_k^\top\hat{\bSigma}\hat{\bGamma}_k\) is close to the signal projected covariance \(\bGamma_k^\top\bSigma\bGamma_k=\bLambda_k\). This motivates us to find \((\hat{\bGamma}_k,\hat{\bSigma})\) such that
\begin{equation}\label{met3}
	\frac{\Vert\hat{\bGamma}_k^\top\hat{\bSigma}\hat{\bGamma}_k-\bGamma_k^\top\bSigma\bGamma_k\Vert_{F}}
	{\Vert\bGamma_k^\top\bSigma\bGamma_k\Vert_{F}}
	\xrightarrow{p}0.
\end{equation}
The left-hand side of \eqref{met3} defines the degree of joint deviation (DJD):
\[
\mathrm{DJD_F}(\hat{\bGamma}_k,\hat{\bSigma})
=
\frac{\Vert\hat{\bGamma}_k^\top\hat{\bSigma}\hat{\bGamma}_k-\bGamma_k^\top\bSigma\bGamma_k\Vert_{F}}
{\Vert\bGamma_k^\top\bSigma\bGamma_k\Vert_{F}}.
\tag{c}\label{tag:c}
\]
Thus, \eqref{met3} states that \(\mathrm{DJD_F}(\hat{\bGamma}_k,\hat{\bSigma})\xrightarrow{p}0\), that is, the relative deviation between \(\hat{\bGamma}_k^\top\hat{\bSigma}\hat{\bGamma}_k\) and \(\bGamma_k^\top\bSigma\bGamma_k=\bLambda_k\) vanishes in probability. Therefore, this quantity measures the relative deviation of the joint estimator \((\hat{\bGamma}_k,\hat{\bSigma})\) from \((\bGamma_k,\bSigma)\) in terms of the projected covariance matrix, and it can be used to evaluate the performance of the joint estimator \((\hat{\bGamma}_k,\hat{\bSigma})\).

An ideal joint estimator \((\hat{\bGamma}_k,\hat{\bSigma})\) should therefore ensure that all three metrics \eqref{tag:a}--\eqref{tag:c} converge to zero in probability, namely,
\[
\mathrm{DED}_{\mathrm{F}}(\hat{\boldsymbol{\Gamma}}_{k},\boldsymbol{\Gamma}_{k})
\xrightarrow{p}0,\quad
\mathrm{DCD}_{\mathrm{F}}(\hat{\boldsymbol{\Sigma}},\boldsymbol{\Sigma};
\hat{\boldsymbol{\Gamma}}_{k})
\xrightarrow{p}0,\quad\text{and}\quad
\mathrm{DJD}_{\mathrm{F}}(\hat{\boldsymbol{\Gamma}}_{k},\hat{\boldsymbol{\Sigma}})
\xrightarrow{p}0.
\]

We also note that the DJD criterion \eqref{met3} is equivalent to \eqref{met2} when \eqref{met1} holds. Indeed, observe that
\begin{equation*}
	\begin{aligned}
		\Vert\hat{\bGamma}_k^\top\hat{\bSigma}\hat{\bGamma}_k-\bGamma_k^\top\bSigma\bGamma_k\Vert_{F}
		&=\Vert\hat{\bGamma}_k^\top(\hat{\bSigma}-\bSigma)\hat{\bGamma}_k+\hat{\bGamma}_k^\top\bSigma\hat{\bGamma}_k-\bGamma_k^\top\bSigma\bGamma_k\Vert_{F}\\
		&\leq\Vert\hat{\bGamma}_k^\top(\hat{\bSigma}-\bSigma)\hat{\bGamma}_k\Vert_{F}
		+\Vert\hat{\bGamma}_k^\top\bSigma\hat{\bGamma}_k-\bGamma_k^\top\bSigma\bGamma_k\Vert_{F}.
	\end{aligned}
\end{equation*}
Assume that \(\|\bLambda_k\|_F>0\) and that \eqref{met1} holds. Then
\[
\frac{\|\hat{\bGamma}_k^\top\bSigma\hat{\bGamma}_k\|_F}{\|\bLambda_k\|_F}\xrightarrow{p}1,
\]
so the denominator in \eqref{met2}, namely \(\|\hat{\bGamma}_k^\top\bSigma\hat{\bGamma}_k\|_F\), can be asymptotically replaced by \(\|\bLambda_k\|_F\). Moreover, by \eqref{met1},
\[
\frac{\Vert\hat{\bGamma}_k^\top\bSigma\hat{\bGamma}_k-\bGamma_k^\top\bSigma\bGamma_k\Vert_{F}}{\|\bLambda_k\|_F}\xrightarrow{p}0.
\]
Hence, \eqref{met2} implies \eqref{met3}. Conversely, the reverse inequality
\begin{equation*}
	\begin{aligned}
		\Vert\hat{\bGamma}_k^\top(\hat{\bSigma}-\bSigma)\hat{\bGamma}_k\Vert_{F}
		&\leq\Vert\hat{\bGamma}_k^\top\hat{\bSigma}\hat{\bGamma}_k-\bGamma_k^\top\bSigma\bGamma_k\Vert_{F}
		+\Vert\hat{\bGamma}_k^\top\bSigma\hat{\bGamma}_k-\bGamma_k^\top\bSigma\bGamma_k\Vert_{F}
	\end{aligned}
\end{equation*}
together with \eqref{met1} gives the reverse implication. Therefore, \eqref{met2} and \eqref{met3} are equivalent under \eqref{met1}.

In simulation studies where the signal quantities are known, the metrics \eqref{tag:a}--\eqref{tag:c} can be computed directly. For real-world datasets, only the DJD in \eqref{tag:c} can be evaluated by replacing \(\bLambda_k\) with a consistent estimator, since DED and DCD require the unknown \(\bSigma\).

Specifically, under Assumptions \ref{ass1}--\ref{ass2} and \ref{ass4}--\ref{ass5}, for \(1\leq i\leq k\), the quantity
\[
\hat{\lambda}_i=-\frac{1}{\hat{\underline{s}}_n(d_i)}
\]
is a consistent estimator of the \(i\)-th diagonal entry \(\tilde{\lambda}_i\) of \(\tilde{\bLambda}_k\), where
\[
\hat{s}_n(d)=\frac{1}{p-k}\sum_{j=k+1}^{p}\frac{1}{d_j-d}, \qquad
\hat{\underline{s}}_n(d)=-\frac{1-c_n}{d}+c_n\hat{s}_n(d)
\]
(see, for example, \citealp{Bai:Ding:2012,Hu:Zhang:Guo:Zhu:2026}). Consequently,  under Assumption \ref{ass3}, \(\bLambda_k\) can be consistently estimated by
\begin{equation}\label{consistent:estimator:lambda}
\hat{\bLambda}_k=\Diag\{\hat{\lambda}_1,\ldots,\hat{\lambda}_k\}.
\end{equation}
Thus, the plug-in version of DJD,
\[
\mathrm{DJD}_F(\hat{\bGamma}_k,\hat{\bSigma})
=
\frac{\Vert\hat{\bGamma}_k^\top\hat{\bSigma}\hat{\bGamma}_k-\hat{\bLambda}_k\Vert_{F}}
{\Vert\hat{\bLambda}_k\Vert_{F}},
\]
can be computed on real-world datasets.

In particular, when \(\hat{\bGamma}_k=\U_k\) and \(\hat{\bSigma}=\S\), the DJD defined in \eqref{tag:c} reduces to
\[
\frac{\Vert\D_k-\bLambda_k\Vert_{F}}{\Vert\bLambda_k\Vert_{F}}
\xrightarrow{p}0,
\]
which is exactly the consistency condition \eqref{met3} in this special case.

When \(p\) is fixed, this ratio is closely related to the sample PVE in classical PCA. Classical PCA treats \(\D_k\) as an estimator of \(\bLambda_k\), and the diagonal entries of \(\D_k\) determine the sample PVE. However, in high-dimensional settings, the sample eigenvalues \(\D_k\) are generally not consistent estimators of \(\bLambda_k\), and the sample PVE may be biased and less informative (see Section \ref{shortcoming} and Section \ref{section:empirical}).

The DJD in \eqref{tag:c} generalizes the sample PVE by measuring the relative deviation of the entire projected covariance matrix rather than only the diagonal variance proportions. Consequently, it provides a more comprehensive criterion for evaluating the performance of a joint estimator of the leading \(k\) signal eigenvectors and the signal covariance matrix. In practice, with the plug-in estimator \(\hat{\bLambda}_k\), it can be applied to real-world datasets in both low- and high-dimensional settings.

\section{Classical PCA and its limitations}
\label{classic:pca}
In this section, we establish the consistency of classical PCA for fixed $p$ and discuss its limitations under high-dimensional asymptotics.

\subsection{Consistency of classical PCA}
\label{classic:asym}

For fixed \(p\), classical PCA uses the leading \(k\)-component sample covariance matrix \(\S_k\) and the leading \(k\) sample eigenvectors \(\U_k\) to estimate the signal covariance matrix \(\bSigma\) and the leading \(k\) signal eigenvectors \(\bGamma_k\), respectively. It also treats the leading \(k\) sample eigenvalues \(\D_k\) as an estimator of the leading \(k\) signal eigenvalues \(\bLambda_k\).

Throughout this section, we write the signal projected covariance \(\bGamma_k^\top\bSigma\bGamma_k\) simply as \(\bLambda_k\), whose diagonal entries define the signal PVE associated with the leading \(k\) signal eigenvalues.

We first show that, with \(\U_k\) as the estimator of \(\bGamma_k\), the projected covariance \(\U_k^\top\bSigma\U_k\) consistently estimates the signal projected covariance \(\bGamma_k^\top\bSigma\bGamma_k=\bLambda_k\) in the relative Frobenius norm.

\begin{lemma}\label{pca:consistency:eigenvector}
	Suppose that Assumptions \ref{ass2}--\ref{ass4} hold. Then
	\begin{equation*}
		\frac{\Vert\U_k^\top\bSigma\U_k-\bLambda_k\Vert_{F}}{\Vert\bLambda_k\Vert_{F}}\xrightarrow{p}0.
	\end{equation*}
\end{lemma}

We then show that, with \(\S_k\) as the  estimator of \(\bSigma\), the fitted projected covariance \(\U_k^\top\S_k\U_k\) consistently estimates the projected covariance \(\U_k^\top\bSigma\U_k\) in the relative Frobenius norm.

\begin{lemma}\label{pca:consistency:covariance}
	Suppose that Assumptions \ref{ass2}--\ref{ass4} hold. Then
	\begin{equation*}
		\frac{\Vert\U_k^\top(\S_k-\bSigma)\U_k\Vert_{F}}{\Vert\U_k^\top\bSigma\U_k\Vert_{F}}
		\xrightarrow{p}0.
	\end{equation*}
\end{lemma}

Finally, we show that with \((\U_k,\S_k)\) as the joint estimator of \((\bGamma_k,\bSigma)\), \(\D_k\) is a consistent estimator of \(\bLambda_k\), and hence the sample PVE determined by \(\D_k\) is a consistent estimator of the signal PVE.

\begin{lemma}\label{pca:consistency:diagonal}
	Suppose that Assumptions \ref{ass2}--\ref{ass4} hold. Then
	\begin{equation*}
		\frac{\Vert\D_k-\bLambda_k\Vert_{F}}{\Vert\bLambda_k\Vert_{F}}\xrightarrow{p}0.
	\end{equation*}
\end{lemma}

\subsection{Limitations}
\label{shortcoming}

Under the high-dimensional asymptotics in Assumption \ref{ass1}, classical PCA may fail to yield consistent estimators even for the standard spiked covariance model. We therefore evaluate the metrics \eqref{tag:a}--\eqref{tag:c} under Assumptions \ref{ass1}--\ref{ass2} and \ref{ass4}--\ref{ass5}. For simplicity, we assume that \(\bPhi=\I\), \(\bSigma=\Diag\{\lambda,\ldots,\lambda,0,\ldots,0\}\), and \(\tilde{\bSigma}=\Diag\{\lambda+1,\ldots,\lambda+1,1,\ldots,1\}\), where \(\bSigma=\tilde{\bSigma}-\bPhi\) is the rank-\(k\) signal covariance, \(\tilde{\bSigma}\) is the population covariance, \(\lambda\) is bounded, and \(\lambda+1>1+\sqrt{c}\). Let \(A=\lambda+1+c+c/\lambda\).

We first consider the metric \eqref{tag:a}:
\begin{equation*}
\frac{\Vert\U_k^\top\bSigma\U_k-\bLambda_k\Vert_{F}}{\Vert\bLambda_k\Vert_{F}}.
\end{equation*}

For \(1\leq i\leq k\), we have \(\tilde{\lambda}_i=\lambda+1\). By known results (see, for example, \citealp{Bai:Yao:2008, Baik:Arous:Peche:2005, Paul:2007}),
\begin{equation*}
\begin{aligned}
d_i &\xrightarrow{p} \tilde{\lambda}_i+\frac{c\tilde{\lambda}_i}{\tilde{\lambda}_i-1}\\
&= \lambda+1+\frac{c(\lambda+1)}{(\lambda+1)-1}\\
&= \lambda+1+c+\frac{c}{\lambda}\\
&=A.
\end{aligned}
\end{equation*}
That is, \(\D_k=A\I_k+o_p(1)\I_k\). For \(1\leq i\leq k\), by Theorem \ref{asym:diagonal}, we have
\begin{equation*}
\Diag\{\U_k^\top\tilde{\bSigma}\U_k\}
=\tilde{\bLambda}_k^2\D_k^{-1}+o_p(1)\I_k
=\frac{(\lambda+1)^2}{A}\I_k+o_p(1)\I_k.
\end{equation*}
Since \(\bPhi=\I\), it follows that
\begin{equation}\label{deviation:classic:pca:0}
\begin{aligned}
\Diag\{\U_k^\top\bSigma\U_k\}
&=\Diag\{\U_k^\top\tilde{\bSigma}\U_k\}-\Diag\{\U_k^\top\bPhi\U_k\}\\
&=\frac{(\lambda+1)^2}{A}\I_k-\I_k+o_p(1)\I_k\\
&=\frac{\lambda^2+\lambda-c-c/\lambda}{A}\I_k+o_p(1)\I_k.
\end{aligned}
\end{equation}
Note that
\begin{equation*}
\bLambda_k=\lambda\I_k.
\end{equation*}
Then
\begin{equation}\label{deviation:classic:pca:1}
\Diag\{\U_k^\top\bSigma\U_k\}-\bLambda_k
=-\frac{c(\lambda+1)}{\lambda+c}\I_k+o_p(1)\I_k.
\end{equation}
For any fixed \(c>0\), the diagonal deviation in \eqref{deviation:classic:pca:1} does not vanish; instead, it converges to \(-\frac{c(\lambda+1)}{\lambda+c}\I_k\). Hence \(\bLambda_k\) differs substantially from \(\Diag\{\U_k^\top\bSigma\U_k\}\), and therefore from \(\U_k^\top\bSigma\U_k\).

Next, we consider the metric \eqref{tag:b}:
\begin{equation*}
\frac{\Vert\U_k^\top(\S_k-\bSigma)\U_k\Vert_{F}}{\Vert\U_k^\top\bSigma\U_k\Vert_{F}}.
\end{equation*}
Note that
\begin{equation*}
\U_k^\top\S_k\U_k=\D_k=A\I_k+o_p(1)\I_k.
\end{equation*}
Then
\begin{equation}\label{deviation:classic:pca:2}
\D_k-\Diag\{\U_k^\top\bSigma\U_k\}
=\left(1+c+\frac{c}{\lambda}+\frac{c(\lambda+1)}{\lambda+c}\right)\I_k+o_p(1)\I_k.
\end{equation}

For any fixed \(c>0\), the diagonal deviation in \eqref{deviation:classic:pca:2} does not vanish; instead, it converges to \(\left(1+c+\frac{c}{\lambda}+\frac{c(\lambda+1)}{\lambda+c}\right)\I_k\). Hence \(\D_k\) differs substantially from \(\Diag\{\U_k^\top\bSigma\U_k\}\), and therefore from \(\U_k^\top\bSigma\U_k\).

Finally, we consider the metric \eqref{tag:c}:
\begin{equation*}
\frac{\Vert\U_k^\top\S_k\U_k-\bLambda_k\Vert_{F}}{\Vert\bLambda_k\Vert_{F}}
=\frac{\Vert\D_k-\bLambda_k\Vert_{F}}{\Vert\bLambda_k\Vert_{F}}.
\end{equation*}
Since \(\D_k=A\I_k+o_p(1)\I_k\) and \(\bLambda_k=\lambda\I_k\), we have
\begin{equation}\label{deviation:classic:pca:3}
\D_k-\bLambda_k=(A-\lambda)\I_k+o_p(1)\I_k=\left(1+c+\frac{c}{\lambda}\right)\I_k+o_p(1)\I_k.
\end{equation}

For any fixed \(c>0\), the diagonal deviation in \eqref{deviation:classic:pca:3} does not vanish; instead, it converges to \((1+c+\frac{c}{\lambda})\I_k\). Hence \(\D_k\) may fail to be a consistent estimator of \(\bLambda_k\) in the high-dimensional setting. 

Thus, when \(p\) grows proportionally with \(n\), classical PCA may no longer perform well. A main reason is that it does not correct the bias in the diagonal entries of the sample covariance matrix.

More fundamentally, for the leading \(k\)-component part, we have \(\S_k=\U_k\D_k\U_k^\top\) and \(\bSigma=\bGamma_k\bLambda_k\bGamma_k^\top\). Equivalently, in the spectral decomposition, using \(\S_k\) as an estimator of \(\bSigma\) and \(\U_k\) as an estimator of \(\bGamma_k\) amounts to using \(\D_k\) as an estimator of \(\bLambda_k\). In high-dimensional settings, \(\D_k\) can differ substantially from \(\bLambda_k\), and consequently \(\U_k\) may fail to be a good estimator of \(\bGamma_k\).

\section{Generalized PCA}
\label{generalized:pca}
In this section, we formally develop GPCA and show that it is a natural extension of classical PCA.

\subsection{The GPCA Estimators}

As the dimension \(p\) increases, \(\U_k\) may deviate substantially from \(\bGamma_k\). In Section \ref{shortcoming}, we attribute this phenomenon to the deviation of \(\D_k\) from \(\bLambda_k\). Thus, when \(p\) diverges, \(\D_k\) is not a reliable estimator of \(\bLambda_k\). Motivated by this, we investigate how to avoid using \(\D_k\) as an estimator of \(\bLambda_k\).

Recall that \(\bSigma\) can be written as
\begin{equation}\label{spectral:gamma:lambda}
\bSigma=\bGamma_k\bLambda_k\bGamma_k^\top.
\end{equation}

We rewrite the spectral decomposition of \(\S_k\) by replacing its sample eigenvalues with the consistent estimator \(\hat{\bLambda}_k\) (defined in \eqref{consistent:estimator:lambda}) of the signal eigenvalues \(\bLambda_k\),  and absorbing the scaling factors into the eigenvectors:
\begin{equation}\label{sample:spectral:gamma:lambda}
\S_k=\U_k\D_k\U_k^\top
=\U_k\D_k^{1/2}\hat{\bLambda}_k^{-1/2}\hat{\bLambda}_k\hat{\bLambda}_k^{-1/2}\D_k^{1/2}\U_k^\top.
\end{equation}
Since \(\hat{\bLambda}_k\) is a consistent estimator of \(\bLambda_k\) (under Assumptions \ref{ass1}-\ref{ass5}), the decomposition in \eqref{sample:spectral:gamma:lambda} has the same structural form as \eqref{spectral:gamma:lambda}, with \(\bLambda_k\) replaced by \(\hat{\bLambda}_k\). Using \(\S_k\) to estimate \(\bSigma\) suggests the following estimator:
\begin{equation}\label{estimate:gamma}
\hat{\bGamma}_k=\U_k\D_k^{1/2}\hat{\bLambda}_k^{-1/2},
\end{equation}
whose columns are used to estimate the leading \(k\) signal eigenvectors \(\bGamma_k\).

Given \(\hat{\bGamma}_k\), we treat it as \(\bGamma_k\) in the constraint \eqref{constraint:condition}, which then becomes \(\hat{\bGamma}_k^\top \bSigma \hat{\bGamma}_k = \bLambda_k\).
Replacing \(\bLambda_k\) by its consistent estimator \(\hat{\bLambda}_k\), we obtain the estimating equation for \(\bSigma\):
\[
\hat{\bGamma}_k^\top \bSigma \hat{\bGamma}_k = \hat{\bLambda}_k.
\]
A natural solution to this equation is the estimator
\begin{equation}\label{estimate:sigma}
\hat{\bSigma}=\hat{\bGamma}_k(\hat{\bLambda}_k^3\D_k^{-2})\hat{\bGamma}_k^\top=\U_k(\hat{\bLambda}_k^2\D_k^{-1})\U_k^\top.
\end{equation}
Indeed,
\begin{equation}\label{estimate:lambda}
\begin{aligned}
\hat{\bGamma}_k^\top\hat{\bSigma}\hat{\bGamma}_k
&=\hat{\bLambda}_k^{-1/2}\D_k^{1/2}\U_k^\top\U_k(\hat{\bLambda}_k^2\D_k^{-1})\U_k^\top\U_k\D_k^{1/2}\hat{\bLambda}_k^{-1/2}\\
&=\hat{\bLambda}_k.
\end{aligned}
\end{equation}
Note that \(\hat{\bSigma}\neq\S_k\) in general, and \(\hat{\bSigma}\) has rank \(k\).

More importantly, although \(\hat{\bSigma}\) is constructed from \(\hat{\bGamma}_k\) (and hence from \(\U_k\)), the pair \((\U_k,\hat{\bSigma})\) does not satisfy the fitted PCA constraint \(U_k^\top\hat{\Sigma}U_k=\hat{\Lambda}_k\). Indeed,
\begin{equation*}
\begin{aligned}
\U_k^\top\hat{\bSigma}\U_k
&=\U_k^\top\U_k(\hat{\bLambda}_k^2\D_k^{-1})\U_k^\top\U_k\\
&=\hat{\bLambda}_k^2\D_k^{-1},
\end{aligned}
\end{equation*}
which is generally not equal to \(\hat{\bLambda}_k\). Hence \((\U_k,\hat{\bSigma})\) is not the joint estimator associated with the estimating equation \(\hat{\bGamma}_k^\top\bSigma\hat{\bGamma}_k=\hat{\bLambda}_k\). In contrast, the GPCA estimator \((\hat{\bGamma}_k,\hat{\bSigma})\) satisfies the fitted PCA constraint \(\hat{\bGamma}_k^\top\hat{\bSigma}\hat{\bGamma}_k=\hat{\bLambda}_k\) by construction, and thus provides a natural joint estimator in the PCA sense.

In high-dimensional spiked covariance models, classical spectral decomposition
is not guaranteed to yield consistent joint estimators of
\((\bGamma_k,\bSigma)\). To address this challenge, we exploit the property
that \(\bLambda_k\) is a consistently estimable quantity in the PCA
constraint. To preserve the core PCA structural constraint, GPCA retains
column orthogonality but relaxes the unit-norm normalization. This
normalization is not intrinsic to the PCA constraint: the scale is already
fixed by the consistent estimator \(\hat{\bLambda}_k\) through
\(\hat{\bGamma}_k^\top\hat{\bSigma}\hat{\bGamma}_k=\hat{\bLambda}_k\).

While GPCA preserves the principal subspace spanned by \(\U_k\), it
corrects the eigenvalue scaling within that subspace by absorbing the scaling matrix \(\D_k^{1/2}\hat{\bLambda}_k^{-1/2}\) into the
sample eigenvectors. The resulting pair \((\hat{\bGamma}_k,\hat{\bSigma})\)  satisfies the fitted PCA constraint by construction.

\subsection{A natural extension of classical PCA}
\label{relation:to:pca}

For fixed \(p\), under Assumptions \ref{ass2}--\ref{ass4} and the additional condition \(\lambda_1=o(\sqrt n\,\lambda_k)\), we show that the GPCA estimators are asymptotically equivalent to their classical PCA counterparts in the relative Frobenius norm. Specifically, we compare \(\hat{\bGamma}_k\) with \(\U_k\), \(\hat{\bSigma}\) with \(\S_k\), and the joint estimator \((\hat{\bGamma}_k,\hat{\bSigma})\) with \((\U_k,\S_k)\) through their fitted projected covariances, namely, \(\hat{\bGamma}_k^\top\hat{\bSigma}\hat{\bGamma}_k\) with \(\U_k^\top\S_k\U_k\).

For \(1\leq i\leq k\), since \(\hat{\lambda}_i\) is a consistent estimator of \(\lambda_i\), we have
\begin{equation}\label{ratio}
\begin{aligned}
\frac{d_i}{\hat{\lambda}_i}-1
=\frac{\lambda_i}{\hat{\lambda}_i}\frac{d_i}{\lambda_i}-1
=\frac{d_i}{\lambda_i}-1+o_p(1).
\end{aligned}
\end{equation}
By \eqref{ratio} and \eqref{pca:consistency:eigenvector:4}, for \(1\leq i\leq k\),
\begin{equation*}
\begin{aligned}
\frac{d_i}{\hat{\lambda}_i}-1
&=\frac{d_i-\lambda_i}{\lambda_i}+o_p(1)\\
&=\frac{O_p(\lambda_1/\sqrt n)+o(\lambda_k)}{\lambda_i}+o_p(1)
=o_p(1),
\end{aligned}
\end{equation*}
where the last equality uses \(\lambda_i\geq\lambda_k\) and \(\lambda_1=o(\sqrt n\,\lambda_k)\).

Consequently, in the relative Frobenius norm,
\[
\frac{\Vert\hat{\bGamma}_k^\top\hat{\bGamma}_k-\I_k\Vert_{F}}{\Vert\I_k\Vert_{F}}
=\frac{1}{\sqrt{k}}\Vert\hat{\bLambda}_k^{-1}\D_k-\I_k\Vert_{F}\xrightarrow{p}0,
\]
\[
\frac{\Vert\hat{\bGamma}_k-\U_k\Vert_{F}}{\Vert\U_k\Vert_{F}}
=\frac{1}{\sqrt{k}}\Vert\D_k^{1/2}\hat{\bLambda}_k^{-1/2}-\I_k\Vert_{F}\xrightarrow{p}0,
\]
\[
\frac{\Vert\hat{\bSigma}-\S_k\Vert_{F}}{\Vert\S_k\Vert_{F}}
=\frac{\Vert\U_k\D_k^{1/2}(\hat{\bLambda}_k^{2}\D_k^{-2}-\I_k)\D_k^{1/2}\U_k^\top\Vert_{F}}{\Vert\S_k\Vert_{F}}\xrightarrow{p}0,
\]
where the equality in the third display follows from \(\|\S_k\|_F=\|\D_k\|_F\) and \(\U_k^\top\U_k=\I_k\), and
\[
\frac{\Vert\hat{\bGamma}_k^\top\hat{\bSigma}\hat{\bGamma}_k-\U_k^\top\S_k\U_k\Vert_{F}}{\Vert\U_k^\top\S_k\U_k\Vert_{F}}
=\frac{\Vert\hat{\bLambda}_k-\D_k\Vert_{F}}{\Vert\D_k\Vert_{F}}\xrightarrow{p}0,
\]
where the final limit follows from \(\hat{\lambda}_i/d_i\to1\) for \(1\leq i\leq k\), established above.

These results show that, in the fixed-\(p\) regime, the relative Frobenius distances between \(\hat{\bGamma}_k\) and \(\U_k\), between \(\hat{\bSigma}\) and \(\S_k\), and between \(\hat{\bGamma}_k^\top\hat{\bSigma}\hat{\bGamma}_k\) and \(\U_k^\top\S_k\U_k\) all vanish in probability. In particular, although \(\hat{\bGamma}_k\) is not column-orthonormal, its columns are mutually orthogonal and become asymptotically column-orthonormal, since \(\hat{\bGamma}_k^\top\hat{\bGamma}_k\xrightarrow{p}\I_k\). Therefore, in the fixed-\(p\) regime, GPCA can be viewed as a natural extension of classical PCA. 

\section{Consistency}
\label{gpca:consistency}
In this section, we study the consistency of \(\hat{\bGamma}_k\) and \(\hat{\bSigma}\), defined in \eqref{estimate:gamma} and \eqref{estimate:sigma}, respectively.

\subsection{Theoretical tools}
To establish consistency, we need a key result, namely Lemma \ref{theorem:Ledoit:Peche:2011}, which was first proved under a finite twelfth-moment condition in \cite{Ledoit:Peche:2011} and was later revisited in \cite{Ledoit:Wolf:2012, Ledoit:Wolf:2015}. Monte Carlo simulations in \cite{Ledoit:Wolf:2012, Ledoit:Wolf:2015} suggested that this assumption may not be needed in practice and could be replaced by the existence of a finite fourth moment. A natural question then arises: what tools are needed to achieve the optimal moment condition? The key challenge lies in relaxing the moment condition in the concentration inequality cited from \cite{Bai:Silverstein:1995}, namely Lemma \ref{lemma:Ledoit:Peche:2011}. The concentration inequality in Theorem \ref{large deviation} provides such a relaxation under the finite fourth-moment condition in Assumption \ref{ass4}, and it plays the same role as Lemma \ref{lemma:Ledoit:Peche:2011} in the argument of Lemma \ref{theorem:Ledoit:Peche:2011}. Consequently, the proof of Lemma \ref{theorem:Ledoit:Peche:2011} carries over under the finite fourth-moment condition.

Next, we establish a key concentration inequality under the finite fourth-moment condition, which includes the deviation between the sample covariance matrix and the population covariance matrix as a special case.

\begin{theorem}\label{large deviation}
	Let \(\Z=[\z_1,\ldots,\z_n]^\top\in\mathbb{R}^{n\times p}\). Suppose that the $Z_{ij}$ are independent and identically distributed random variables with $\mathbb{E}(Z_{ij})=0$, $\mathrm{Var}(Z_{ij})=1$, and $\mathbb{E}(Z_{ij}^4)=\xi<\infty$. For any $n\times n$ positive semidefinite matrix $\A$, let $l_1\geq\cdots\geq l_n$ denote its eigenvalues. Then
	\[
	\left\Vert \frac{1}{n}\Z^\top\A\Z-\frac{1}{n}\tr(\A)\I \right\Vert
	=\mathcal{O}_p(p\bar l /\sqrt{n}),
	\]
	where $\bar l=\left(\frac{1}{n}\sum_{s=1}^n l_s^2\right)^{1/2}$.
\end{theorem}

As a direct consequence of Theorem \ref{large deviation}, we obtain the following corollary.

\begin{corollary}\label{large deviation:2}
	Under the assumptions of Theorem \ref{large deviation}, let \(\Y=\Z\tilde{\bSigma}^{1/2}\). Then
	\[
	\left\Vert
	\frac{1}{n}\Y^\top\A\Y-\frac{1}{n}\tr(\A)\tilde{\bSigma}
	\right\Vert
	=\mathcal{O}_p(\Vert\tilde{\bSigma}\Vert p\bar l /\sqrt{n}),
	\]
	where
	\(\bar l=\left(\frac{1}{n}\sum_{s=1}^n l_s^2\right)^{1/2}.\)
\end{corollary}

Theorem \ref{large deviation} and Corollary \ref{large deviation:2}  extend existing results in the literature, such as Lemmas \ref{lemma:spectral:bickel2008}, \ref{lemma:spectral:cai2016}, and \ref{lemma:Ledoit:Peche:2011}.

To compare our method with classical PCA, we need to characterize the limiting behavior of the diagonal entries of \(\U_k^\top\tilde{\bSigma}\U_k\).

\begin{theorem}\label{asym:diagonal}
	Suppose that Assumptions \ref{ass1}, \ref{ass4}-\ref{ass5} hold. For \(1\leq i\leq k\),
	\[
	\frac{\u_i^\top\tilde{\bSigma}\u_i}{\tilde{\lambda}_i^2/d_i}\xrightarrow{p}1.
	\]
\end{theorem}
Note that
\[
\tilde{\bLambda}_k^2\D_k^{-1}
=\Diag\{\tilde{\lambda}_1^2/d_1,\ldots,\tilde{\lambda}_k^2/d_k\}.
\]
Moreover,
\[
\Diag\{\U_k^\top\tilde{\bSigma}\U_k\}
=\Diag\{\u_1^\top\tilde{\bSigma}\u_1,\ldots,\u_k^\top\tilde{\bSigma}\u_k\}.
\]
By Theorem \ref{asym:diagonal},
\[
\u_i^\top\tilde{\bSigma}\u_i =\frac{\tilde{\lambda}_i^2}{d_i}\{1+o_p(1)\}, \quad 1\le i\le k.
\]
Equivalently, in matrix form,
\[
\Diag\{\U_k^\top\tilde{\bSigma}\U_k\} = \tilde{\bLambda}_k^2\D_k^{-1} + \Diag\{\frac{\tilde{\lambda}_i^2}{d_i} o_p(1)\}.
\]
Since these relative deviations are asymptotically negligible for the purposes of the subsequent proof, we write, for simplicity,
\[
\Diag\{\U_k^\top\tilde{\bSigma}\U_k\} = \tilde{\bLambda}_k^2\D_k^{-1},
\]
where the equality is understood up to an asymptotically negligible relative error.

\subsection{Consistency of GPCA}
\label{generalized:asym}

We first establish that, with \(\hat{\bGamma}_k\) as the estimator of \(\bGamma_k\), the projected covariance \(\hat{\bGamma}_k^\top\bSigma\hat{\bGamma}_k\) consistently estimates the signal projected covariance \(\bGamma_k^\top\bSigma\bGamma_k\) in the relative Frobenius norm.

\begin{theorem}\label{theorem:consistency:eigenvector}
Suppose that Assumptions \ref{ass1}--\ref{ass5} hold. Then
\[
\frac{\Vert\hat{\bGamma}_k^\top\bSigma\hat{\bGamma}_k-\bGamma_k^\top\bSigma\bGamma_k\Vert_{F}}{\Vert\bGamma_k^\top\bSigma\bGamma_k\Vert_{F}}
\xrightarrow{p}0.
\]
\end{theorem}

We then show that, with \(\hat{\bSigma}\) as the  estimator of \(\bSigma\), the fitted projected covariance \(\hat{\bGamma}_k^\top\hat{\bSigma}\hat{\bGamma}_k\) consistently estimates the projected covariance \(\hat{\bGamma}_k^\top\bSigma\hat{\bGamma}_k\) in the relative Frobenius norm.

\begin{theorem}\label{theorem:consistency:covariance}
Suppose that Assumptions \ref{ass1}--\ref{ass5} hold. Then
\[
\frac{\Vert\hat{\bGamma}_k^\top(\hat{\bSigma}-\bSigma)\hat{\bGamma}_k\Vert_{F}}{\Vert\hat{\bGamma}_k^\top\bSigma\hat{\bGamma}_k\Vert_{F}}
\xrightarrow{p}0.
\]
\end{theorem}

Finally, we show that with \((\hat{\bGamma}_k,\hat{\bSigma})\) as the joint estimator of \((\bGamma_k,\bSigma)\), the fitted projected covariance \(\hat{\bGamma}_k^\top\hat{\bSigma}\hat{\bGamma}_k\) consistently estimates the signal projected covariance \(\bGamma_k^\top\bSigma\bGamma_k\) in the relative Frobenius norm.

\begin{theorem}\label{theorem:consistency:diagonal}
Suppose that Assumptions \ref{ass1}--\ref{ass5} hold. Then
\begin{equation*}
\frac{\Vert\hat{\bGamma}_k^\top\hat{\bSigma}\hat{\bGamma}_k-\bGamma_k^\top\bSigma\bGamma_k\Vert_{F}}{\Vert\bGamma_k^\top\bSigma\bGamma_k\Vert_{F}}\xrightarrow{p}0.
\end{equation*}
\end{theorem}

\subsection{Comparison with classical PCA}\label{comparison:generalized}

Unlike many existing methods, GPCA can directly control the bias in the diagonal entries of the projected covariance matrix. In particular, under Assumptions \ref{ass1}--\ref{ass2} and \ref{ass4}--\ref{ass5}, we show that, for the standard spiked covariance model, GPCA yields smaller relative deviations than classical PCA in the metrics \eqref{tag:a}--\eqref{tag:c}. For brevity, all details are provided in Section \ref{details:1} of the Supplementary Material.

\section{Applications}
\label{denoising}

In this section, we apply the GPCA estimator \(\hat{\bSigma}\) to matrix denoising  and clustering.

\subsection{GPCA for matrix denoising}\label{GPCA:denoising}

Recall that \(\hat{\bSigma}=\U_k(\hat{\bLambda}_k^2\D_k^{-1})\U_k^\top\), which is a low-rank estimator of \(\bSigma\). GPCA estimates \(\bSigma\) through the leading \(k\) sample eigenvectors \(\U_k\) rather than the full sample covariance matrix \(\S\). This is a reasonable approach: since \(\U_k^\top\S_k\U_k=\U_k^\top\S\U_k=\D_k\), the full-rank matrix \(\S\) and the low-rank matrix \(\S_k\) are equivalent from the perspective of \(\U_k\). Since \(\hat{\bSigma}\) is low-rank, it is natural to evaluate it through the projected covariance \(\hat{\bGamma}_k^\top\hat{\bSigma}\hat{\bGamma}_k\). Given \(\hat\bGamma_k\), the fitted projected covariance \(\hat\bGamma_k^\top\hat\bSigma\hat\bGamma_k\) is a consistent estimator of \(\hat\bGamma_k^\top\bSigma\hat\bGamma_k\) (see Theorem \ref{theorem:consistency:covariance}).

However, this consistency result relies on a preliminary estimator \(\hat{\bGamma}_k\). In the following, we show that even if we replace \(\hat{\bGamma}_k\) by \(\U_k\), the fitted projected covariance \(\U_k^\top\hat{\bSigma}\U_k\) is still a consistent estimator of \(\U_k^\top\bSigma\U_k\) in the relative Frobenius norm.

\begin{theorem}\label{matrix:denoising}
	Suppose that Assumptions \ref{ass1}--\ref{ass5} hold. Then
	\[
	\frac{\Vert\U_k^\top(\hat{\bSigma}-\bSigma)\U_k\Vert_{F}}{\Vert\U_k^\top\bSigma\U_k\Vert_{F}}
	\xrightarrow{p}0.
	\]
\end{theorem}

The quantity in Theorem \ref{matrix:denoising} can be interpreted as a DCD measure evaluated after projection onto \(\U_k\), and can be viewed as a variant of the DCD measure in \eqref{tag:b}. For reference, we define the measure as
\[
\mathrm{DCD_F}(\hat{\bSigma},\bSigma;\U_k)
=
\frac{\Vert\U_k^\top(\hat{\bSigma}-\bSigma)\U_k\Vert_{F}}
{\Vert\U_k^\top\bSigma\U_k\Vert_{F}}.
\tag{d}\label{tag:d}
\]
When the projection is onto the full space, that is, replacing \(\U_k\) by the \(p\times p\) identity matrix \(\I_p\), the corresponding DCD measure becomes
\[
\mathrm{DCD_F}(\hat{\bSigma},\bSigma;\I_p)
=
\frac{\Vert\I_p^\top(\hat{\bSigma}-\bSigma)\I_p\Vert_{F}}
{\Vert\I_p^\top\bSigma\I_p\Vert_{F}}
=
\frac{\Vert\hat{\bSigma}-\bSigma\Vert_{F}}
{\Vert\bSigma\Vert_{F}}.
\tag{e}\label{tag:e}
\]

From the perspective of matrix denoising, the measure in \eqref{tag:e} quantifies the global relative Frobenius error between the denoised low-rank estimator \(\hat{\bSigma}\) and the true low-rank signal covariance matrix \(\bSigma\). In matrix denoising, relative Frobenius error is a standard criterion for evaluating low-rank matrix recovery; hence \eqref{tag:e} provides a natural global measure for comparing GPCA with classical PCA and other denoising methods, such as WSC. 

In particular, we compare \(\hat{\bSigma}\) with \(\S_k\) from the perspective of matrix denoising. Under Assumptions \ref{ass1}--\ref{ass2} and \ref{ass4}--\ref{ass5}, by the metric \eqref{tag:b}, we show in Section \ref{comparison:generalized} that, given \(\hat{\bGamma}_k\), the GPCA estimator \(\hat{\bSigma}\) yields a smaller relative deviation than the classical PCA estimator \(\S_k\).

Next, we show that when \(\hat{\bGamma}_k\) is replaced by \(\U_k\), the GPCA estimator \(\hat{\bSigma}\) remains better than the classical PCA estimator \(\S_k\) for the standard spiked covariance model. For brevity, all details are provided in Section \ref{details:2} of the Supplementary Material.

\subsection{GPCA for clustering}
 Since the GPCA estimator \(\hat{\bSigma}\) can be viewed as a bias-corrected extension of the PCA estimator \(\S_k\), the GPCA score matrix provides a natural input for clustering, especially in high-dimensional settings.
 
The PCA score matrix is $\mathbf{P}_k=\Y\U_k$, the sample covariance of which is 
\begin{equation}\label{eq:pca-clustering}
\frac{1}{n}\mathbf{P}_k^{\top}\mathbf{P}_k=\U_k^{\top}\S\U_k
=\U_k^{\top}\S_k\U_k=\D_k.
\end{equation}
Applying K-means to the score matrix $\mathbf{P}_k$ yields a PCA-based clustering. In
high-dimensional regimes, however, the
PCA estimator $\S_k$ deviates
substantially from $\bSigma$ in terms of the projected covariance, that is, $\D_k$ deviates
substantially from the diagonal of $\U_k^\top\bSigma\U_k$,  and this deviation is carried
directly into the PCA scores.
 
To reduce this deviation while retaining the same leading-$k$ subspace, we reweight
the columns of $\U_k$ using the consistent signal eigenvalue estimate
$\hat{\bLambda}_k$. Let
\begin{equation}\label{eq:gpca-clustering}
  \hat{\T}_k=\U_k\D_k^{-1}\hat{\bLambda}_k,
\end{equation}
and let $\G_k=\Y\hat{\T}_k$ be the GPCA score matrix. By \eqref{eq:pca-clustering} and \eqref{eq:gpca-clustering}, the sample covariance of $\G_k$ is
\begin{equation*}
\frac{1}{n}\G_k^{\top}\G_k=\hat{\T}_k^{\top}\S\hat{\T}_k
=\U_k^{\top}\hat\bSigma\U_k
=\hat{\bLambda}_k^2\D_k^{-1},
\end{equation*}
which coincides with the projection of \eqref{estimate:sigma}  onto $\U_k$.

While the principal subspace remains unchanged, that is, $\operatorname{col}(\hat{\T}_k)=\operatorname{col}(\U_k)$, the correction enters through the diagonal factor $\D_k^{-1}\hat{\bLambda}_k$. As shown in Section \ref{GPCA:denoising} (see Section \ref{details:2} for details), under the standard spiked covariance model, the
GPCA estimator $\hat{\bSigma}$ attains a smaller relative deviation than the
PCA estimator $\S_k$ in terms of the projected covariance, that is, the reweighted diagonal
scale $\hat{\bLambda}_k^2\D_k^{-1}$ approximates the diagonal of
$\U_k^{\top}\bSigma\U_k$ more closely than $\D_k$ does. 

Applying K-means to the score matrix $\G_k$ yields a GPCA-based clustering that can modestly improve upon PCA-based clustering. A full analysis of this procedure and its comparison with PCA-based clustering are deferred to a companion paper.

\section{Simulation studies}
\label{section:simulation}
In this section, we conduct numerical simulations to systematically compare the estimation performance of the proposed GPCA with that of four existing methods, namely HeteroPCA \citep{Zhang:Cai:Wu:2022}, Deflated HeteroPCA \citep{Zhou:Chen:2025}, Classical PCA and WSC \citep{leeb2021optimal}. Since OptShrink \citep{Nadakuditi:2017} was not specifically designed for heteroskedastic PCA and has already been compared with related methods in \citet{Zhang:Cai:Wu:2022} and \citet{leeb2021optimal}, we omit it from the simulation studies to avoid redundant comparisons and conserve space. Nevertheless, OptShrink \citep{Nadakuditi:2017} is included in the real-data analysis. To ensure the reliability of the experimental results, we perform 200 independent Monte Carlo replications under each experimental setting and report the average value of each evaluation metric across these replications.

Since preliminary simulation results indicate that $\mathrm{DCD_F}(\hat{\mathbf{\Sigma}},\mathbf{\Sigma};\hat{\mathbf{\Gamma}}_{k})$ and $\mathrm{DCD_F}(\hat{\mathbf{\Sigma}},\mathbf{\Sigma};\mathbf{U}_{k})$ exhibit similar trends across different experimental setting, we adopt the following four metrics to comprehensively assess the estimation performance of different methods: (a) $\mathrm{DED_F}(\hat{\mathbf{\Gamma}}_{k},\mathbf{\Gamma}_{k})$, (b) $\mathrm{DCD_F}(\hat{\mathbf{\Sigma}},\mathbf{\Sigma};\hat{\mathbf{\Gamma}}_{k})$, (c) $\mathrm{DJD_F}(\hat{\mathbf{\Gamma}}_{k},\hat{\mathbf{\Sigma}})$, and (e) $\mathrm{DCD_F}(\hat{\mathbf{\Sigma}},\mathbf{\Sigma};\mathbf{I}_{p})$. For both HeteroPCA and Deflated HeteroPCA, we set the number of iterations to $20$ to maintain consistency in the experimental settings. For WSC, we employ the noise covariance matrix estimator proposed in the original paper.

We evaluate the estimation performance of the proposed GPCA (Section~\ref{generalized:pca}) under the model $\mathbf{Y}=\mathbf{X}+\mathbf{E}$. Specifically, the observations are independently and identically generated as
\[
\mathbf{Y}_i=\mathbf{\widetilde{\Sigma}}^{1/2}\mathbf{Z}_i,\quad i=1,\ldots,n,
\]
where $\mathbf{\widetilde{\Sigma}}=\mathbf{\Sigma}+\Phi$, and $\mathbf{\Sigma}=\bGamma\bLambda\bGamma^\top$ and $\mathbf{\Phi}$ denote the signal covariance matrix and the noise covariance matrix, respectively. To investigate the estimation performance of GPCA under different population distributions, we consider two settings: Gaussian and Student's $t$ distributions. Specifically, the random vectors $\mathbf{Z}_i$ are generated as follows:

(1) Student's $t$ distribution:
\[
Z_{ij}\overset{\mathrm{i.i.d.}}{\sim}\sqrt{\frac{3}{5}}\,t_5,\quad i=1,\ldots,n,\quad j=1,\ldots,p,
\]
where $t_5$ denotes the Student's $t$ distribution with five degrees of freedom.

(2) Gaussian distribution:
\[
Z_{ij}\overset{\mathrm{i.i.d.}}{\sim}\mathcal{N}(0,1),\quad i=1,\ldots,n,\quad j=1,\ldots,p.
\]

Both data-generating mechanisms ensure that $\mathbb{E}(\mathbf{Z}_i)=\mathbf{0}$ and $\cov(\mathbf{Z}_i)=\mathbf{I}_p$. Consequently, the observations have the same population covariance matrix under both distributions, namely, $\cov(\mathbf{Y}_i)=\widetilde{\mathbf{\Sigma}}$.

To construct the signal covariance matrix $\mathbf{\Sigma}$, we first generate a random matrix $\mathbf{A}\in\mathbb{R}^{p\times p}$ whose entries are independently drawn from the standard normal distribution $\mathcal{N}(0,1)$. We then perform singular value decomposition on $\mathbf{A}$ to obtain the orthogonal matrix $\bGamma\in\mathbb{R}^{p\times p}$ consisting of its left singular vectors. Let
$\mathbf{\Lambda}=\operatorname{Diag}\{\lambda_1,\ldots,\lambda_k,0,\ldots,0\}\in\mathbb{R}^{p\times p}$,
where $\lambda_1,\ldots,\lambda_k$ denote the $k$ nonzero signal eigenvalues. Finally, the noise covariance matrix is specified as
$\mathbf{\Phi}=\operatorname{Diag}\{\phi_1^2,\ldots,\phi_{p}^2\}$,
whose diagonal entries are generated according to the following scenarios:

Scenario 1: $\phi^2_{1}=\dots=\phi^2_{p}=\phi^2$.

Scenario 2: $\phi^2_{1},\dots, \phi^2_{p}\overset{\text{i.i.d.}}{\sim}\text{Unif}[0,0.5]$.

Scenario 3: For a given heterogeneity level $\gamma\geq 1$, define $a_j=1/\gamma+(1-1/\gamma)(j-1)/(p-1)$ and $\phi_j^2=\mu p a_j/\sum_{l=1}^p a_l$, $j=1,\ldots,p$, where $\mu=0.5$. This construction keeps the average noise variance fixed at $\mu$, while $\gamma$ controls the ratio of the maximum to the minimum noise variance.

These three scenarios are designed to systematically investigate the effects of the overall noise level and the degree of heteroskedasticity on estimation performance. Scenario~1 serves as the homoskedastic baseline, in which all noise variances are fixed at $\phi^2$. In Scenario~2, the noise variances are independently generated from a uniform distribution on \([0,0.5]\) to introduce heteroskedasticity. Scenario~3 considers a controlled heteroskedastic setting in which the average noise variance is fixed at $\mu=0.5$, while the degree of heteroskedasticity is controlled by systematically varying the heterogeneity parameter $\gamma$. Specifically, $\gamma$ is defined as the ratio of the maximum noise variance to the minimum noise variance, with larger values of $\gamma$ indicating a higher degree of heteroskedasticity.

\subsection{Simulation 1: Performance comparison of different methods under heteroskedastic noise with Student's $t$-distributed data}
\label{subsec:sim1_heteroskedasticity}
In this simulation, we investigate the estimation performance of the five methods under non-Gaussian data following a Student's \(t\)-distribution with five degrees of freedom and heteroskedastic noise, following the data generation schemes described in Scenarios 2 and 3. Specifically, we examine the effects of varying the sample size $n$, dimension $p$, signal strength $\lambda$, rank $k$, and heteroskedasticity level $\gamma$ on the estimation performance of these methods.

\begin{figure}[htbp]
	\centering
	\begin{subfigure}[b]{0.49\textwidth}
		\centering
		\includegraphics[width=\linewidth]{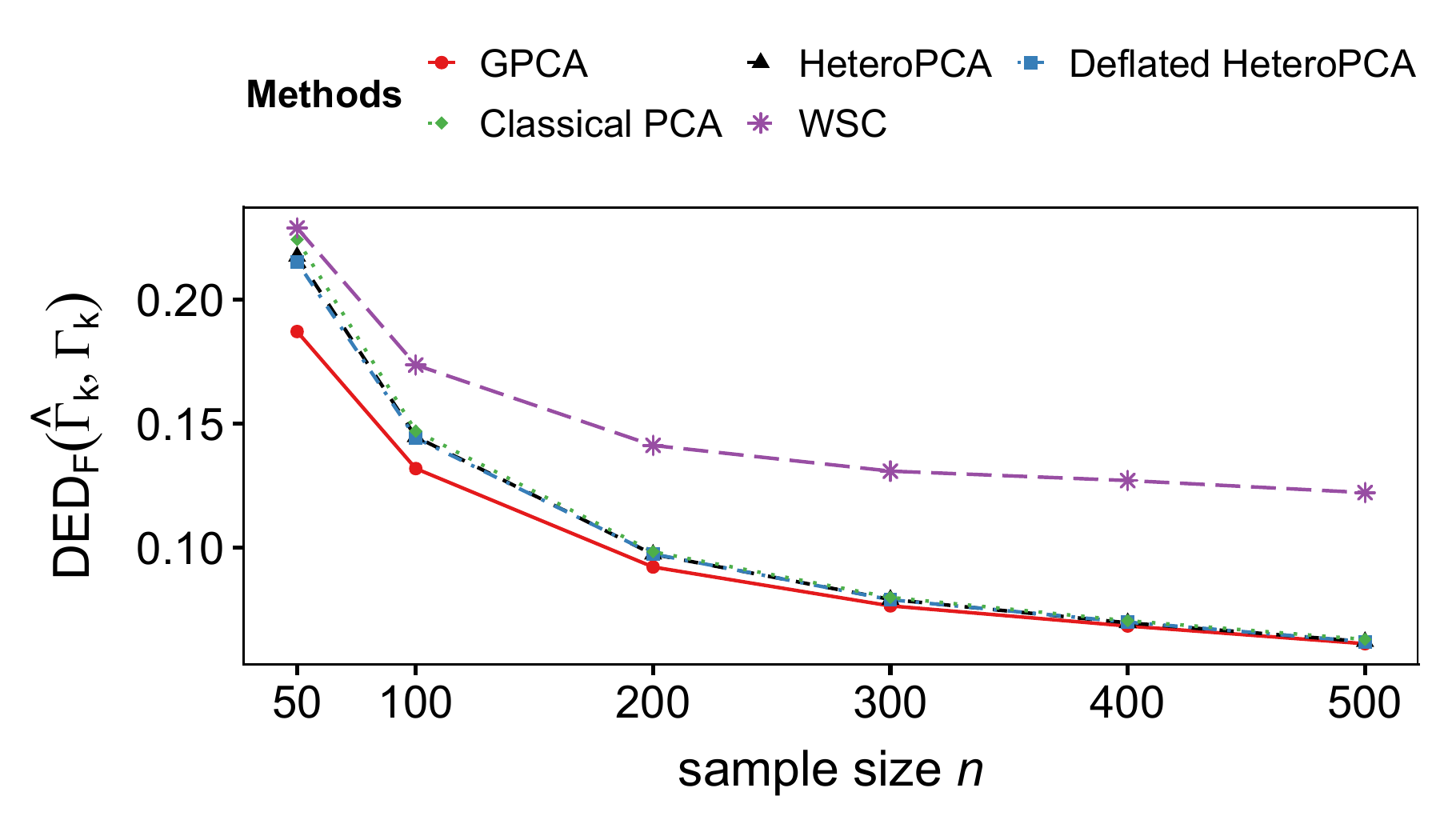}
	\end{subfigure}
	\hfill
	\begin{subfigure}[b]{0.49\textwidth}
		\centering
		\includegraphics[width=\linewidth]{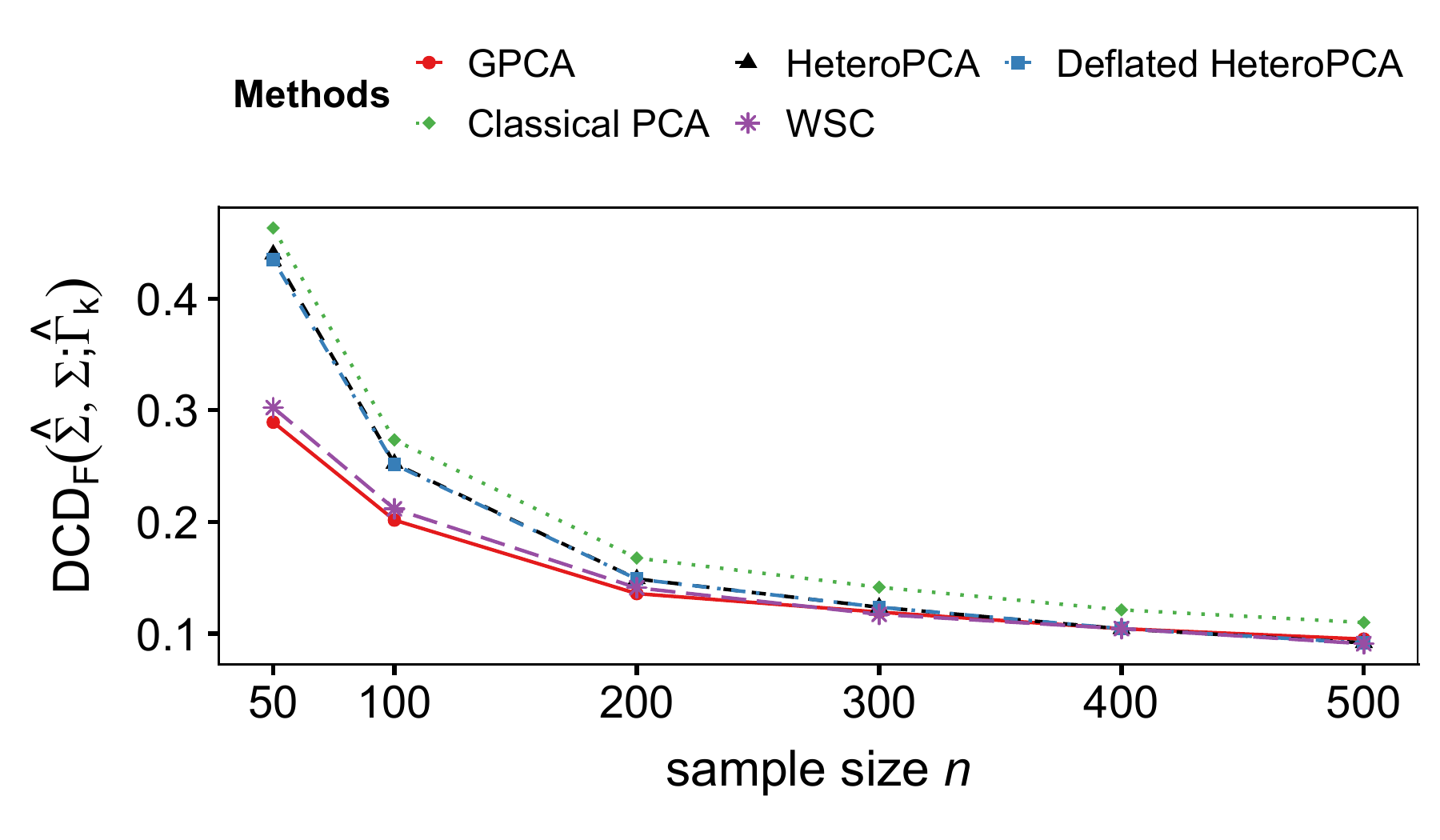}
	\end{subfigure}
	
	\begin{subfigure}[b]{0.49\textwidth}
		\centering
		\includegraphics[width=\linewidth]{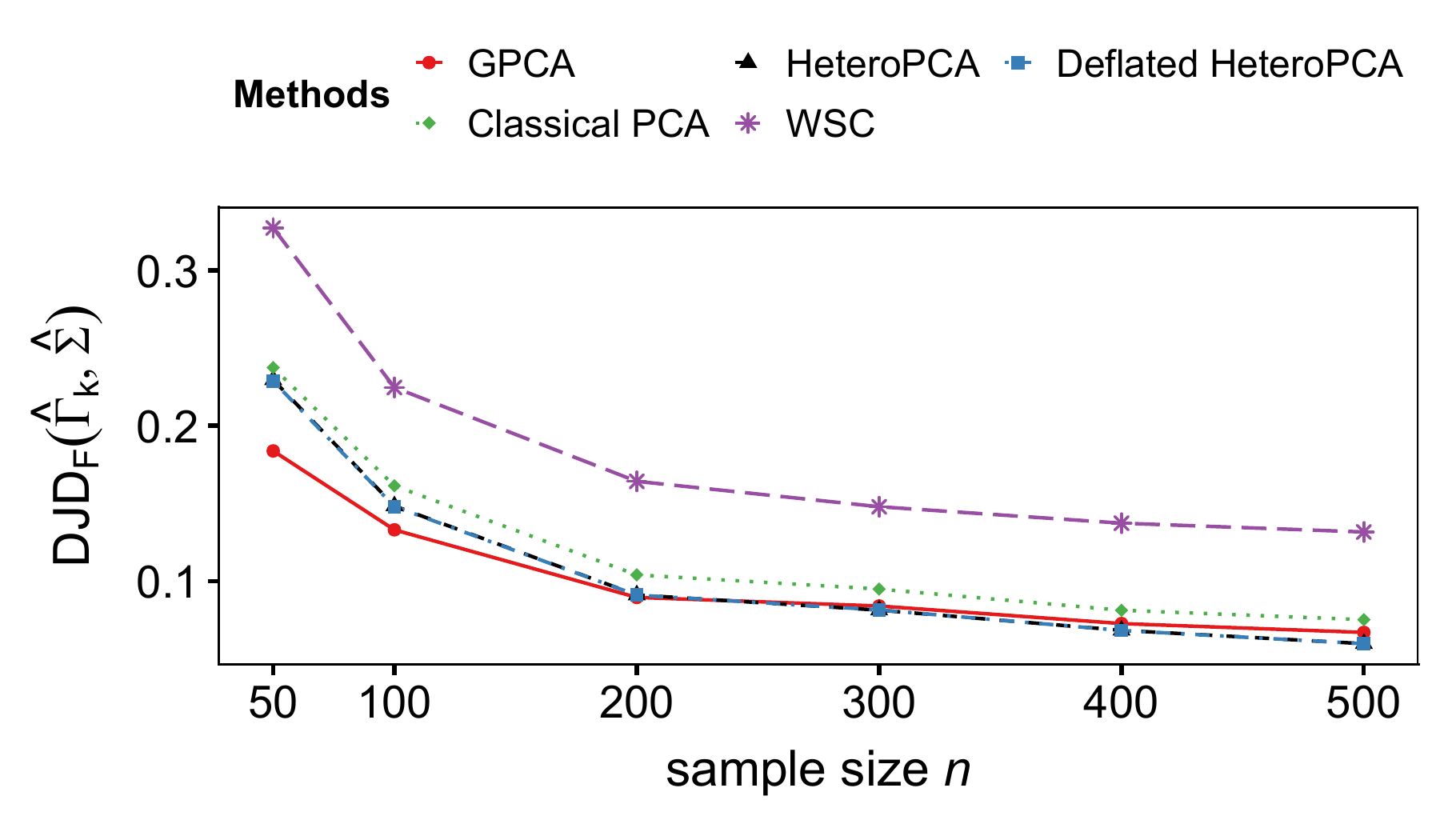}
	\end{subfigure}
	\hfill
	\begin{subfigure}[b]{0.49\textwidth}
		\centering
		\includegraphics[width=\linewidth]{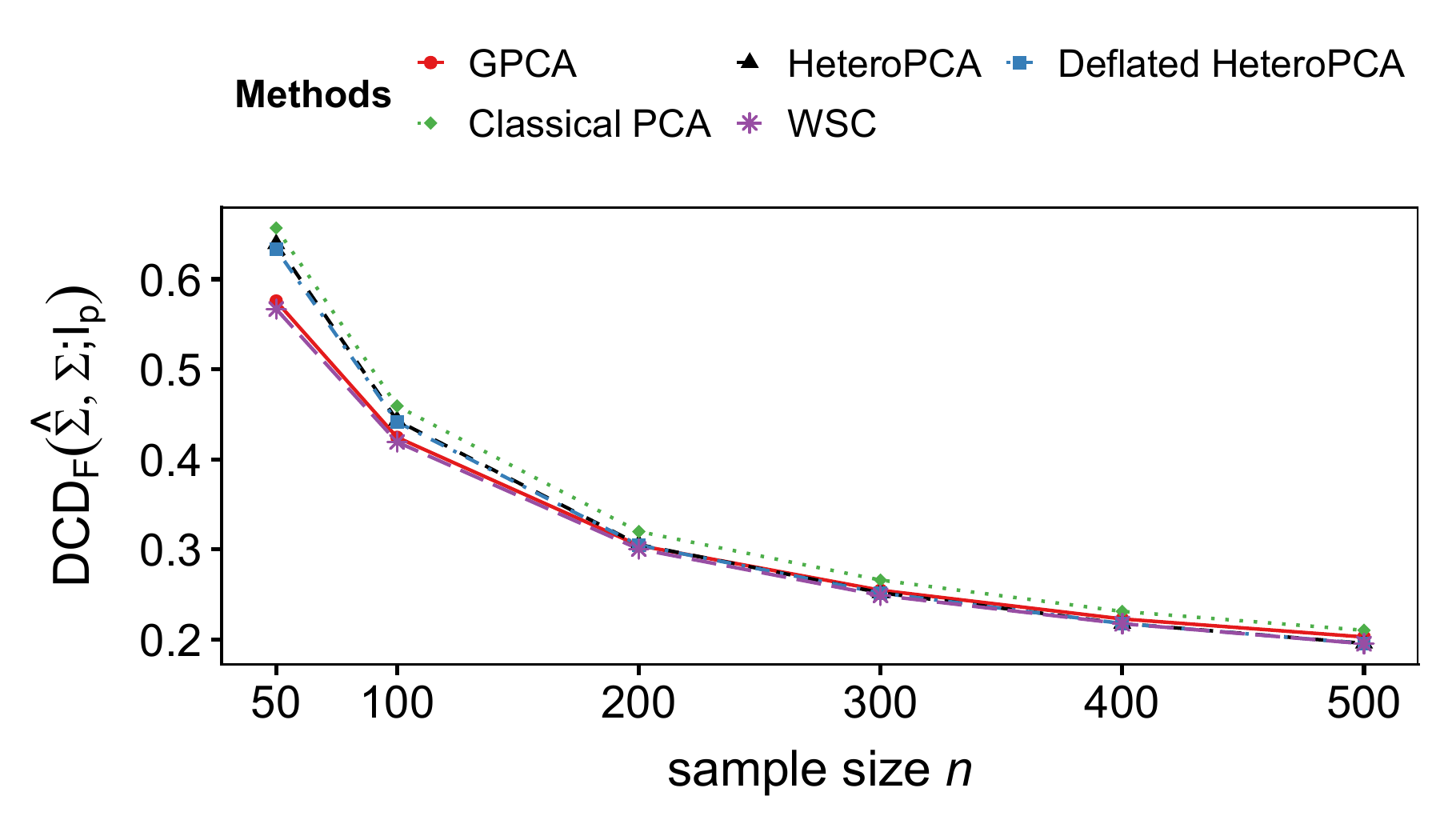}
	\end{subfigure}
	\caption{Effects of the sample size $n$ on estimation performance under Scenario 2 with Student's $t$-distributed data. The dimension is $p=200$, the nonzero signal eigenvalues are $(9,6,5)$, and the rank is $k=3$.}
	\label{fig:sim1_sample_size}
\end{figure}

We first investigate the estimation performance of different methods across sample sizes $n\in\{50,100,200,300,400,500\}$. We fix the dimension at $p=200$, the rank at $k=3$, and the nonzero signal eigenvalues at $(\lambda_1,\lambda_2,\lambda_3)=(9,6,5)$. We compare GPCA, HeteroPCA, Deflated HeteroPCA, Classical PCA, and WSC under four evaluation metrics. As shown in Figure~\ref{fig:sim1_sample_size}, the estimation errors of all five methods generally decrease as the sample size increases, with GPCA exhibiting favorable performance, particularly when $n<p=200$. Specifically, under $\mathrm{DED}_F(\hat{\mathbf{\Gamma}}_k,\mathbf{\Gamma}_k)$, GPCA achieves the smallest estimation error across all considered sample sizes. For $\mathrm{DCD}_F(\hat{\mathbf{\Sigma}},\mathbf{\Sigma};\hat{\mathbf{\Gamma}}_k)$ and $\mathrm{DCD}_F(\hat{\mathbf{\Sigma}},\mathbf{\Sigma};\mathbf{I}_p)$, GPCA and WSC generally yield relatively small estimation errors, with the differences among methods gradually diminishing as $n$ increases. Under $\mathrm{DJD}_F(\hat{\mathbf{\Gamma}}_k,\hat{\mathbf{\Sigma}})$, GPCA achieves the smallest or nearly smallest estimation error for most sample sizes, particularly when $n$ is relatively small. However, its error reduction gradually slows as $n$ increases, and its estimation error becomes slightly higher than that of certain competing methods in some cases. This behavior may be related to the estimation of nonzero signal eigenvalues, since the fixed signal-to-noise ratio in the current setting may not fully satisfy Assumption~\ref{ass3}, potentially limiting further improvements in estimation accuracy. 

\begin{figure}[htbp]
	\centering
	\begin{subfigure}[b]{0.49\textwidth}
		\centering
		\includegraphics[width=\linewidth]{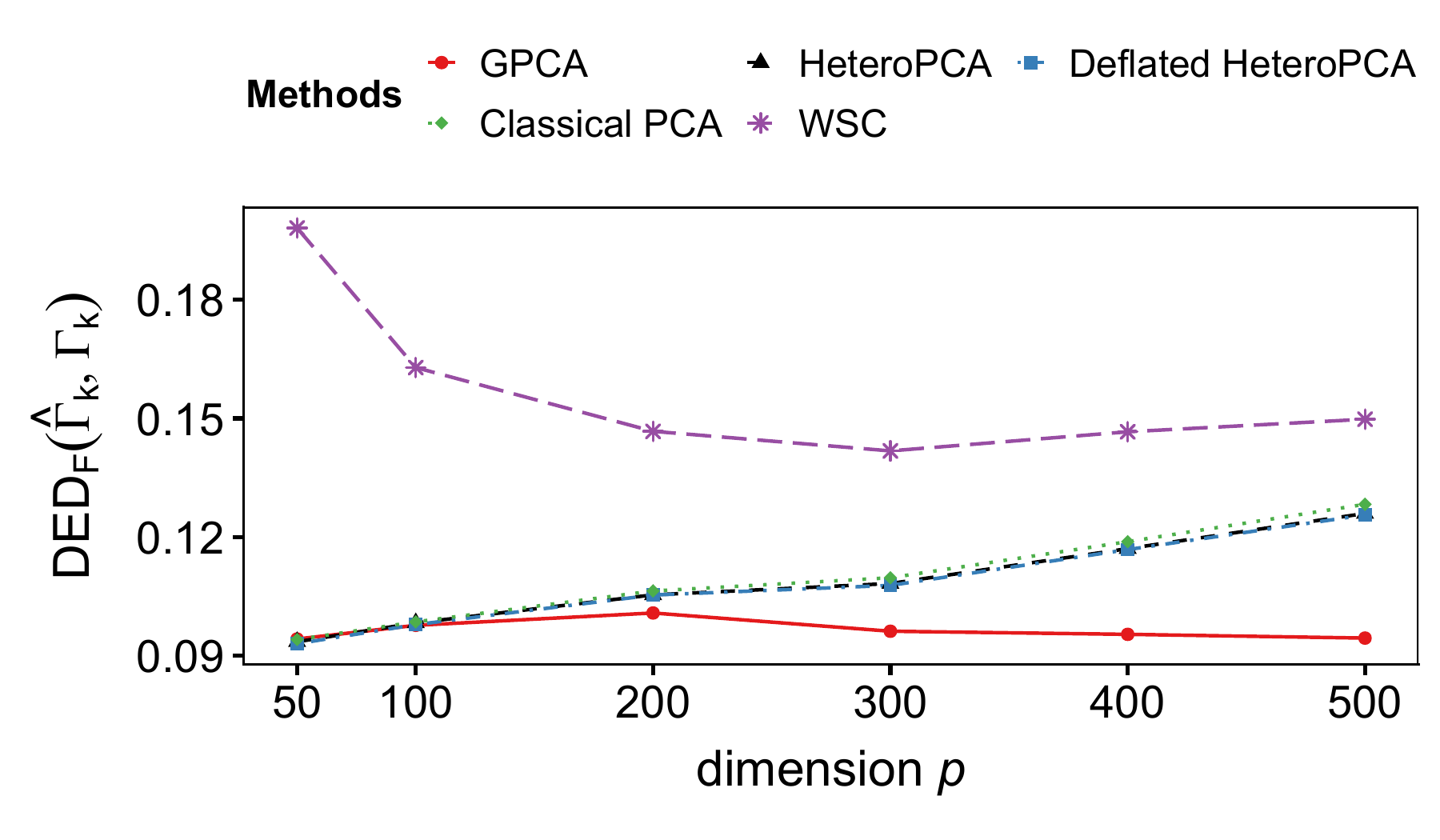}
	\end{subfigure}
	\hfill
	\begin{subfigure}[b]{0.49\textwidth}
		\centering
		\includegraphics[width=\linewidth]{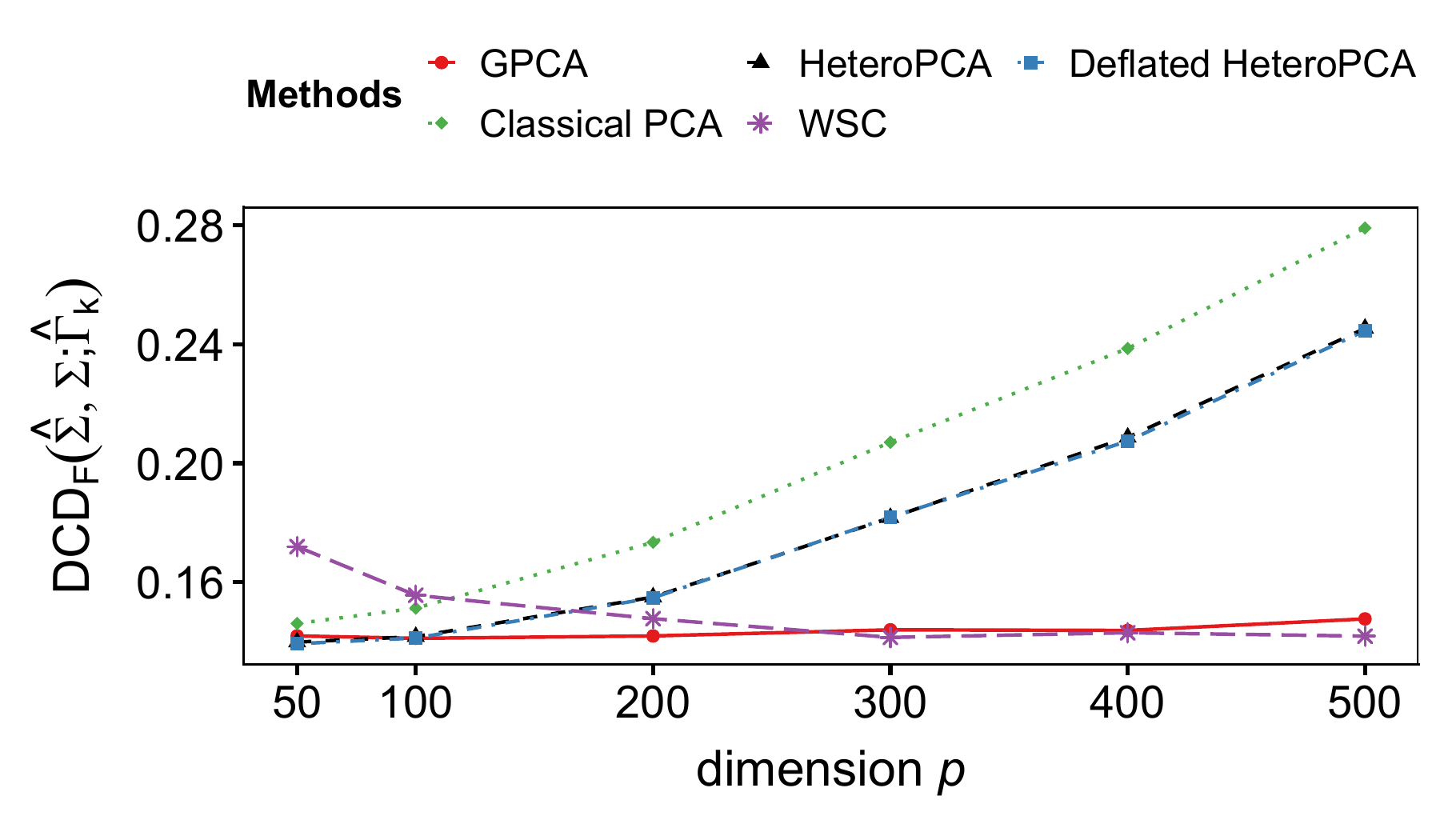}
	\end{subfigure}
	
	\begin{subfigure}[b]{0.49\textwidth}
		\centering
		\includegraphics[width=\linewidth]{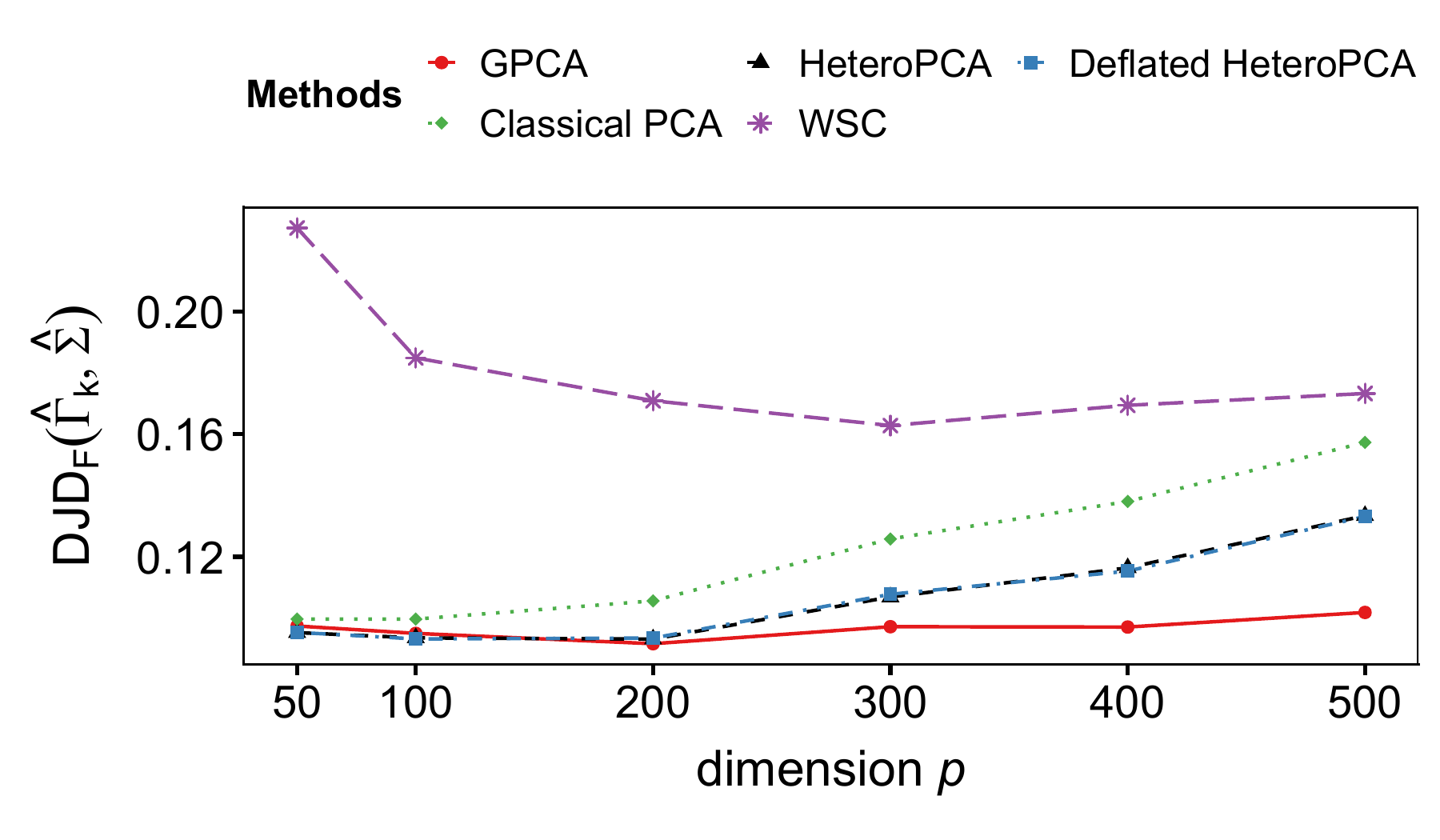}
	\end{subfigure}
	\hfill
	\begin{subfigure}[b]{0.49\textwidth}
		\centering
		\includegraphics[width=\linewidth]{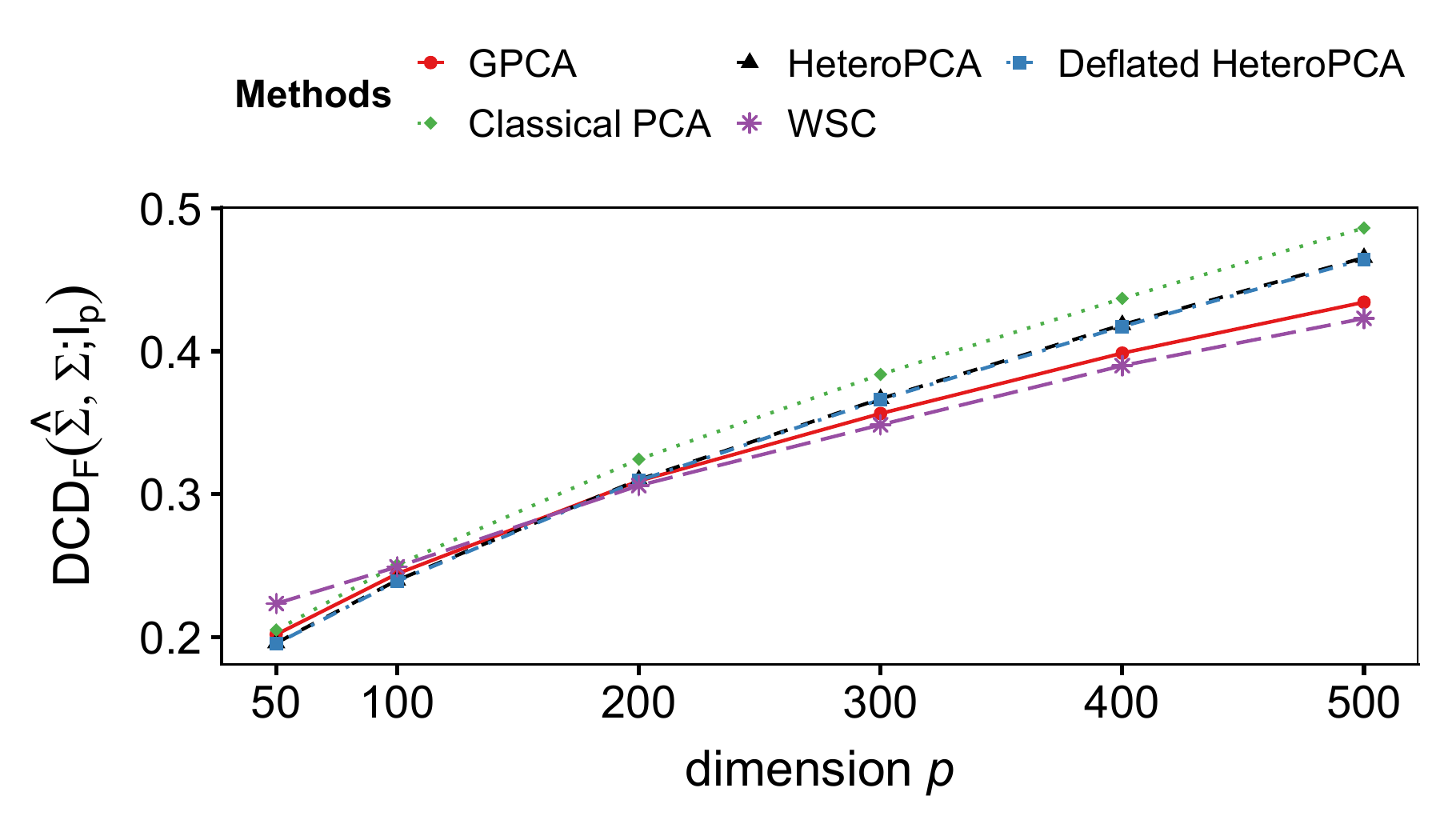}
	\end{subfigure}
	\caption{Effects of the dimension $p$ on estimation performance under Scenario 2 with Student's $t$-distributed data. The sample size is $n=200$, the nonzero signal eigenvalues are $(9,6,5)$, and the rank is $k=3$.}
	\label{fig:sim1_dimension}
\end{figure}

Next, we investigate the effect of the dimension $p\in\{50,100,200,300,400,500\}$ on estimation performance. We adopt the same experimental settings as in the previous experiment, except that the sample size is fixed at $n=200$ while the dimension $p$ varies. As shown in Figure~\ref{fig:sim1_dimension}, the estimation errors of the five methods exhibit different trends as $p$ increases. Under $\mathrm{DED}_F(\hat{\mathbf{\Gamma}}_k,\mathbf{\Gamma}_k)$ and $\mathrm{DJD}_F(\hat{\mathbf{\Gamma}}_k,\hat{\mathbf{\Sigma}})$, GPCA maintains relatively stable estimation errors of approximately $0.10$ and $0.12$, respectively, while the errors of several competing methods generally increase with $p$, particularly when $p>n=200$. For $\mathrm{DCD}_F(\hat{\mathbf{\Sigma}},\mathbf{\Sigma};\hat{\mathbf{\Gamma}}_k)$, GPCA and WSC yield relatively small estimation errors across the considered dimensions, whereas the errors of HeteroPCA, Deflated HeteroPCA, and Classical PCA increase noticeably as $p$ grows. Under $\mathrm{DCD}_F(\hat{\mathbf{\Sigma}},\mathbf{\Sigma};\mathbf{I}_p)$, the estimation errors of all five methods increase with the dimension, although GPCA and WSC generally exhibit relatively small errors. 

\begin{figure}[htbp]
	\centering
	\begin{subfigure}[b]{0.49\textwidth}
		\centering
		\includegraphics[width=\linewidth]{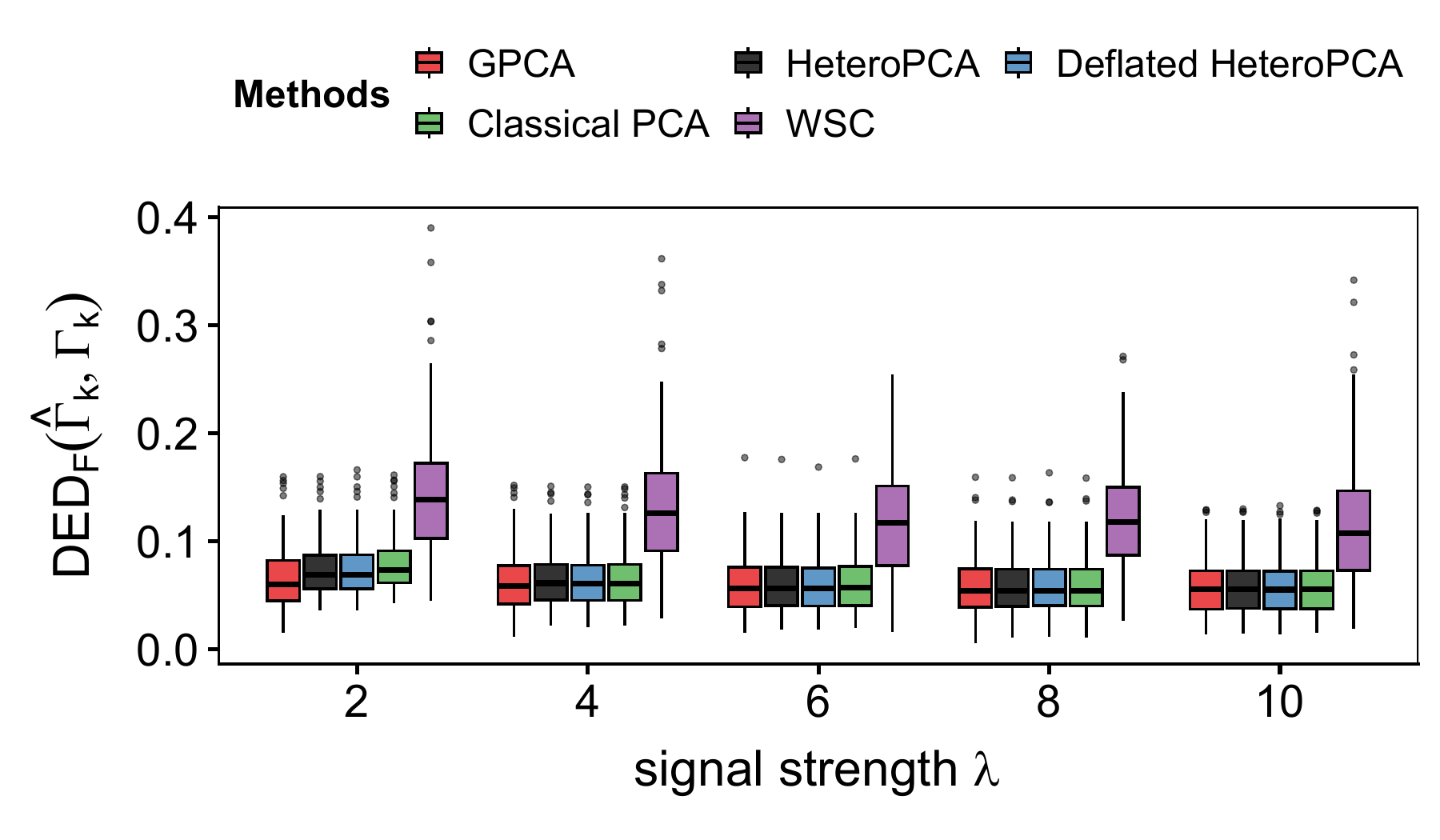}
	\end{subfigure}
	\hfill
	\begin{subfigure}[b]{0.49\textwidth}
		\centering
		\includegraphics[width=\linewidth]{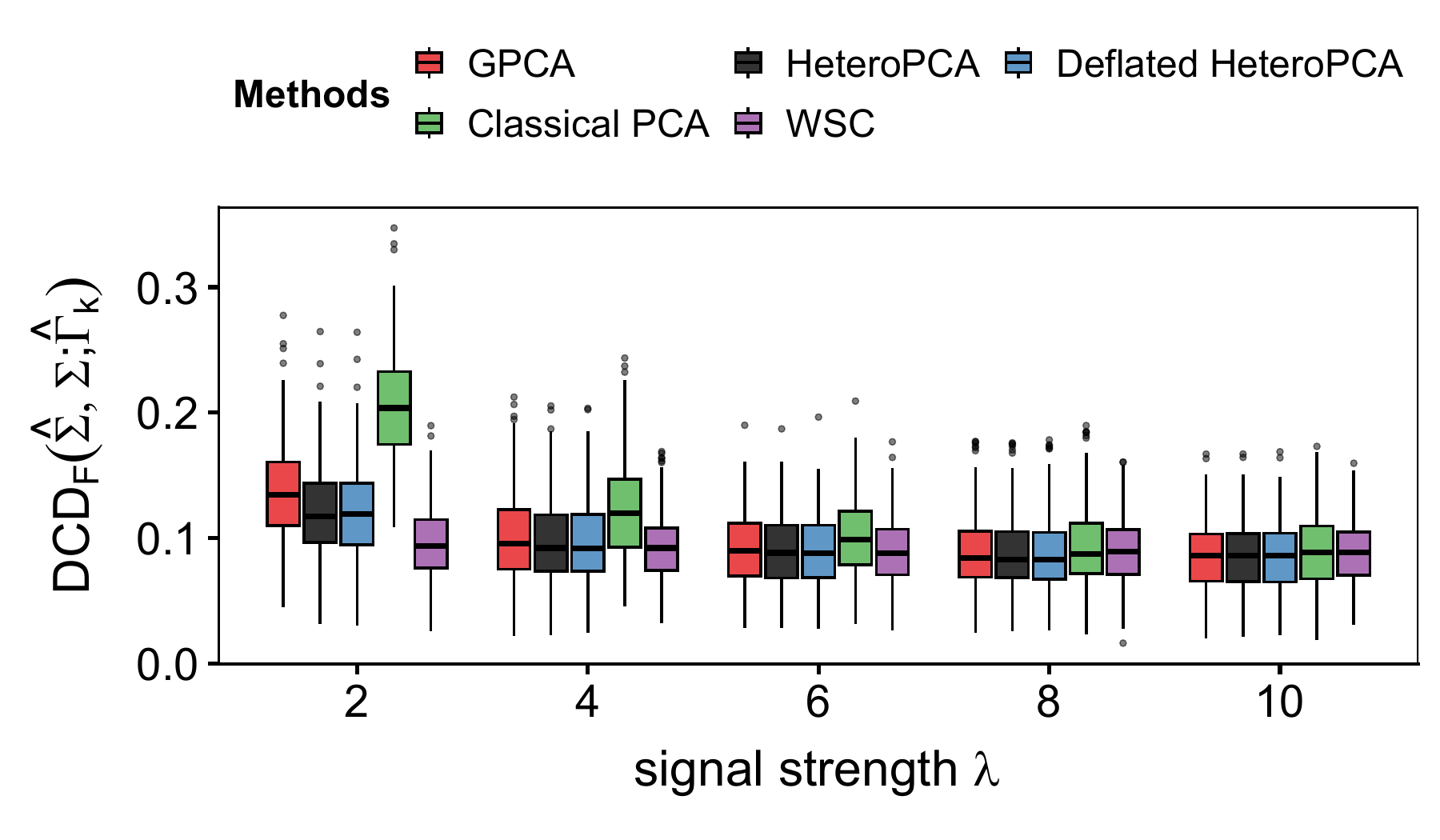}
	\end{subfigure}
	
	\begin{subfigure}[b]{0.49\textwidth}
		\centering
		\includegraphics[width=\linewidth]{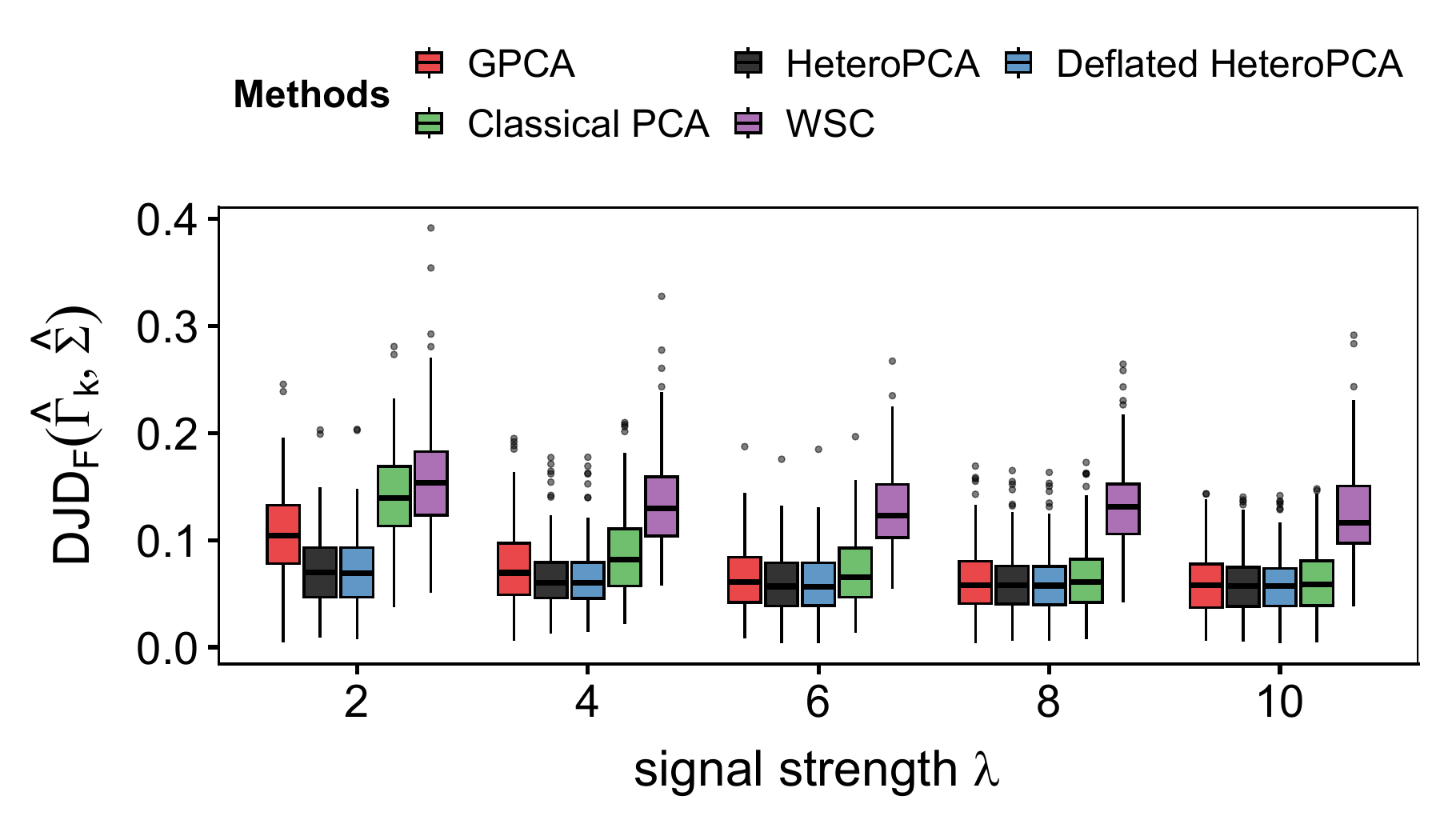}
	\end{subfigure}
	\hfill
	\begin{subfigure}[b]{0.49\textwidth}
		\centering
		\includegraphics[width=\linewidth]{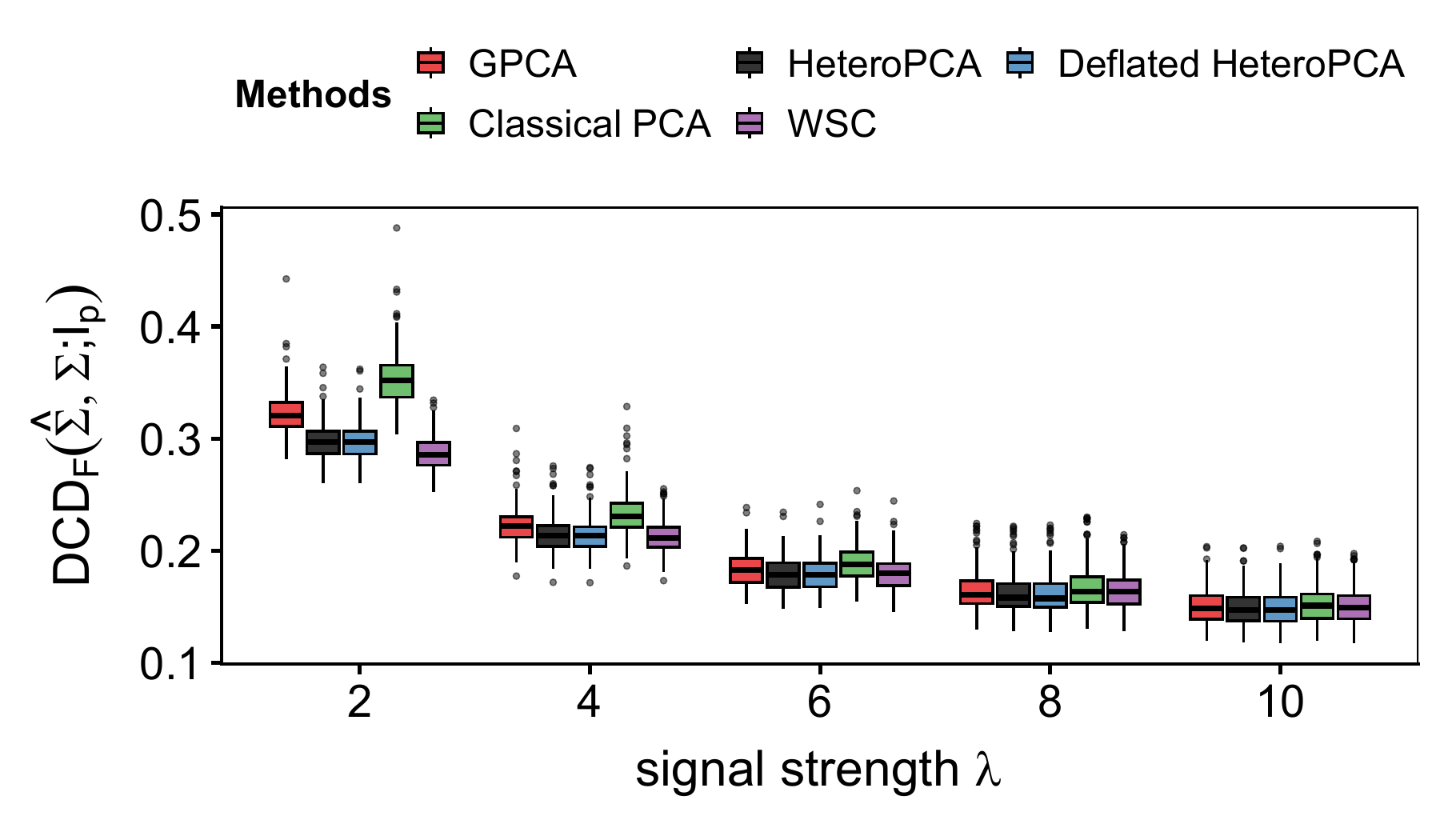}
	\end{subfigure}
	\caption{Effects of the signal strength $\lambda$ on estimation performance under Scenario 2 with Student's $t$-distributed data. The sample size is $n=500$, the dimension is $p=200$, the nonzero signal eigenvalues are \((1.8\lambda,1.2\lambda,\lambda)\), and the rank is $k=3$.}
	\label{fig:sim1_lambda_low}
\end{figure}

\begin{figure}[htbp]
	\centering
	\begin{subfigure}[b]{0.49\textwidth}
		\centering
		\includegraphics[width=\linewidth]{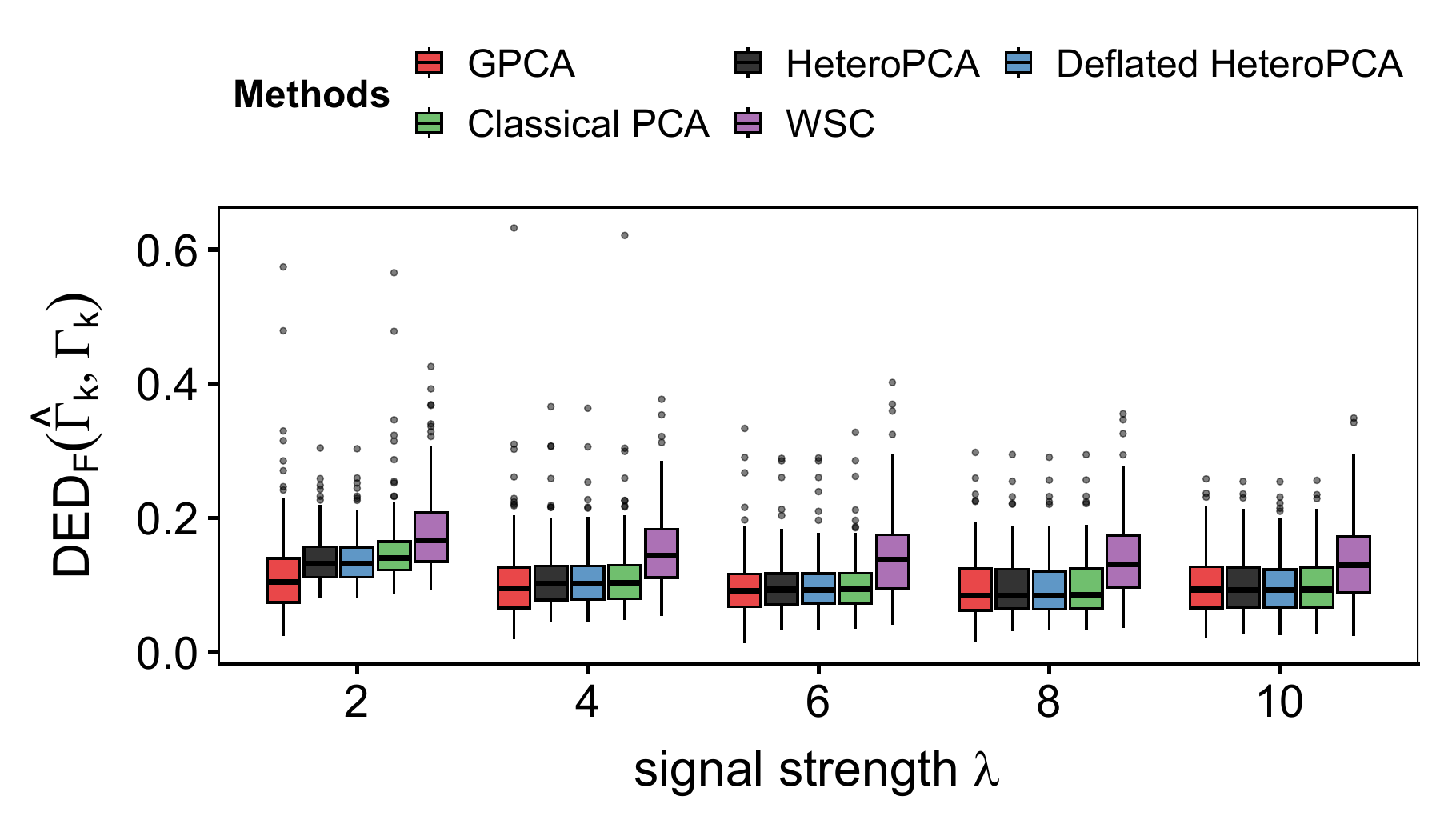}
	\end{subfigure}
	\hfill
	\begin{subfigure}[b]{0.49\textwidth}
		\centering
		\includegraphics[width=\linewidth]{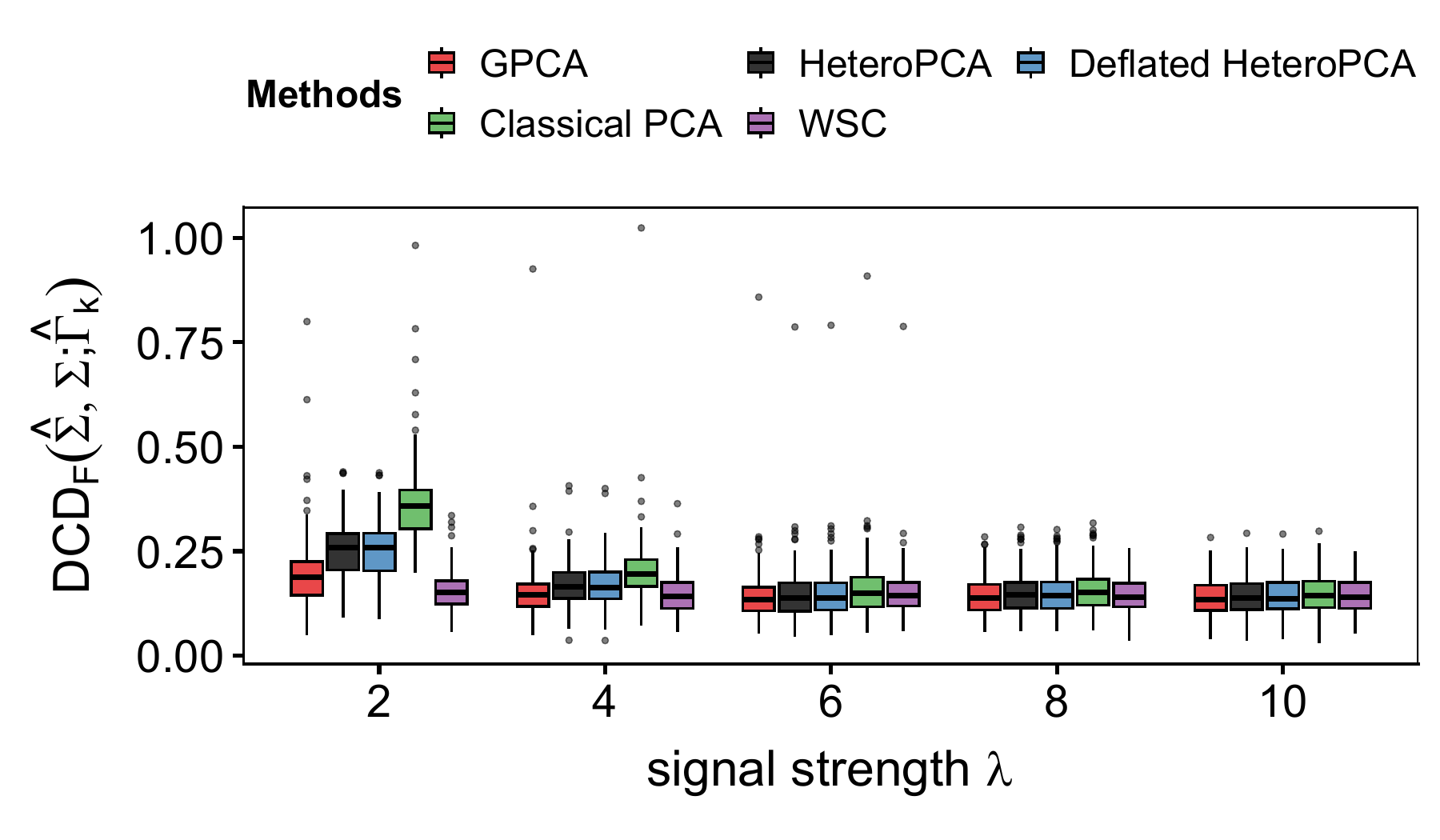}
	\end{subfigure}
	
	\begin{subfigure}[b]{0.49\textwidth}
		\centering
		\includegraphics[width=\linewidth]{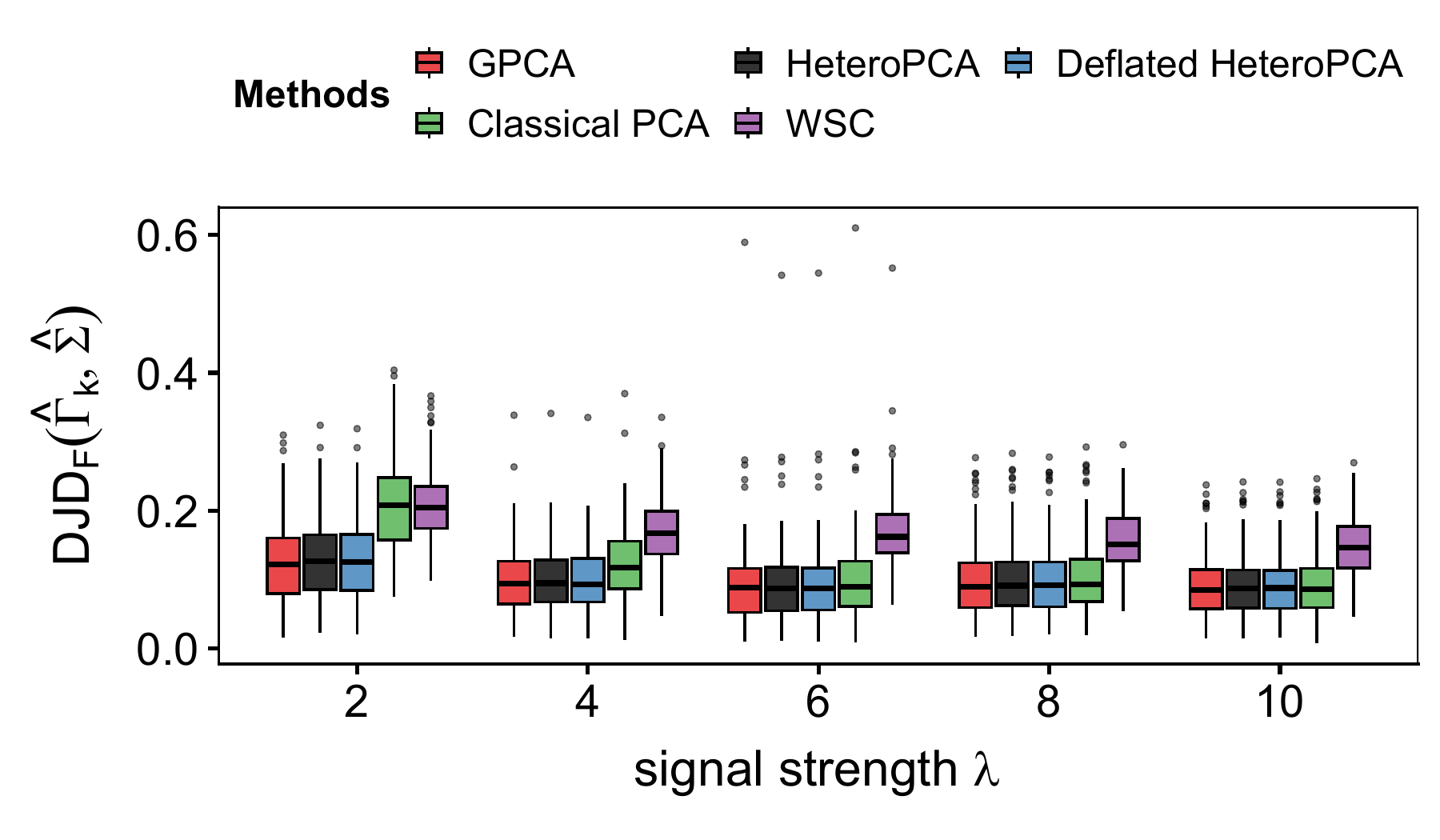}
	\end{subfigure}
	\hfill
	\begin{subfigure}[b]{0.49\textwidth}
		\centering
		\includegraphics[width=\linewidth]{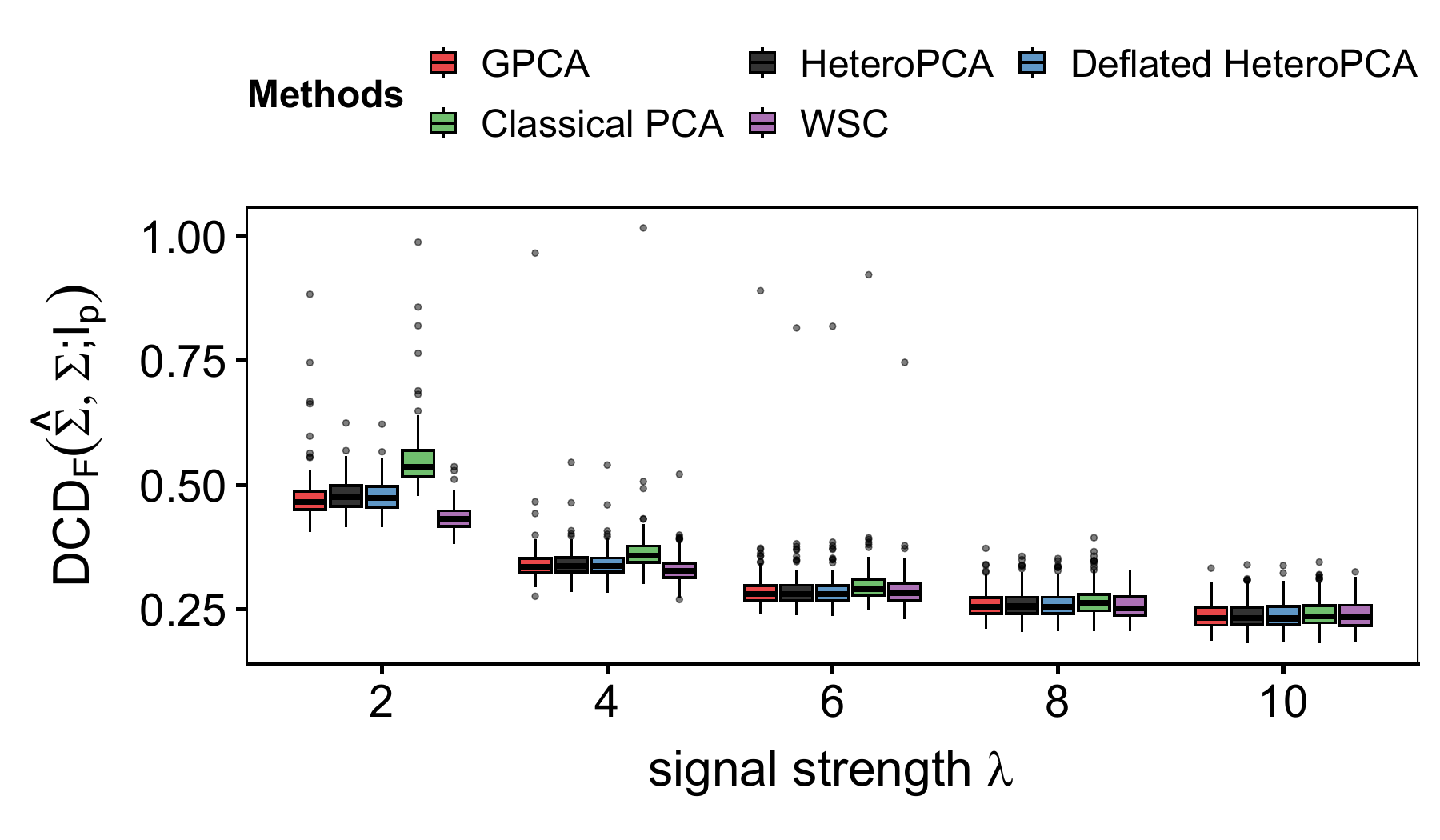}
	\end{subfigure}
	\caption{Effects of the signal strength $\lambda$ on estimation performance under Scenario 2 with Student's $t$-distributed data. The sample size is $n=200$, the dimension is $p=200$, the nonzero signal eigenvalues are \((1.8\lambda,1.2\lambda,\lambda)\), and the rank is $k=3$.}
	\label{fig:sim1_lambda_middle}
\end{figure}

\begin{figure}[htbp]
	\centering
	\begin{subfigure}[b]{0.49\textwidth}
		\centering
		\includegraphics[width=\linewidth]{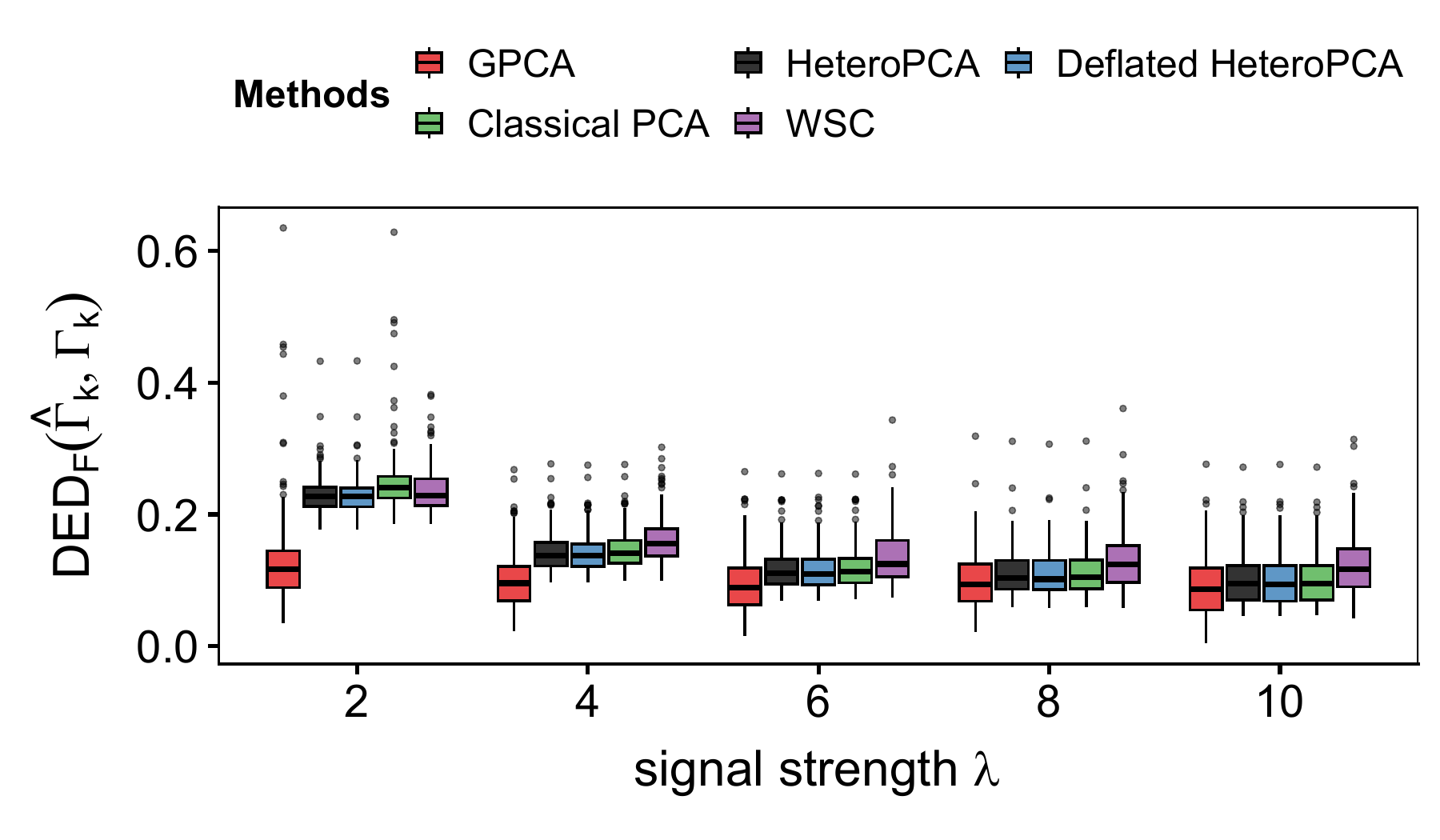}
	\end{subfigure}
	\hfill
	\begin{subfigure}[b]{0.49\textwidth}
		\centering
		\includegraphics[width=\linewidth]{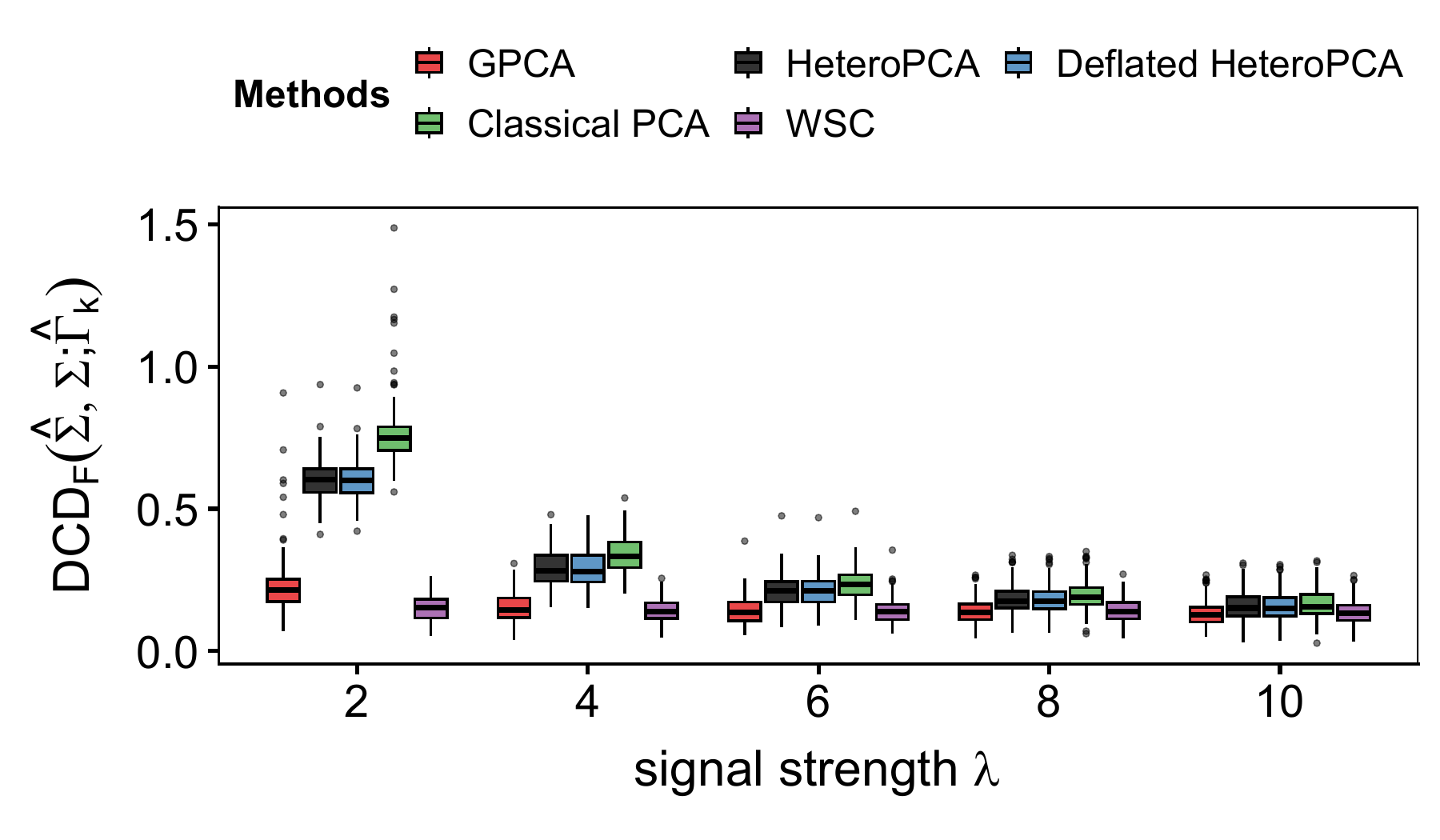}
	\end{subfigure}
	
	\begin{subfigure}[b]{0.49\textwidth}
		\centering
		\includegraphics[width=\linewidth]{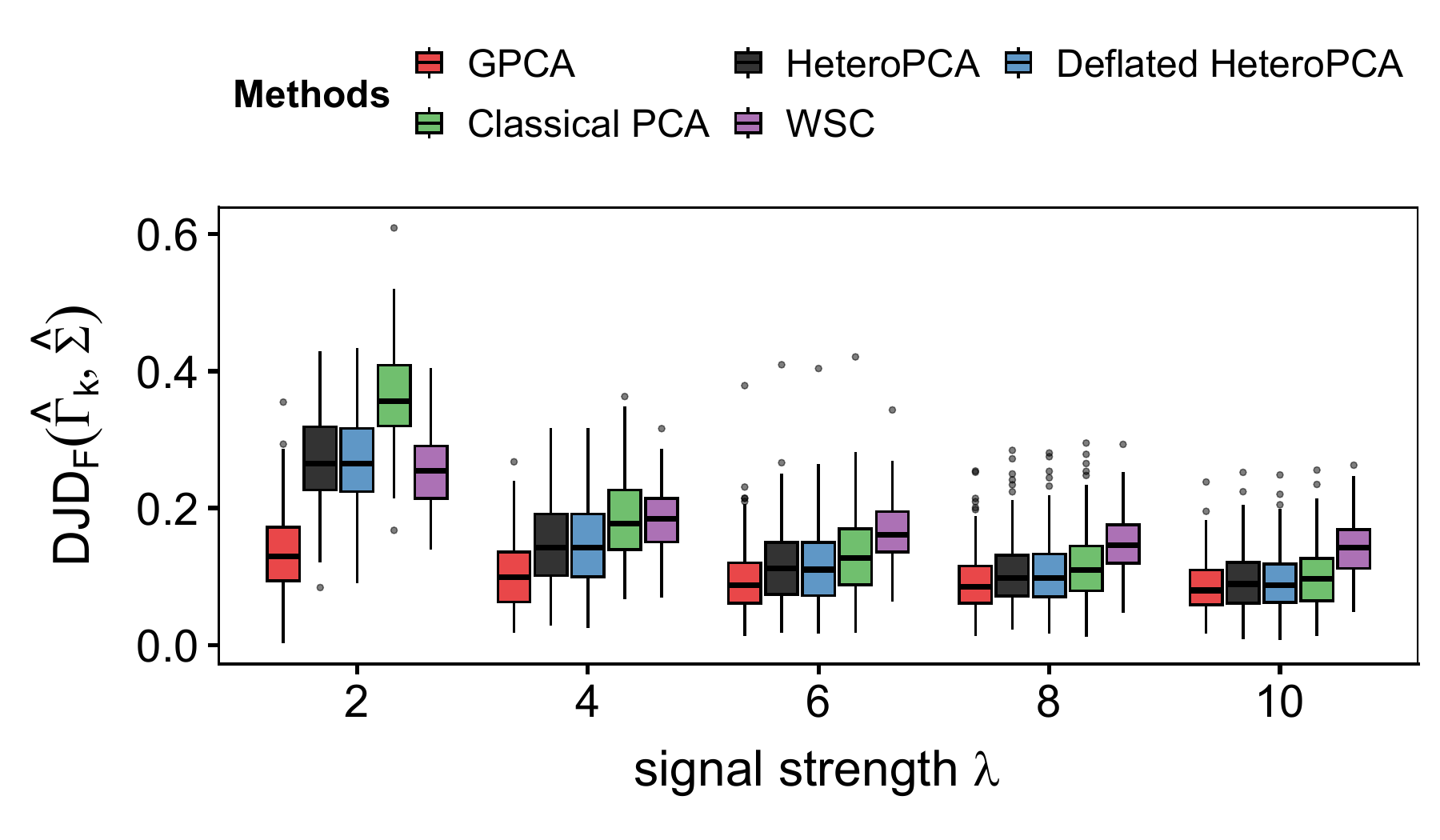}
	\end{subfigure}
	\hfill
	\begin{subfigure}[b]{0.49\textwidth}
		\centering
		\includegraphics[width=\linewidth]{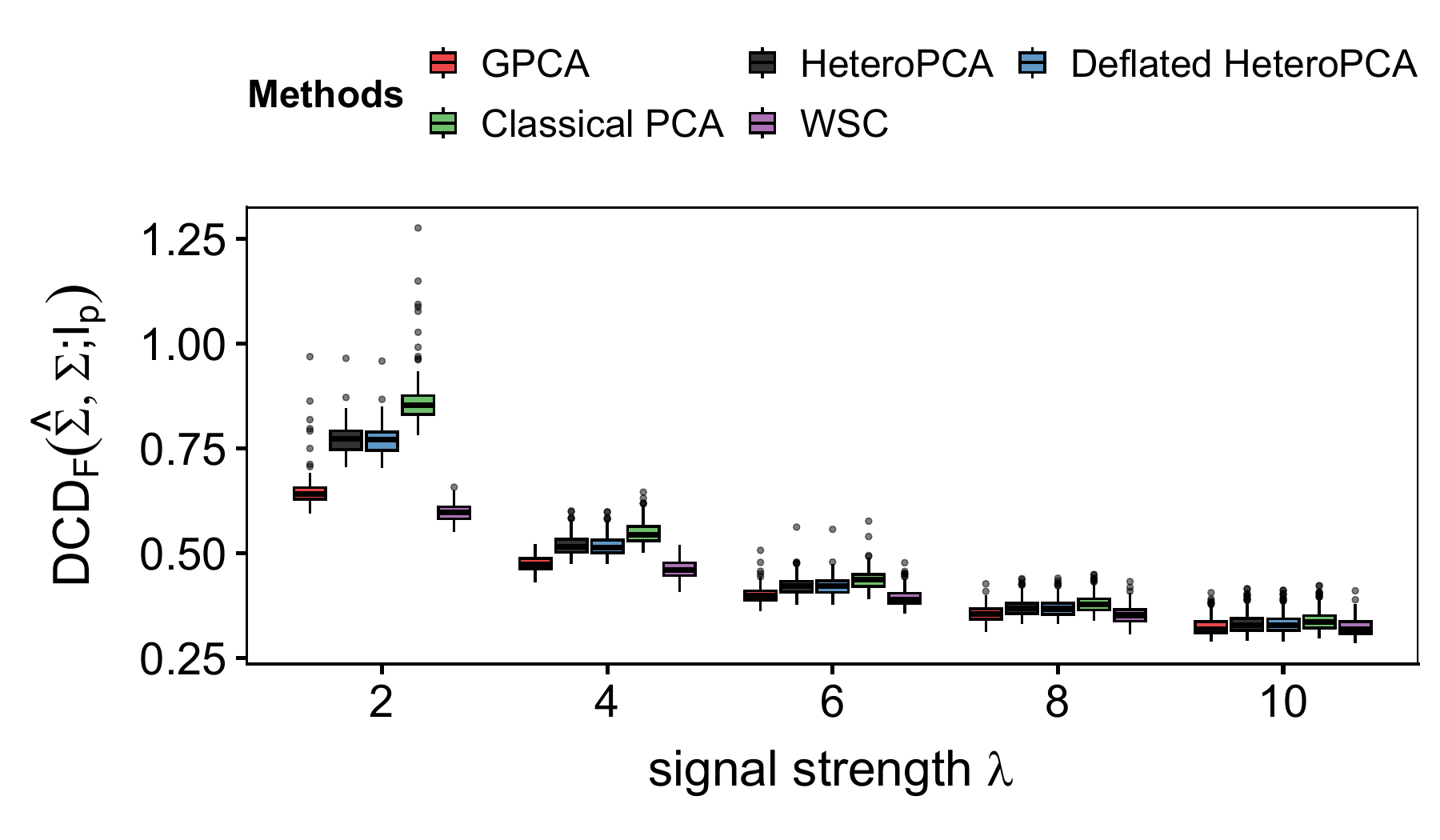}
	\end{subfigure}
	\caption{Effects of the signal strength $\lambda$ on estimation performance under Scenario 2 with Student's $t$-distributed data. The sample size is $n=200$, the dimension is $p=500$, the nonzero signal eigenvalues are \((1.8\lambda,1.2\lambda,\lambda)\), and the rank is $k=3$.}
	\label{fig:sim1_lambda_high}
\end{figure}

Third, we investigate the effect of signal strength on estimation performance. We fix the rank at $k=3$, with nonzero signal eigenvalues $(\lambda_1,\lambda_2,\lambda_3)=(1.8\lambda,1.2\lambda,\lambda)$, where $\lambda\in\{2,4,6,8,10\}$. We consider three settings, $(n,p)=(500,200)$, $(200,200)$, and $(200,500)$, corresponding to $p<n$, $p=n$, and $p>n$, respectively. The results are presented in Figures~\ref{fig:sim1_lambda_low}--\ref{fig:sim1_lambda_high}. Overall, the estimation errors of all five methods generally decrease as the signal strength increases, with the differences among methods gradually diminishing under certain evaluation metrics. When $p<n$, as shown in Figure~\ref{fig:sim1_lambda_low}, GPCA achieves relatively small estimation errors under the $\mathrm{DED}_F(\hat{\mathbf{\Gamma}}_k,\mathbf{\Gamma}_k)$ metric across all considered signal strengths. For the $\mathrm{DCD}_F(\hat{\mathbf{\Sigma}},\mathbf{\Sigma};\hat{\mathbf{\Gamma}}_k)$ and $\mathrm{DJD}_F(\hat{\mathbf{\Gamma}}_k,\hat{\mathbf{\Sigma}})$ metrics, GPCA exhibits relatively larger estimation errors under weak signals, but the differences from the competing methods gradually diminish as the signal strength increases. Under the $\mathrm{DCD}_F(\hat{\mathbf{\Sigma}},\mathbf{\Sigma};\mathbf{I}_p)$ metric, all methods except Classical PCA yield relatively similar estimation errors. When $p=n$, GPCA achieves relatively small estimation errors under the $\mathrm{DED}_F(\hat{\mathbf{\Gamma}}_k,\mathbf{\Gamma}_k)$ and $\mathrm{DJD}_F(\hat{\mathbf{\Gamma}}_k,\hat{\mathbf{\Sigma}})$ metrics, with more pronounced advantages under weak signals. For the $\mathrm{DCD}_F(\hat{\mathbf{\Sigma}},\mathbf{\Sigma};\hat{\mathbf{\Gamma}}_k)$ and $\mathrm{DCD}_F(\hat{\mathbf{\Sigma}},\mathbf{\Sigma};\mathbf{I}_p)$ metrics, GPCA and WSC exhibit comparable and relatively small estimation errors. When $p>n$, the overall performance of the methods follows a similar pattern to that observed when $p=n$. However, the advantages of GPCA become more pronounced under the $\mathrm{DED}_F(\hat{\mathbf{\Gamma}}_k,\mathbf{\Gamma}_k)$ and $\mathrm{DJD}_F(\hat{\mathbf{\Gamma}}_k,\hat{\mathbf{\Sigma}})$ metrics, particularly under weak signals.

\begin{figure}[htbp]
	\centering
	\begin{subfigure}[b]{0.49\textwidth}
		\centering
		\includegraphics[width=\linewidth]{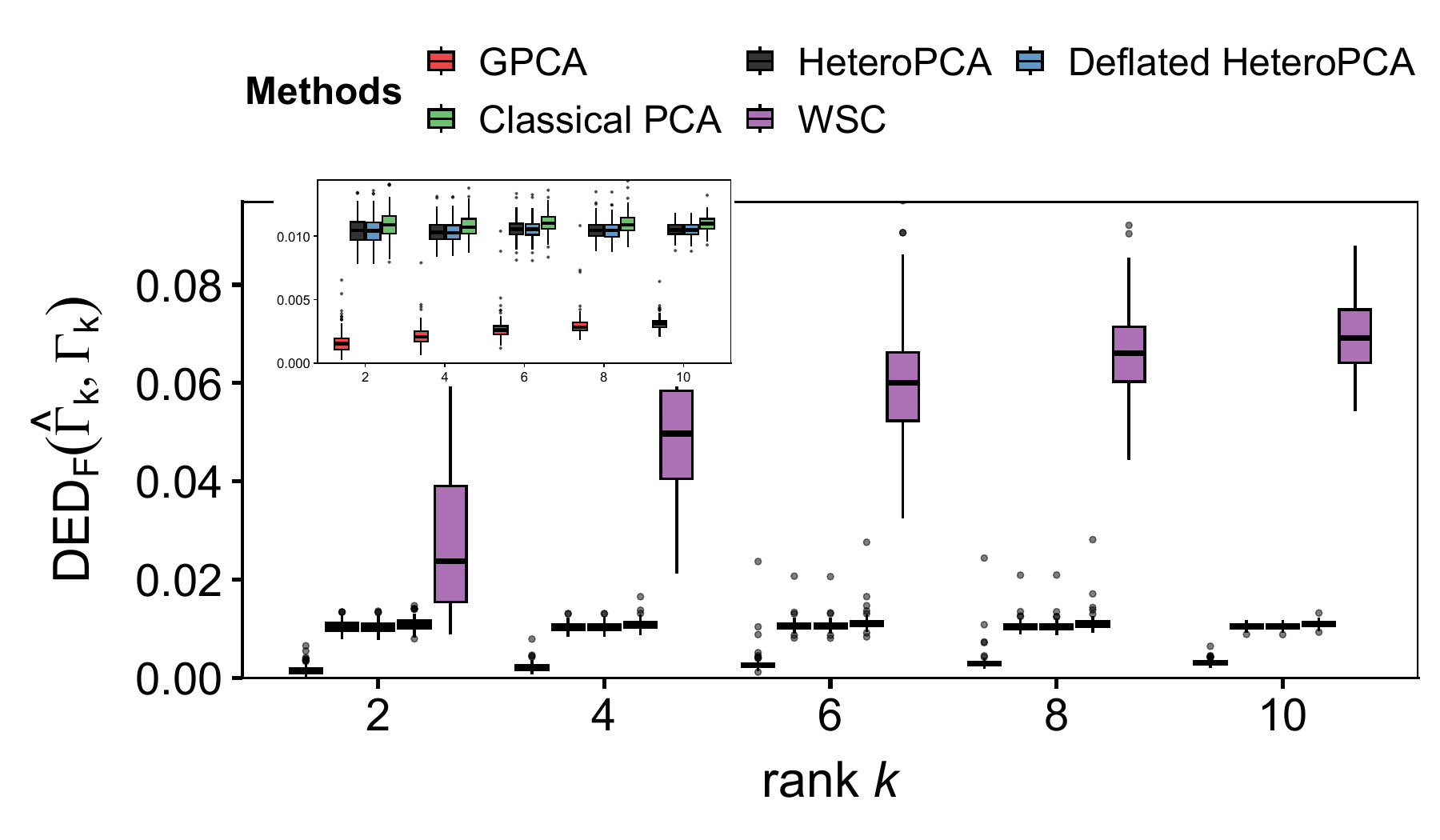}
	\end{subfigure}
	\hfill
	\begin{subfigure}[b]{0.49\textwidth}
		\centering
		\includegraphics[width=\linewidth]{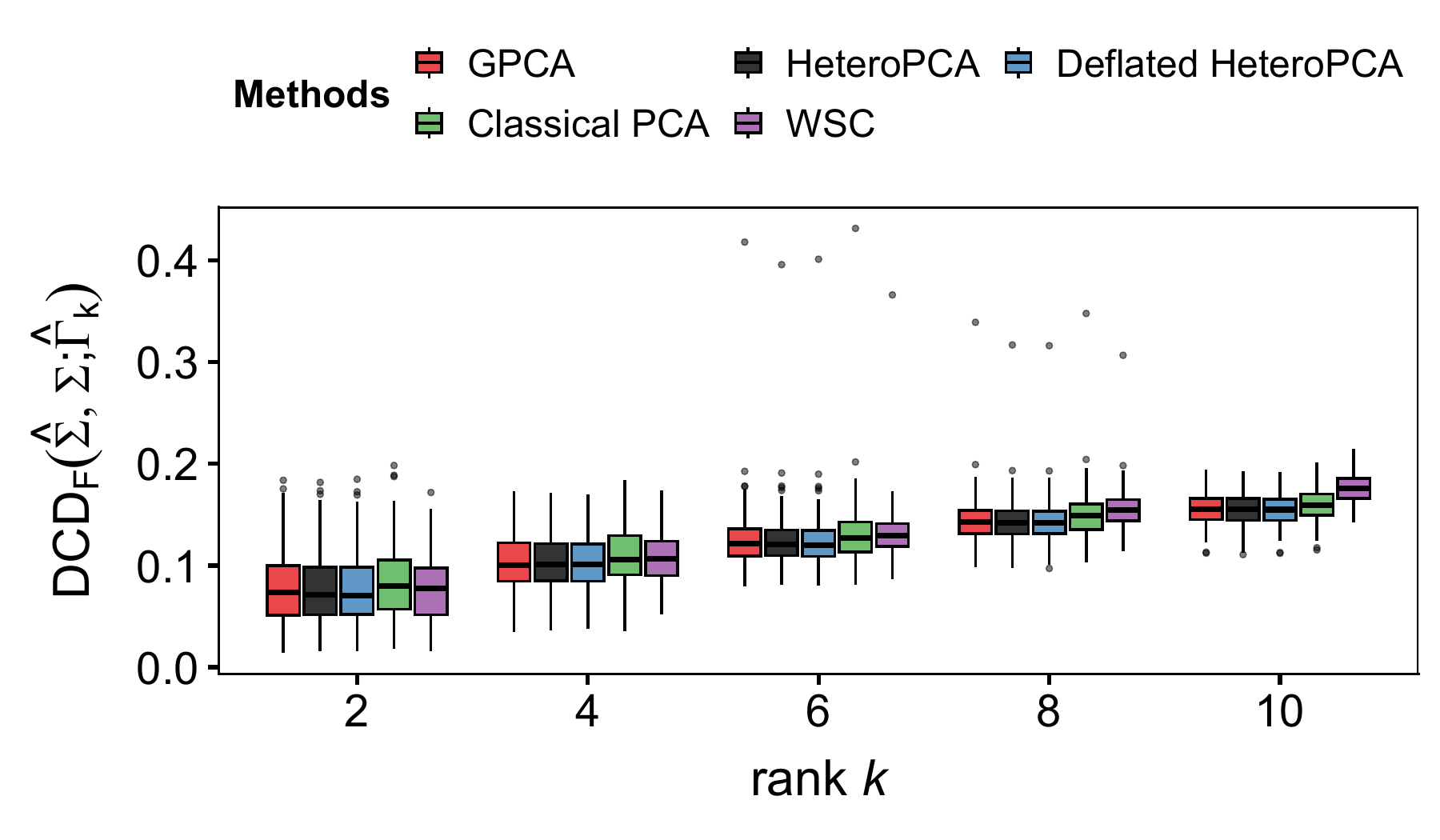}
	\end{subfigure}
	
	\begin{subfigure}[b]{0.49\textwidth}
		\centering
		\includegraphics[width=\linewidth]{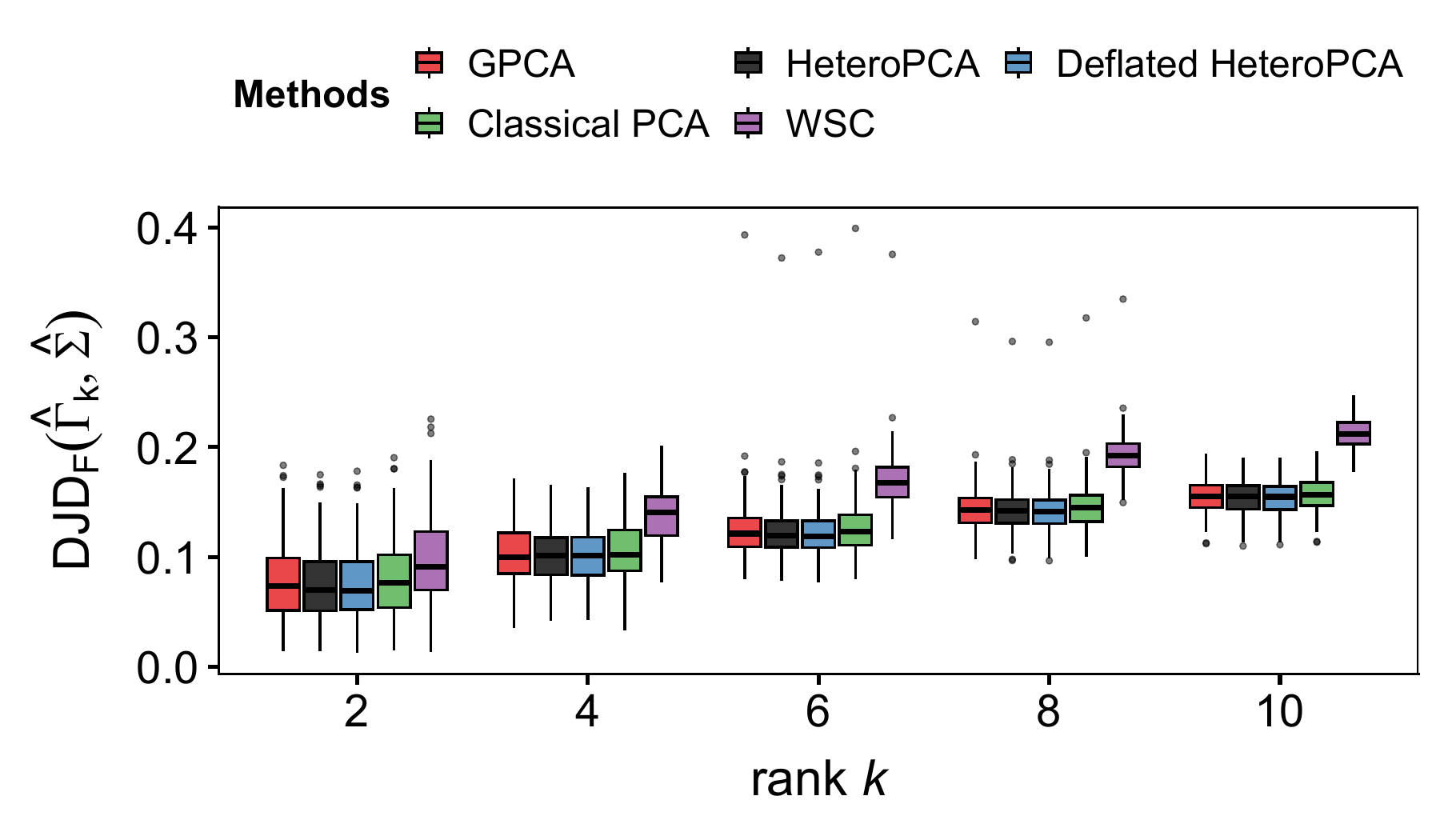}
	\end{subfigure}
	\hfill
	\begin{subfigure}[b]{0.49\textwidth}
		\centering
		\includegraphics[width=\linewidth]{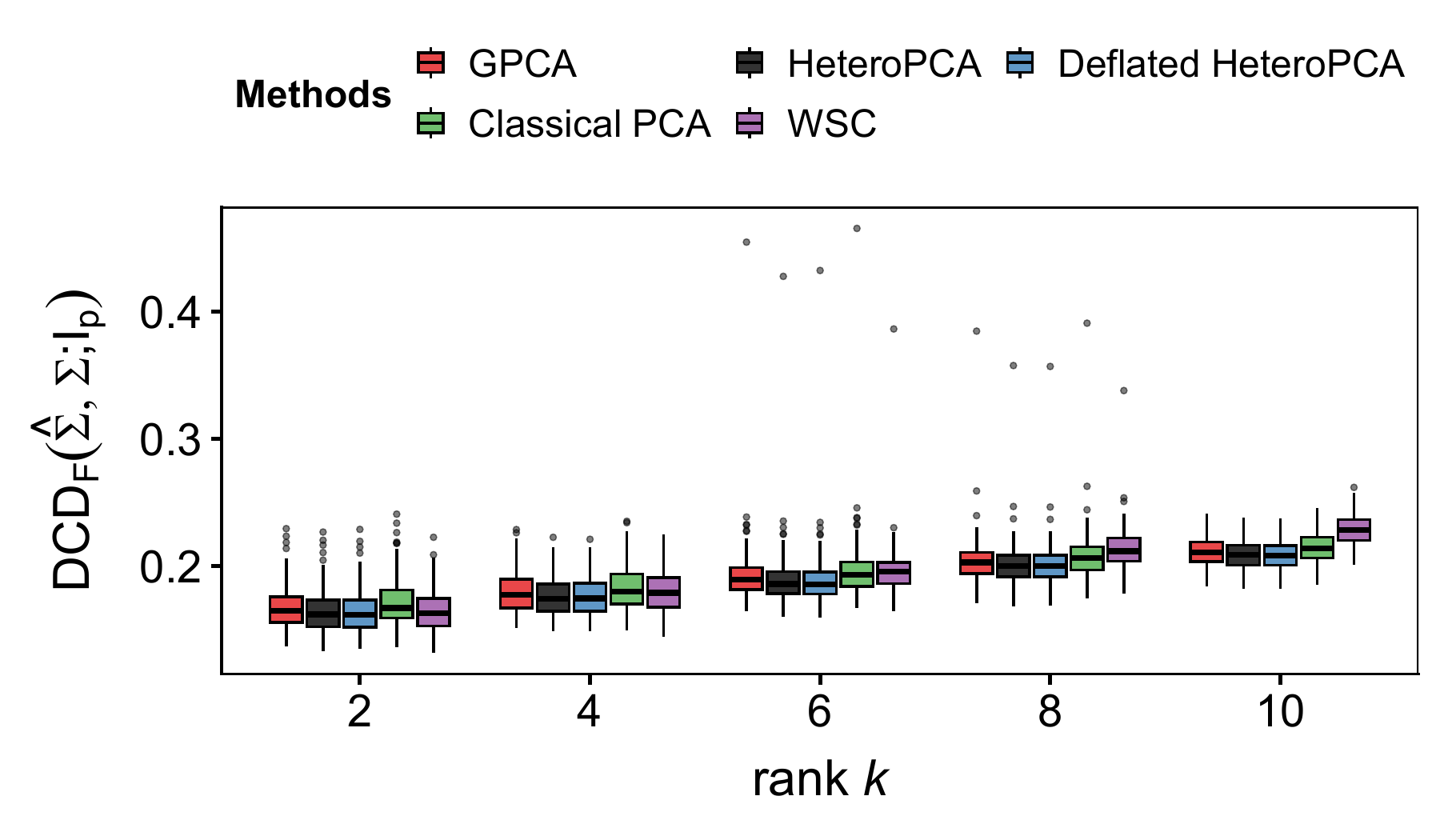}
	\end{subfigure}
	\caption{Effects of the rank $k$ on estimation performance under Scenario 2 with Student's $t$-distributed data. The sample size is $n=500$, the dimension is $p=200$, the nonzero signal eigenvalues are all equal to $10$.}
	\label{fig:sim1_k_low}
\end{figure}

\begin{figure}[htbp]
	\centering
	\begin{subfigure}[b]{0.49\textwidth}
		\centering
		\includegraphics[width=\linewidth]{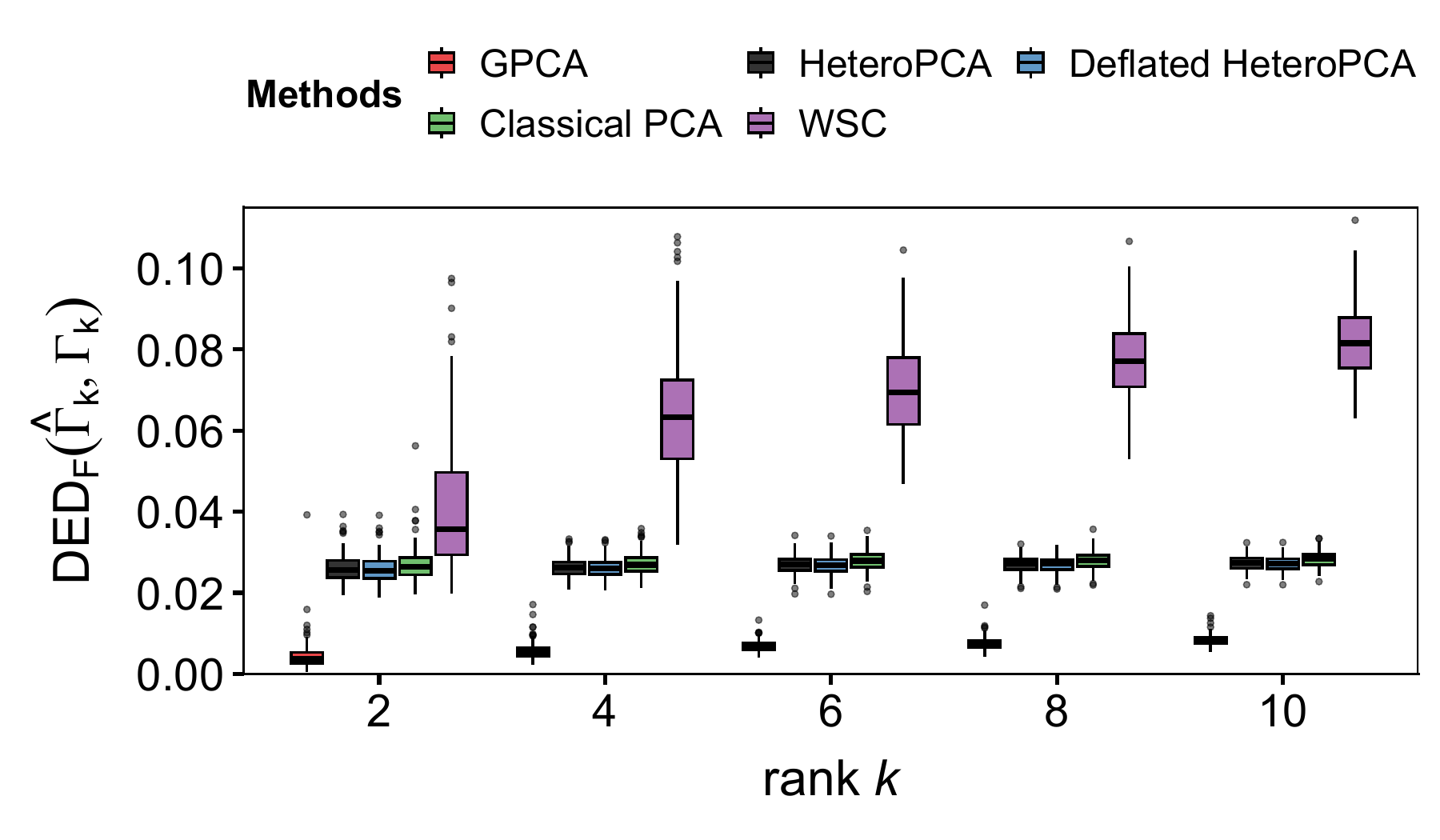}
	\end{subfigure}
	\hfill
	\begin{subfigure}[b]{0.49\textwidth}
		\centering
		\includegraphics[width=\linewidth]{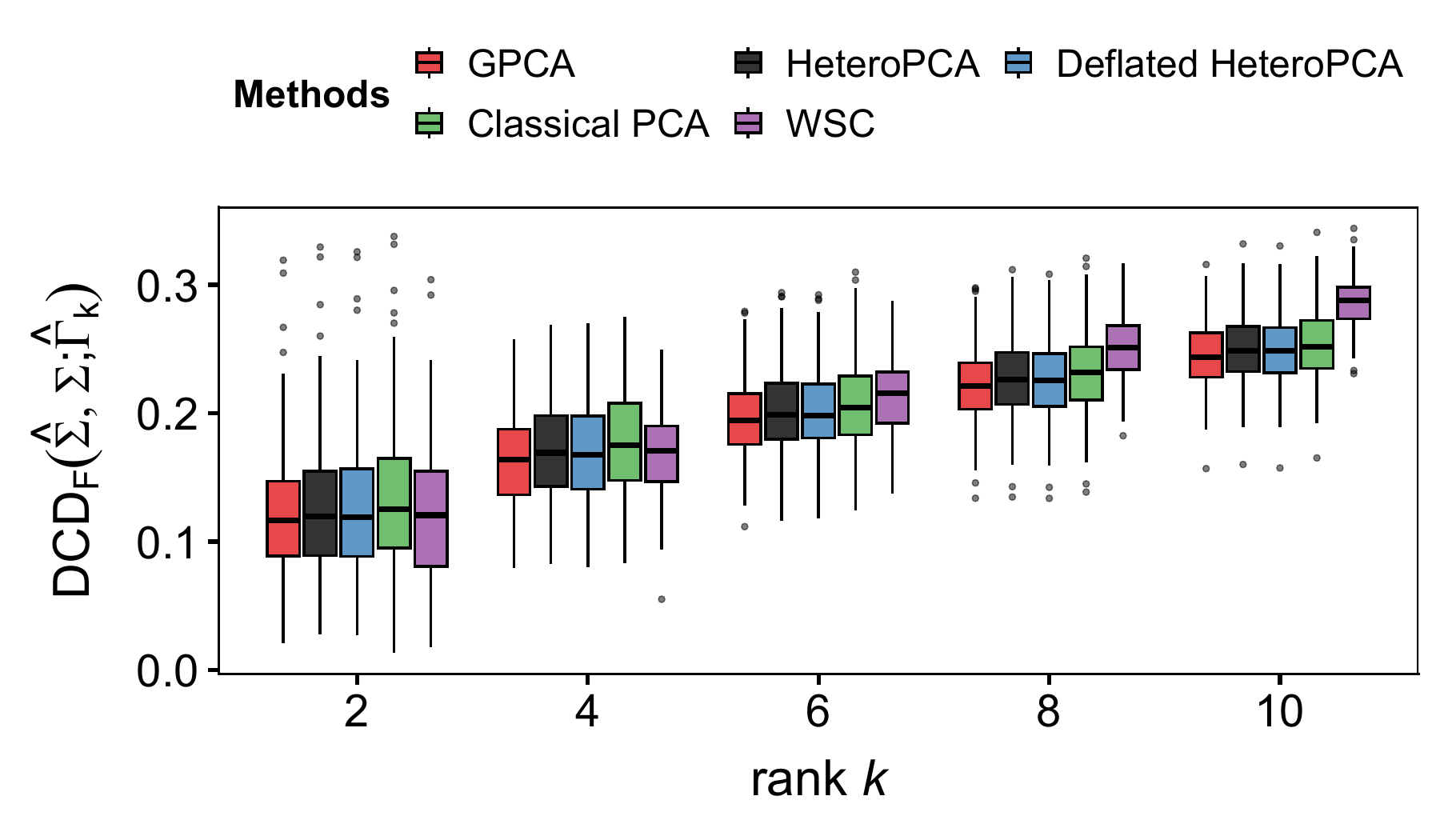}
	\end{subfigure}
	
	\begin{subfigure}[b]{0.49\textwidth}
		\centering
		\includegraphics[width=\linewidth]{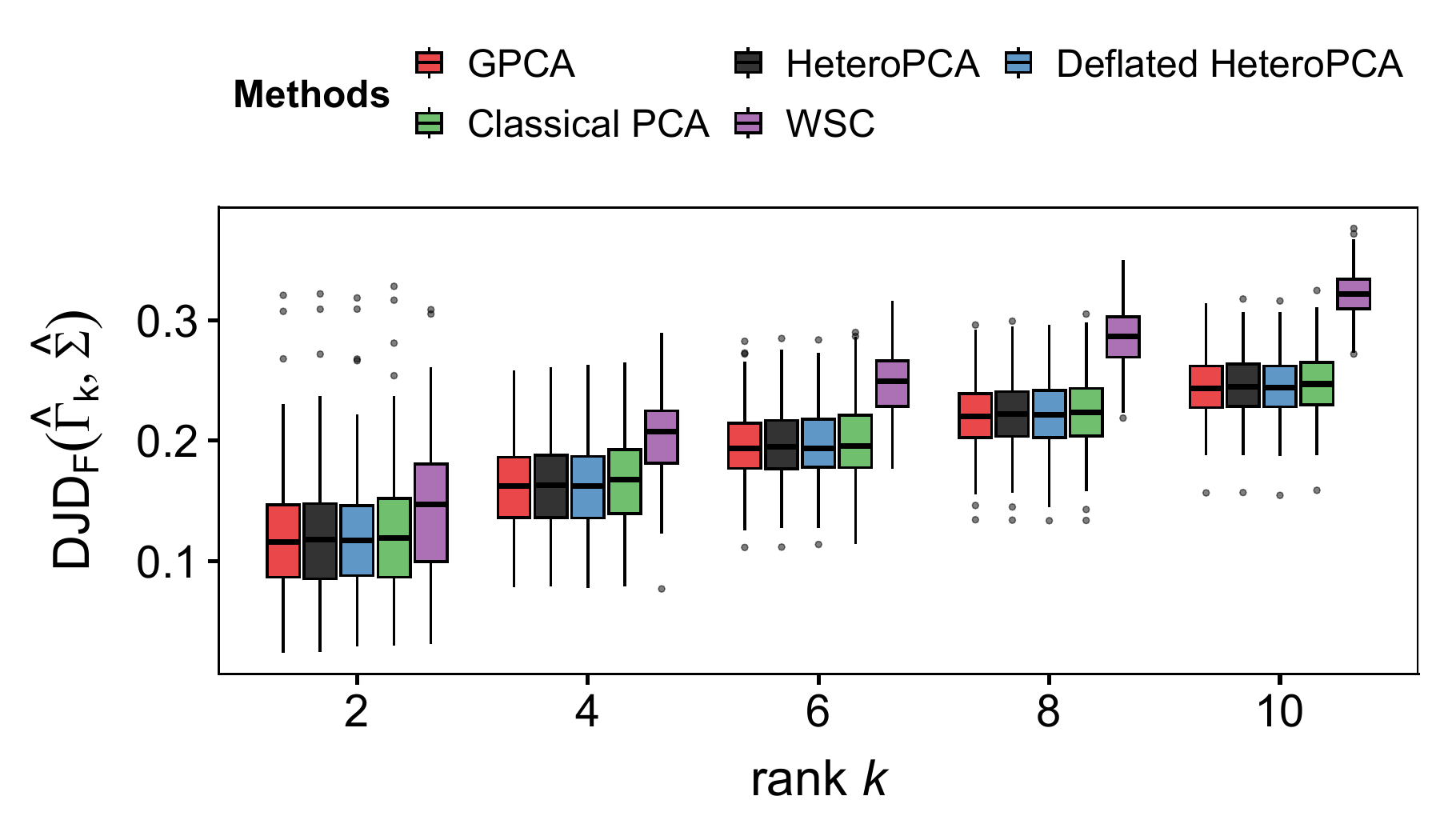}
	\end{subfigure}
	\hfill
	\begin{subfigure}[b]{0.49\textwidth}
		\centering
		\includegraphics[width=\linewidth]{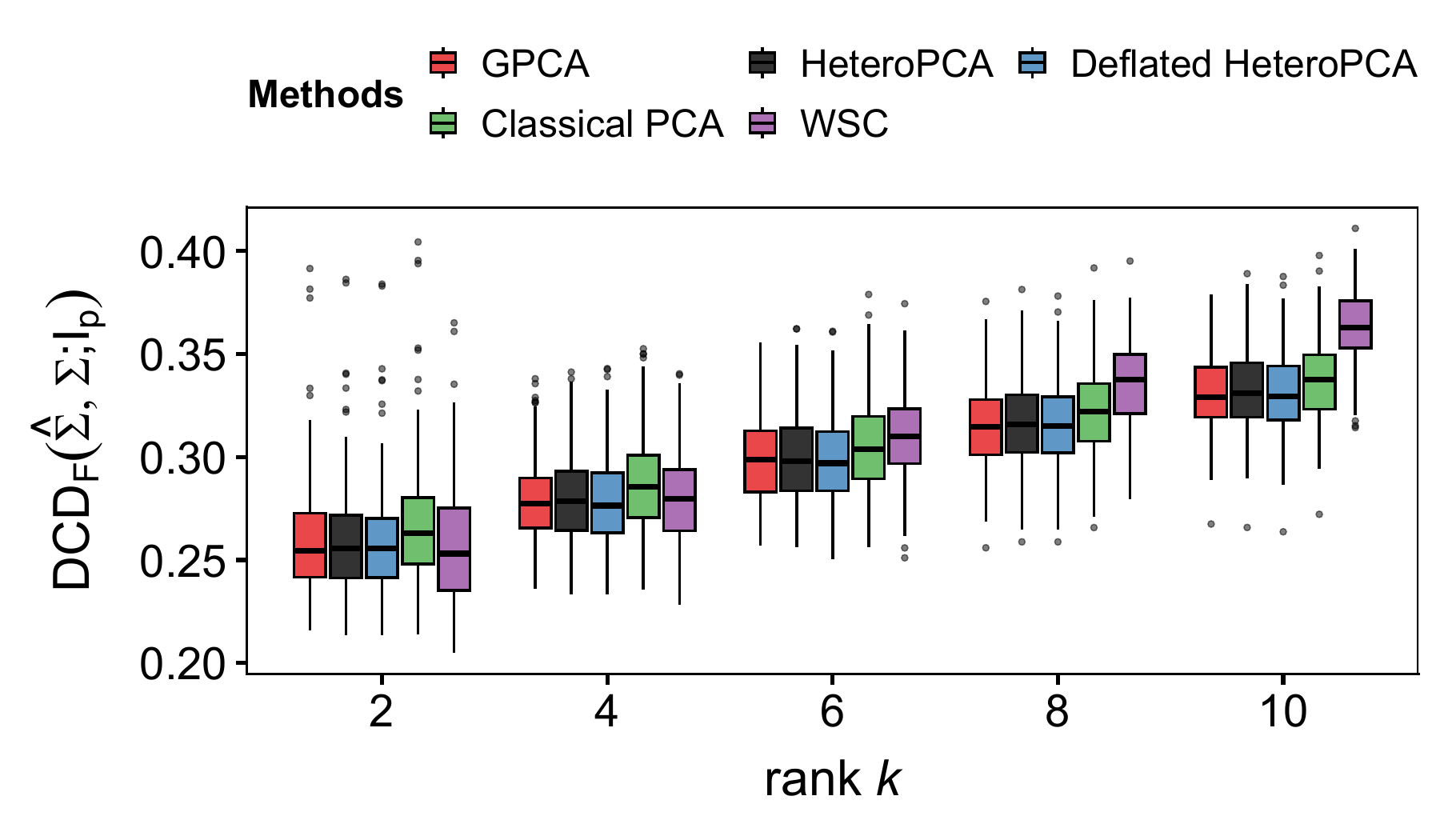}
	\end{subfigure}
	\caption{Effects of the rank $k$ on estimation performance under Scenario 2 with Student's $t$-distributed data. The sample size is $n=200$, the dimension is $p=200$, the nonzero signal eigenvalues are all equal to $10$.}
	\label{fig:sim1_k_middle}
\end{figure}

\begin{figure}[htbp]
	\centering
	\begin{subfigure}[b]{0.49\textwidth}
		\centering
		\includegraphics[width=\linewidth]{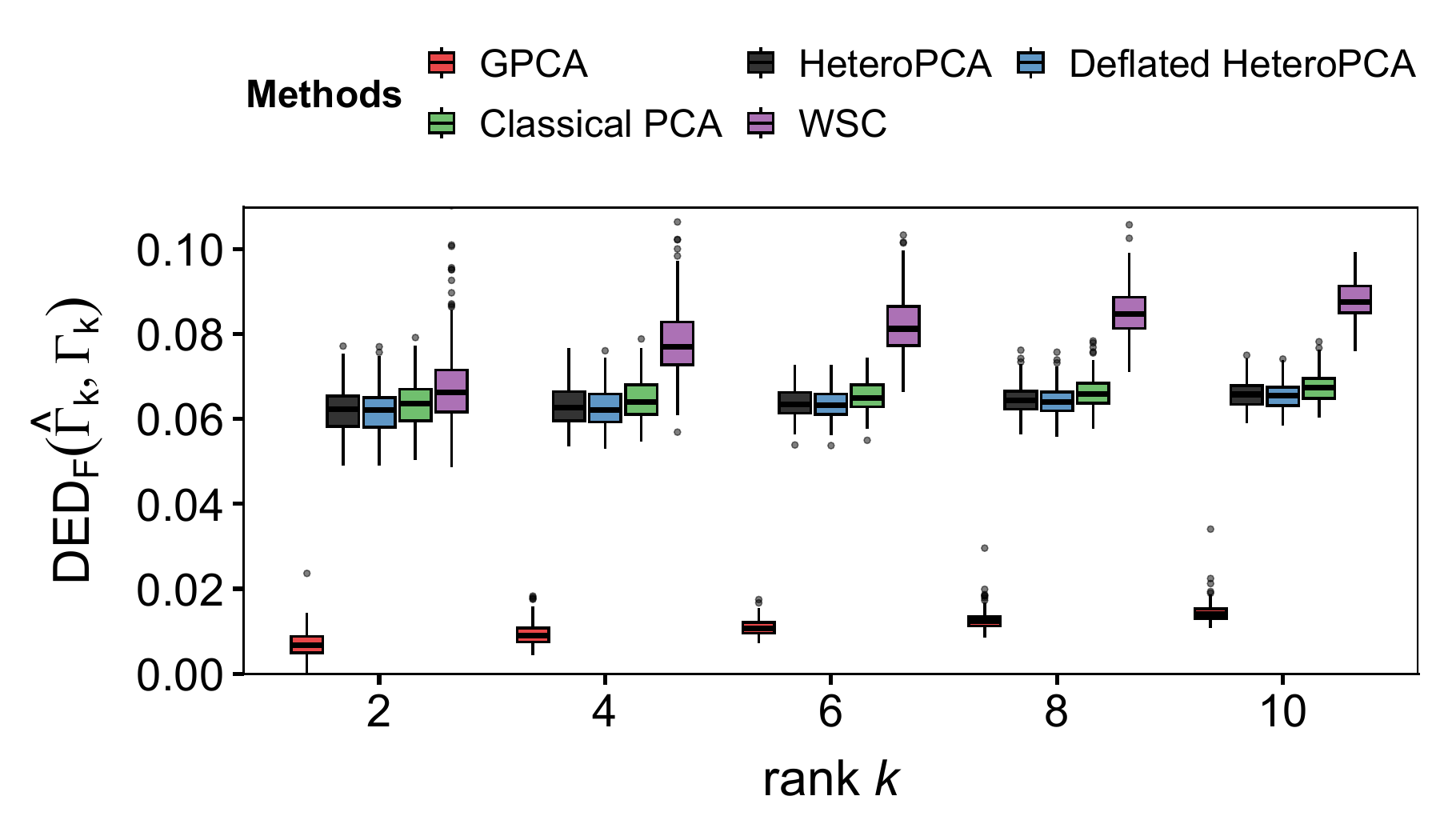}
	\end{subfigure}
	\hfill
	\begin{subfigure}[b]{0.49\textwidth}
		\centering
		\includegraphics[width=\linewidth]{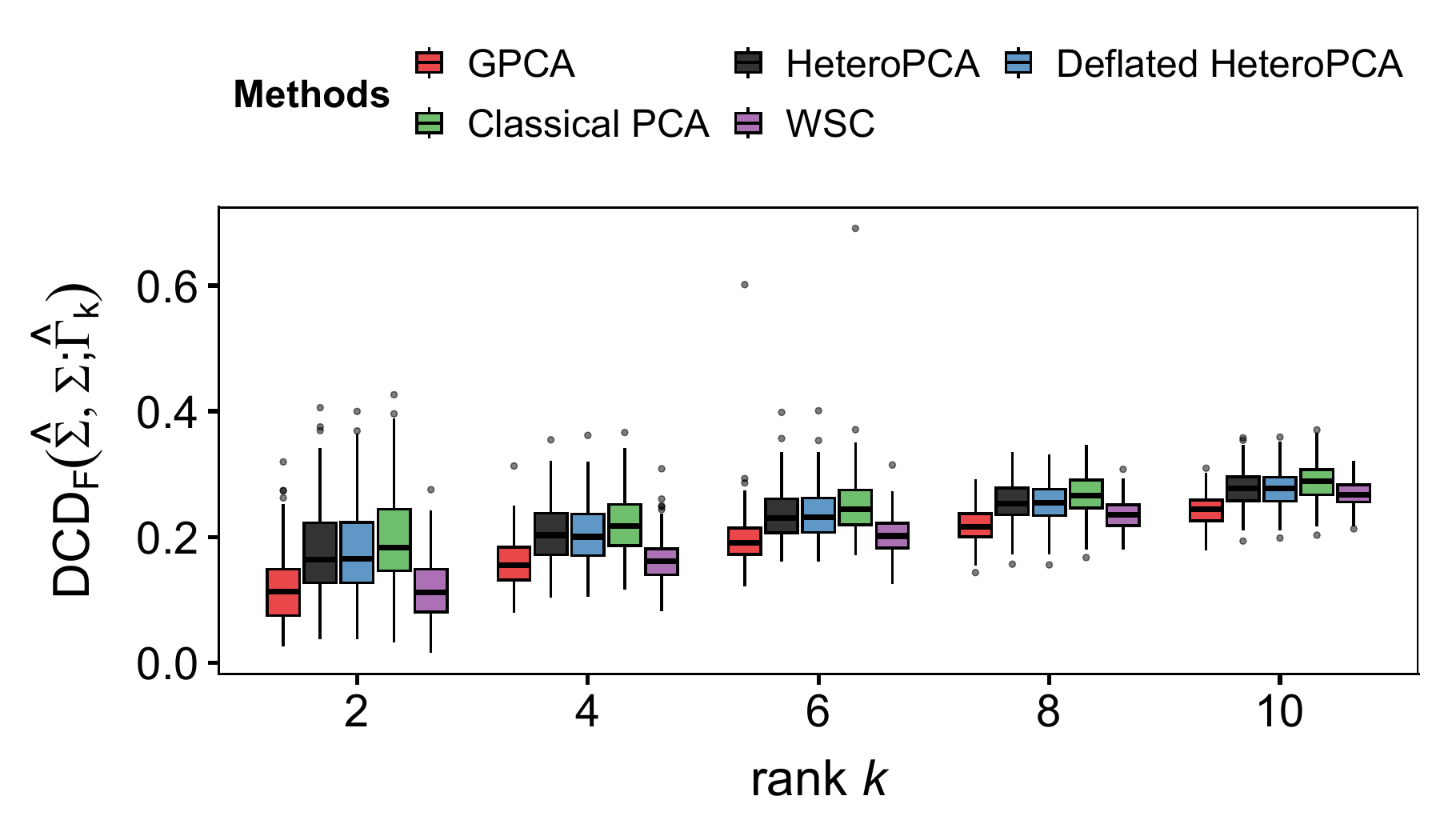}
	\end{subfigure}
	
	\begin{subfigure}[b]{0.49\textwidth}
		\centering
		\includegraphics[width=\linewidth]{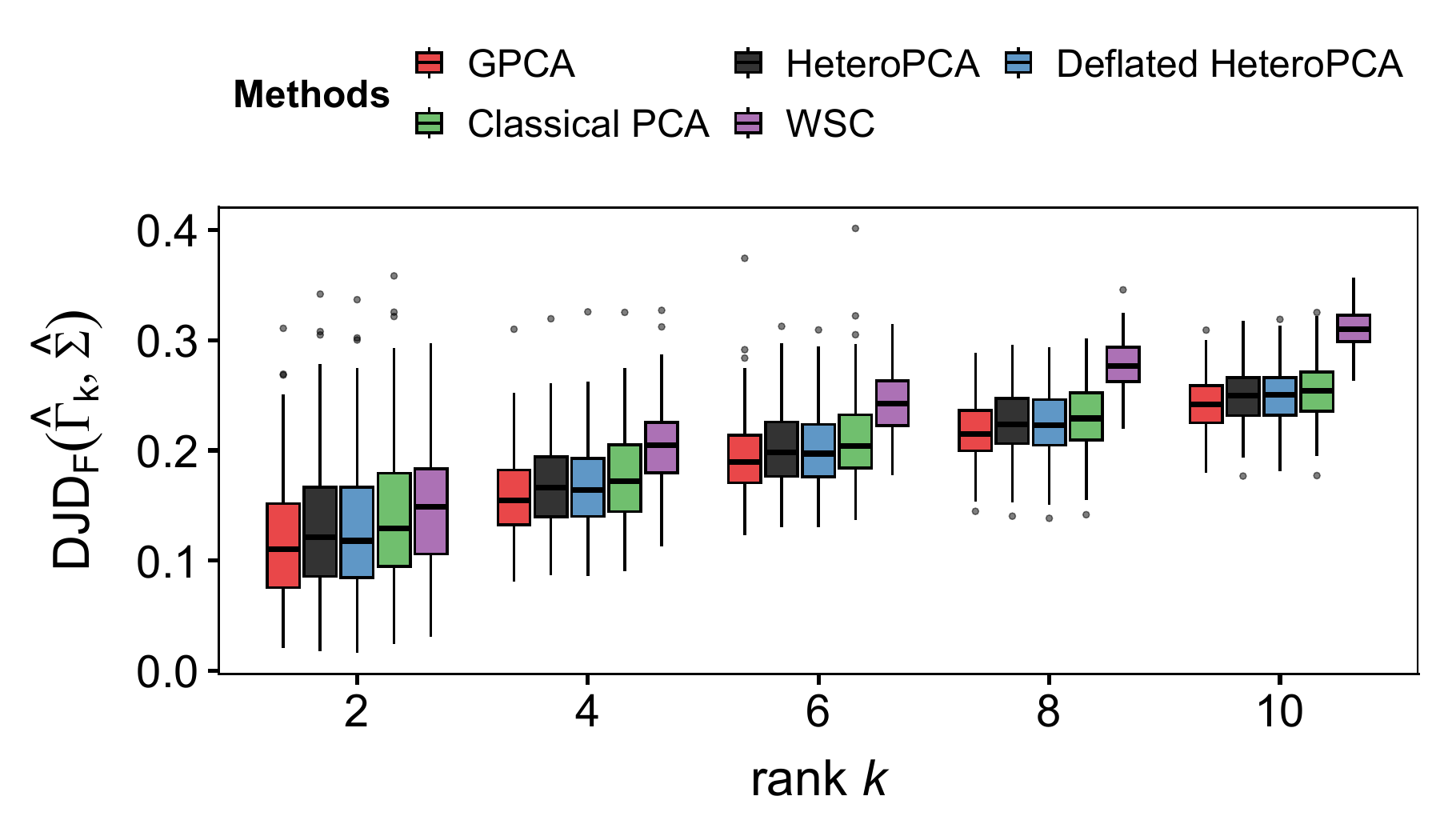}
	\end{subfigure}
	\hfill
	\begin{subfigure}[b]{0.49\textwidth}
		\centering
		\includegraphics[width=\linewidth]{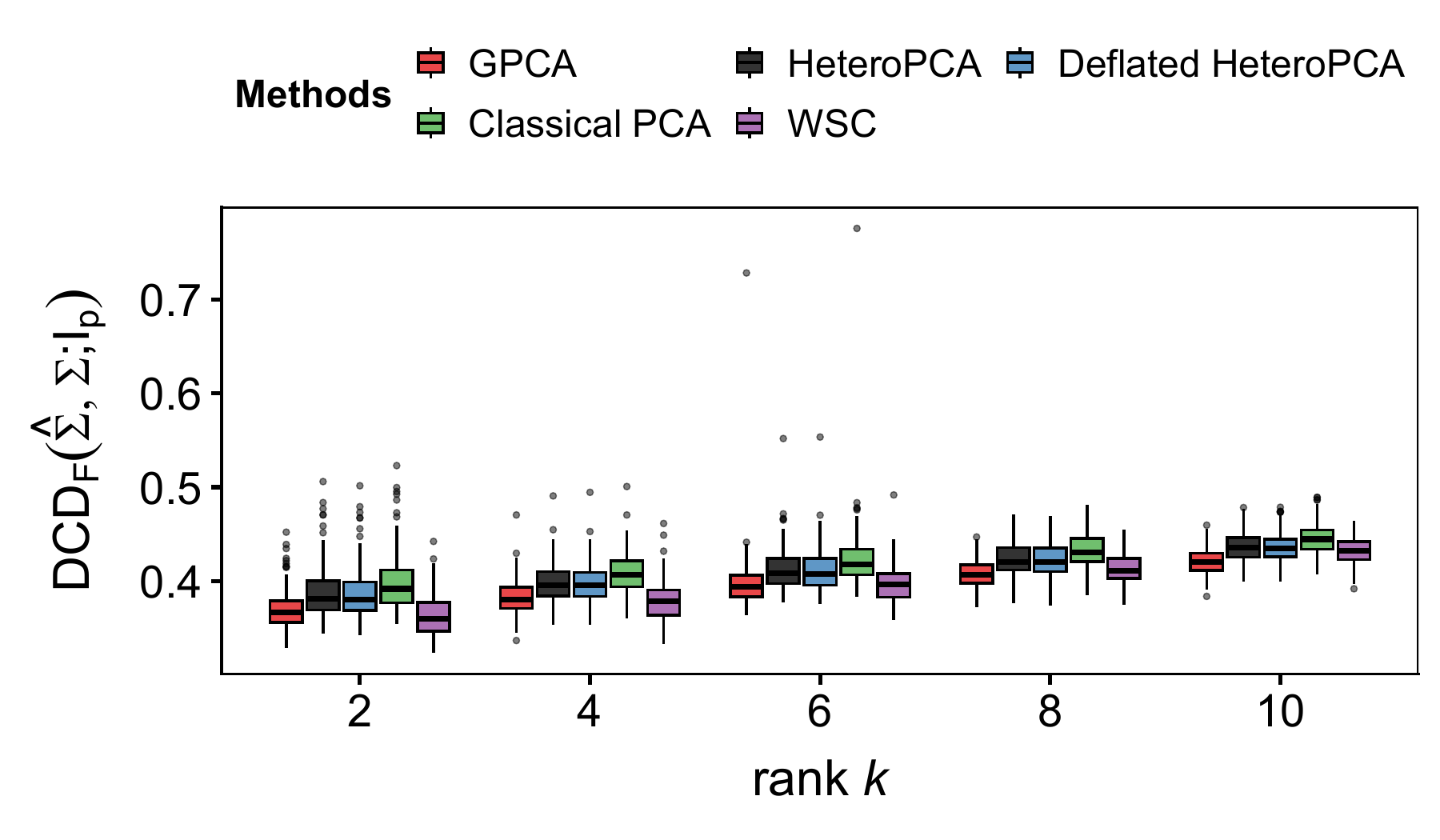}
	\end{subfigure}
	\caption{Effects of the rank $k$ on estimation performance under Scenario 2 with Student's $t$-distributed data. The sample size is $n=200$, the dimension is $p=500$, the nonzero signal eigenvalues are all equal to $10$.}
	\label{fig:sim1_k_high}
\end{figure}

Fourth, we investigate the effect of the rank $k$ on estimation performance. We fix all nonzero signal eigenvalues at $\lambda=10$, with $k\in\{2,4,6,8,10\}$. Using the same combinations of sample sizes and dimensions as in the signal strength experiment, we compare five methods under the settings $p<n$, $p=n$, and $p>n$. The results are presented in Figures~\ref{fig:sim1_k_low}--\ref{fig:sim1_k_high}. Overall, the estimation errors of the five methods generally increase with the rank. When $p<n$, as shown in Figure~\ref{fig:sim1_k_low}, GPCA consistently achieves the smallest estimation error under the $\mathrm{DED}_F(\hat{\mathbf{\Gamma}}_k,\mathbf{\Gamma}_k)$ metric, whereas the errors of the other methods remain relatively stable or increase noticeably with the rank. Under the two DCD metrics, the five methods exhibit comparable estimation errors. Under the DJD metric, GPCA exhibits estimation errors comparable to those of HeteroPCA, Deflated HeteroPCA and Classical PCA. When $p=n$, GPCA maintains a clear advantage under the DED metric, while the five methods exhibit relatively similar estimation performance under the two DCD metrics. Under the DJD metric, GPCA exhibits estimation errors comparable to those of the other three methods, except for WSC. When $p>n$, the advantage of GPCA under the DED metric becomes even more pronounced. Under the two DCD metrics, GPCA and WSC generally yield smaller estimation errors than the other three methods. Meanwhile, GPCA maintains relatively small estimation errors under the DJD metric.

To further investigate the effect of heteroskedasticity on estimation performance, we adopt the data generation scheme in Scenario 3 and consider five heteroskedasticity levels, $\gamma\in\{2,4,6,8,10\}$. We fix $k=3$, set all three nonzero signal eigenvalues to 10, and keep the average noise variance at $\mu=0.5$. We consider three settings: $(n,p)=(500,200)$, $(200,200)$, and $(200,500)$, corresponding to $p<n$, $p=n$, and $p>n$, respectively. The results are presented in Figures~\ref{fig:sim1_gamma_low}--\ref{fig:sim1_gamma_high} in Section~\ref{subsec:add_sim1_heteroskedasticity} of the Supplementary Material. Overall, the estimation errors of the five methods fluctuate within a relatively limited range as $\gamma$ increases. When $p<n$, GPCA consistently achieves the smallest estimation errors under the $\mathrm{DED}_F(\hat{\mathbf{\Gamma}}_k,\mathbf{\Gamma}_k)$ metric. Under the two DCD metrics, GPCA exhibits estimation errors comparable to those of the other three methods, except for classical PCA. Under the DJD metric, HeteroPCA and Deflated HeteroPCA generally perform slightly better than GPCA. When $p=n$, GPCA maintains a clear advantage under the DED metric, while GPCA and WSC achieve relatively small estimation errors under the two DCD metrics. Under the DJD metric, GPCA, HeteroPCA, and Deflated HeteroPCA exhibit comparable performance. When $p>n$, GPCA retains its pronounced advantage under the DED metric. Moreover, GPCA and WSC achieve substantially smaller estimation errors under the two DCD metrics, while GPCA maintains relatively small errors under the DJD metric.

\subsection{Simulation 2: Performance comparison of different methods under homoskedastic noise with Student's $t$-distributed data}
\label{subsec:sim2_homoscedasticity}
In this simulation, following the data generation scheme in Scenario 1, we generate non-Gaussian data from a Student's $t$-distribution with five degrees of freedom under homoskedastic noise. We evaluate the estimation performance of the five methods with the noise variance fixed at $\phi^2=0.5$. The results are presented in Section~\ref{subsec:add_sim2_homoscedastic} of the Supplementary Material. Overall, GPCA maintains good estimation performance, with more pronounced advantages when $p\geq n$.

\subsection{Simulation 3: Performance comparison of different methods under heteroskedastic noise with Gaussian-Distributed data}
\label{subsec:sim3_heteroskedasticity}
In this simulation, we generate Gaussian data under heteroskedastic noise, keeping the experimental settings consistent with those in Simulation 1. We investigate the estimation performance of the five methods under varying degrees of heteroskedasticity. The results are presented in Section~\ref{subsec:add_sim3_heteroskedasticity} of the Supplementary Material. 

\subsection{Simulation 4: Performance comparison of different methods under homoskedastic noise with Gaussian-Distributed data}
\label{subsec:sim4_homoscedasticity}
In this simulation, following the data generation scheme in Scenario 1, we generate Gaussian data under homoskedastic noise with the noise variance fixed at $\phi^2=0.5$, and evaluate the estimation performance of the five methods. The results are presented in Section~\ref{subsec:add_sim4_homoscedastic} of the Supplementary Material.

\section{Real-world data examples}
\label{section:empirical}
In the previous section, we evaluated the performance of GPCA through numerical simulations using several metrics, including DED, DCD, and DJD. To further assess its applicability to real-world data, we conduct empirical studies using two datasets: the Wisconsin Diagnostic Breast Cancer (WDBC) dataset and the peripheral blood mononuclear cell (PBMC) single-cell RNA sequencing dataset provided by 10x Genomics\footnote{\url{https://cf.10xgenomics.com/samples/cell/pbmc3k/pbmc3k_filtered_gene_bc_matrices.tar.gz}}. We compare GPCA with five existing methods: HeteroPCA \citep{Zhang:Cai:Wu:2022}, Deflated HeteroPCA \citep{Zhou:Chen:2025}, Classical PCA, WSC \citep{leeb2021optimal}, and OptShrink \citep{Nadakuditi:2017}. Both HeteroPCA methods are run with 20 iterations, consistent with the numerical simulations.

To compare different PCA methods on real-world datasets, we introduce an adjusted cumulative proportion of variance explained (adjusted PVE) based on projected variances. Recall that $d_1 \geq \cdots \geq d_p$ denote the eigenvalues of $\S$. The adjusted PVE based on the first $m$ principal components is defined as $\sum_{j=1}^{m}\hat{\bGamma}_j^\top \S \hat{\bGamma}_j/(\sum_{j=1}^{k}\hat{\bGamma}_j^\top \S \hat{\bGamma}_j+\sum_{j=k+1}^{p}d_j)$, $m=1,\ldots,k$. Unlike conventional PVE, this measure accounts for both the projected variances of the estimated components and the remaining eigenvalues $d_{k+1},\ldots,d_p$. We refer to it simply as PVE hereafter.

Furthermore, since the signal covariance matrix $\mathbf{\Sigma}$ and its population eigenvalue matrix $\mathbf{\Lambda}_k$ are generally unknown in real-data applications, we consider three approaches—five-fold, full-sample, and sample-splitting—to construct reference estimates of $\mathbf{\Lambda}_k$ for evaluating different methods under metric (c), thereby assessing their adherence to the PCA constraint $\bGamma_k^\top\bSigma\bGamma_k=\bLambda_k$. Specifically, for the five-fold approach, we randomly partition the observations into five approximately equal-sized subsets, estimate the leading $k$ population eigenvalues using four subsets at a time, and average the resulting estimates to obtain $\hat{\mathbf{\Lambda}}_k^{\mathrm{fold}}$. For the full-sample approach, all observations are used to obtain $\hat{\mathbf{\Lambda}}_k^{\mathrm{full}}$. For sample splitting, we randomly divide the observations into two approximately equal-sized, non-overlapping subsets, using one to construct the competing estimators and the other to independently estimate $\mathbf{\Lambda}_k$, yielding $\hat{\mathbf{\Lambda}}_k^{\mathrm{split}}$. This procedure is repeated 200 times, with the competing estimators, reference eigenvalue estimates, and corresponding DJD values recomputed in each repetition. The final evaluation result for each method is obtained by averaging the DJD values over the 200 repetitions.

It is worth noting that, under the five-fold and full-sample approaches, GPCA uses the full-sample eigenvalue estimate \(\hat{\mathbf{\Lambda}}_k^{\mathrm{full}}\) to construct the estimators of \(\mathbf{\Gamma}_k\) and \(\mathbf{\Sigma}\). In contrast, under the sample-splitting approach, GPCA constructs its estimators using only the training data and the corresponding eigenvalue estimates, while the eigenvalue estimates obtained from the reference set are used solely for evaluation. This avoids using the same observations for both reference eigenvalue estimation and model construction.To distinguish the evaluation results based on these three reference estimates, we denote the corresponding DJD metrics by
$\mathrm{DJD}_{F}^{\mathrm{fold}}(\hat{\boldsymbol{\Gamma}}_k,\hat{\boldsymbol{\Sigma}})$,
$\mathrm{DJD}_{F}^{\mathrm{full}}(\hat{\boldsymbol{\Gamma}}_k,\hat{\boldsymbol{\Sigma}})$, and
$\mathrm{DJD}_{F}^{\mathrm{split}}(\hat{\boldsymbol{\Gamma}}_k,\hat{\boldsymbol{\Sigma}})$,
respectively. They are defined in a unified form as 
\(\mathrm{DJD}_{F}^{a}
(\hat{\boldsymbol{\Gamma}}_k,\hat{\boldsymbol{\Sigma}})=\Vert
\hat{\boldsymbol{\Gamma}}_k^\top
\hat{\boldsymbol{\Sigma}}
\hat{\boldsymbol{\Gamma}}_k-\hat{\boldsymbol{\Lambda}}_k^{a}\Vert_F/\Vert\hat{\boldsymbol{\Lambda}}_k^{a}\Vert_F\), where \(a\in\{\mathrm{fold},\mathrm{full},\mathrm{split}\}\).
Comparing the DJD values obtained using these three reference eigenvalue estimates allows us to further assess the relative performance of different methods and the sensitivity of the evaluation results to the choice of reference estimation approach.

\begin{table}[htbp]
    \centering
    \caption{Values of PVE for different methods on the WDBC dataset.}
    \label{tab:wdbc_pve}
    \resizebox{\textwidth}{!}{%
    \begin{tabular}{c|c|c|c|c|c|c}
        \toprule
        Methods & GPCA & HeteroPCA & Deflated HeteroPCA & Classical PCA & WSC & OptShrink\\
        \midrule
        $\mathrm{PVE}(1)$
        & $26.32894\%$ & $26.36838\%$ & $26.36859\%$ & $26.34180\%$ & $26.34180\%$ & $26.34180\%$\\
        \midrule
        $\mathrm{PVE}(2)$
        & $37.62201\%$ & $37.66117\%$ & $37.66146\%$ & $37.62962\%$ & $37.62962\%$ & $37.62962\%$\\
        \midrule
        $\mathrm{PVE}(3)$
        & $43.22561\%$ & $43.23013\%$ & $43.23041\%$ & $43.21854\%$ & $43.21854\%$ & $43.21854\%$\\
        \midrule
        $\mathrm{PVE}(4)$
        & $47.17489\%$ & $47.12376\%$ & $47.12336\%$ & $47.14680\%$ & $47.14680\%$ & $47.14680\%$\\
        \midrule
        $\mathrm{PVE}(5)$
        & $50.47243\%$ & $50.36266\%$ & $50.36227\%$ & $50.41678\%$ & $50.41678\%$ & $50.41678\%$\\
        \bottomrule
    \end{tabular}
    }
\end{table}

\begin{table}[htbp]
	\centering
	\caption{Values of $\mathrm{DJD}_F(\hat{\mathbf{\Gamma}}_k,\hat{\mathbf{\Sigma}})$ for different methods on the WDBC dataset.}
	\label{tab:wdbc_djd}
	\resizebox{\textwidth}{!}{%
    \begin{tabular}{c|c|c|c|c|c|c}
		\toprule
		Methods
		& GPCA
		& HeteroPCA
		& Deflated HeteroPCA
		& Classical PCA
		& WSC 
        & OptShrink\\
		\midrule
		$\mathrm{DJD}_F^{\mathrm{fold}}$
		& $1.149183\times 10^{-3}$
		& $2.832024\times 10^{-2}$
		& $2.926284\times 10^{-2}$
		& $2.178020\times 10^{-3}$
		& $1.762284\times 10^{-1}$ 
        & $9.170830\times 10^{-2}$\\
		\midrule
		$\mathrm{DJD}_F^{\mathrm{full}}$
		& $9.354460\times 10^{-16}$
		& $2.842985\times 10^{-2}$
		& $2.932802\times 10^{-2}$
		& $1.733790\times 10^{-3}$
		& $1.762836\times 10^{-1}$
        & $9.190669\times 10^{-2}$\\
		\midrule
		$\mathrm{DJD}_F^{\mathrm{split}}$
        & $6.144882\times 10^{-2}$
		& $6.717650\times 10^{-2}$
		& $6.781878\times 10^{-2}$
		& $6.144938\times 10^{-2}$
		& $2.136483\times 10^{-1}$ 
        & $1.144812\times 10^{-1}$\\
		\bottomrule
	\end{tabular}
    }
\end{table}

\subsection{The WDBC dataset}
We apply the proposed GPCA and the competing methods to evaluate their performance on the WDBC dataset. The dataset is obtained from the UCI Machine Learning Repository and was provided by Wolberg and his collaborators. It consists of $n=569$ observations and $p=30$ variables extracted from digitized images of fine needle aspirates of breast masses. These variables describe various morphological characteristics of cell nuclei, including radius, texture, perimeter, area, smoothness, compactness, concavity, concave points, symmetry, and fractal dimension. We employ the AGIC criterion \citep{Hu:Zhang:Guo:Zhu:2026} to estimate the number of spikes, yielding $\hat{k}=5$. Accordingly, we retain the first five principal components for subsequent analysis and compare six methods, namely GPCA, HeteroPCA, Deflated HeteroPCA, Classical PCA, WSC, and OptShrink.

The experimental results are presented in Tables~\ref{tab:wdbc_pve} and \ref{tab:wdbc_djd}. Under the PVE criterion, the six methods exhibit similar cumulative performance, with the first five principal components explaining approximately $50\%$ of the total variance. GPCA achieves the highest cumulative PVE of $50.47243\%$, slightly exceeding those of the competing methods ($50.36227\%$--$50.41678\%$), suggesting that cumulative PVE alone may not adequately distinguish their estimation performance. In contrast, the DJD results reveal more noticeable differences. Under five-fold cross-validation, full-sample evaluation, and sample splitting, GPCA achieves DJD values of $1.149183\times10^{-3}$, $9.354460\times10^{-16}$ (by construction), and $6.144882\times10^{-2}$, respectively. Notably, GPCA and Classical PCA yield nearly identical DJD values under sample splitting ($6.144882\times10^{-2}$ and $6.144938\times10^{-2}$, respectively), possibly due to the relatively low dimensionality of the WDBC dataset. Despite variations across the three reference eigenvalue estimation strategies, GPCA consistently exhibits relatively small DJD values, including under sample splitting, where the reference eigenvalue estimates and method-specific estimators are constructed using independent subsets of observations.

\begin{table}[htbp]
	\centering
	\caption{Values of PVE for different methods on the PBMC dataset.}
	\label{tab:pbmc_pve}
	\begin{tabular}{c|c|c|c|c|c}
		\toprule
		Methods & GPCA & HeteroPCA & Deflated HeteroPCA & Classical PCA& OptShrink\\
		\midrule
		$\mathrm{PVE}(1)$& $0.708167\%$ & $0.670647\%$ & $0.670647\%$ & $0.670649\%$ &$0.670649\%$\\
		\midrule
		$\mathrm{PVE}(2)$& $1.089354\%$ & $1.009814\%$ & $1.009814\%$ & $1.009821\%$&$1.009821\%$\\
		\midrule
		$\mathrm{PVE}(3)$& $1.373624\%$ & $1.248073\%$ & $1.248073\%$ & $1.248089\%$&$1.248089\%$ \\
		\midrule
		$\mathrm{PVE}(4)$& $1.576166\%$ & $1.391533\%$ & $1.391533\%$ & $1.391585\%$&$1.391585\%$\\
		\midrule
		$\mathrm{PVE}(5)$& $1.774653\%$ & $1.528567\%$ & $1.528567\%$ & $1.528643\%$&$1.528643\%$ \\
		\midrule
		$\mathrm{PVE}(6)$& $1.972746\%$ & $1.664936\%$ & $1.664936\%$ & $1.665018\%$&$1.665018\%$\\
		\bottomrule
	\end{tabular}
\end{table}

\begin{table}[htbp]
	\centering
	\caption{Values of $\mathrm{DJD_F}(\mathbf{\hat{\Gamma}}_k,\mathbf{\hat{\Sigma}})$ for different methods on the PBMC dataset.}
	\label{tab:pbmc_djd}
    \resizebox{\textwidth}{!}{%
	\begin{tabular}{c|c|c|c|c|c}
		\toprule
		Methods & GPCA & HeteroPCA & Deflated HeteroPCA & Classical PCA &OptShrink\\
		\midrule
		$\mathrm{DJD_F}^{\mathrm{fold}}$
		& $2.746098\times 10^{-2}$ & $9.822922\times 10^{-2}$ & $9.788892\times 10^{-2}$ & $1.162949\times10^{-1}$&$1.798946\times 10^{-1}$ \\
		\midrule
		$\mathrm{DJD_F}^{\mathrm{full}}$
		& $4.496419\times 10^{-15}$ & $1.141873\times 10^{-1}$ & $1.138618\times 10^{-1}$ & $1.327077\times10^{-1}$ &$1.624637\times 10^{-1}$ \\
		\midrule
		$\mathrm{DJD_F}^{\mathrm{split}}$
		& $8.788063\times 10^{-2}$ & $2.381364\times 10^{-1}$ & $2.373956\times 10^{-1}$ & $2.553035\times10^{-1}$&$2.932860\times10^{-1}$ \\
		\bottomrule
	\end{tabular}
    }
\end{table}

\subsection{The PBMC dataset}
Finally, we apply the proposed GPCA and the competing methods to the PBMC dataset obtained from 10X Genomics to evaluate their performance on real-world high-dimensional data. The dataset consists of $n=2626$ samples and $p=13711$ variables, covering six major cell types: T cells, B cells, monocytes, natural killer cells, dendritic cells, and platelets. We employ the AGIC criterion to estimate the number of spikes, yielding $\hat{k}=6$, and accordingly retain the first six principal components for subsequent analysis. Notably, WSC is excluded from the comparison because the estimated noise covariance matrix obtained for this dataset is singular, preventing the required whitening operation. Therefore, we compare five methods, namely GPCA, HeteroPCA, Deflated HeteroPCA, Classical PCA, and OptShrink.

The experimental results are presented in Tables~\ref{tab:pbmc_pve} and \ref{tab:pbmc_djd}. Under the PVE criterion, the first six principal components explain less than $2\%$ of the total variance for all methods, with GPCA achieving a cumulative PVE of $1.972746\%$, compared with $1.664936\%$, $1.664936\%$, $1.665018\%$, and $1.665018\%$ for HeteroPCA, Deflated HeteroPCA, Classical PCA, and OptShrink, respectively. These relatively small differences suggest that PVE alone may not adequately distinguish their estimation performance. In contrast, the DJD results reveal more noticeable differences across methods. GPCA achieves DJD values of $2.746098\times10^{-2}$, $4.496419\times10^{-15}$ (by construction), and $8.788063\times10^{-2}$ under the fold-based, full-sample, and sample-splitting evaluations, respectively. Despite variations across the three reference eigenvalue estimation strategies, GPCA consistently exhibits relatively small DJD values, including under sample splitting, where the reference eigenvalue estimates and method-specific estimators are constructed using independent subsets of observations.

\section*{Statement on AI use}
AI-assisted tools were used solely for copyediting, proofreading, and language editing. The authors reviewed and approved all edits and take full responsibility for the final manuscript.

\bibliographystyle{imsart-nameyear}
\begingroup
\baselineskip=17.5pt
\bibliography{ref}
\endgroup

\newpage

\renewcommand{\thesection}{S\arabic{section}}

\renewcommand{\thetheorem}{S\arabic{theorem}}

\renewcommand{\theequation}{S\arabic{equation}}

\setcounter{section}{0}
\setcounter{theorem}{0}
\setcounter{equation}{0}
\setcounter{page}{1}

\begin{center}
	{\Large\bf Supplementary Material}
\end{center}

\section{Auxiliary Lemmas}
\begin{lemma}[\citealp{Weyl:1912}]
	\label{lemma:weyl}
	Let $\A$ and $\B$ be $p\times p$ Hermitian matrices with eigenvalues ordered as $\lambda_1\geq \cdots\geq\lambda_p$ and $\mu_1\geq\cdots\geq\mu_p$, respectively. Then
	\[
	\sup_{1\leq j\leq p}|\mu_j-\lambda_j|\leq\|\A-\B\|,
	\]
	where $\|\cdot\|$ denotes the spectral norm.
\end{lemma}

\begin{lemma}[\citealp{bickel2008regularized}]
	\label{lemma:spectral:bickel2008}
	Suppose that a mean-zero random vector $\Y=(Y_1,\ldots,Y_p)^\top$ satisfies $\mathbb{E}|Y_j|^\beta\le C$ for some $\beta>2$ and some constant $C>0$, and has covariance matrix $\bSigma$. Let $\Y^{(1)},\ldots,\Y^{(n)}$ be $n$ independent copies of $\Y$. Then there exists a universal constant $c>0$ such that the sample covariance matrix of $\Y^{(1)},\ldots,\Y^{(n)}$, denoted by $\S_n$, satisfies
	\[
	\mathbb{P}(\|\S_n-\bSigma\|>t)\leq cn^{-\beta/4}(2p+1)p(t/p)^{-\beta/2}.
	\]
\end{lemma}

\begin{lemma}[Lemma 1 in \citealp{Cai:Ren:Zhou:2016}]
	\label{lemma:spectral:cai2016}
	Suppose that a mean-zero random vector $\Y=(Y_1,\ldots,Y_p)^\top$ is sub-Gaussian, that is, $\mathbb{P}\{|v^\top\Y|>t\}\le 2e^{-t^2\rho/2}$ for all $t>0$ and all unit vectors $v$, with constant $\rho>0$, and has covariance matrix $\bSigma$. Let $\Y^{(1)},\ldots,\Y^{(n)}$ be $n$ independent copies of $\Y$. Then there exist a universal constant $C>0$ and a constant $\rho_1$ depending on $\rho$ such that the sample covariance matrix of $\Y^{(1)},\ldots,\Y^{(n)}$, denoted by $\S_n$, satisfies
	\[
	\mathbb{P}(\|\S_n-\bSigma\|>t)\leq 2\exp(-nt^2\rho_1+Cp)
	\]
	for all $0<t<\rho_1$, where $\|\cdot\|$ denotes the spectral norm.
\end{lemma}

\begin{lemma}[Lemma 3.1 in \citealp{Bai:Silverstein:1995}; Lemma 1 in \citealp{Ledoit:Peche:2011}]
	\label{lemma:Ledoit:Peche:2011}
	Let $\Z=(z_1,\ldots,z_n)^\top\in\mathbb{R}^n$ be a random vector with independent and identically distributed entries such that $\mathbb{E}z_i=0$, $\mathrm{Var}(z_i)=1$, and $\mathbb{E}z_i^{12}<\infty$. Then
	\[
	\mathbb{E}|\Z^\top\A\Z-\tr(\A)|^6\leq K\|\A\|^6n^3.
	\]
\end{lemma}

\begin{lemma}[Theorem 4 in \citealp{Ledoit:Peche:2011}]
	\label{theorem:Ledoit:Peche:2011}
	Let $\Y=[\y_1,\ldots,\y_n]^\top\in\mathbb{R}^{n\times p}$ denote a sample of size $n$ from a multivariate distribution, where $\y_i=\tilde{\bSigma}^{1/2}\z_i$, $\tilde{\bSigma}\in\mathbb{R}^{p\times p}$, and $\Z=[\z_1,\ldots,\z_n]^\top\in\mathbb{R}^{n\times p}$. Suppose that the $Z_{ij}$ are independent and identically distributed random variables with $\mathbb{E}(Z_{ij})=0$, $\mathrm{Var}(Z_{ij})=1$, and $\mathbb{E}Z_{ij}^{12}<\infty$. For $1\leq i\leq k$,
	\[
	\frac{\u_i^\top\tilde{\bSigma}\u_i}{\check{\delta}_i}\xrightarrow{p}1,
	\]
	where $\check{\delta}_i=\frac{d_i}{(1-c_n-c_nd_is(d_i))^2}$.
\end{lemma}

\begin{lemma}\label{lemma:consistency:eigenvector}
	Suppose that Assumptions \ref{ass1}--\ref{ass5} hold. Then
	\[
	\frac{\Vert\hat{\bGamma}_k^\top\bSigma\hat{\bGamma}_k-\bGamma_k^\top\bSigma\bGamma_k\Vert_{F}}{\Vert\bGamma_k^\top\bSigma\bGamma_k\Vert_{F}}
	\leq\frac{(1+o_{p}(1))\frac{d_k}{\lambda_k}\Vert\U_k^\top\tilde{\bSigma}\U_k-\Diag\{\U_k^\top\tilde{\bSigma}\U_k\}\Vert_{F}}{\sqrt{\sum_{i=1}^k\lambda_i^2}}+o_p(1).
	\]
\end{lemma}

\begin{lemma}\label{lemma:consistency:eigenvector:diagonal}
	Suppose that Assumptions \ref{ass1}--\ref{ass5} hold. Then
	\[
	\frac{\Vert\U_k^\top\tilde{\bSigma}\U_k-\Diag\{\U_k^\top\tilde{\bSigma}\U_k\}\Vert_{F}}{\Vert\Diag\{\U_k^\top\tilde{\bSigma}\U_k\}\Vert_{F}}=o_p(1).
	\]
\end{lemma}

The proofs of Lemmas \ref{lemma:consistency:eigenvector}--\ref{lemma:consistency:eigenvector:diagonal} are deferred to Section \ref{sec:proofaux}.

\section{Comparison with classical PCA}
\subsection{Details of Section \ref{comparison:generalized}}\label{details:1}

 Recall that \(\bPhi=\I\), \(\bSigma=\Diag\{\lambda,\ldots,\lambda,0,\ldots,0\}\), \(\tilde{\bSigma}=\Diag\{\lambda+1,\ldots,\lambda+1,1,\ldots,1\}\), \(\lambda\) is bounded, \(\lambda+1>1+\sqrt{c}\), and \(A=\lambda+1+c+c/\lambda\).

We first consider the metric \eqref{tag:a}:
\begin{equation*}
\frac{\Vert\hat{\bGamma}_k^\top\bSigma\hat{\bGamma}_k-\bGamma_k^\top\bSigma\bGamma_k\Vert_{F}}{\Vert\bGamma_k^\top\bSigma\bGamma_k\Vert_{F}}.
\end{equation*}
We have
\begin{equation*}
\begin{aligned}
\hat{\bGamma}_k^\top\bSigma\hat{\bGamma}_k-\bGamma_k^\top\bSigma\bGamma_k
&=\hat{\bLambda}_k^{-1/2}\D_k^{1/2}\U_k^\top\bSigma\U_k\D_k^{1/2}\hat{\bLambda}_k^{-1/2}-\bLambda_k\\
&=\hat{\bLambda}_k^{-1/2}\D_k^{1/2}\U_k^\top\bSigma\U_k\D_k^{1/2}\hat{\bLambda}_k^{-1/2}-\hat{\bLambda}_k^{-1}\bLambda_k^{2}+\hat{\bLambda}_k^{-1}\bLambda_k^{2}-\bLambda_k\\
&=\hat{\bLambda}_k^{-1/2}\D_k^{1/2}\left(\U_k^\top\bSigma\U_k-\bLambda_k^{2}\D_k^{-1}\right)\D_k^{1/2}\hat{\bLambda}_k^{-1/2}+\hat{\bLambda}_k^{-1}\bLambda_k^{2}-\bLambda_k.
\end{aligned}
\end{equation*}
Since \(\hat{\bLambda}_k\) is a consistent estimator of \(\tilde{\bLambda}_k\), it follows that (without Assumption \ref{ass3})
\begin{equation*}
\hat{\bLambda}_k=\tilde{\bLambda}_k+o_p(1)\I_k=(\lambda+1)\I_k+o_p(1)\I_k.
\end{equation*}
Then
\begin{equation*}
\hat{\bLambda}_k^{-1}\bLambda_k^{2}-\bLambda_k=-\frac{\lambda}{\lambda+1}\I_k+o_p(1)\I_k.
\end{equation*}
By \eqref{deviation:classic:pca:0},
\begin{equation*}
\Diag\{\U_k^\top\bSigma\U_k\}-\bLambda_k^2\D_k^{-1}
=\frac{\lambda-c-c/\lambda}{A}\I_k+o_p(1)\I_k.
\end{equation*}
That is,
\begin{equation}\label{deviation:generalized:pca:1}
\begin{aligned}
\Diag\{\hat{\bGamma}_k^\top\bSigma\hat{\bGamma}_k\}-\bLambda_k
&=\frac{1}{\lambda+1}\frac{\lambda-c-c/\lambda}{A}\D_k-\frac{\lambda}{\lambda+1}\I_k+o_p(1)\I_k\\
&=\frac{\lambda-c-c/\lambda}{\lambda+1}\I_k-\frac{\lambda}{\lambda+1}\I_k+o_p(1)\I_k\\
&=-\frac{c}{\lambda}\I_k+o_p(1)\I_k.
\end{aligned}
\end{equation}
The deviation in \eqref{deviation:generalized:pca:1} arises because the GPCA estimator is based on \(\bSigma\) rather than \(\tilde{\bSigma}\). For any fixed \(c>0\), the diagonal deviation in \eqref{deviation:generalized:pca:1} converges to \(-\frac{c}{\lambda}\I_k\), whereas the corresponding classical PCA deviation in \eqref{deviation:classic:pca:1} converges to \(-\frac{c(\lambda+1)}{\lambda+c}\I_k\). Since for any fixed \(c>0\) and \(\lambda>\sqrt{c}\) (equivalently, \(\lambda+1>1+\sqrt{c}\)), it holds that
\[
\left|-\frac{c}{\lambda}\right|<\left|-\frac{c(\lambda+1)}{\lambda+c}\right|.
\]
Hence, for any fixed \(c>0\), the diagonal deviation for GPCA is smaller than that of classical PCA.

Next, we consider the metric \eqref{tag:b}:
\begin{equation*}
\frac{\Vert\hat{\bGamma}_k^\top(\hat{\bSigma}-\bSigma)\hat{\bGamma}_k\Vert_{F}}{\Vert\hat{\bGamma}_k^\top\bSigma\hat{\bGamma}_k\Vert_{F}}.
\end{equation*}
We have
\begin{equation*}
\begin{aligned}
\hat{\bGamma}_k^\top\hat{\bSigma}\hat{\bGamma}_k-\hat{\bGamma}_k^\top\bSigma\hat{\bGamma}_k
&=\hat{\bLambda}_k-\hat{\bLambda}_k^{-1/2}\D_k^{1/2}\U_k^\top\bSigma\U_k\D_k^{1/2}\hat{\bLambda}_k^{-1/2}\\
&=\hat{\bLambda}_k-\hat{\bLambda}_k^{-1}\bLambda_k^{2}+\hat{\bLambda}_k^{-1}\bLambda_k^{2}-\hat{\bLambda}_k^{-1/2}\D_k^{1/2}\U_k^\top\bSigma\U_k\D_k^{1/2}\hat{\bLambda}_k^{-1/2}\\
&=\hat{\bLambda}_k-\hat{\bLambda}_k^{-1}\bLambda_k^{2}+\hat{\bLambda}_k^{-1/2}\D_k^{1/2}\left(\bLambda_k^2\D_k^{-1}-\U_k^\top\bSigma\U_k\right)\D_k^{1/2}\hat{\bLambda}_k^{-1/2}.
\end{aligned}
\end{equation*}
Note that
\begin{equation*}
\hat{\bLambda}_k-\hat{\bLambda}_k^{-1}\bLambda_k^{2}=\frac{2\lambda+1}{\lambda+1}\I_k+o_p(1)\I_k.
\end{equation*}
By \eqref{deviation:classic:pca:0},
\begin{equation*}
\bLambda_k^2\D_k^{-1}-\Diag\{\U_k^\top\bSigma\U_k\}
=-\frac{\lambda-c-c/\lambda}{A}\I_k+o_p(1)\I_k.
\end{equation*}
Then
\begin{equation}\label{deviation:generalized:pca:2}
\Diag\{\hat{\bGamma}_k^\top\hat{\bSigma}\hat{\bGamma}_k-\hat{\bGamma}_k^\top\bSigma\hat{\bGamma}_k\}
=\hat{\bLambda}_k-\Diag\{\hat{\bGamma}_k^\top\bSigma\hat{\bGamma}_k\}
=(1+\frac{c}{\lambda})\I_k+o_p(1)\I_k.
\end{equation}
The deviation in \eqref{deviation:generalized:pca:2} arises because the GPCA estimator is based on \(\bSigma\) rather than \(\tilde{\bSigma}\). For any fixed \(c>0\), the diagonal deviation in \eqref{deviation:generalized:pca:2} converges to \((1+\frac{c}{\lambda})\I_k\), whereas the corresponding classical PCA deviation in \eqref{deviation:classic:pca:2} converges to \(\left(1+c+\frac{c}{\lambda}+\frac{c(\lambda+1)}{\lambda+c}\right)\I_k\). Hence, for any fixed \(c>0\), the diagonal deviation for GPCA is smaller than that of classical PCA.

Finally, we consider the metric \eqref{tag:c}:
\begin{equation*}
\frac{\Vert\hat{\bGamma}_k^\top\hat{\bSigma}\hat{\bGamma}_k-\bGamma_k^\top\bSigma\bGamma_k\Vert_{F}}{\Vert\bGamma_k^\top\bSigma\bGamma_k\Vert_{F}}=\frac{\Vert\hat{\bLambda}_k-\bLambda_k\Vert_{F}}{\Vert\bLambda_k\Vert_{F}}.
\end{equation*}
Note that
\begin{equation}\label{deviation:generalized:pca:3}
\hat{\bGamma}_k^\top\hat{\bSigma}\hat{\bGamma}_k-\bGamma_k^\top\bSigma\bGamma_k=\hat{\bLambda}_k-\bLambda_k=\I_k+o_p(1)\I_k.
\end{equation}
The deviation in \eqref{deviation:generalized:pca:3} arises because the GPCA estimator is based on \(\bSigma\) rather than \(\tilde{\bSigma}\). Since the deviation in \eqref{deviation:generalized:pca:3} converges to \(\I_k\), whereas the corresponding classical PCA deviation in \eqref{deviation:classic:pca:3} converges to \((1+c+\frac{c}{\lambda})\I_k\), the GPCA deviation is strictly smaller than that of classical PCA for any fixed \(c>0\).

\qed

\subsection{Details of Section \ref{GPCA:denoising}}\label{details:2}
 Recall that \(\bPhi=\I\), \(\bSigma=\Diag\{\lambda,\ldots,\lambda,0,\ldots,0\}\), \(\tilde{\bSigma}=\Diag\{\lambda+1,\ldots,\lambda+1,1,\ldots,1\}\), \(\lambda\) is bounded, \(\lambda+1>1+\sqrt{c}\), and \(A=\lambda+1+c+c/\lambda\). Note that
\[
\Vert\U_k^\top(\hat{\bSigma}-\bSigma)\U_k\Vert_{F}
=\Vert\hat{\bLambda}_k^2\D_k^{-1}-\U_k^\top\bSigma\U_k\Vert_{F},
\]
and
\[
\Vert\U_k^\top(\S_k-\bSigma)\U_k\Vert_{F}
=\Vert\D_k-\U_k^\top\bSigma\U_k\Vert_{F}.
\]
Following the same argument as in Sections \ref{shortcoming} and \ref{comparison:generalized}, we have
\begin{equation*}
\begin{aligned}
\hat{\bLambda}_k^2\D_k^{-1}-\Diag\{\U_k^\top\bSigma\U_k\}&=\hat{\bLambda}_k^2\D_k^{-1}-\bLambda_k^2\D_k^{-1}+\bLambda_k^2\D_k^{-1}-\Diag\{\U_k^\top\bSigma\U_k\}\\
&=\frac{2\lambda+1}{A}\I_k-\frac{\lambda-c-c/\lambda}{A}\I_k+o_p(1)\I_k\\
&=\I_k+o_p(1)\I_k,
\end{aligned}
\end{equation*}
and hence
\begin{equation}\label{deviation:generalized:pca:4}
\Diag\{\U_k^\top(\hat{\bSigma}-\bSigma)\U_k\}
=\hat{\bLambda}_k^2\D_k^{-1}-\Diag\{\U_k^\top\bSigma\U_k\}
=\I_k+o_p(1)\I_k.
\end{equation}
The deviation in \eqref{deviation:generalized:pca:4} arises because the GPCA estimator is based on \(\bSigma\) rather than \(\tilde{\bSigma}\). For any fixed \(c>0\), it converges to \(\I_k\), whereas the corresponding classical PCA deviation in \eqref{deviation:classic:pca:2} converges to \(\left(1+c+\frac{c}{\lambda}+\frac{c(\lambda+1)}{\lambda+c}\right)\I_k\). Hence, for any fixed \(c>0\), the diagonal deviation for GPCA  is smaller than that of classical PCA. This confirms that the advantage of GPCA over classical PCA persists even when the leading \(k\) sample eigenvectors are used directly.

To further illustrate this advantage under the global DCD measure in \eqref{tag:e}, note that
\begin{equation*}
\begin{aligned}
\|\hat{\bSigma}-\bSigma\|_F
&= \|\U^\top(\hat{\bSigma}-\bSigma)\U\|_F \\
&= \left\| \U^\top \hat{\bSigma} \U - \U^\top \bSigma \U \right\|_F \\
&= \left\| \begin{pmatrix}
\hat{\bLambda}_k^2\D_k^{-1} & \mathbf{0} \\
\mathbf{0} & \mathbf{0}
\end{pmatrix}
-
\begin{pmatrix}
\U_k^\top\bSigma\U_k & \U_k^\top\bSigma\bar{\U}_k \\
\bar{\U}_k^\top\bSigma\U_k & \bar{\U}_k^\top\bSigma\bar{\U}_k
\end{pmatrix} \right\|_F \\
&= \left\| \begin{pmatrix}
\hat{\bLambda}_k^2\D_k^{-1} - \U_k^\top\bSigma\U_k & -\U_k^\top\bSigma\bar{\U}_k \\
-\bar{\U}_k^\top\bSigma\U_k & -\bar{\U}_k^\top\bSigma\bar{\U}_k
\end{pmatrix} \right\|_F,
\end{aligned}
\end{equation*}
and, since \(\U_k^\top\S_k\U_k=\D_k\) and \(\U^\top\S_k\U=\begin{pmatrix}\D_k & \mathbf{0}\\ \mathbf{0} & \mathbf{0}\end{pmatrix}\),
\begin{equation*}
\begin{aligned}
\|\S_k-\bSigma\|_F
&= \|\U^\top(\S_k-\bSigma)\U\|_F \\
&= \left\| \U^\top \S_k \U - \U^\top \bSigma \U \right\|_F \\
&= \left\| \begin{pmatrix}
\D_k & \mathbf{0} \\
\mathbf{0} & \mathbf{0}
\end{pmatrix}
-
\begin{pmatrix}
\U_k^\top\bSigma\U_k & \U_k^\top\bSigma\bar{\U}_k \\
\bar{\U}_k^\top\bSigma\U_k & \bar{\U}_k^\top\bSigma\bar{\U}_k
\end{pmatrix} \right\|_F \\
&= \left\| \begin{pmatrix}
\D_k - \U_k^\top\bSigma\U_k & -\U_k^\top\bSigma\bar{\U}_k \\
-\bar{\U}_k^\top\bSigma\U_k & -\bar{\U}_k^\top\bSigma\bar{\U}_k
\end{pmatrix} \right\|_F.
\end{aligned}
\end{equation*}
After projecting onto the sample eigenvector basis \(\U=(\U_k,\bar\U_k)\), the two error matrices have identical off-diagonal and lower-right blocks. Moreover, since \(\hat{\bLambda}_k^2\D_k^{-1}\) and \(\D_k\) are diagonal, the off-diagonal entries of the upper-left block are also identical, so the two error matrices differ only in the diagonal entries of the upper-left block. The diagonal deviation for GPCA is
\(\I_k+o_p(1)\I_k\), which converges to \(\I_k\), whereas the corresponding classical PCA deviation converges to \(\left(1+c+\frac{c}{\lambda}+\frac{c(\lambda+1)}{\lambda+c}\right)\I_k\). Consequently, the global relative Frobenius error \(\|\hat{\bSigma}-\bSigma\|_F/\|\bSigma\|_F\) is smaller than \(\|\S_k-\bSigma\|_F/\|\bSigma\|_F\), confirming that GPCA outperforms classical PCA under the DCD measure \eqref{tag:e}.

\qed

\section{Proofs of main results}\label{sec:proof}
\subsection{Proof of Lemma \ref{pca:consistency:eigenvector}}

By \(\tilde{\bSigma}=\bSigma+\bPhi\), we have
\begin{equation}
\begin{aligned}\label{pca:consistency:eigenvector:1}
\Vert\U_k^\top\bSigma\U_k-\bLambda_k\Vert_{F}
&=\Vert\U_k^\top\tilde{\bSigma}\U_k-\bLambda_k-\U_k^\top\bPhi\U_k\Vert_{F}\\
&\leq\Vert\U_k^\top\tilde{\bSigma}\U_k-\bLambda_k\Vert_{F}+\Vert\U_k^\top\bPhi\U_k\Vert_{F}\\
&\leq\Vert\U_k^\top\tilde{\bSigma}\U_k-\bLambda_k\Vert_{F}+\sqrt{k}\Vert\U_k^\top\bPhi\U_k\Vert\\
&\leq\Vert\U_k^\top\tilde{\bSigma}\U_k-\bLambda_k\Vert_{F}+\sqrt{k}\Vert\bPhi\Vert.
\end{aligned}
\end{equation}
By Weyl's inequality and Assumption \ref{ass3}, we have
\begin{equation}\label{pca:consistency:eigenvector:02}
	\sup_{1\leq j\leq p}|\tilde{\lambda}_j-\lambda_j|\leq \Vert\tilde{\bSigma}-\bSigma\Vert=\Vert\bPhi\Vert=o(\lambda_k).
\end{equation}
Since \(p\) is fixed, by Corollary \ref{large deviation:2}, we have
\begin{equation}\label{pca:consistency:eigenvector:002}
	\begin{aligned}
		\Vert\S-\tilde{\bSigma}\Vert
		&=\mathcal{O}_p(p\Vert\tilde{\bSigma}\Vert/\sqrt{n})\\
		&=\mathcal{O}_p(\Vert\tilde{\bSigma}\Vert/\sqrt{n}).
	\end{aligned}
\end{equation}
By \eqref{pca:consistency:eigenvector:02} and \eqref{pca:consistency:eigenvector:002}, we have
\begin{equation}\label{pca:consistency:eigenvector:2}
	\Vert\S-\tilde{\bSigma}\Vert=\mathcal{O}_p(\tilde{\lambda}_1/\sqrt{n})=\mathcal{O}_p(\lambda_1/\sqrt{n}).
\end{equation}
By Weyl's inequality and \eqref{pca:consistency:eigenvector:2}, we have
\begin{equation}\label{pca:consistency:eigenvector:3}
	\sup_{1\leq j\leq p}|d_j-\tilde{\lambda}_j|\leq \Vert\S-\tilde{\bSigma}\Vert=\mathcal{O}_p(\lambda_1/\sqrt{n}).
\end{equation}
By \eqref{pca:consistency:eigenvector:02} and \eqref{pca:consistency:eigenvector:3}, we have
\begin{equation}\label{pca:consistency:eigenvector:4}
	\begin{aligned}
		|d_i-\lambda_i|
		&=|d_i-\tilde{\lambda}_i+\tilde{\lambda}_i-\lambda_i|\\
		&\leq |d_i-\tilde{\lambda}_i|+|\tilde{\lambda}_i-\lambda_i|\\
		&=\mathcal{O}_p(\lambda_1/\sqrt{n})+o(\lambda_k).
	\end{aligned}
\end{equation}
By \eqref{pca:consistency:eigenvector:4}, we have
\begin{equation}\label{pca:consistency:eigenvector:5}
	\Vert\D_k-\bLambda_k\Vert=\mathcal{O}_p(\lambda_1/\sqrt{n})+o(\lambda_k).
\end{equation}
By \eqref{pca:consistency:eigenvector:2} and \eqref{pca:consistency:eigenvector:5}, we have
\begin{equation}\label{pca:consistency:eigenvector:7}
	\begin{aligned}
		\Vert\U_k^\top\tilde{\bSigma}\U_k-\bLambda_k\Vert_{F}
		&=\Vert\U_k^\top(\tilde{\bSigma}-\S)\U_k+\U_k^\top\S\U_k-\bLambda_k\Vert_{F}\\
		&\leq\Vert\U_k^\top(\tilde{\bSigma}-\S)\U_k\Vert_{F}+\Vert\D_k-\bLambda_k\Vert_{F}\\
		&\leq\Vert\U^\top(\tilde{\bSigma}-\S)\U\Vert_{F}+\Vert\D_k-\bLambda_k\Vert_{F}\\
		&\leq\Vert\tilde{\bSigma}-\S\Vert_{F}+\Vert\D_k-\bLambda_k\Vert_{F}\\
		&=\mathcal{O}_p(\lambda_1/\sqrt{n})+o(\lambda_k).
	\end{aligned}
\end{equation}
Note that
\begin{equation}\label{pca:consistency:eigenvector:8}
	\Vert\bLambda_k\Vert_F\geq\lambda_1.
\end{equation}
By Assumption \ref{ass3}, \eqref{pca:consistency:eigenvector:1}, \eqref{pca:consistency:eigenvector:7}, and \eqref{pca:consistency:eigenvector:8}, we have
\[
\frac{\Vert\U_k^\top\bSigma\U_k-\bLambda_k\Vert_{F}}{\Vert\bLambda_k\Vert_{F}}
\leq\frac{\mathcal{O}_p(\lambda_1/\sqrt{n})+o(\lambda_k)}{\lambda_1}
=o_p(1).
\]

\qed

\subsection{Proof of Lemma \ref{pca:consistency:covariance}}

For a given \(\U_k\), by \eqref{pca:consistency:eigenvector:5} and Lemma \ref{pca:consistency:eigenvector}, we have
\begin{equation}\label{pca:consistency:covariance:1}
	\begin{aligned}
		\Vert\U_k^\top(\S_k-\bSigma)\U_k\Vert_{F}
		&=\Vert\U_k^\top\S_k\U_k-\bGamma_k^\top\bSigma\bGamma_k-(\U_k^\top\bSigma\U_k-\bGamma_k^\top\bSigma\bGamma_k)\Vert_{F}\\
		&\leq\Vert\U_k^\top\S_k\U_k-\bGamma_k^\top\bSigma\bGamma_k\Vert_{F}+\Vert\U_k^\top\bSigma\U_k-\bGamma_k^\top\bSigma\bGamma_k\Vert_{F}\\
		&\leq\Vert\D_k-\bLambda_k\Vert_{F}+\Vert\U_k^\top\bSigma\U_k-\bGamma_k^\top\bSigma\bGamma_k\Vert_{F}\\
		&=\mathcal{O}_p(\lambda_1/\sqrt{n})+o(\lambda_k)+o_p(1)\Vert\bLambda_k\Vert_{F}\\
		&=o_p(1)\Vert\bLambda_k\Vert_{F}.
	\end{aligned}
\end{equation}
By Lemma \ref{pca:consistency:eigenvector}, we have
\begin{equation}\label{pca:consistency:covariance:2}
	\begin{aligned}
		\Vert\U_k^\top\bSigma\U_k\Vert_{F}
		&=\Vert\U_k^\top\bSigma\U_k-\bLambda_k+\bLambda_k\Vert_{F}\\
		&\geq\Vert\bLambda_k\Vert_{F}-\Vert\U_k^\top\bSigma\U_k-\bLambda_k\Vert_{F}\\
		&=(1-o_p(1))\Vert\bLambda_k\Vert_{F}.
	\end{aligned}
\end{equation}
By \eqref{pca:consistency:covariance:1} and \eqref{pca:consistency:covariance:2}, we have
\[
\frac{\Vert\U_k^\top(\S_k-\bSigma)\U_k\Vert_{F}}{\Vert\U_k^\top\bSigma\U_k\Vert_{F}}
\leq\frac{o_p(1)\Vert\bLambda_k\Vert_{F}}{(1-o_p(1))\Vert\bLambda_k\Vert_{F}}
=o_p(1).
\]

\qed

\subsection{Proof of Lemma \ref{pca:consistency:diagonal}}
By \eqref{pca:consistency:eigenvector:5} and \eqref{pca:consistency:eigenvector:8}, we get the result.

\qed

\subsection{Proof of Theorem \ref{large deviation}}
Let \(\L=\Diag\{l_1,\ldots,l_n\}\) and
\[
\A=\U\L\U^\top,
\]
where \(\U\) is orthogonal and its column \(\U_j\) is the eigenvector of \(\A\) with eigenvalue \(l_j\). Let \(\T=\Z^\top\U\). Then \(T_{is}=\sum_{1\leq m\leq n}Z_{mi}U_{ms}\), and
\[
\mathbb{E}(T_{is})=0,\qquad \mathrm{Var}(T_{is})=1,\qquad \mathbb{E}(T_{is}T_{js})=0\quad (i\neq j).
\]
Note that
\[
\{\Z^\top\A\Z\}_{ij}=\left\{\T\L\T^\top\right\}_{ij}=\sum_{s=1}^nl_sT_{is}T_{js}.
\]
Thus,
\[
\mathbb{E}\left\{\frac{1}{n}\Z^\top\A\Z\right\}=\frac{1}{n}\tr(\A)\I.
\]
By Markov's inequality, it holds that
\begin{equation}
	\label{lemma:large deviation2-equation-1}
	\begin{aligned}
		&\mathbb{P}\left\{\left\Vert\frac{1}{n}\Z^\top\A\Z-\frac{1}{n}\tr(\A)\I\right\Vert>t\right\}\\
		&\leq\mathbb{P}\left\{\tr\left[\frac{1}{n}\Z^\top\A\Z-\frac{1}{n}\tr(\A)\I\right]^2>t^2\right\}\\
		&\leq\mathbb{P}\left\{\sum_{1\leq i,j\leq p}\left[\frac{1}{n}\sum_{s=1}^nl_sT_{is}T_{js}-\frac{1}{n}\sum_{s=1}^nl_sI_{ij}\right]^2>t^2\right\}\\
		&\leq\mathbb{P}\left\{\sum_{1\leq i,j\leq p}\left[\sum_{s=1}^nl_s(T_{is}T_{js}-I_{ij})\right]^2>n^2t^2\right\}\\
		&\leq\frac{\sum_{1\leq i,j\leq p}\mathbb{E}\left[\sum_{s=1}^nl_s(T_{is}T_{js}-I_{ij})\right]^2}{n^2t^2}\\
		&\leq\frac{\sum_{1\leq i,j\leq p}\mathbb{E}Q_{ij}^2}{n^2t^2}.
	\end{aligned}
\end{equation}
Let \(R_s=T_{is}T_{js}-I_{ij}\). Then
\begin{equation}
	\label{lemma:large deviation2-equation-2}
	\mathbb{E}Q_{ij}^2=\sum_{1\leq s,t\leq n}l_sl_t\mathbb{E}(R_sR_t).
\end{equation}
Recall that \(T_{is}=\sum_{1\leq m\leq n}Z_{mi}U_{ms}\). Note that for \(m\neq m'\), \(Z_{mi}\) and \(Z_{m'j}\) are independent, and for \(i\neq j\), \(Z_{mi}\) and \(Z_{mj}\) are also independent. It holds that
\begin{equation}
	\label{lemma:large deviation2-equation-0}
	\mathbb{E}(T_{is}T_{jt})=\sum_{m_1,m_2}U_{m_1s}U_{m_2t}\mathbb{E}(Z_{m_1i}Z_{m_2j})=\sum_{m}^nU_{ms}U_{mt}\mathbb{E}(Z_{mi}Z_{mj})=I_{ij}I_{st}.
\end{equation}
By \eqref{lemma:large deviation2-equation-0}, we have
\begin{equation}
	\label{lemma:large deviation2-equation-3}
	\begin{aligned}
		\mathbb{E}(R_sR_t)
		&=\mathbb{E}\left[(T_{is}T_{js}-I_{ij})(T_{it}T_{jt}-I_{ij})\right]\\
		&=\mathbb{E}(T_{is}T_{js}T_{it}T_{jt})-I_{ij}\mathbb{E}(T_{is}T_{js})-I_{ij}\mathbb{E}(T_{it}T_{jt})+I_{ij}^2\\
		&=\mathbb{E}(T_{is}T_{js}T_{it}T_{jt})-I_{ij}.
	\end{aligned}
\end{equation}
By \eqref{lemma:large deviation2-equation-2} and \eqref{lemma:large deviation2-equation-3}, we have
\begin{equation}
	\label{lemma:large deviation2-equation-4}
	\mathbb{E}Q_{ij}^2=\sum_{1\leq s,t\leq n}l_sl_t\left[\mathbb{E}(T_{is}T_{js}T_{it}T_{jt})-I_{ij}\right].
\end{equation}
For \(s=t\), it holds that
\begin{equation}
	\label{lemma:large deviation2-equation-6}
	\mathbb{E}(T_{is}^2T_{js}^2)=\sum_{m_1,m_2,m_3,m_4}U_{m_1s}U_{m_2s}U_{m_3s}U_{m_4s}\mathbb{E}(Z_{m_1i}Z_{m_2j}Z_{m_3i}Z_{m_4j}).
\end{equation}
For \(m_1=m_2=m_3=m_4=m\), by \eqref{lemma:large deviation2-equation-6}, we have
\begin{equation}
	\label{lemma:large deviation2-equation-7}
	\sum_{m=1}^nU_{m_1s}U_{m_2s}U_{m_3s}U_{m_4s}\mathbb{E}(Z_{m_1i}Z_{m_2j}Z_{m_3i}Z_{m_4j})
	=\sum_{m=1}^nU_{ms}^4\left[1+(\xi-1)I_{ij}\right].
\end{equation}
For \(m_1=m_2=m\), \(m_3=m_4=m'\), \(m'\neq m\), it holds that
\begin{equation}
	\label{lemma:large deviation2-equation-8}
	\begin{aligned}
		&\sum_{m\neq m'} U_{m_1s}U_{m_2s}U_{m_3s}U_{m_4s}\mathbb{E}(Z_{m_1i}Z_{m_2j}Z_{m_3i}Z_{m_4j})\\
		&=\sum_{m\neq m'} U_{m_1s}U_{m_2s}U_{m_3s}U_{m_4s}\mathbb{E}(Z_{m_1i}Z_{m_2j})\mathbb{E}(Z_{m_3i}Z_{m_4j})\\
		&=\sum_{m\neq m'} U_{ms}^2U_{m's}^2I_{ij}
		=\left[\left(\sum_{m} U_{ms}^2\right)^2-\sum_{m} U_{ms}^4\right]I_{ij}
		=\left[1-\sum_{m} U_{ms}^4\right]I_{ij}.
	\end{aligned}
\end{equation}
Similarly, for \(m_1=m_3=m\), \(m_2=m_4=m'\), \(m'\neq m\), it holds that
\begin{equation}
	\label{lemma:large deviation2-equation-9}
	\sum_{m\neq m'} U_{m_1s}U_{m_2s}U_{m_3s}U_{m_4s}\mathbb{E}(Z_{m_1i}Z_{m_2j}Z_{m_3i}Z_{m_4j})
	=\left[1-\sum_{m} U_{ms}^4\right].
\end{equation}
For \(m_1=m_4=m\), \(m_2=m_3=m'\), \(m'\neq m\), it also holds that
\begin{equation}
	\label{lemma:large deviation2-equation-10}
	\sum_{m\neq m'} U_{m_1s}U_{m_2s}U_{m_3s}U_{m_4s}\mathbb{E}(Z_{m_1i}Z_{m_2j}Z_{m_3i}Z_{m_4j})
	=\left[1-\sum_{m} U_{ms}^4\right]I_{ij}.
\end{equation}
Thus, for \(s=t\), combining \eqref{lemma:large deviation2-equation-6}--\eqref{lemma:large deviation2-equation-10}, we have
\begin{equation}
	\label{lemma:large deviation2-equation-12}
	\mathbb{E}(T_{is}^2T_{js}^2)=1+\left[2+(\xi-3)\sum_{m=1}^nU_{ms}^4\right]I_{ij}.
\end{equation}

For \(s\neq t\), it holds that
\begin{equation}
	\label{lemma:large deviation2-equation-13}
	\mathbb{E}(T_{is}T_{js}T_{it}T_{jt})=\sum_{m_1,m_2,m_3,m_4}U_{m_1s}U_{m_2s}U_{m_3t}U_{m_4t}\mathbb{E}(Z_{m_1i}Z_{m_2j}Z_{m_3i}Z_{m_4j}).
\end{equation}
For \(m_1=m_2=m_3=m_4=m\), by \eqref{lemma:large deviation2-equation-13}, we have
\begin{equation}
	\label{lemma:large deviation2-equation-14}
	\sum_{m=1}^nU_{m_1s}U_{m_2s}U_{m_3t}U_{m_4t}\mathbb{E}(Z_{m_1i}Z_{m_2j}Z_{m_3i}Z_{m_4j})
	=\sum_{m=1}^nU_{ms}^2U_{mt}^2\left[1+(\xi-1)I_{ij}\right].
\end{equation}
For \(m_1=m_2=m\), \(m_3=m_4=m'\), \(m'\neq m\), by \eqref{lemma:large deviation2-equation-13}, we have
\begin{equation}
	\label{lemma:large deviation2-equation-15}
	\begin{aligned}
		&\sum_{m\neq m'} U_{m_1s}U_{m_2s}U_{m_3t}U_{m_4t}\mathbb{E}(Z_{m_1i}Z_{m_2j}Z_{m_3i}Z_{m_4j})\\
		&=\sum_{m\neq m'} U_{ms}^2U_{m't}^2I_{ij}
		=\left[\sum_{m} U_{ms}^2\sum_{m'} U_{m't}^2-\sum_{m} U_{ms}^2U_{mt}^2\right]I_{ij}
		=\left[1-\sum_{m} U_{ms}^2U_{mt}^2\right]I_{ij}.
	\end{aligned}
\end{equation}
For \(m_1=m_3=m\), \(m_2=m_4=m'\), \(m'\neq m\), by \eqref{lemma:large deviation2-equation-13}, we have
\begin{equation}
	\label{lemma:large deviation2-equation-16}
	\begin{aligned}
		&\sum_{m\neq m'} U_{m_1s}U_{m_2s}U_{m_3t}U_{m_4t}\mathbb{E}(Z_{m_1i}Z_{m_2j}Z_{m_3i}Z_{m_4j})\\
		&=\sum_{m\neq m'} U_{ms}U_{mt}U_{m's}U_{m't}
		=\left[\left(\sum_{m} U_{ms}U_{mt}\right)^2-\sum_{m} U_{ms}^2U_{mt}^2\right]
		=-\sum_{m} U_{ms}^2U_{mt}^2.
	\end{aligned}
\end{equation}
Similarly, for \(m_1=m_4=m\), \(m_2=m_3=m'\), \(m'\neq m\), it holds that
\begin{equation}
	\label{lemma:large deviation2-equation-17}
	\sum_{m\neq m'} U_{m_1s}U_{m_2s}U_{m_3t}U_{m_4t}\mathbb{E}(Z_{m_1i}Z_{m_2j}Z_{m_3i}Z_{m_4j})
	=-\sum_{m} U_{ms}^2U_{mt}^2I_{ij}.
\end{equation}
Thus, for \(s\neq t\), combining \eqref{lemma:large deviation2-equation-13}--\eqref{lemma:large deviation2-equation-17}, we have
\begin{equation}
	\label{lemma:large deviation2-equation-19}
	\mathbb{E}(T_{is}T_{js}T_{it}T_{jt})=\left[1+(\xi-3)\sum_{m=1}^nU_{ms}^2U_{mt}^2\right]I_{ij}.
\end{equation}

For \(i=j\), by \eqref{lemma:large deviation2-equation-4}, \eqref{lemma:large deviation2-equation-12}, and \eqref{lemma:large deviation2-equation-19}, we have
\[
\begin{aligned}
	\mathbb{E}Q_{ii}^2
	&=\sum_{s=1}^nl_s^2\left[2+(\xi-3)\sum_{m=1}^nU_{ms}^4\right]
	+\sum_{s\neq t}^nl_sl_t(\xi-3)\sum_{m=1}^nU_{ms}^2U_{mt}^2\\
	&=2\sum_{s=1}^nl_s^2+(\xi-3)\sum_{m=1}^n\left[\sum_{s=1}^nl_s^2U_{ms}^4+\sum_{s\neq t}^nl_sl_tU_{ms}^2U_{mt}^2\right]\\
	&=2\sum_{s=1}^nl_s^2+(\xi-3)\sum_{m=1}^n\left[\sum_{s=1}^nl_sU_{ms}^2\right]^2.
\end{aligned}
\]
That is,
\begin{equation}
	\label{lemma:large deviation2-equation-20}
	\begin{aligned}
		\mathbb{E}Q_{ii}^2
		&=2\sum_{s=1}^nl_s^2+(\xi-3)\sum_{m=1}^n\left[\sum_{s=1}^nl_sU_{ms}^2\right]^2\\
		&\leq 2\sum_{s=1}^nl_s^2+|\xi-3|\sum_{m=1}^n\sum_{s=1}^nl_s^2U_{ms}^2\sum_{s=1}^nU_{ms}^2\\
		&=2\sum_{s=1}^nl_s^2+|\xi-3|\sum_{s=1}^nl_s^2\sum_{m=1}^nU_{ms}^2\\
		&=(2+|\xi-3|)\sum_{s=1}^nl_s^2.
	\end{aligned}
\end{equation}
Similarly, for \(i\neq j\), we have
\begin{equation}
	\label{lemma:large deviation2-equation-21}
	\mathbb{E}Q_{ij}^2=\sum_{s=1}^nl_s^2.
\end{equation}
Combining \eqref{lemma:large deviation2-equation-1}, \eqref{lemma:large deviation2-equation-20}, and \eqref{lemma:large deviation2-equation-21}, we have
\begin{equation}
	\label{lemma:large deviation2-equation-22}
	\begin{aligned}
		&\mathbb{P}\left\{\left\Vert\frac{1}{n}\Z^\top\A\Z-\frac{1}{n}\tr(\A)\I\right\Vert>t\right\}\\
		&\leq\frac{\sum_{1\leq i,j\leq p}\mathbb{E}Q_{ij}^2}{n^2t^2}
		\leq\frac{p^2(\xi+5)\sum_{s=1}^nl_s^2/n}{nt^2}.
	\end{aligned}
\end{equation}
Therefore, by \eqref{lemma:large deviation2-equation-22}, we have
\[
\left\Vert\frac{1}{n}\Z^\top\A\Z-\frac{1}{n}\tr(\A)\I\right\Vert
=\sqrt{\frac{1}{n}\sum_{s=1}^nl_s^2}\,\mathcal{O}_p(p/\sqrt{n}).
\]

\qed

\subsection{Proof of Corollary \ref{large deviation:2}}
By Theorem \ref{large deviation}, we have
\begin{equation*}
	\begin{aligned}
		\left\Vert\frac{1}{n}\Y^\top\A\Y-\frac{1}{n}\tr(\A)\tilde{\bSigma}\right\Vert
		&=\left\Vert\tilde{\bSigma}^{1/2}\left[\frac{1}{n}\Z^\top\A\Z-\frac{1}{n}\tr(\A)\I\right]\tilde{\bSigma}^{1/2}\right\Vert\\
		&\leq\Vert\tilde{\bSigma}\Vert\left\Vert\frac{1}{n}\Z^\top\A\Z-\frac{1}{n}\tr(\A)\I\right\Vert\\
		&=\mathcal{O}_p(\Vert\tilde{\bSigma}\Vert p\bar l /\sqrt{n}).
	\end{aligned}
\end{equation*}

\qed

\subsection{Proof of Theorem \ref{asym:diagonal}}

The proof follows the lines of Lemma \ref{theorem:Ledoit:Peche:2011}, but replaces the twelfth-moment concentration inequality used there by the fourth-moment concentration inequality of Theorem \ref{large deviation}. By Theorem \ref{large deviation}, when \(p=1\), we have
\begin{equation}\label{asym:diagonal:equation:1}
	\left\Vert\frac{1}{n}\Z^\top\A\Z-\frac{1}{n}\tr(\A)\I\right\Vert
	=\mathcal{O}_p(\bar l/\sqrt{n})=\mathcal{O}_p(l_1/\sqrt{n}).
\end{equation}
This estimate is a key input in the proof of Lemma \ref{theorem:Ledoit:Peche:2011}; under Assumption \ref{ass4} it is available with only a finite fourth moment. Therefore, repeating the argument of Lemma \ref{theorem:Ledoit:Peche:2011} with \eqref{asym:diagonal:equation:1} in place of its original concentration inequality shows that the conclusion of Lemma \ref{theorem:Ledoit:Peche:2011} remains valid under Assumption \ref{ass4}.

Next, by the definition of the Stieltjes transform (see, for example, \citealp{Bai:Ding:2012, Hu:Zhang:Guo:Zhu:2026}), we have
\begin{equation}\label{asym:diagonal:equation:3}
	1-c_n-c_nd_is(d_i)=-d_i\underline{s}(d_i).
\end{equation}
According to the proof of Theorem 1 in \cite{Hu:Zhang:Guo:Zhu:2026}, we have
\begin{equation}\label{asym:diagonal:equation:4}
	d_i\hat{\underline{s}}_{n}(d_i)-d_i\underline{s}(d_i)=\mathcal{O}_p(k/n).
\end{equation}
By Theorem 1 in \cite{Hu:Zhang:Guo:Zhu:2026} (see also, for example, \citealp{Bai:Ding:2012}), we have
\begin{equation}\label{asym:diagonal:equation:5}
	\frac{-1/\hat{\underline{s}}_{n}(d_i)}{\tilde{\lambda}_i}-1=o_p(1).
\end{equation}
Combining \eqref{asym:diagonal:equation:3}--\eqref{asym:diagonal:equation:5}, we have
\begin{equation}\label{asym:diagonal:equation:6}
	\frac{1-c_n-c_nd_is(d_i)}{d_i/\tilde{\lambda}_i}\xrightarrow{p}1.
\end{equation}
By the argument of Lemma \ref{theorem:Ledoit:Peche:2011} under Assumption \ref{ass4}, together with \eqref{asym:diagonal:equation:6}, we get the result.

\qed

\subsection{Proof of Theorem \ref{theorem:consistency:eigenvector}}

By Lemmas \ref{lemma:consistency:eigenvector}--\ref{lemma:consistency:eigenvector:diagonal} and \eqref{lemma:consistency:eigenvector:6}, we have
\[
\begin{aligned}
	\frac{\Vert\hat{\bGamma}_k^\top\bSigma\hat{\bGamma}_k-\bGamma_k^\top\bSigma\bGamma_k\Vert_{F}}{\Vert\bGamma_k^\top\bSigma\bGamma_k\Vert_{F}}
	&\leq\frac{(1+o_{p}(1))\frac{d_k}{\lambda_k}\Vert\U_k^\top\tilde{\bSigma}\U_k-\Diag\{\U_k^\top\tilde{\bSigma}\U_k\}\Vert_{F}}{\sqrt{\sum_{i=1}^k\lambda_i^2}}+o_p(1)\\
	&=\frac{(1+o_{p}(1))\frac{d_k}{\lambda_k}o_p\!\left(\sqrt{\sum_{i=1}^k\lambda_i^2}\right)}{\sqrt{\sum_{i=1}^k\lambda_i^2}}+o_p(1)\\
	&=o_p(1).
\end{aligned}
\]

\qed

\subsection{Proof of Theorem \ref{theorem:consistency:covariance}}

By \eqref{estimate:lambda}, we have
\begin{equation}\label{theorem:consistency:covariance:1}
\begin{aligned}
\Vert\hat{\bGamma}_k^\top(\hat{\bSigma}-\bSigma)\hat{\bGamma}_k\Vert_{F}
&=\Vert\hat{\bGamma}_k^\top\bSigma\hat{\bGamma}_k-\hat{\bGamma}_k^\top\hat{\bSigma}\hat{\bGamma}_k\Vert_{F}\\
&=\Vert\hat{\bGamma}_k^\top\bSigma\hat{\bGamma}_k-\hat{\bLambda}_k\Vert_{F}\\
&=\Vert\hat{\bGamma}_k^\top\bSigma\hat{\bGamma}_k-\bLambda_k+\bLambda_k-\hat{\bLambda}_k\Vert_{F}\\
&\leq\Vert\hat{\bGamma}_k^\top\bSigma\hat{\bGamma}_k-\bLambda_k\Vert_{F}+\Vert\hat{\bLambda}_k-\bLambda_k\Vert_{F}\\
&=\Vert\hat{\bGamma}_k^\top\bSigma\hat{\bGamma}_k-\bGamma_k^\top\bSigma\bGamma_k\Vert_{F}+\Vert\hat{\bLambda}_k-\bLambda_k\Vert_{F}\\
\end{aligned}
\end{equation}
By Theorem \ref{theorem:consistency:eigenvector}, we have
\begin{equation}\label{theorem:consistency:covariance:2}
	\begin{aligned}
		\Vert\hat{\bGamma}_k^\top\bSigma\hat{\bGamma}_k\Vert_{F}
		&=\Vert\hat{\bGamma}_k^\top\bSigma\hat{\bGamma}_k-\bLambda_k+\bLambda_k\Vert_{F}\\
		&\leq \Vert\hat{\bGamma}_k^\top\bSigma\hat{\bGamma}_k-\bLambda_k\Vert_{F}+\Vert\bLambda_k\Vert_{F}\\
		&=(1+o_p(1))\Vert\bLambda_k\Vert_{F}.
	\end{aligned}
\end{equation}
We also have
\begin{equation}\label{theorem:consistency:covariance:3}
	\begin{aligned}
		\Vert\hat{\bGamma}_k^\top\bSigma\hat{\bGamma}_k\Vert_{F}
		&=\Vert\hat{\bGamma}_k^\top\bSigma\hat{\bGamma}_k-\bLambda_k+\bLambda_k\Vert_{F}\\
		&\geq \Vert\bLambda_k\Vert_{F}-\Vert\hat{\bGamma}_k^\top\bSigma\hat{\bGamma}_k-\bLambda_k\Vert_{F}\\
		&=(1+o_p(1))\Vert\bLambda_k\Vert_{F}.
	\end{aligned}
\end{equation}
By \eqref{theorem:consistency:covariance:2} and \eqref{theorem:consistency:covariance:3}, we have
\begin{equation}\label{theorem:consistency:covariance:4}
	\Vert\hat{\bGamma}_k^\top\bSigma\hat{\bGamma}_k\Vert_{F}=(1+o_p(1))\Vert\bLambda_k\Vert_{F}.
\end{equation}
By Theorem \ref{theorem:consistency:eigenvector}, \eqref{theorem:consistency:covariance:1}, and \eqref{theorem:consistency:covariance:4}, we get the result.

\qed

\subsection{Proof of Theorem \ref{theorem:consistency:diagonal}}
By Assumption \ref{ass3}, we have
\[
\begin{aligned}
\frac{\Vert\hat{\bGamma}_k^\top\hat{\bSigma}\hat{\bGamma}_k-\bGamma_k^\top\bSigma\bGamma_k\Vert_{F}}{\Vert\bGamma_k^\top\bSigma\bGamma_k\Vert_{F}}=\frac{\Vert\hat{\bLambda}_k-\bLambda_k\Vert_{F}}{\Vert\bLambda_k\Vert_{F}}=o_p(1).
\end{aligned}
\]
\qed

\subsection{Proof of Theorem \ref{matrix:denoising}}

Note that
\[
\U_k^\top\hat{\bSigma}\U_k=\U_k^\top\U_k(\hat{\bLambda}_k^2\D_k^{-1})\U_k^\top\U_k=\hat{\bLambda}_k^2\D_k^{-1},
\]
where \(\hat{\bSigma}=\U_k(\hat{\bLambda}_k^2\D_k^{-1})\U_k^\top\).
By Theorem \ref{asym:diagonal}, we have
\begin{equation}\label{matrix:denoising:1}
\begin{aligned}
\Vert\U_k^\top(\hat{\bSigma}-\bSigma)\U_k\Vert_{F}
&=\Vert\U_k^\top\hat{\bSigma}\U_k-\U_k^\top\bSigma\U_k\Vert_{F}\\
&=\Vert\U_k^\top\hat{\bSigma}\U_k-\U_k^\top\tilde{\bSigma}\U_k+\U_k^\top\bPhi\U_k\Vert_{F}\\
&\leq\Vert\U_k^\top\hat{\bSigma}\U_k-\U_k^\top\tilde{\bSigma}\U_k\Vert_{F}+\Vert\U_k^\top\bPhi\U_k\Vert_{F}\\
&=\Vert\hat{\bLambda}_k^2\D_k^{-1}-\U_k^\top\tilde{\bSigma}\U_k\Vert_{F}+\Vert\U_k^\top\bPhi\U_k\Vert_{F}\\
&=\Vert\U_k^\top\tilde{\bSigma}\U_k-\hat{\bLambda}_k^2\D_k^{-1}\Vert_{F}+\Vert\U_k^\top\bPhi\U_k\Vert_{F}\\
&=\Vert\U_k^\top\tilde{\bSigma}\U_k-\Diag\{\U_k^\top\tilde{\bSigma}\U_k\}+\Diag\{\U_k^\top\tilde{\bSigma}\U_k\}-\hat{\bLambda}_k^2\D_k^{-1}\Vert_{F}+\Vert\U_k^\top\bPhi\U_k\Vert_{F}\\
&\leq\Vert\U_k^\top\tilde{\bSigma}\U_k-\Diag\{\U_k^\top\tilde{\bSigma}\U_k\}\Vert_{F}+\Vert\tilde{\bLambda}_k^2\D_k^{-1}-\hat{\bLambda}_k^2\D_k^{-1}\Vert_{F}+\sqrt{k}\Vert\U_k^\top\bPhi\U_k\Vert\\
&\leq\Vert\U_k^\top\tilde{\bSigma}\U_k-\Diag\{\U_k^\top\tilde{\bSigma}\U_k\}\Vert_{F}+\Vert\tilde{\bLambda}_k^2\D_k^{-1}-\hat{\bLambda}_k^2\D_k^{-1}\Vert_{F}+\sqrt{k}\Vert\bPhi\Vert.
\end{aligned}
\end{equation}
By Assumption \ref{ass3}, we have
\begin{equation}\label{matrix:denoising:2}
\begin{aligned}
\Vert\tilde{\bLambda}_k^2\D_k^{-1}-\hat{\bLambda}_k^2\D_k^{-1}\Vert_{F}
&=\sqrt{\sum_{1\leq i\leq k}\frac{(\tilde{\lambda}_i^2-\hat{\lambda}_i^2)^2}{d_i^2}}\\
&=\sqrt{\sum_{1\leq i\leq k}\frac{\lambda_i^4}{d_i^2}\left(\frac{\tilde{\lambda}_i}{\lambda_i}+\frac{\hat{\lambda}_i}{\lambda_i}\right)^2\left(\frac{\tilde{\lambda}_i}{\lambda_i}-\frac{\hat{\lambda}_i}{\lambda_i}\right)^2}\\
&=o_p\!\left(\sqrt{\sum_{1\leq i\leq k}\frac{\lambda_i^4}{d_i^2}}\right)\\
&=o_p\!\left(\sqrt{\sum_{1\leq i\leq k}\lambda_i^2\frac{\lambda_i^2}{d_i^2}}\right)\\
&=o_p\!\left(\sqrt{\sum_{1\leq i\leq k}\lambda_i^2}\right).
\end{aligned}
\end{equation}
By \eqref{matrix:denoising:1}--\eqref{matrix:denoising:2}, \eqref{lemma:consistency:eigenvector:6}, Lemma \ref{lemma:consistency:eigenvector:diagonal}, and Assumption \ref{ass3}, we have
\begin{equation}\label{matrix:denoising:0}
	\Vert\U_k^\top(\hat{\bSigma}-\bSigma)\U_k\Vert_{F}=o_p\!\left(\sqrt{\sum_{1\leq i\leq k}\lambda_i^2}\right).
\end{equation}
We have
\begin{equation}\label{matrix:denoising:3}
\begin{aligned}
\Vert\U_k^\top\bSigma\U_k\Vert_{F}
&=\Vert\U_k^\top\tilde{\bSigma}\U_k-\U_k^\top\bPhi\U_k\Vert_{F}\\
&\geq\Vert\U_k^\top\tilde{\bSigma}\U_k\Vert_{F}-\Vert\U_k^\top\bPhi\U_k\Vert_{F}\\
&=\Vert\Diag\{\U_k^\top\tilde{\bSigma}\U_k\}+(\U_k^\top\tilde{\bSigma}\U_k-\Diag\{\U_k^\top\tilde{\bSigma}\U_k\})\Vert_{F}-\Vert\U_k^\top\bPhi\U_k\Vert_{F}\\
&\geq\Vert\Diag\{\U_k^\top\tilde{\bSigma}\U_k\}\Vert_{F}-\Vert\U_k^\top\tilde{\bSigma}\U_k-\Diag\{\U_k^\top\tilde{\bSigma}\U_k\}\Vert_{F}-\Vert\U_k^\top\bPhi\U_k\Vert_{F}\\
&\geq\Vert\Diag\{\U_k^\top\tilde{\bSigma}\U_k\}\Vert_{F}-\Vert\U_k^\top\tilde{\bSigma}\U_k-\Diag\{\U_k^\top\tilde{\bSigma}\U_k\}\Vert_{F}-\sqrt{k}\Vert\U_k^\top\bPhi\U_k\Vert\\
&\geq\Vert\Diag\{\U_k^\top\tilde{\bSigma}\U_k\}\Vert_{F}-\Vert\U_k^\top\tilde{\bSigma}\U_k-\Diag\{\U_k^\top\tilde{\bSigma}\U_k\}\Vert_{F}-\sqrt{k}\Vert\bPhi\Vert.
\end{aligned}
\end{equation}
We also have
\begin{equation}\label{matrix:denoising:4}
\begin{aligned}
\Vert\U_k^\top\bSigma\U_k\Vert_{F}
&=\Vert\U_k^\top\tilde{\bSigma}\U_k-\U_k^\top\bPhi\U_k\Vert_{F}\\
&\leq\Vert\U_k^\top\tilde{\bSigma}\U_k\Vert_{F}+\Vert\U_k^\top\bPhi\U_k\Vert_{F}\\
&=\Vert\Diag\{\U_k^\top\tilde{\bSigma}\U_k\}+(\U_k^\top\tilde{\bSigma}\U_k-\Diag\{\U_k^\top\tilde{\bSigma}\U_k\})\Vert_{F}+\Vert\U_k^\top\bPhi\U_k\Vert_{F}\\
&\leq\Vert\Diag\{\U_k^\top\tilde{\bSigma}\U_k\}\Vert_{F}+\Vert\U_k^\top\tilde{\bSigma}\U_k-\Diag\{\U_k^\top\tilde{\bSigma}\U_k\}\Vert_{F}+\Vert\U_k^\top\bPhi\U_k\Vert_{F}\\
&\leq\Vert\Diag\{\U_k^\top\tilde{\bSigma}\U_k\}\Vert_{F}+\Vert\U_k^\top\tilde{\bSigma}\U_k-\Diag\{\U_k^\top\tilde{\bSigma}\U_k\}\Vert_{F}+\sqrt{k}\Vert\U_k^\top\bPhi\U_k\Vert\\
&\leq\Vert\Diag\{\U_k^\top\tilde{\bSigma}\U_k\}\Vert_{F}+\Vert\U_k^\top\tilde{\bSigma}\U_k-\Diag\{\U_k^\top\tilde{\bSigma}\U_k\}\Vert_{F}+\sqrt{k}\Vert\bPhi\Vert.
\end{aligned}
\end{equation}
By \eqref{matrix:denoising:3}--\eqref{matrix:denoising:4}, \eqref{lemma:consistency:eigenvector:diagonal:14}, Lemma \ref{lemma:consistency:eigenvector:diagonal}, and Assumption \ref{ass3}, we have
\begin{equation}\label{matrix:denoising:5}
	\begin{aligned}
		\Vert\U_k^\top\bSigma\U_k\Vert_{F}
		&=\Vert\Diag\{\U_k^\top\tilde{\bSigma}\U_k\}\Vert_{F}+o_p(1)\Vert\Diag\{\U_k^\top\tilde{\bSigma}\U_k\}\Vert_{F}+o(\Vert\bLambda_k\Vert_{F})\\
		&=(1+o_p(1))\sqrt{\sum_{i=1}^k\lambda_i^2}+o\!\left(\sqrt{\sum_{i=1}^k\lambda_i^2}\right)\\
		&=(1+o_p(1))\sqrt{\sum_{i=1}^k\lambda_i^2}.
	\end{aligned}
\end{equation}
By \eqref{matrix:denoising:0} and \eqref{matrix:denoising:5}, we get the result.

\qed

\section{Proofs of auxiliary lemmas}\label{sec:proofaux}
\subsection{Proof of Lemma \ref{lemma:consistency:eigenvector}}

Note that
\begin{equation}\label{lemma:consistency:eigenvector:1}
	\begin{aligned}
		\Vert\hat{\bGamma}_k^\top\bSigma\hat{\bGamma}_k-\bGamma_k^\top\bSigma\bGamma_k\Vert_{F}
		&=\Vert\hat{\bGamma}_k^\top\bSigma\hat{\bGamma}_k-\hat{\bGamma}_k^\top\tilde{\bSigma}\hat{\bGamma}_k+\hat{\bGamma}_k^\top\tilde{\bSigma}\hat{\bGamma}_k-\bGamma_k^\top\bSigma\bGamma_k\Vert_{F}\\
		&\leq\Vert\hat{\bGamma}_k^\top\bSigma\hat{\bGamma}_k-\hat{\bGamma}_k^\top\tilde{\bSigma}\hat{\bGamma}_k\Vert_{F}
		+\Vert\hat{\bGamma}_k^\top\tilde{\bSigma}\hat{\bGamma}_k-\bGamma_k^\top\bSigma\bGamma_k\Vert_{F}.
	\end{aligned}
\end{equation}
By Assumptions \ref{ass1}--\ref{ass5}, we have
\begin{equation}\label{lemma:consistency:eigenvector:2}
\begin{aligned}
\Vert\hat{\bGamma}_k^\top\tilde{\bSigma}\hat{\bGamma}_k-\hat{\bGamma}_k^\top\bSigma\hat{\bGamma}_k\Vert_{F}
&=\Vert\hat{\bLambda}_k^{-1/2}\D_k^{1/2}\U_k^\top\bPhi\U_k\D_k^{1/2}\hat{\bLambda}_k^{-1/2}\Vert_{F}\\
&\leq\Vert\hat{\bLambda}_k^{-1/2}\D_k^{1/2}\Vert^2\Vert\U_k^\top\bPhi\U_k\Vert_{F}\\
&\leq\max_{1\leq i\leq k}\frac{d_i}{\hat{\lambda}_i}\Vert\U_k^\top\bPhi\U_k\Vert_{F}\\
&=\max_{1\leq i\leq k}\frac{\tilde{\lambda}_i}{\hat{\lambda}_i}\frac{d_i}{\tilde{\lambda}_i}\Vert\U_k^\top\bPhi\U_k\Vert_{F}\\
&=(1+o_{p}(1))\frac{d_k}{\tilde{\lambda}_k}\Vert\U_k^\top\bPhi\U_k\Vert_{F}\\
&\leq(1+o_{p}(1))\frac{d_k}{\lambda_k}\sqrt{k}\Vert\U_k^\top\bPhi\U_k\Vert\\
&\leq(1+o_{p}(1))\frac{d_k}{\lambda_k}\sqrt{k}\Vert\bPhi\Vert\\
&=(1+o_{p}(1))\frac{d_k}{\lambda_k}o(\Vert\bLambda_k\Vert_{F})\\
&=(1+o_{p}(1))\frac{d_k}{\lambda_k}o\left(\sqrt{\sum_{i=1}^k\lambda_i^2}\right).
\end{aligned}
\end{equation}
By Assumptions \ref{ass1}--\ref{ass5}, we have
\begin{equation}\label{lemma:consistency:eigenvector:7}
\begin{aligned}
\Vert\hat{\bGamma}_k^\top\tilde{\bSigma}\hat{\bGamma}_k-\bGamma_k^\top\bSigma\bGamma_k\Vert_{F}
&=\Vert\hat{\bLambda}_k^{-1/2}\D_k^{1/2}\U_k^\top\tilde{\bSigma}\U_k\D_k^{1/2}\hat{\bLambda}_k^{-1/2}-\tilde{\bLambda}_k^2\hat{\bLambda}_k^{-1}+\tilde{\bLambda}_k^2\hat{\bLambda}_k^{-1}-\bLambda_k\Vert_{F}\\
&\leq\Vert\hat{\bLambda}_k^{-1/2}\D_k^{1/2}(\U_k^\top\tilde{\bSigma}\U_k-\tilde{\bLambda}_k^2\D_k^{-1})\D_k^{1/2}\hat{\bLambda}_k^{-1/2}\Vert_{F}
+\Vert\tilde{\bLambda}_k^2\hat{\bLambda}_k^{-1}-\bLambda_k\Vert_{F}\\
&\leq\Vert\hat{\bLambda}_k^{-1/2}\D_k^{1/2}\Vert^2\Vert\U_k^\top\tilde{\bSigma}\U_k-\tilde{\bLambda}_k^2\D_k^{-1}\Vert_{F}
+\Vert\tilde{\bLambda}_k^2\hat{\bLambda}_k^{-1}-\bLambda_k\Vert_{F}\\
&\leq\max_{1\leq i\leq k}\frac{d_i}{\hat{\lambda}_i}\Vert\U_k^\top\tilde{\bSigma}\U_k-\tilde{\bLambda}_k^2\D_k^{-1}\Vert_{F}
+\Vert\tilde{\bLambda}_k^2\hat{\bLambda}_k^{-1}-\bLambda_k\Vert_{F}\\
&=(1+o_{p}(1))\frac{d_k}{\lambda_k}\Vert\U_k^\top\tilde{\bSigma}\U_k-\tilde{\bLambda}_k^2\D_k^{-1}\Vert_{F}
+\Vert\tilde{\bLambda}_k^2\hat{\bLambda}_k^{-1}-\hat{\bLambda}_k\Vert_{F}\\
&=(1+o_{p}(1))\frac{d_k}{\lambda_k}\Vert\U_k^\top\tilde{\bSigma}\U_k-\Diag\{\U_k^\top\tilde{\bSigma}\U_k\}\Vert_{F}
+\Vert\tilde{\bLambda}_k^2\hat{\bLambda}_k^{-1}-\hat{\bLambda}_k\Vert_{F}.
\end{aligned}
\end{equation}
We also have
\begin{equation}\label{lemma:consistency:eigenvector:8}
\begin{aligned}
\Vert\tilde{\bLambda}_k^2\hat{\bLambda}_k^{-1}-\bLambda_k\Vert_{F}
&=\sqrt{\sum_{i=1}^k\left(\frac{\tilde{\lambda}_i^2}{\hat{\lambda}_i}-\lambda_i\right)^2}\\
&=\sqrt{\sum_{i=1}^k\lambda_i^2\left(\frac{\tilde{\lambda}_i^2}{\lambda_i\hat{\lambda}_i}-1\right)^2}\\
&\leq\max_{1\leq i\leq k}\left|\frac{\tilde{\lambda}_i^2}{\lambda_i\hat{\lambda}_i}-1\right|\sqrt{\sum_{i=1}^k\lambda_i^2}\\
&=o_p\left(\sqrt{\sum_{i=1}^k\lambda_i^2}\right).
\end{aligned}
\end{equation}
By \eqref{lemma:consistency:eigenvector:7} and \eqref{lemma:consistency:eigenvector:8}, we have
\begin{equation}\label{lemma:consistency:eigenvector:9}
	\begin{aligned}
		\Vert\hat{\bGamma}_k^\top\tilde{\bSigma}\hat{\bGamma}_k-\bGamma_k^\top\bSigma\bGamma_k\Vert_{F}
		&\leq(1+o_{p}(1))\frac{d_k}{\lambda_k}\Vert\U_k^\top\tilde{\bSigma}\U_k-\Diag\{\U_k^\top\tilde{\bSigma}\U_k\}\Vert_{F}
		+o_p\left(\sqrt{\sum_{i=1}^k\lambda_i^2}\right).
	\end{aligned}
\end{equation}
By \eqref{lemma:consistency:eigenvector:1}, \eqref{lemma:consistency:eigenvector:2}, and \eqref{lemma:consistency:eigenvector:9}, we get the result.

\qed

\subsection{Proof of Lemma \ref{lemma:consistency:eigenvector:diagonal}}

Recall that \(\tilde{\bSigma}=\tilde{\bGamma}\tilde{\bLambda}\tilde{\bGamma}^\top\). We have
\begin{equation*}
	\begin{aligned}
		\U_k^\top\tilde{\bSigma}\U_k
		&=\U_k^\top\tilde{\bGamma}\tilde{\bLambda}\tilde{\bGamma}^\top\U_k\\
		&=\V_k^\top\tilde{\bLambda}\V_k,
	\end{aligned}
\end{equation*}
where \(\V_k=\tilde{\bGamma}^\top\U_k\). Let \(\V_k=(V_{ij})_{p\times k}=(\v_1,\ldots,\v_k)\).

For \(1\leq i\leq k\), we have
\begin{equation}\label{lemma:consistency:eigenvector:diagonal:0}
	\begin{aligned}
		\u_i^\top\tilde{\bSigma}\u_i
		&=\v_i^\top\tilde{\bLambda}\v_i\\
		&=\sum_{l=1}^p\tilde{\lambda}_lV_{li}^2\\
		&=\sum_{l=1}^p\tilde{\lambda}_l(\u_i^\top\boldsymbol{\tilde{\gamma}}_l)^2\\
		&=\tilde{\lambda}_i(\u_i^\top\boldsymbol{\tilde{\gamma}}_i)^2+\sum_{l\neq i}^p\tilde{\lambda}_l(\u_i^\top\boldsymbol{\tilde{\gamma}}_l)^2.
	\end{aligned}
\end{equation}
By \eqref{lemma:consistency:eigenvector:diagonal:0}, we have
\begin{equation}\label{lemma:consistency:eigenvector:diagonal:1}
	\begin{aligned}
		\sum_{i=1}^k\frac{\u_i^\top\tilde{\bSigma}\u_i}{\tilde{\lambda}_i^2/d_i}
		&=\sum_{i=1}^k\frac{\sum_{l=1}^p\tilde{\lambda}_lV_{li}^2}{\tilde{\lambda}_i^2/d_i}\\
		&=\sum_{i=1}^k\frac{\sum_{l=1}^p\tilde{\lambda}_l(\u_i^\top\boldsymbol{\tilde{\gamma}}_l)^2}{\tilde{\lambda}_i^2/d_i}\\
		&=\sum_{i=1}^k\frac{(\u_i^\top\boldsymbol{\tilde{\gamma}}_i)^2}{\tilde{\lambda}_i/d_i}+\sum_{i=1}^k\sum_{l\neq i}^p\frac{\tilde{\lambda}_l(\u_i^\top\boldsymbol{\tilde{\gamma}}_l)^2}{\tilde{\lambda}_i^2/d_i}.
	\end{aligned}
\end{equation}
By \eqref{pca:consistency:eigenvector:02}, for \(k+1\leq i\leq p\),  we have
\begin{equation}\label{lemma:consistency:eigenvector:diagonal:01}
	0\leq \tilde{\lambda}_{i}\leq \Vert\bPhi\Vert=o(\lambda_k).
\end{equation}
By \eqref{lemma:consistency:eigenvector:diagonal:01} and Assumptions \ref{ass1}--\ref{ass5}, for \(1\leq i\leq k\), we have (see, for example, \citealp{Cai:Han:Pan:2020,Hu:Zhang:Guo:Zhu:2026})
\begin{equation}\label{lemma:consistency:eigenvector:diagonal:2}
	\frac{d_i}{\tilde{\lambda}_i}\xrightarrow{p}1.
\end{equation}
By Theorem \ref{asym:diagonal}, \eqref{lemma:consistency:eigenvector:diagonal:1}, and \eqref{lemma:consistency:eigenvector:diagonal:2}, we have
\begin{equation}\label{lemma:consistency:eigenvector:diagonal:3}
	k+o_{p}(1)=\sum_{i=1}^k(\u_i^\top\boldsymbol{\tilde{\gamma}}_i)^2+\sum_{i=1}^k\frac{1}{\tilde{\lambda}_i}\sum_{l\neq i}^p\tilde{\lambda}_l(\u_i^\top\boldsymbol{\tilde{\gamma}}_l)^2.
\end{equation}
By Theorem 4.1 in \cite{Cai:Han:Pan:2020}, we have
\begin{equation}\label{lemma:consistency:eigenvector:diagonal:4}
	\sum_{i=1}^k(\u_i^\top\boldsymbol{\tilde{\gamma}}_i)^2\xrightarrow{p}k.
\end{equation}
By \eqref{lemma:consistency:eigenvector:diagonal:3}--\eqref{lemma:consistency:eigenvector:diagonal:4}, we have
\begin{equation}\label{lemma:consistency:eigenvector:diagonal:5}
	\sum_{i=1}^k\frac{1}{\tilde{\lambda}_i}\sum_{l\neq i}^p\tilde{\lambda}_l(\u_i^\top\boldsymbol{\tilde{\gamma}}_l)^2=o_p(1).
\end{equation}
Similarly, we have
\begin{equation}
	\begin{aligned}
		k
		=\sum_{i=1}^{k}\u_i^\top\u_i&=\sum_{i=1}^{k}
		\u_i^\top
		\left(
		\sum_{l=1}^{p}
		\boldsymbol{\tilde{\gamma}}_l\boldsymbol{\tilde{\gamma}}_l^\top
		\right)\u_i\\
		&=\sum_{i=1}^{k}\sum_{l=1}^{p}
		(\u_i^\top\boldsymbol{\tilde{\gamma}}_l)^2\\
		&=\sum_{i=1}^{k}
		(\u_i^\top\boldsymbol{\tilde{\gamma}}_i)^2
		+\sum_{i=1}^{k}
		\sum_{\substack{l\ne i}}^{p}
		(\u_i^\top\boldsymbol{\tilde{\gamma}}_l)^2.
	\end{aligned}
\end{equation}
That is,
\begin{equation}\label{lemma:consistency:eigenvector:diagonal:7}
	\sum_{i=1}^k\sum_{i\neq l}^p(\u_i^\top\boldsymbol{\tilde{\gamma}}_l)^2=o_p(1).
\end{equation}
For \(1\leq i,j\leq k\), we have
\begin{equation}\label{lemma:consistency:eigenvector:diagonal:8}
	\begin{aligned}
		\u_i^\top\tilde{\bSigma}\u_j
		&=\sum_{l=1}^p\tilde{\lambda}_lV_{li}V_{lj}\\
		&=\sum_{l=1}^p\tilde{\lambda}_l(\u_i^\top\boldsymbol{\tilde{\gamma}}_l)(\u_j^\top\boldsymbol{\tilde{\gamma}}_l)\\
		&=\tilde{\lambda}_i(\u_i^\top\boldsymbol{\tilde{\gamma}}_i)(\u_j^\top\boldsymbol{\tilde{\gamma}}_i)+\tilde{\lambda}_j(\u_i^\top\boldsymbol{\tilde{\gamma}}_j)(\u_j^\top\boldsymbol{\tilde{\gamma}}_j)+\sum_{l\neq i,j}^p\tilde{\lambda}_l(\u_i^\top\boldsymbol{\tilde{\gamma}}_l)(\u_j^\top\boldsymbol{\tilde{\gamma}}_l).
	\end{aligned}
\end{equation}
By \eqref{lemma:consistency:eigenvector:diagonal:8}, we have
\begin{equation}\label{lemma:consistency:eigenvector:diagonal:9}
	\begin{aligned}
		\sum_{i=1}^{k}\sum_{j\neq i}^{k}(\u_i^\top\tilde{\bSigma}\u_j)^2
		&=\sum_{i=1}^{k}\sum_{j\neq i}^{k}\left[\tilde{\lambda}_i(\u_i^\top\boldsymbol{\tilde{\gamma}}_i)(\u_j^\top\boldsymbol{\tilde{\gamma}}_i)+\tilde{\lambda}_j(\u_i^\top\boldsymbol{\tilde{\gamma}}_j)(\u_j^\top\boldsymbol{\tilde{\gamma}}_j)+\sum_{l\neq i,j}^p\tilde{\lambda}_l(\u_i^\top\boldsymbol{\tilde{\gamma}}_l)(\u_j^\top\boldsymbol{\tilde{\gamma}}_l)\right]^2\\
		&\leq 3\sum_{i=1}^{k}\sum_{j\neq i}^{k}\left\{[\tilde{\lambda}_i(\u_i^\top\boldsymbol{\tilde{\gamma}}_i)(\u_j^\top\boldsymbol{\tilde{\gamma}}_i)]^2+[\tilde{\lambda}_j(\u_i^\top\boldsymbol{\tilde{\gamma}}_j)(\u_j^\top\boldsymbol{\tilde{\gamma}}_j)]^2+\left[\sum_{l\neq i,j}^p\tilde{\lambda}_l(\u_i^\top\boldsymbol{\tilde{\gamma}}_l)(\u_j^\top\boldsymbol{\tilde{\gamma}}_l)\right]^2\right\}\\
		&= 3\sum_{i=1}^{k}\sum_{j\neq i}^{k}\left\{[\tilde{\lambda}_i(\u_i^\top\boldsymbol{\tilde{\gamma}}_i)(\u_j^\top\boldsymbol{\tilde{\gamma}}_i)]^2+[\tilde{\lambda}_j(\u_i^\top\boldsymbol{\tilde{\gamma}}_j)(\u_j^\top\boldsymbol{\tilde{\gamma}}_j)]^2\right\}\\
		&\quad+3\sum_{i=1}^{k}\sum_{j\neq i}^{k}\left[\sum_{l\neq i,j}^p\tilde{\lambda}_l(\u_i^\top\boldsymbol{\tilde{\gamma}}_l)(\u_j^\top\boldsymbol{\tilde{\gamma}}_l)\right]^2.
	\end{aligned}
\end{equation}
By \eqref{lemma:consistency:eigenvector:diagonal:7}, we have
\begin{equation}\label{lemma:consistency:eigenvector:diagonal:10}
	\begin{aligned}
		\sum_{i=1}^{k}\sum_{j\neq i}^{k}[\tilde{\lambda}_i(\u_i^\top\boldsymbol{\tilde{\gamma}}_i)(\u_j^\top\boldsymbol{\tilde{\gamma}}_i)]^2
		&=\sum_{i=1}^{k}\tilde{\lambda}_i^2\sum_{j\neq i}^{k}(\u_j^\top\boldsymbol{\tilde{\gamma}}_i)^2(\u_i^\top\boldsymbol{\tilde{\gamma}}_i)^2\\
		&\leq(\max_{1\leq i\leq k}\Vert \u^{\top}_{i}\Vert^2\Vert\boldsymbol{\tilde{\gamma}}_i\Vert^2)\sum_{i=1}^{k}\tilde{\lambda}_i^2\sum_{j\neq i}^{k}(\u_j^\top\boldsymbol{\tilde{\gamma}}_i)^2\\
		&\leq\tilde{\lambda}_1^2\sum_{i=1}^{k}\sum_{j\neq i}^{k}(\u_j^\top\boldsymbol{\tilde{\gamma}}_i)^2\\
		&=o_p(\tilde{\lambda}_1^2).
	\end{aligned}
\end{equation}
By \eqref{lemma:consistency:eigenvector:diagonal:7}, we also have
\begin{equation}\label{lemma:consistency:eigenvector:diagonal:11}
	\begin{aligned}
		\sum_{i=1}^{k}\sum_{j\neq i}^{k}[\tilde{\lambda}_j(\u_i^\top\boldsymbol{\tilde{\gamma}}_j)(\u_j^\top\boldsymbol{\tilde{\gamma}}_j)]^2
		&=\sum_{j=1}^{k}\tilde{\lambda}_j^2\sum_{i\neq j}^{k}(\u_i^\top\boldsymbol{\tilde{\gamma}}_j)^2(\u_j^\top\boldsymbol{\tilde{\gamma}}_j)^2\\
		&\leq(\max_{1\leq j\leq k}\Vert \u^{\top}_{j}\Vert^2\Vert\boldsymbol{\tilde{\gamma}}_j\Vert^2)\sum_{j=1}^{k}\tilde{\lambda}_j^2\sum_{i\neq j}^{k}(\u_i^\top\boldsymbol{\tilde{\gamma}}_j)^2\\
		&\leq\tilde{\lambda}_1^2\sum_{j=1}^{k}\sum_{i\neq j}^{k}(\u_i^\top\boldsymbol{\tilde{\gamma}}_j)^2\\
		&=o_p(\tilde{\lambda}_1^2).
	\end{aligned}
\end{equation}
By \eqref{lemma:consistency:eigenvector:diagonal:5}, we have
\begin{equation}\label{lemma:consistency:eigenvector:diagonal:12}
	\begin{aligned}
		\sum_{i=1}^{k}\sum_{j\neq i}^{k}\left[\sum_{l\neq i,j}^p\tilde{\lambda}_l(\u_i^\top\boldsymbol{\tilde{\gamma}}_l)(\u_j^\top\boldsymbol{\tilde{\gamma}}_l)\right]^2
		&\leq \sum_{i=1}^{k}\sum_{j\neq i}^{k}\sum_{l\neq i}^p\tilde{\lambda}_l(\u_i^\top\boldsymbol{\tilde{\gamma}}_l)^2\sum_{l\neq j}^p\tilde{\lambda}_l(\u_j^\top\boldsymbol{\tilde{\gamma}}_l)^2\\
		&=\sum_{i=1}^{k}\sum_{l\neq i}^p\tilde{\lambda}_l(\u_i^\top\boldsymbol{\tilde{\gamma}}_l)^2\sum_{j\neq i}^{k}\sum_{l\neq j}^p\tilde{\lambda}_l(\u_j^\top\boldsymbol{\tilde{\gamma}}_l)^2\\
		&=\sum_{i=1}^{k}\frac{\tilde{\lambda}_i}{\tilde{\lambda}_i}\sum_{l\neq i}^p\tilde{\lambda}_l(\u_i^\top\boldsymbol{\tilde{\gamma}}_l)^2\sum_{j\neq i}^{k}\frac{\tilde{\lambda}_j}{\tilde{\lambda}_j}\sum_{l\neq j}^p\tilde{\lambda}_l(\u_j^\top\boldsymbol{\tilde{\gamma}}_l)^2\\
		&\leq\tilde{\lambda}_1^2\sum_{i=1}^{k}\frac{1}{\tilde{\lambda}_i}\sum_{l\neq i}^p\tilde{\lambda}_l(\u_i^\top\boldsymbol{\tilde{\gamma}}_l)^2\sum_{j\neq i}^{k}\frac{1}{\tilde{\lambda}_j}\sum_{l\neq j}^p\tilde{\lambda}_l(\u_j^\top\boldsymbol{\tilde{\gamma}}_l)^2\\
		&=o_p(\tilde{\lambda}_1^2).
	\end{aligned}
\end{equation}
By \eqref{lemma:consistency:eigenvector:diagonal:9}--\eqref{lemma:consistency:eigenvector:diagonal:12} and Assumption \ref{ass3}, we have
\begin{equation}\label{lemma:consistency:eigenvector:diagonal:13}
	\sum_{i=1}^{k}\sum_{j\neq i}^{k}(\u_i^\top\tilde{\bSigma}\u_j)^2
	=o_p(\tilde{\lambda}_1^2)\\
	=o_p(\lambda_1^2).
\end{equation}
By Assumption \ref{ass3}, we have
\begin{equation}\label{lemma:consistency:eigenvector:3}
	\begin{aligned}
		\Vert\Diag\{\U_k^\top\tilde{\bSigma}\U_k\}\Vert_{F}
		=\Vert\tilde{\bLambda}_k^2\D_k^{-1}\Vert_{F}
		&=\sqrt{\sum_{i=1}^k\left(\frac{\tilde{\lambda}_i^2}{d_i}\right)^2}
		=\sqrt{\sum_{i=1}^k\tilde{\lambda}_i^2\left(\frac{\tilde{\lambda}_i}{d_i}\right)^2}\\
		&\geq\min_{1\leq i\leq k}\frac{\tilde{\lambda}_i}{d_i}\sqrt{\sum_{i=1}^k\tilde{\lambda}_i^2}
		=\frac{\tilde{\lambda}_k}{d_k}\sqrt{\sum_{i=1}^k\lambda_i^2\left(\frac{\tilde{\lambda}_i}{\lambda_i}\right)^2}\\
		&\geq\frac{\tilde{\lambda}_k}{d_k}\min_{1\leq i\leq k}\frac{\tilde{\lambda}_i}{\lambda_i}\sqrt{\sum_{i=1}^k\lambda_i^2}\\
		&\geq(1+o(1))\frac{\tilde{\lambda}_k}{d_k}\sqrt{\sum_{i=1}^k\lambda_i^2}.
	\end{aligned}
\end{equation}
We also have
\begin{equation}\label{lemma:consistency:eigenvector:4}
	\begin{aligned}
		\Vert\Diag\{\U_k^\top\tilde{\bSigma}\U_k\}\Vert_{F}
		&=\Vert\tilde{\bLambda}_k^2\D_k^{-1}\Vert_{F}
		=\sqrt{\sum_{i=1}^k\left(\frac{\tilde{\lambda}_i^2}{d_i}\right)^2}
		=\sqrt{\sum_{i=1}^k\tilde{\lambda}_i^2\left(\frac{\tilde{\lambda}_i}{d_i}\right)^2}\\
		&\leq\max_{1\leq i\leq k}\frac{\tilde{\lambda}_i}{d_i}\sqrt{\sum_{i=1}^k\tilde{\lambda}_i^2}
		=\frac{\tilde{\lambda}_1}{d_1}\sqrt{\sum_{i=1}^k\lambda_i^2\left(\frac{\tilde{\lambda}_i}{\lambda_i}\right)^2}\\
		&\leq\frac{\tilde{\lambda}_1}{d_1}\max_{1\leq i\leq k}\frac{\tilde{\lambda}_i}{\lambda_i}\sqrt{\sum_{i=1}^k\lambda_i^2}\\
		&\leq(1+o(1))\frac{\tilde{\lambda}_1}{d_1}\sqrt{\sum_{i=1}^k\lambda_i^2}.
	\end{aligned}
\end{equation}
By \eqref{lemma:consistency:eigenvector:3} and \eqref{lemma:consistency:eigenvector:4}, we have
\begin{equation}\label{lemma:consistency:eigenvector:5}
	\begin{aligned}
		(1+o(1))\frac{\tilde{\lambda}_k}{d_k}\sqrt{\sum_{i=1}^k\lambda_i^2}
		\leq\Vert\Diag\{\U_k^\top\tilde{\bSigma}\U_k\}\Vert_{F}
		=\Vert\tilde{\bLambda}_k^2\D_k^{-1}\Vert_{F}
		\leq(1+o(1))\frac{\tilde{\lambda}_1}{d_1}\sqrt{\sum_{i=1}^k\lambda_i^2}.
	\end{aligned}
\end{equation}
That is,
\begin{equation}\label{lemma:consistency:eigenvector:6}
	\Vert\Diag\{\U_k^\top\tilde{\bSigma}\U_k\}\Vert_{F}
	=\Vert\tilde{\bLambda}_k^2\D_k^{-1}\Vert_{F}
	=\mathcal{O}_p\left(\sqrt{\sum_{i=1}^k\lambda_i^2}\right).
\end{equation}
By \eqref{lemma:consistency:eigenvector:diagonal:2} and \eqref{lemma:consistency:eigenvector:5}, we further have
\begin{equation}\label{lemma:consistency:eigenvector:diagonal:14}
	\Vert\Diag\{\U_k^\top\tilde{\bSigma}\U_k\}\Vert_{F}
	=\sqrt{(1+o_p(1))\sum_{i=1}^k\lambda_i^2}.
\end{equation}
By \eqref{lemma:consistency:eigenvector:diagonal:9} and \eqref{lemma:consistency:eigenvector:diagonal:14}, we have
\begin{equation*}
	\begin{aligned}
		\frac{\Vert\U_k^\top\tilde{\bSigma}\U_k-\Diag\{\U_k^\top\tilde{\bSigma}\U_k\}\Vert_{F}}{\Vert\Diag\{\U_k^\top\tilde{\bSigma}\U_k\}\Vert_{F}}
		&=\frac{\sqrt{\sum_{i=1}^{k}\sum_{j\neq i}^{k}(\u_i^\top\tilde{\bSigma}\u_j)^2}}{\Vert\Diag\{\U_k^\top\tilde{\bSigma}\U_k\}\Vert_{F}}\\
		&=\frac{o_p(\lambda_1)}{\sqrt{(1+o_p(1))\sum_{i=1}^k\lambda_i^2}}\\
		&=\frac{o_p(\lambda_1)}{\sqrt{(1+o_p(1))\sum_{i=1}^k\lambda_i^2}}\\
		&=o_p(1).
	\end{aligned}
\end{equation*}

\qed

\section{Simulation results}
\subsection{Simulation results for Simulation 1: Performance comparison of different methods under heteroskedastic noise with Student's $t$-distributed data}
\label{subsec:add_sim1_heteroskedasticity}

\leavevmode\par
\begin{figure}[htbp]
	\centering
	\begin{subfigure}[b]{0.49\textwidth}
		\centering
		\includegraphics[width=\linewidth]{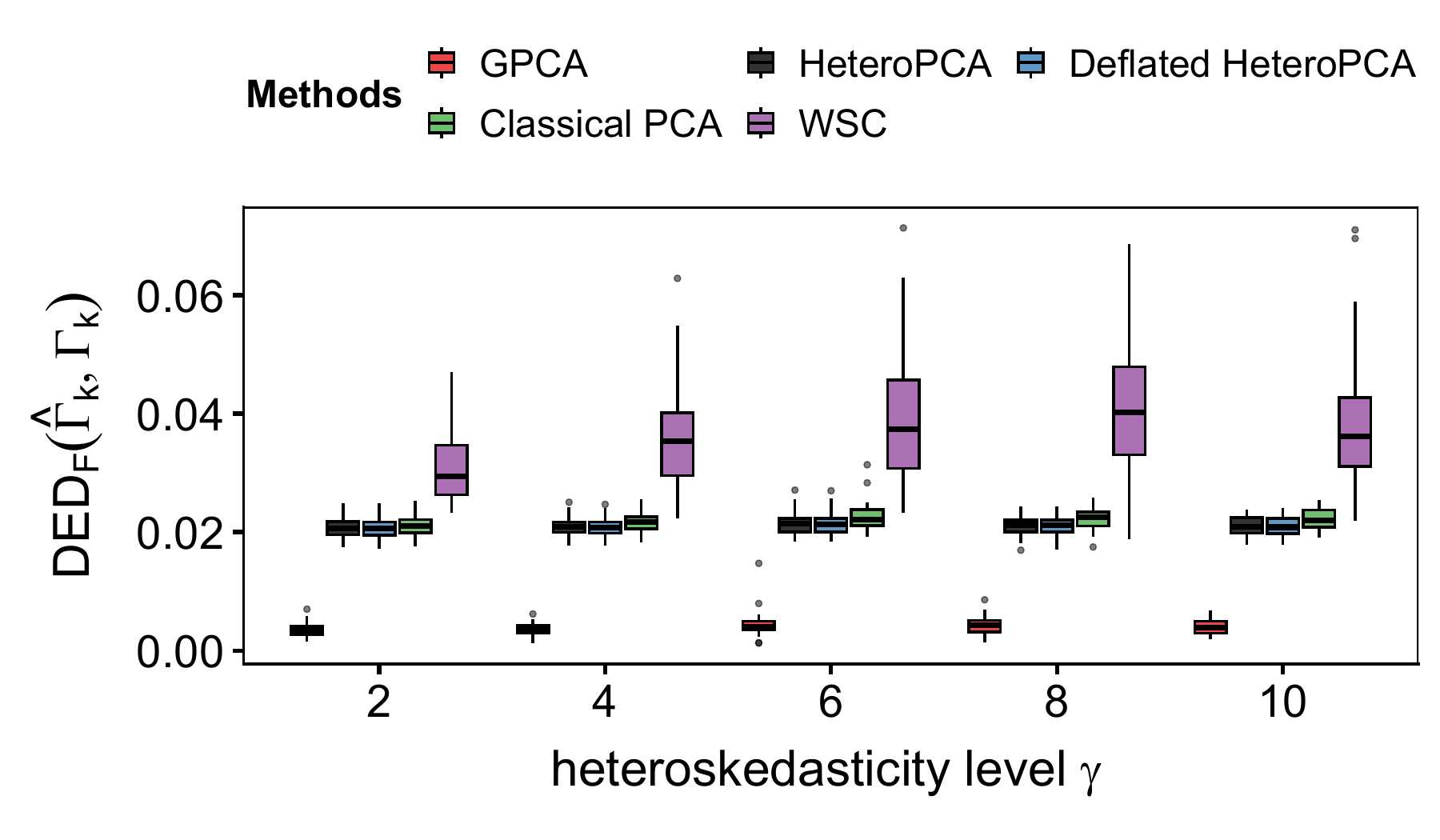}
	\end{subfigure}
	\hfill
	\begin{subfigure}[b]{0.49\textwidth}
		\centering
		\includegraphics[width=\linewidth]{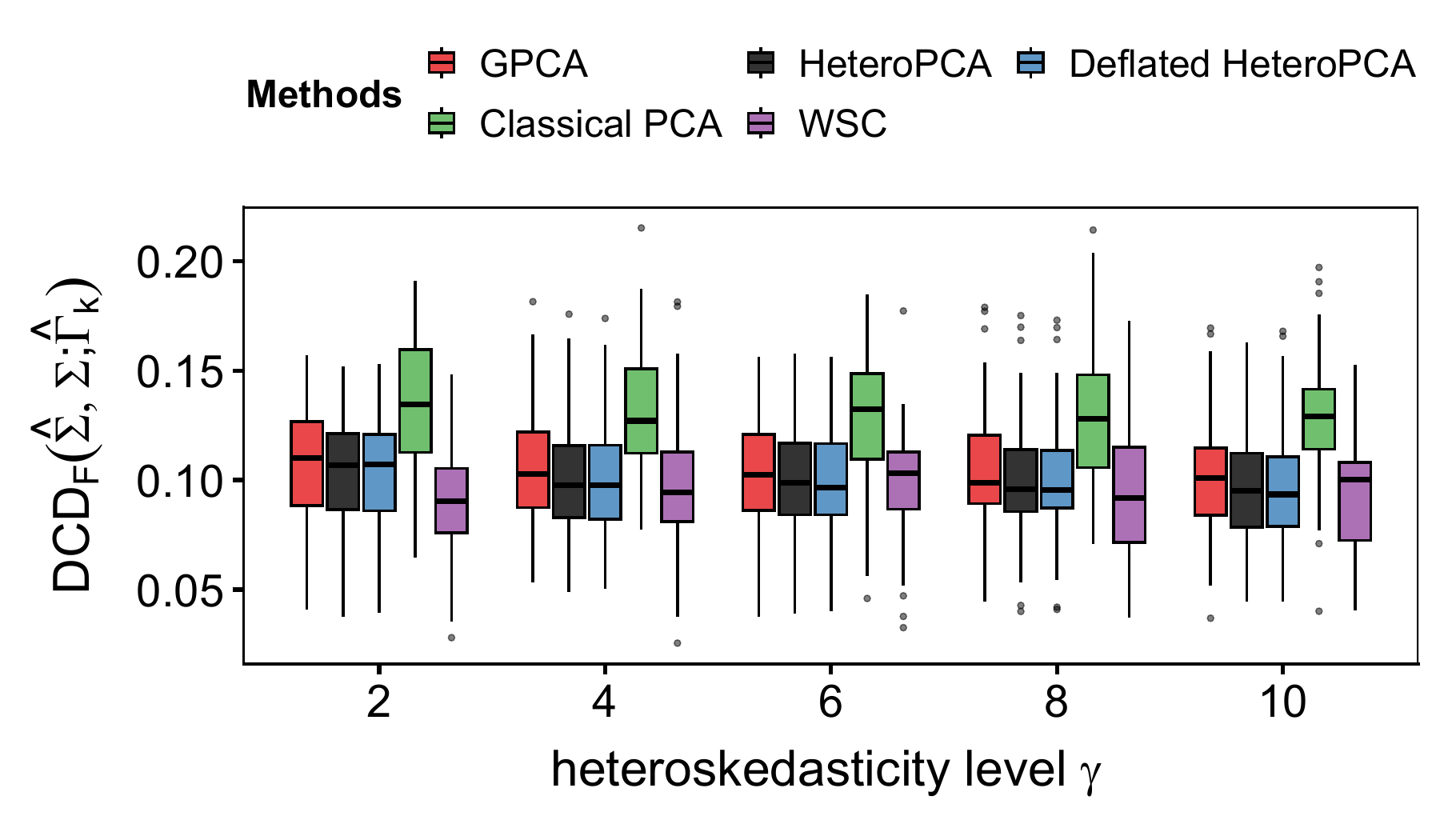}
	\end{subfigure}
	
	\begin{subfigure}[b]{0.49\textwidth}
		\centering
		\includegraphics[width=\linewidth]{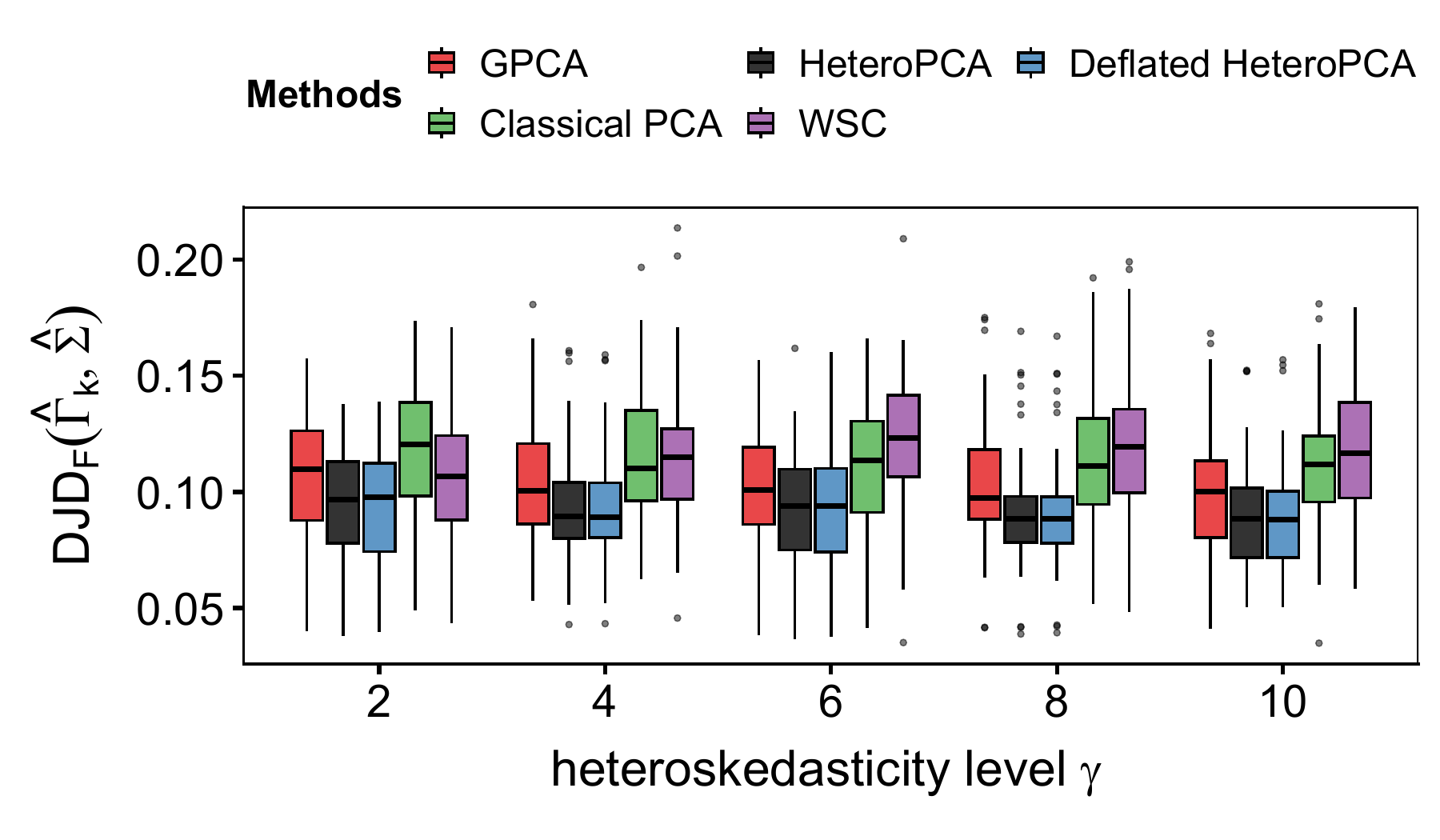}
	\end{subfigure}
	\hfill
	\begin{subfigure}[b]{0.49\textwidth}
		\centering
		\includegraphics[width=\linewidth]{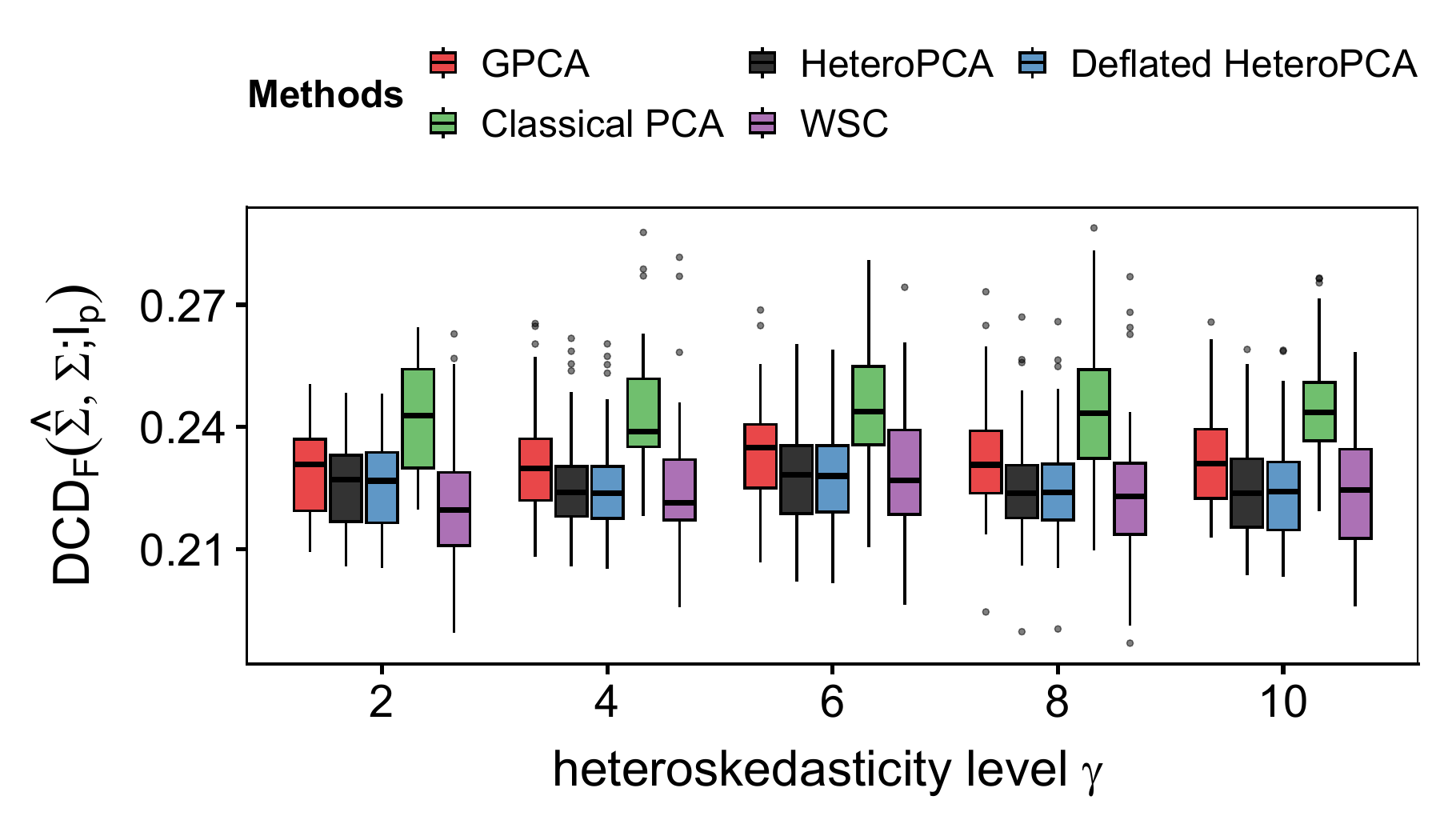}
	\end{subfigure}
	\caption{Effects of the heteroskedasticity level $\gamma$ on estimation performance under Scenario 3 with Student's $t$-distributed data. The sample size is $n=500$ and the dimension is $p=200$. The nonzero signal eigenvalues are all equal to $10$ and the rank is $k=3$.}
	\label{fig:sim1_gamma_low}
\end{figure}
\begin{figure}[htbp]
	\centering
	\begin{subfigure}[b]{0.49\textwidth}
		\centering
		\includegraphics[width=\linewidth]{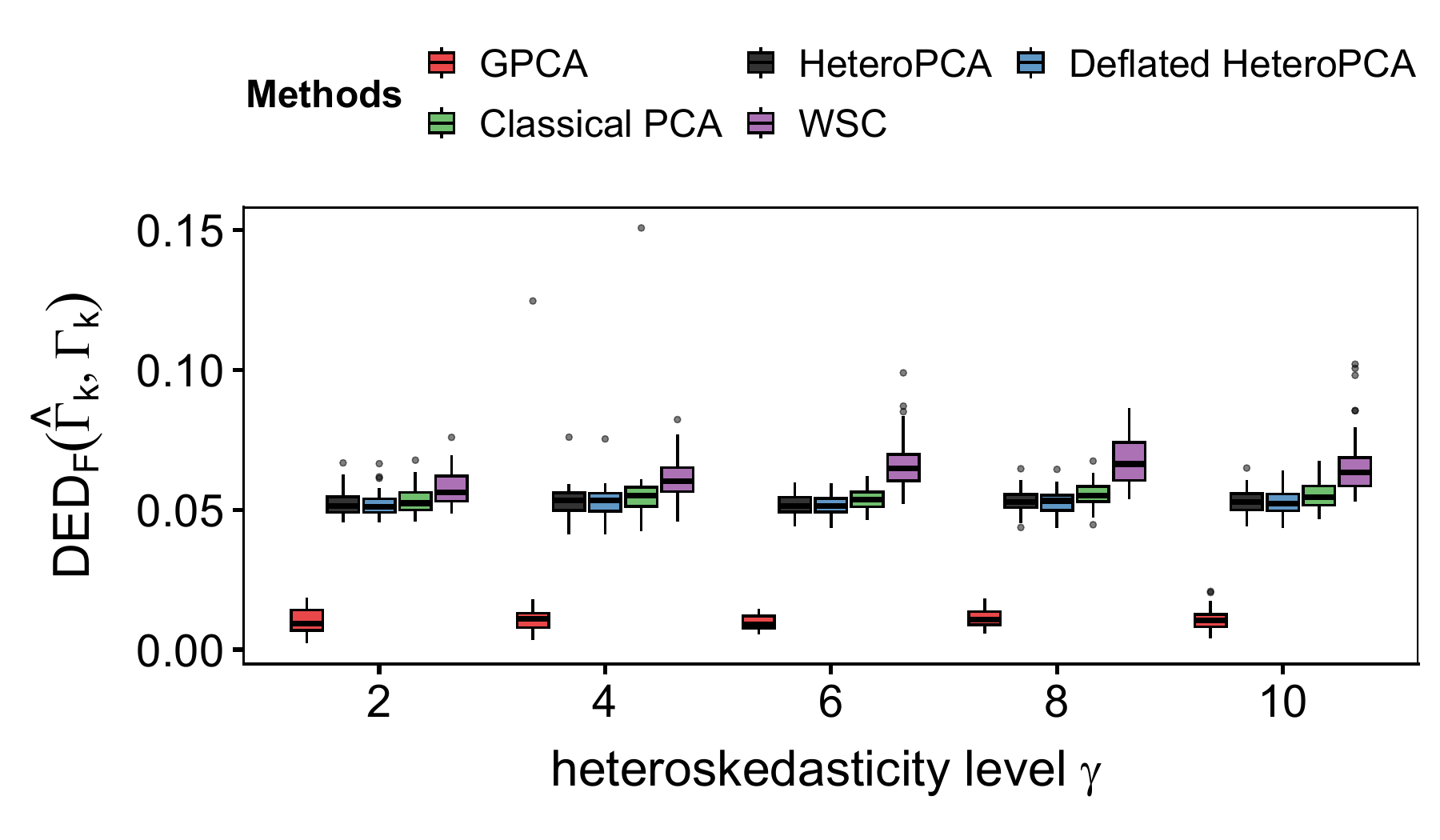}
	\end{subfigure}
	\hfill
	\begin{subfigure}[b]{0.49\textwidth}
		\centering
		\includegraphics[width=\linewidth]{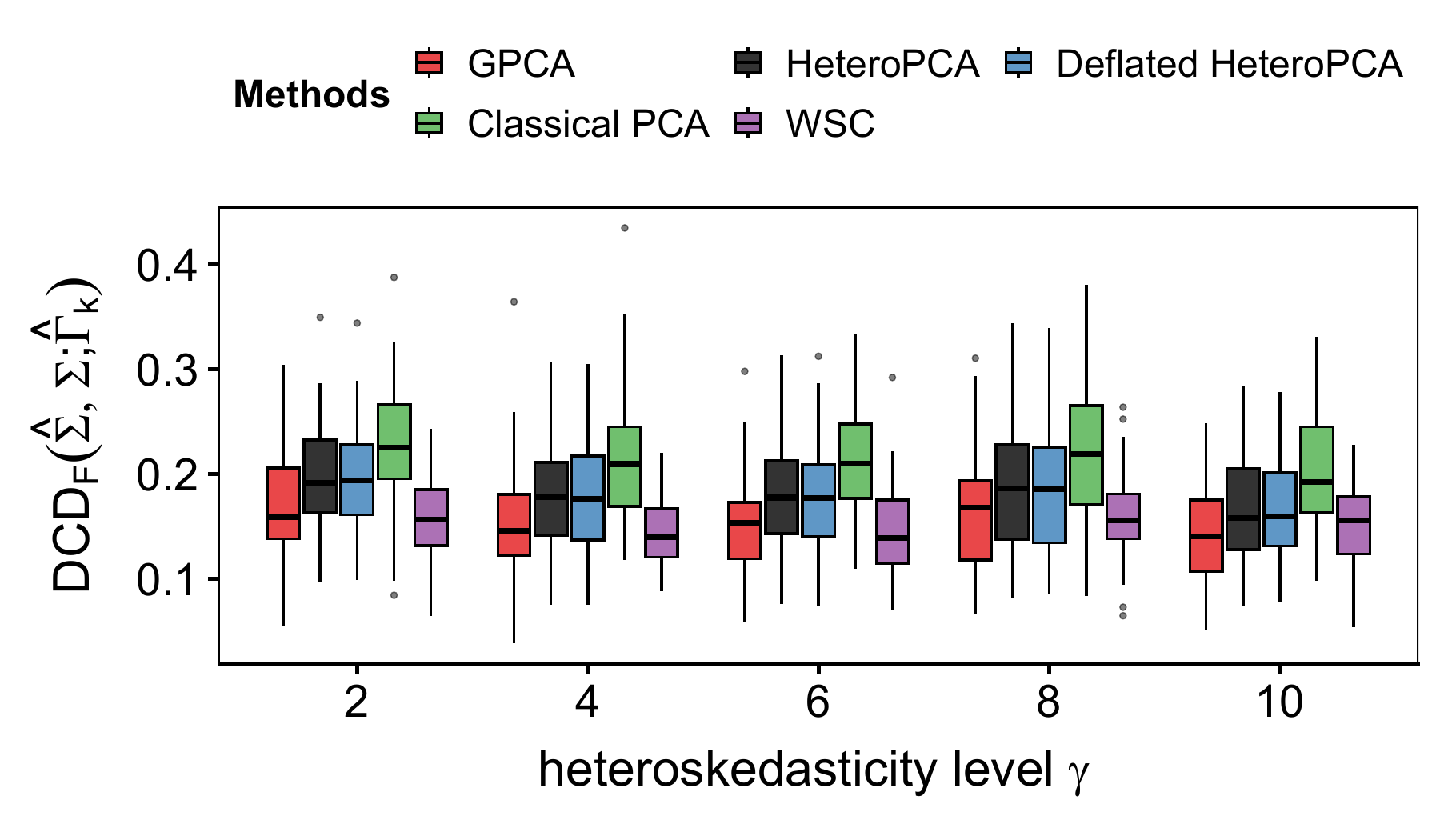}
	\end{subfigure}
	
	\begin{subfigure}[b]{0.49\textwidth}
		\centering
		\includegraphics[width=\linewidth]{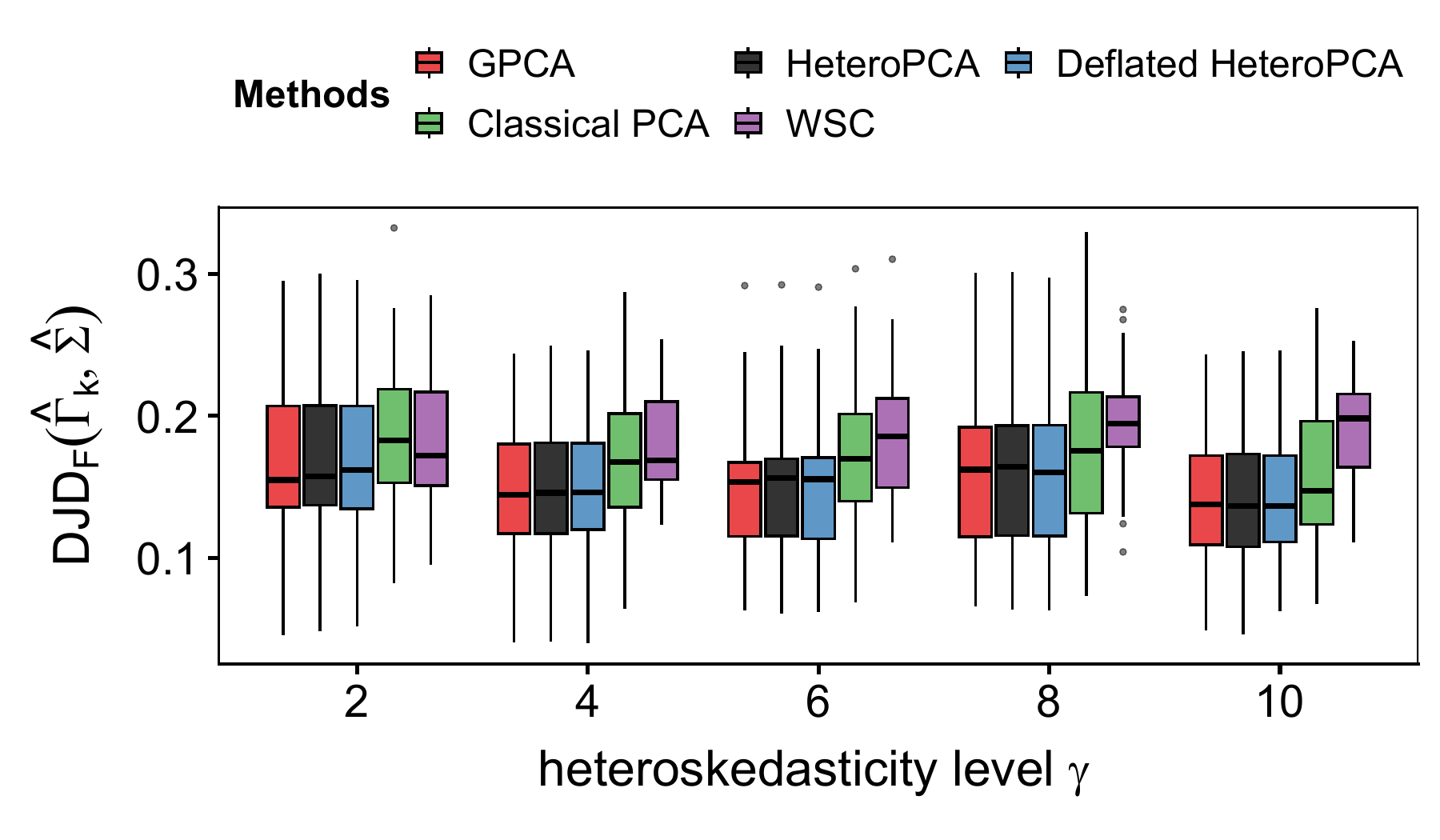}
	\end{subfigure}
	\hfill
	\begin{subfigure}[b]{0.49\textwidth}
		\centering
		\includegraphics[width=\linewidth]{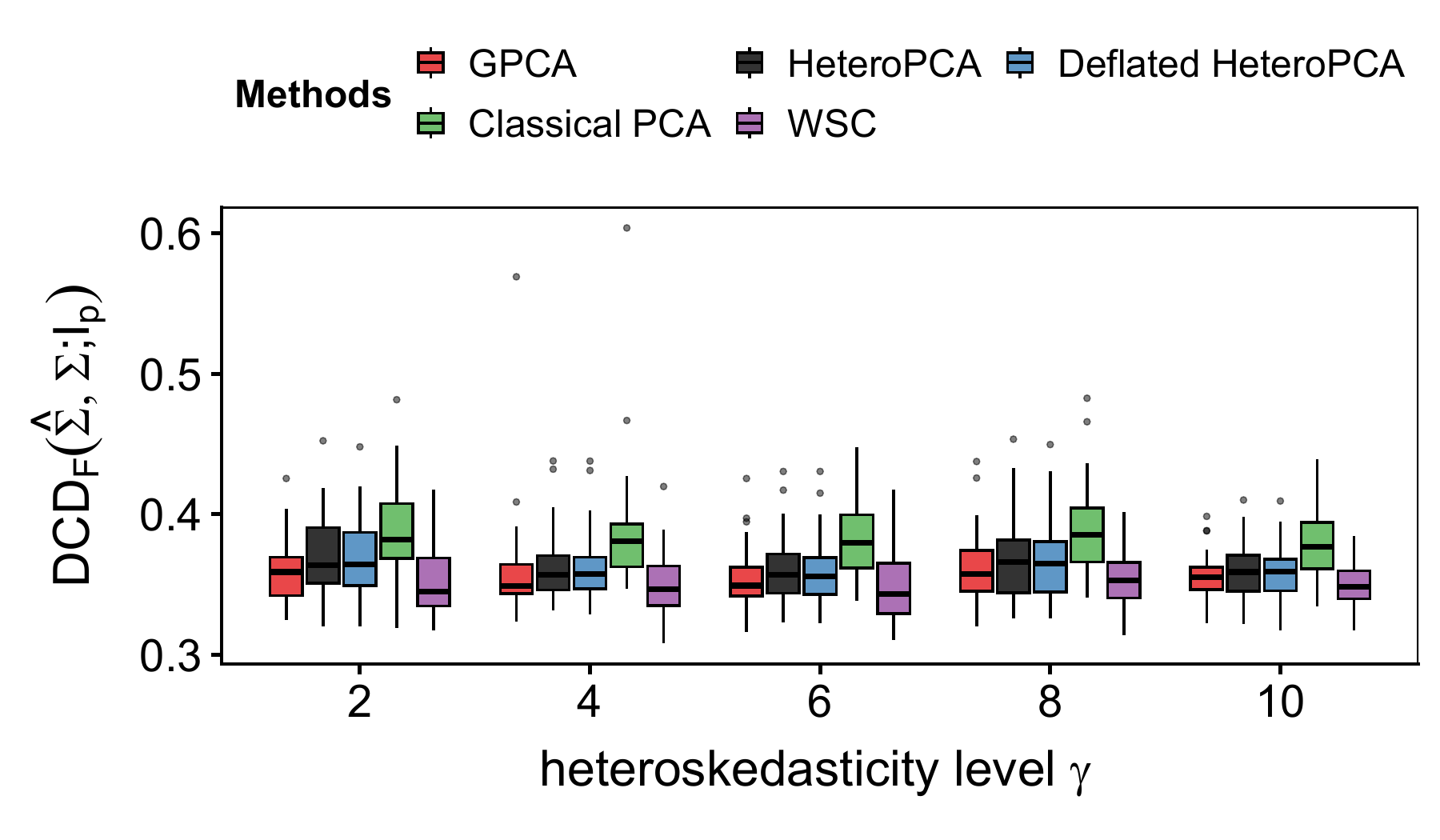}
	\end{subfigure}
	\caption{Effects of the heteroskedasticity level $\gamma$ on estimation performance under Scenario 3 with Student's $t$-distributed data. The sample size is $n=200$ and the dimension is $p=200$. The nonzero signal eigenvalues are all equal to $10$ and the rank is $k=3$.}
	\label{fig:sim1_gamma_middle}
\end{figure}
\begin{figure}[htbp]
	\centering
	\begin{subfigure}[b]{0.49\textwidth}
		\centering
		\includegraphics[width=\linewidth]{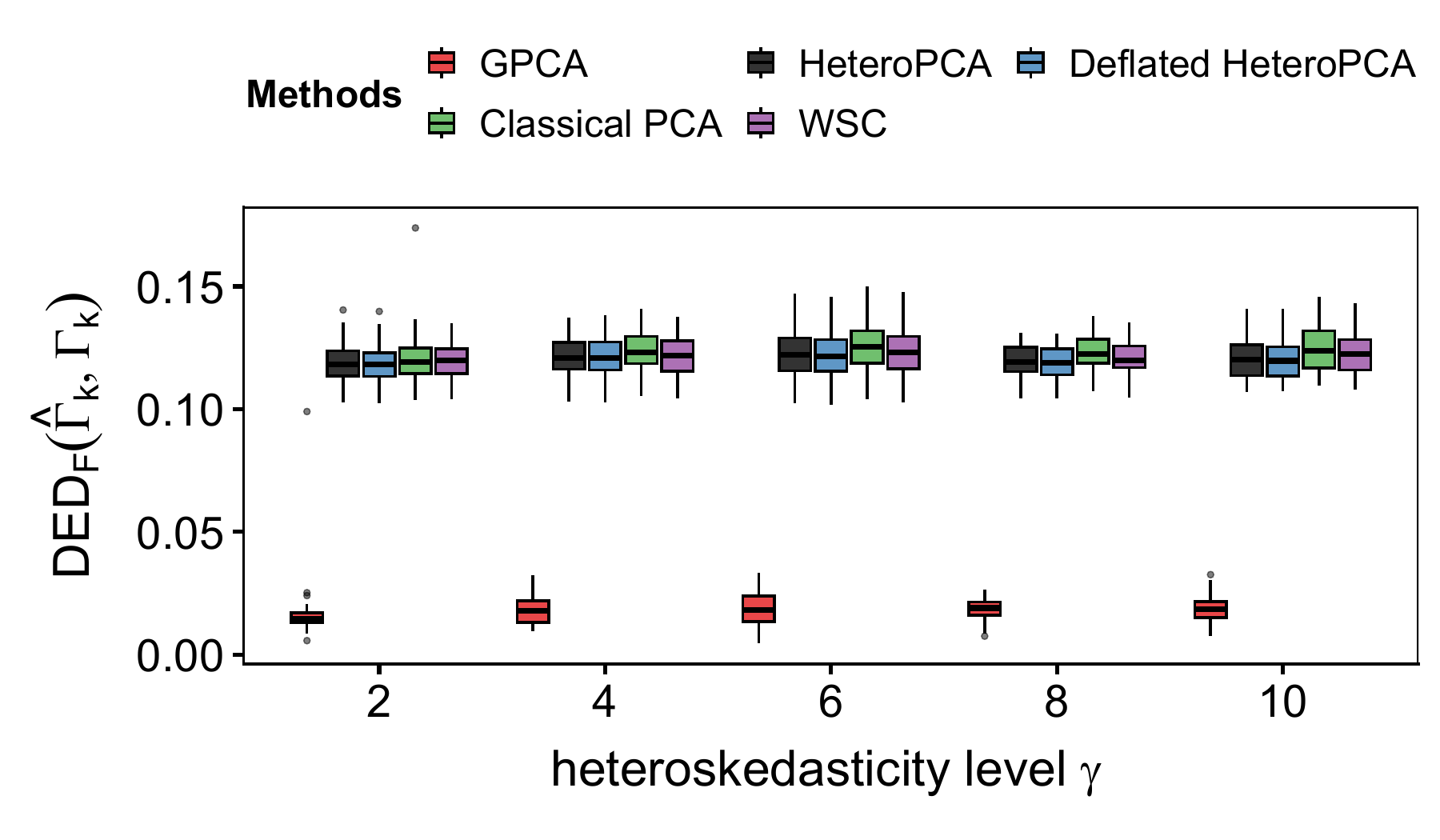}
	\end{subfigure}
	\hfill
	\begin{subfigure}[b]{0.49\textwidth}
		\centering
		\includegraphics[width=\linewidth]{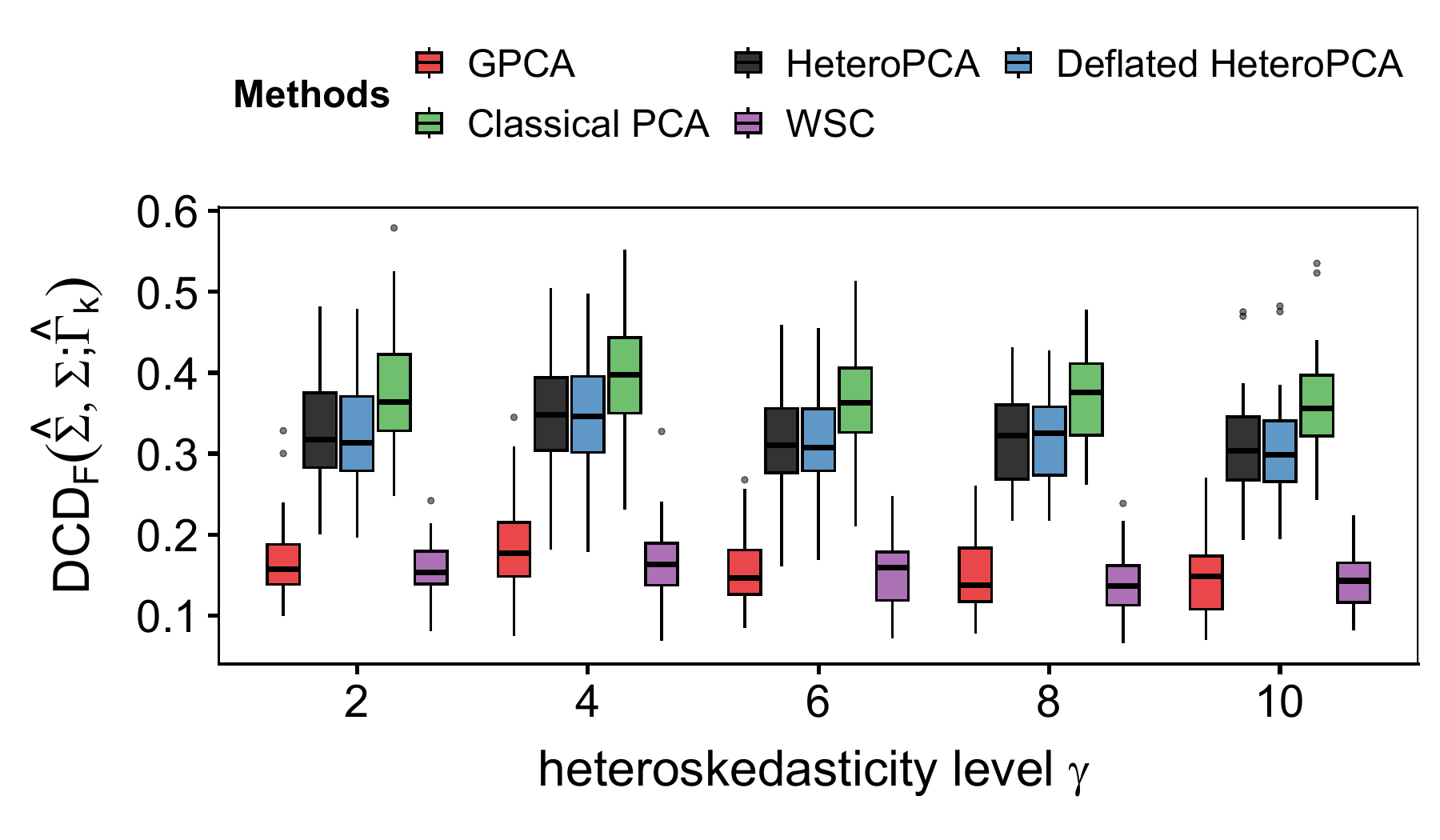}
	\end{subfigure}
	
	\begin{subfigure}[b]{0.49\textwidth}
		\centering
		\includegraphics[width=\linewidth]{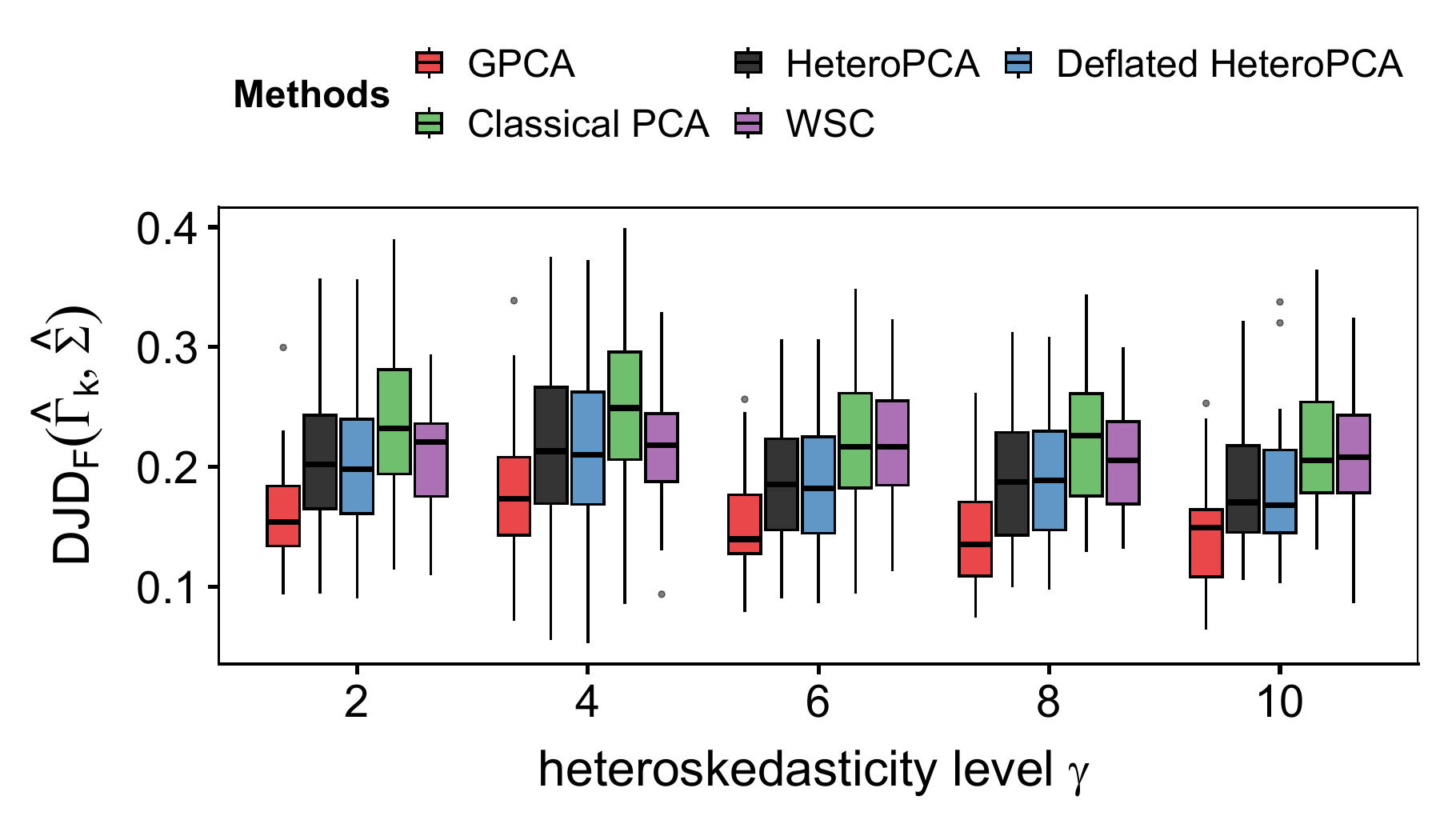}
	\end{subfigure}
	\hfill
	\begin{subfigure}[b]{0.49\textwidth}
		\centering
		\includegraphics[width=\linewidth]{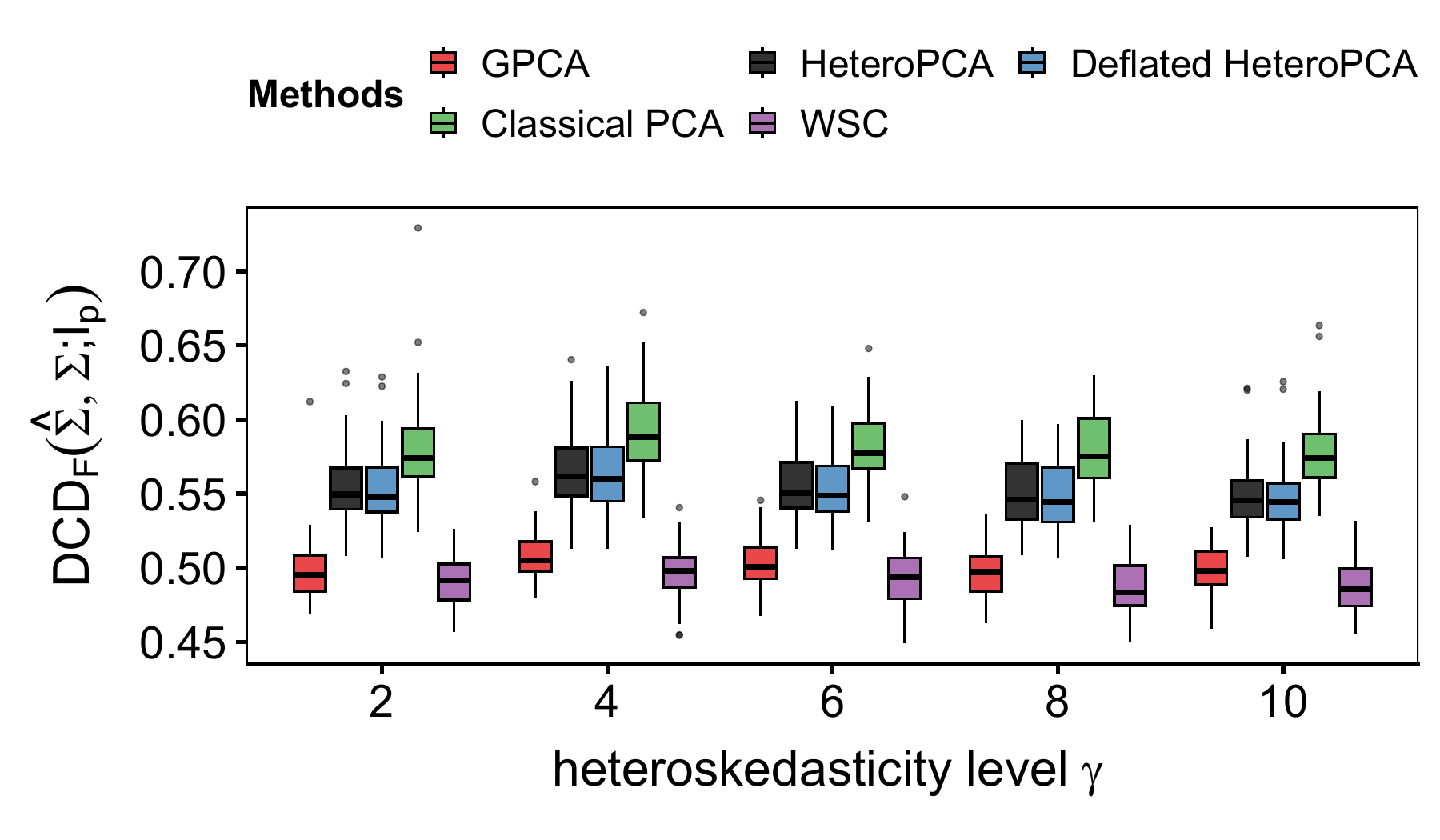}
	\end{subfigure}
	\caption{Effects of the heteroskedasticity level $\gamma$ on estimation performance under Scenario 3 with Student's $t$-distributed data. The sample size is $n=200$ and the dimension is $p=500$. The nonzero signal eigenvalues are all equal to $10$ and the rank is $k=3$.}
	\label{fig:sim1_gamma_high}
\end{figure}

Please see Figures~\ref{fig:sim1_gamma_low}--\ref{fig:sim1_gamma_high}.

\subsection{Simulation results for Simulation 2: Performance comparison of different methods under homoskedastic noise with Student's $t$-distributed data}
\label{subsec:add_sim2_homoscedastic}

\leavevmode\par
\begin{figure}[htbp]
	\centering
	\begin{subfigure}[b]{0.49\textwidth}
		\centering
		\includegraphics[width=\linewidth]{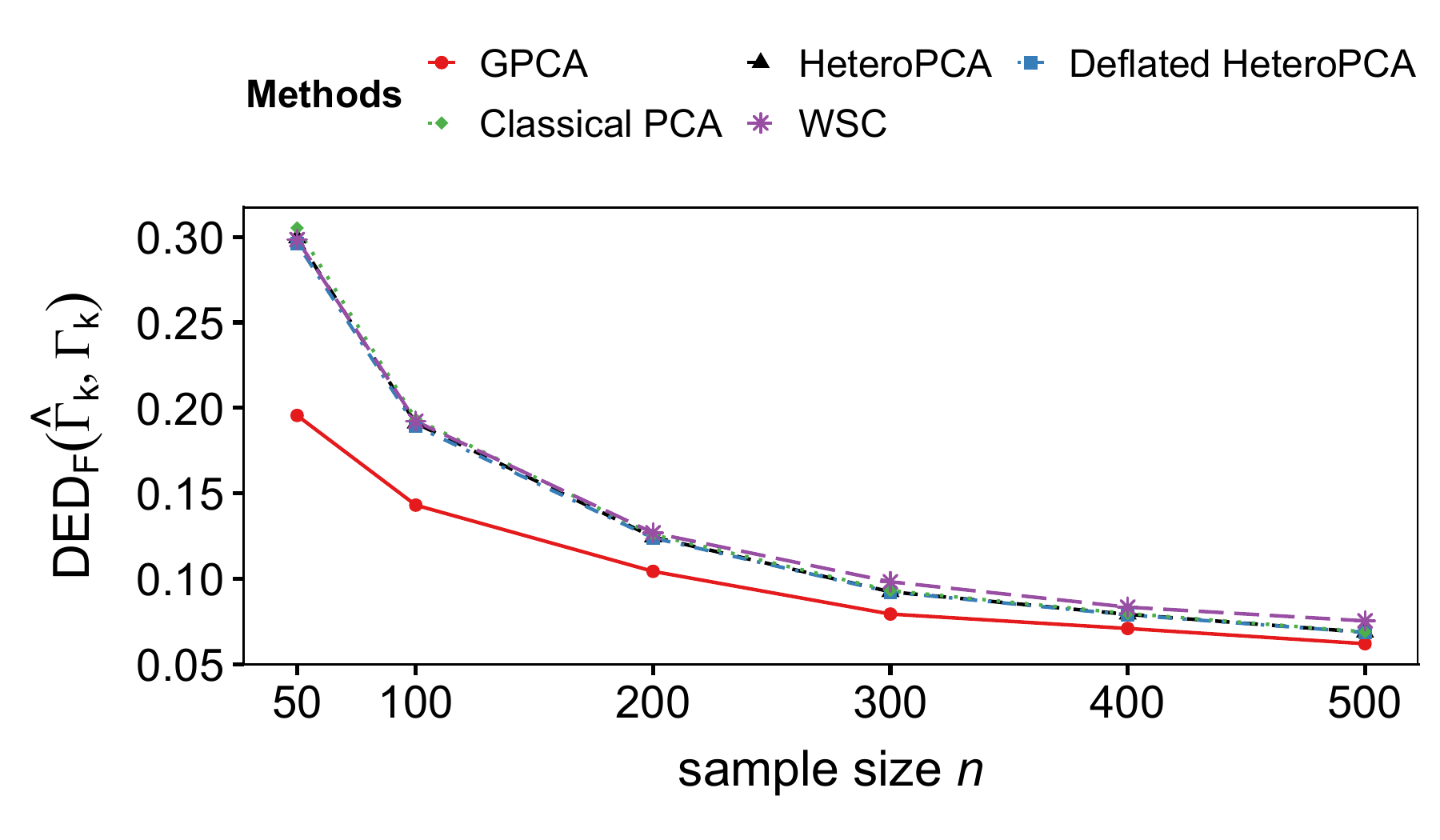}
	\end{subfigure}
	\hfill
	\begin{subfigure}[b]{0.49\textwidth}
		\centering
		\includegraphics[width=\linewidth]{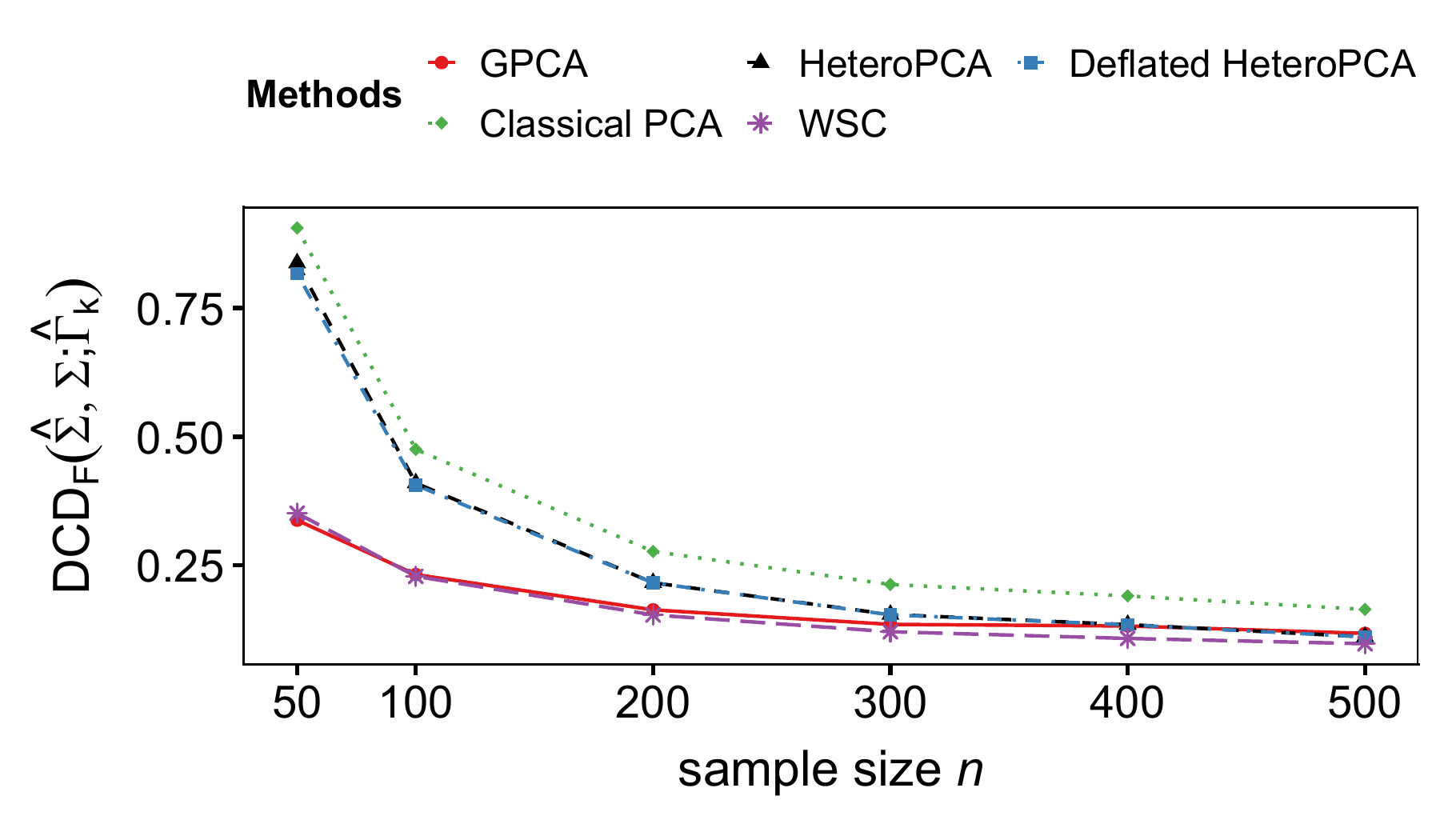}
	\end{subfigure}
	
	\begin{subfigure}[b]{0.49\textwidth}
		\centering
		\includegraphics[width=\linewidth]{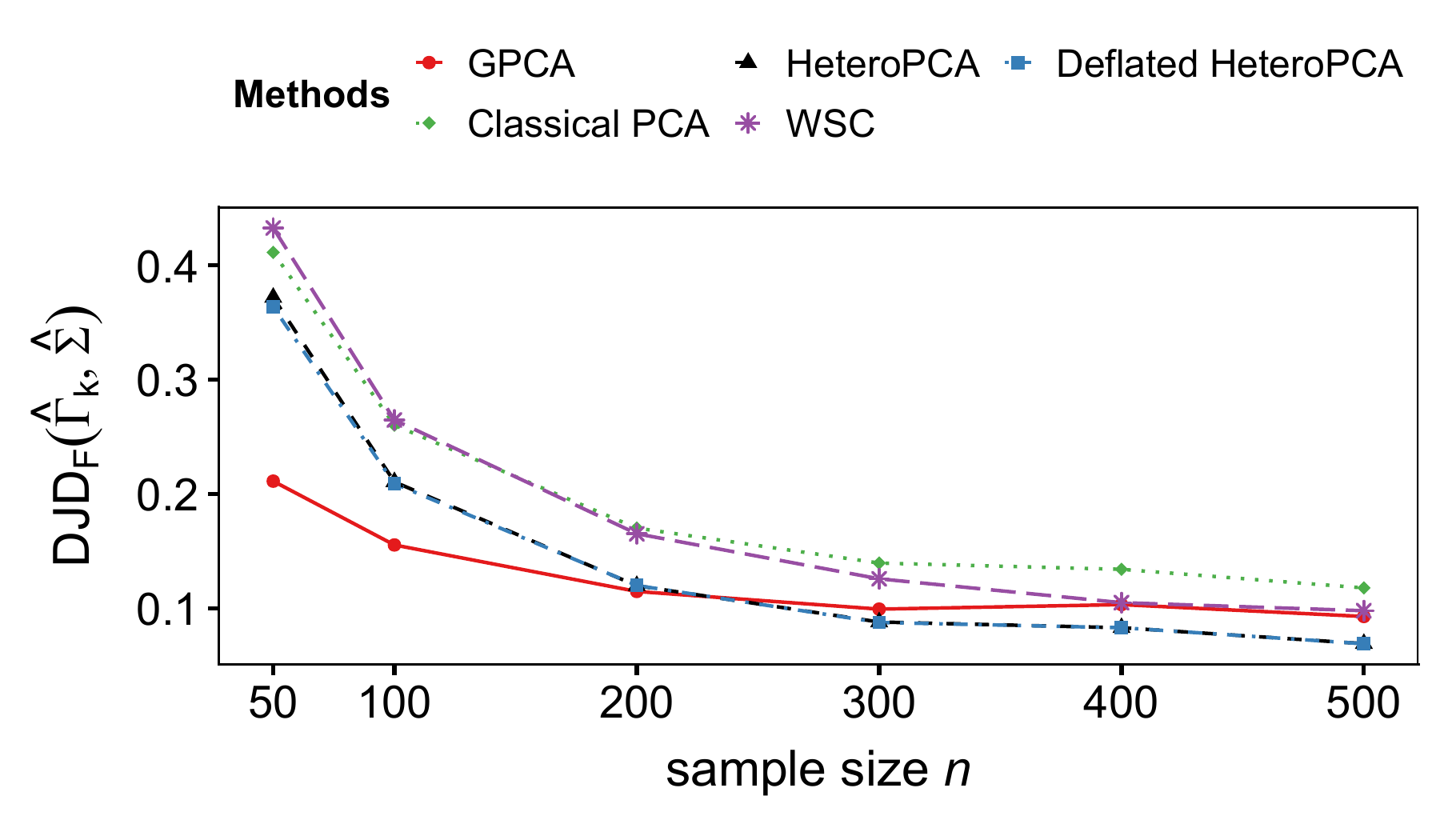}
	\end{subfigure}
	\hfill
	\begin{subfigure}[b]{0.49\textwidth}
		\centering
		\includegraphics[width=\linewidth]{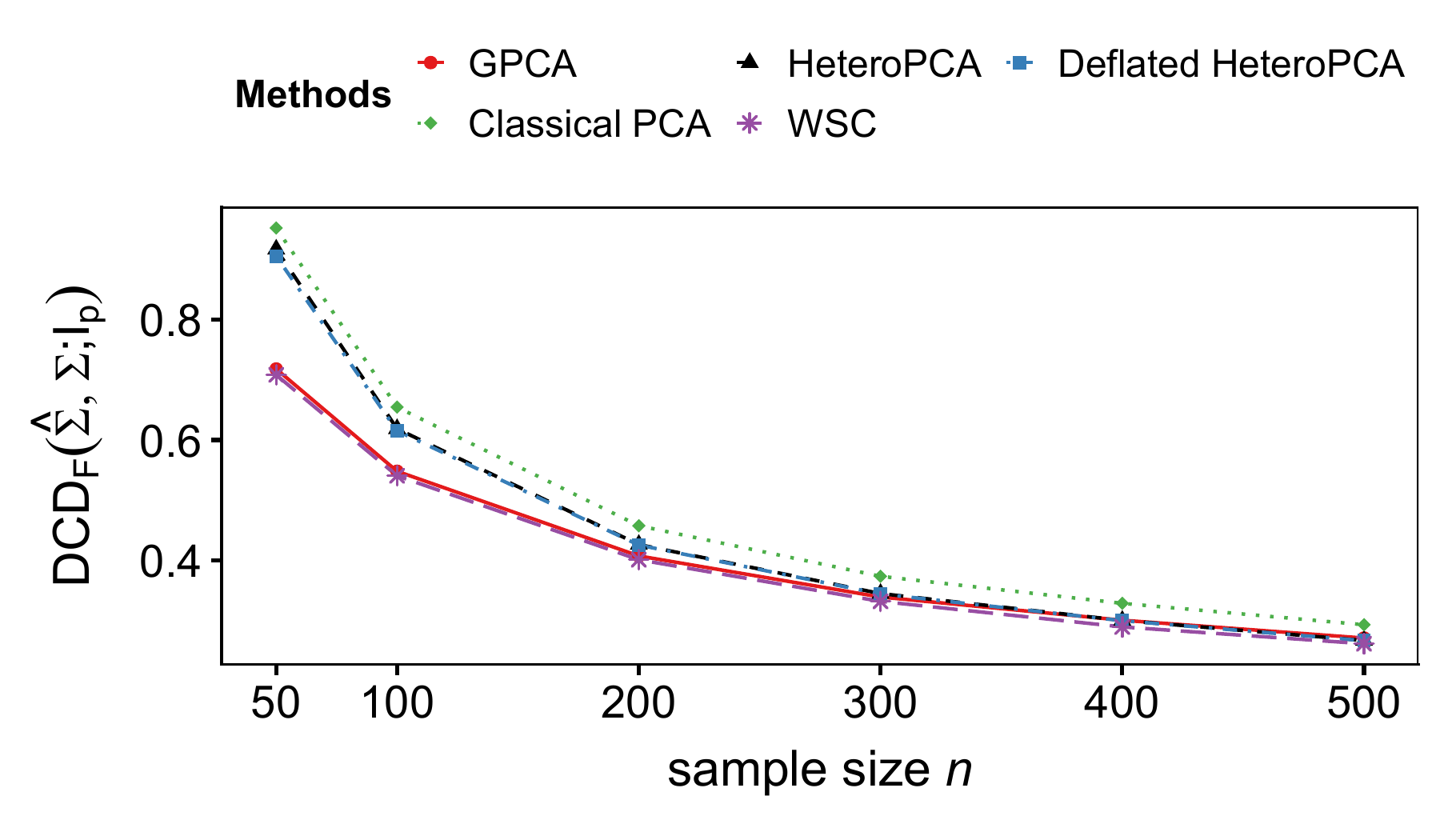}
	\end{subfigure}
	
	\caption{Effects of the sample size $n$ on estimation performance under Scenario 1 with Student's $t$-distributed data. The four panels, from left to right and top to bottom, correspond to $\mathrm{DED}_F(\hat{\mathbf{\Gamma}}_k,\mathbf{\Gamma}_k)$, $\mathrm{DCD}_F(\hat{\mathbf{\Sigma}},\mathbf{\Sigma};\hat{\mathbf{\Gamma}}_k)$, $\mathrm{DJD}_F(\hat{\mathbf{\Gamma}}_k,\hat{\mathbf{\Sigma}})$, and $\mathrm{DCD}_F(\hat{\mathbf{\Sigma}},\mathbf{\Sigma};\mathbf{I}_p)$, respectively. The dimension is $p=200$, the nonzero signal eigenvalues are $(9,6,5)$, the noise variance is $\phi^2=0.5$, and the rank is $k=3$.}
	\label{fig:sim2_sample_size}
\end{figure}
\begin{figure}[htbp]
	\centering
	\begin{subfigure}[b]{0.49\textwidth}
		\centering
		\includegraphics[width=\linewidth]{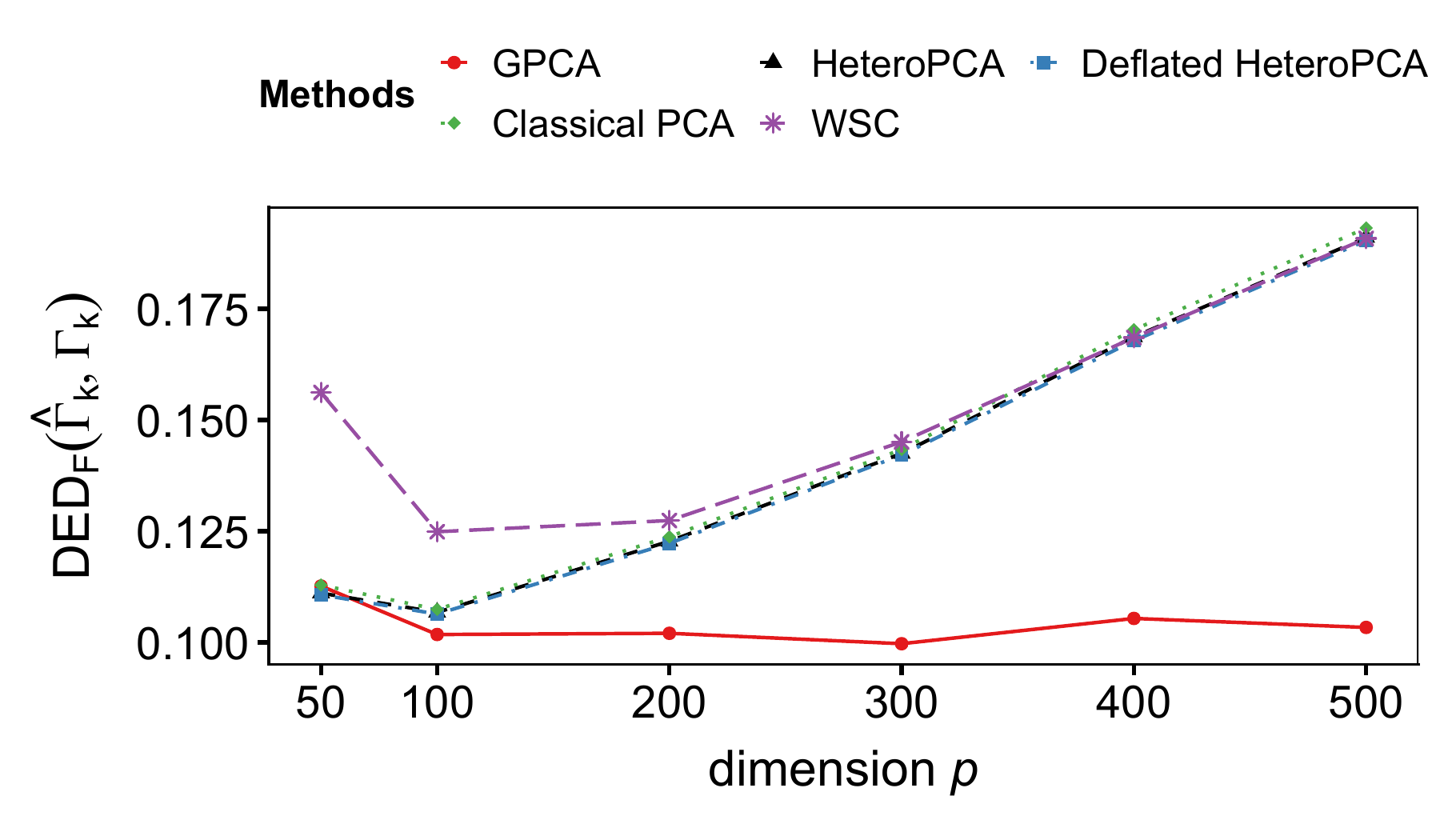}
	\end{subfigure}
	\hfill
	\begin{subfigure}[b]{0.49\textwidth}
		\centering
		\includegraphics[width=\linewidth]{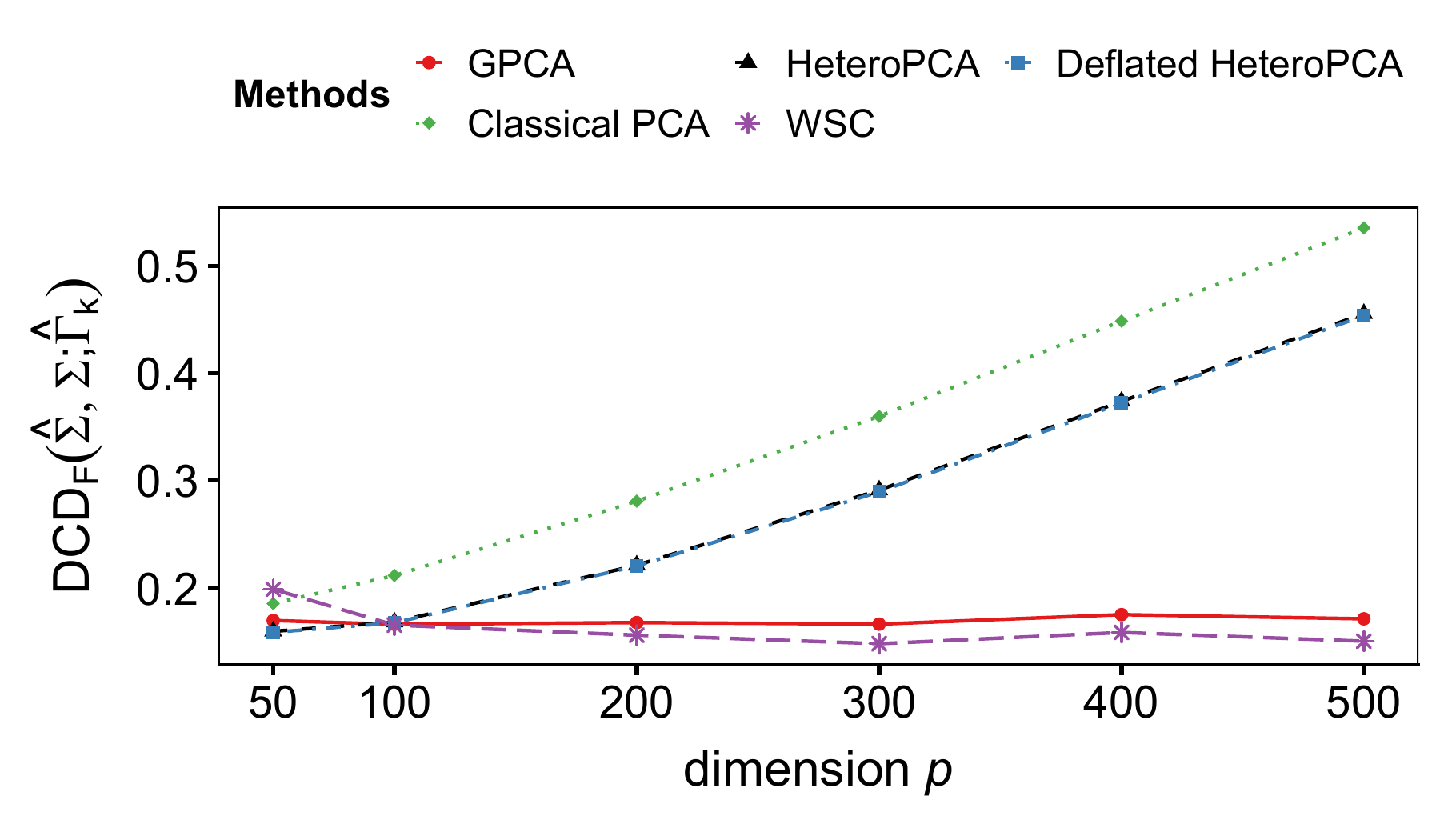}
	\end{subfigure}
	
	\begin{subfigure}[b]{0.49\textwidth}
		\centering
		\includegraphics[width=\linewidth]{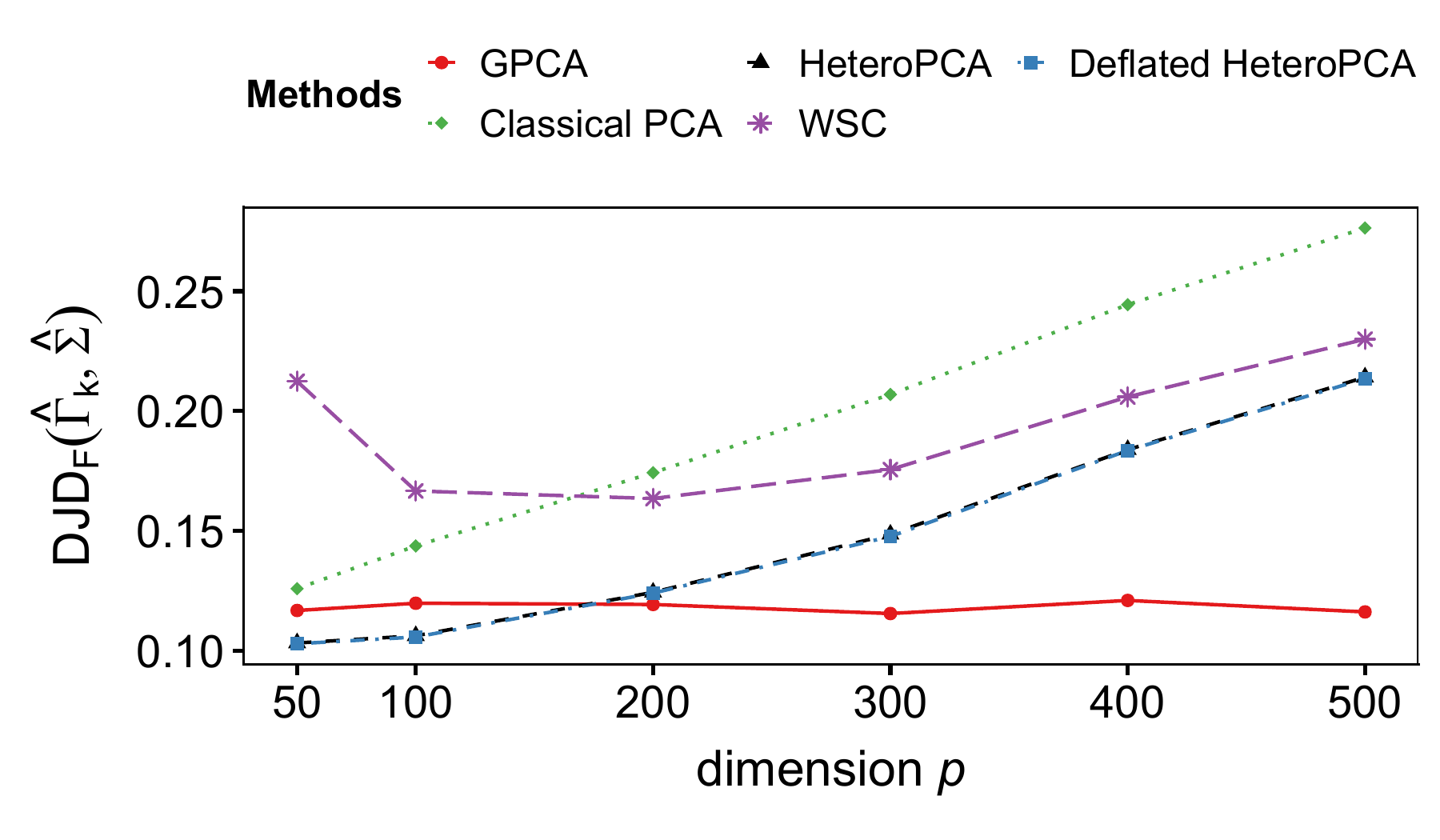}
	\end{subfigure}
	\hfill
	\begin{subfigure}[b]{0.49\textwidth}
		\centering
		\includegraphics[width=\linewidth]{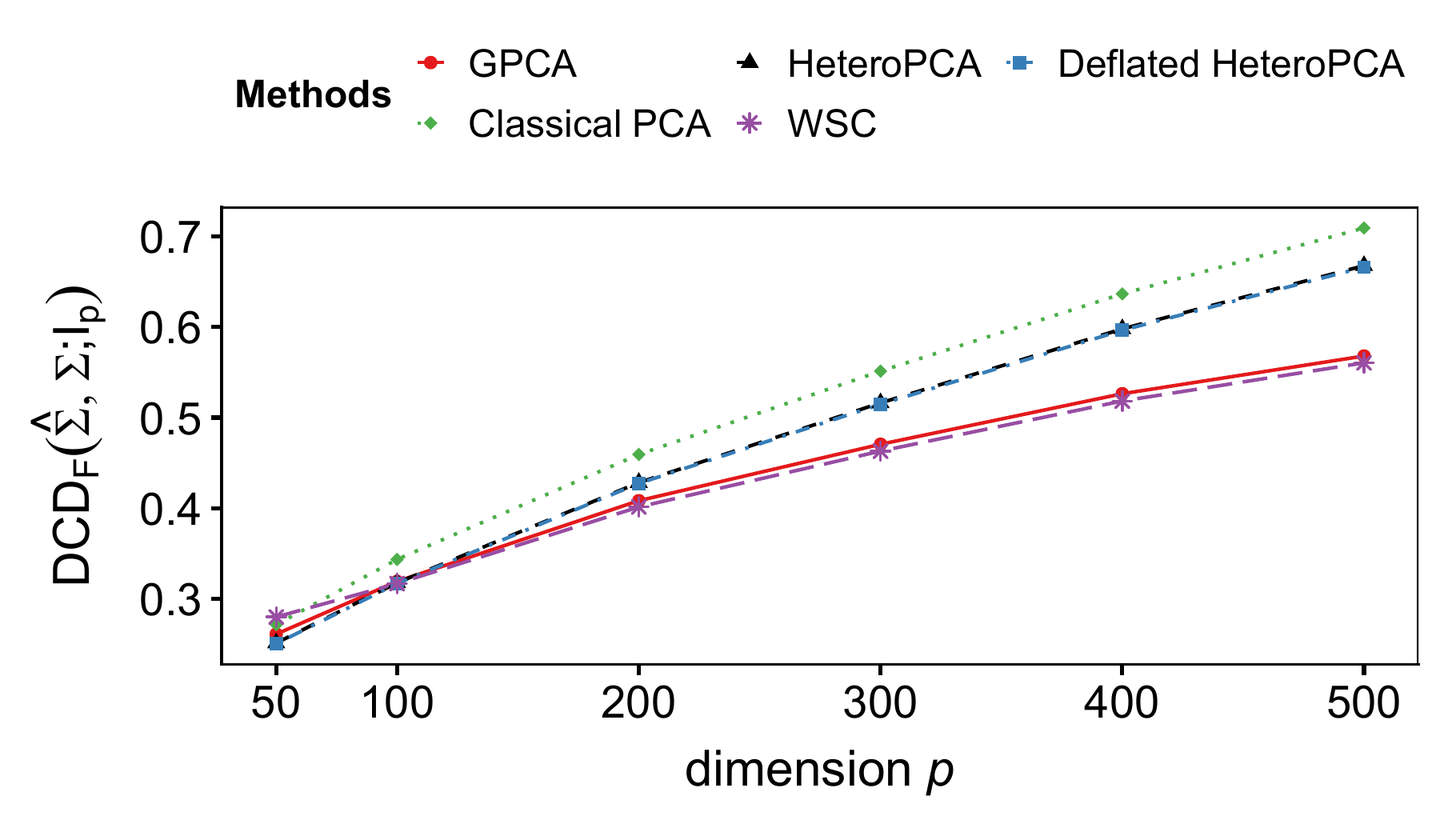}
	\end{subfigure}
	
	\caption{Effects of the dimension $p$ on estimation performance under Scenario 1 with Student's $t$-distributed data. The sample size is $n=200$, the nonzero signal eigenvalues are $(9,6,5)$, the noise variance is $\phi^2=0.5$, and the rank is $k=3$.}
	\label{fig:sim2_dimension}
\end{figure}
\begin{figure}[htbp]
	\centering
	\begin{subfigure}[b]{0.49\textwidth}
		\centering
		\includegraphics[width=\linewidth]{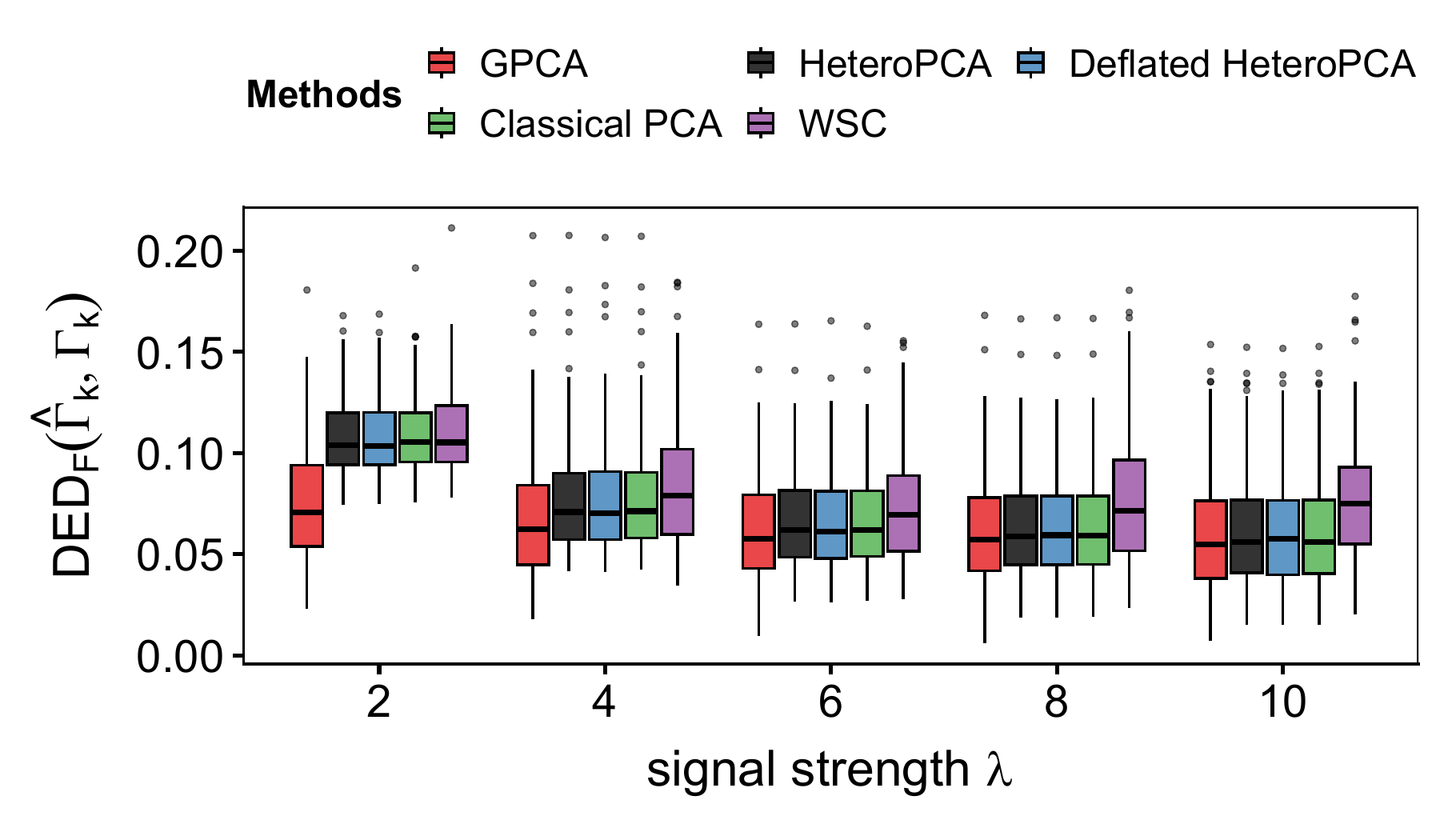}
	\end{subfigure}
	\hfill
	\begin{subfigure}[b]{0.49\textwidth}
		\centering
		\includegraphics[width=\linewidth]{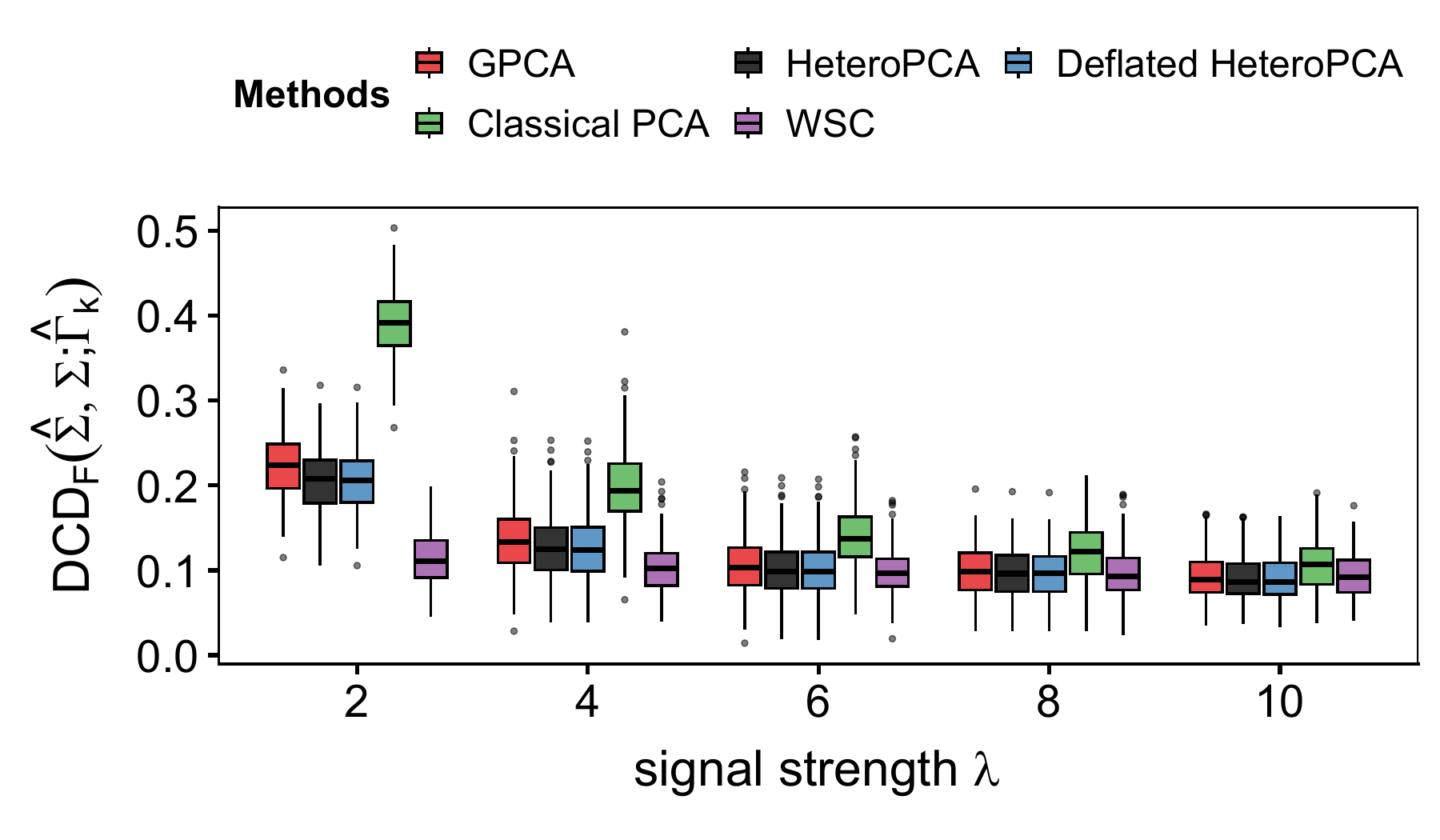}
	\end{subfigure}
	
	\begin{subfigure}[b]{0.49\textwidth}
		\centering
		\includegraphics[width=\linewidth]{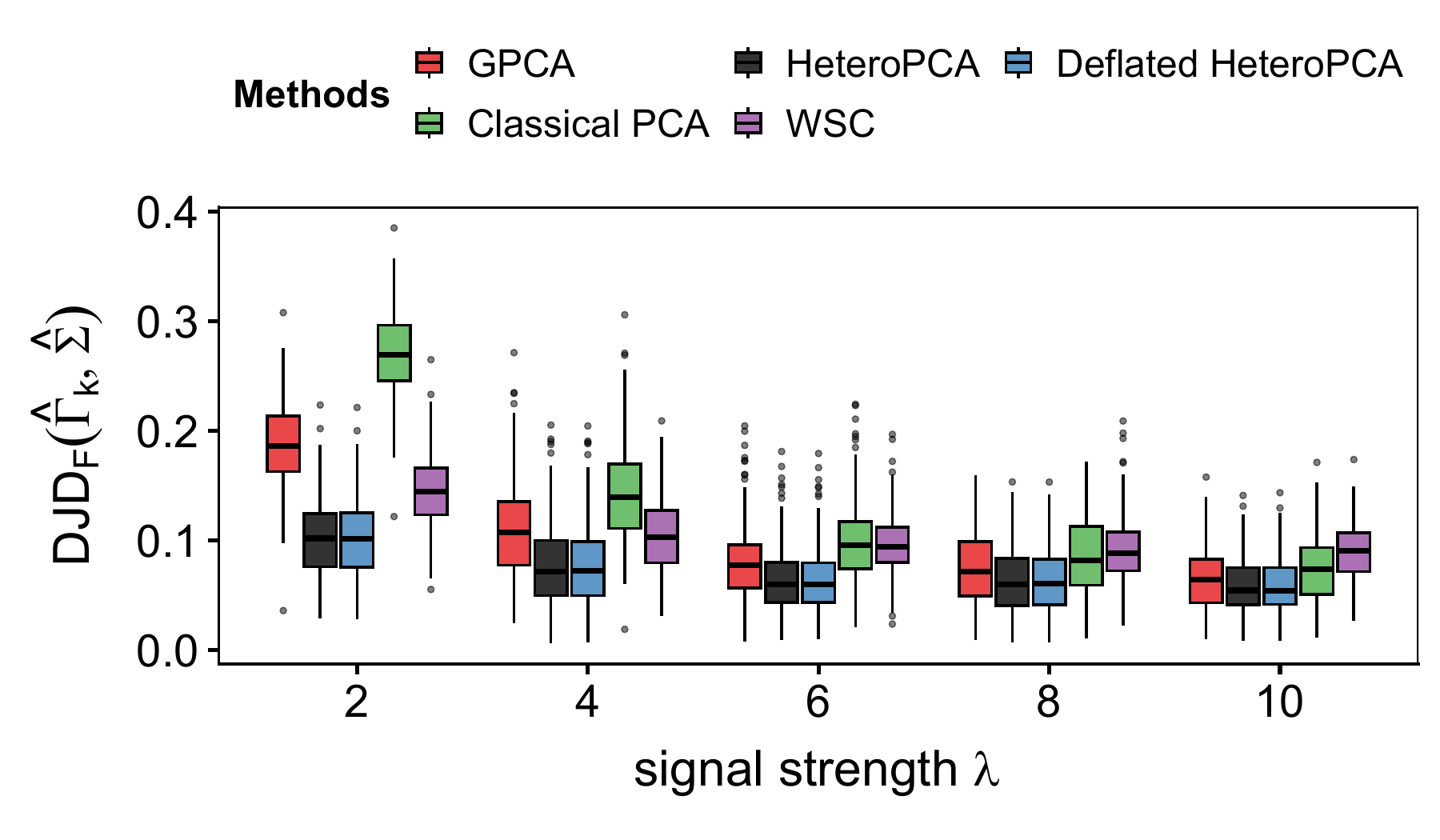}
	\end{subfigure}
	\hfill
	\begin{subfigure}[b]{0.49\textwidth}
		\centering
		\includegraphics[width=\linewidth]{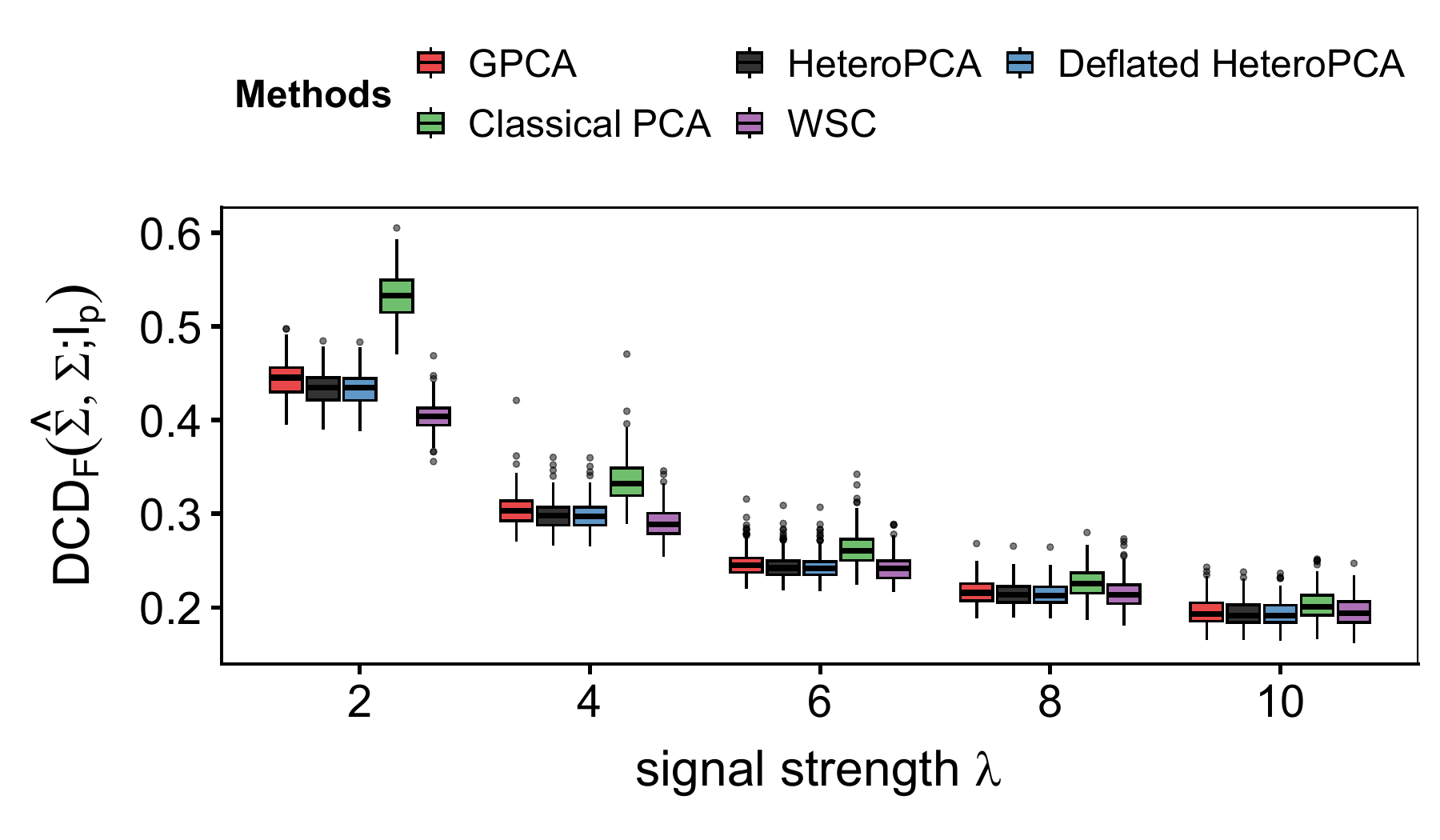}
	\end{subfigure}
	
	\caption{Effects of the signal strength $\lambda$ on estimation performance under Scenario 1 with Student's $t$-distributed data. The sample size is $n=500$, the dimension is $p=200$, the nonzero signal eigenvalues are \((1.8\lambda,1.2\lambda,\lambda)\), the noise variance is $\phi^2=0.5$, and the rank is $k=3$.}
	\label{fig:sim2_lambda_low}
\end{figure}
\begin{figure}[htbp]
	\centering
	\begin{subfigure}[b]{0.49\textwidth}
		\centering
		\includegraphics[width=\linewidth]{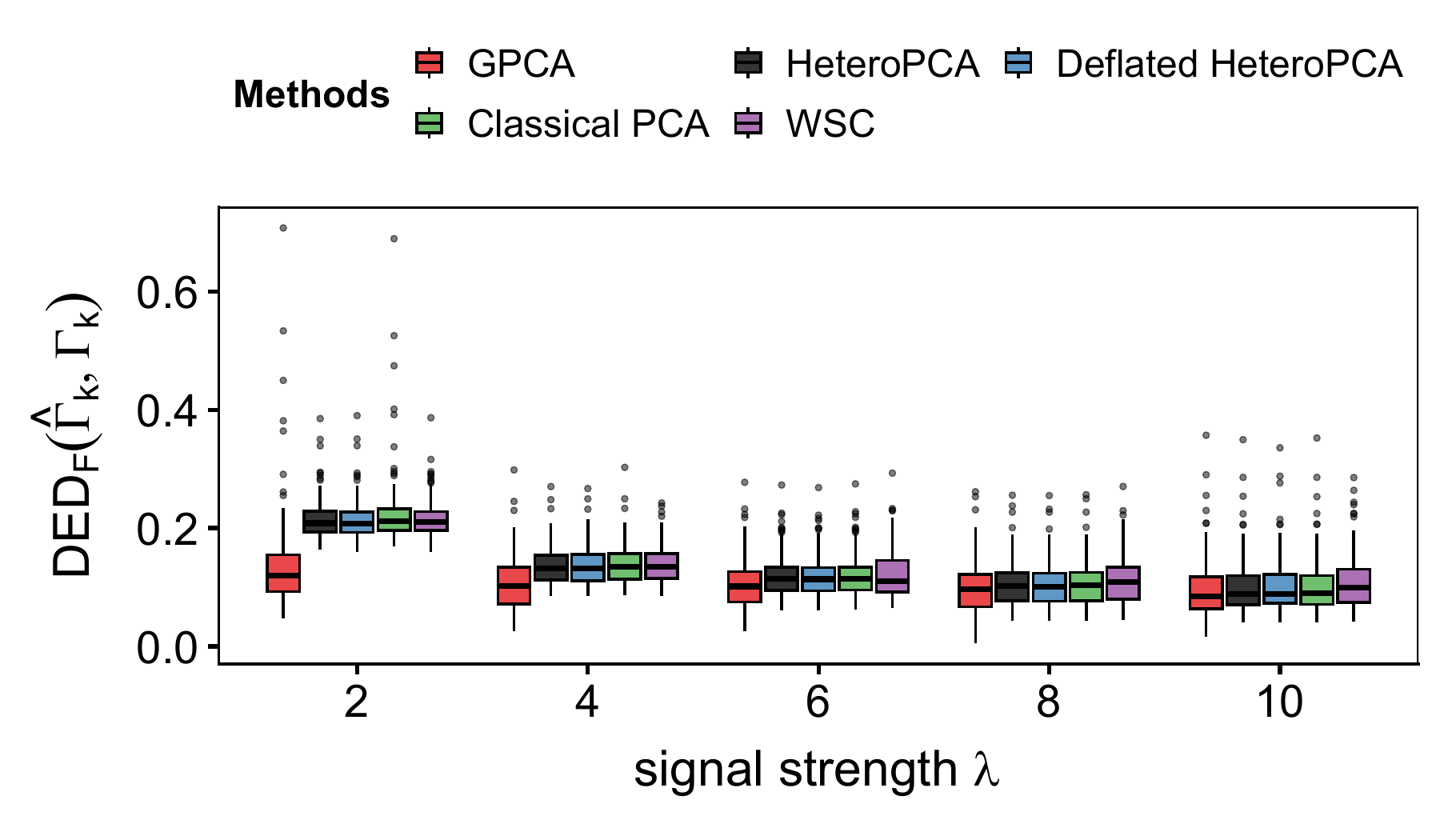}
	\end{subfigure}
	\hfill
	\begin{subfigure}[b]{0.49\textwidth}
		\centering
		\includegraphics[width=\linewidth]{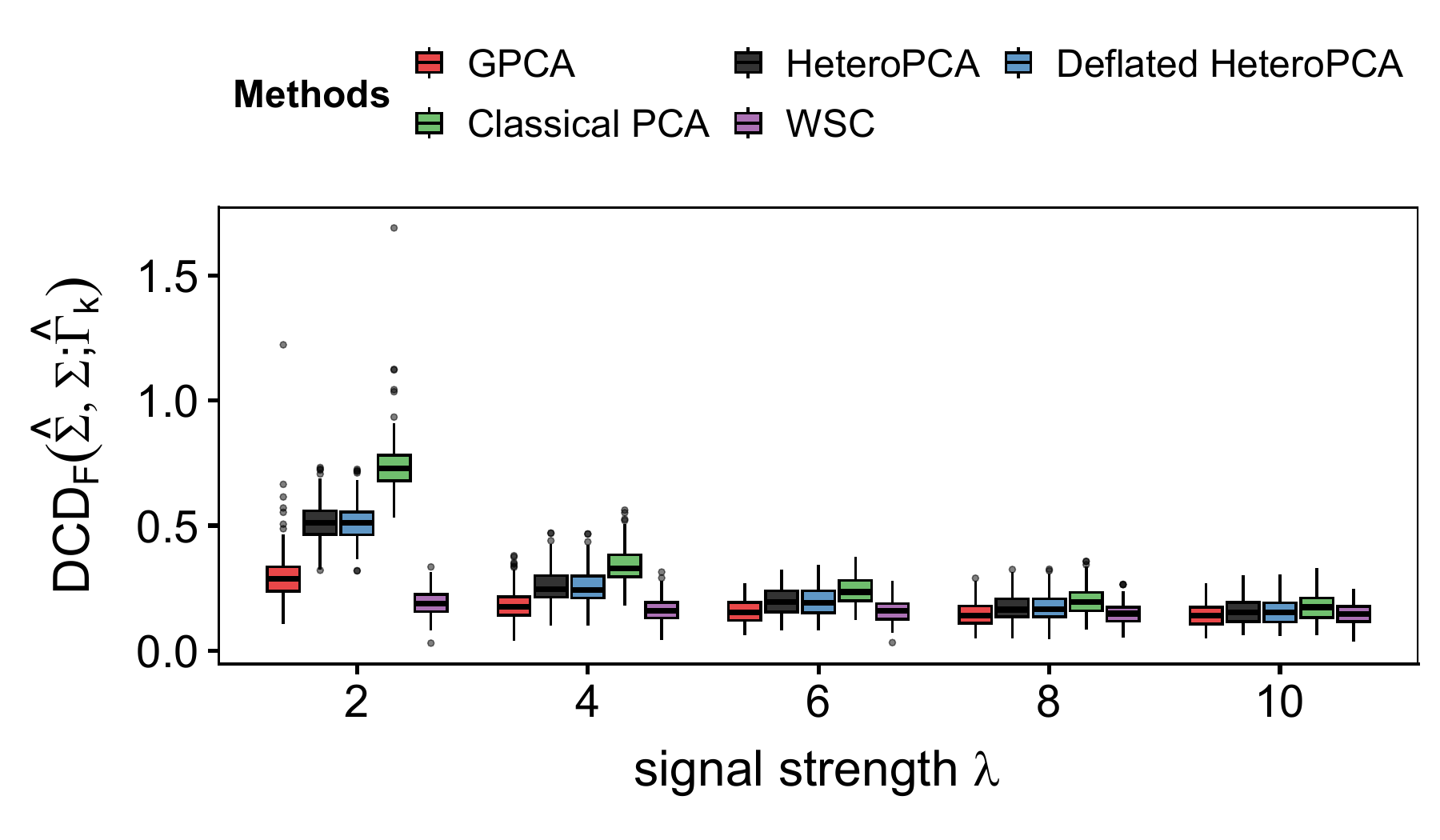}
	\end{subfigure}
	
	\begin{subfigure}[b]{0.49\textwidth}
		\centering
		\includegraphics[width=\linewidth]{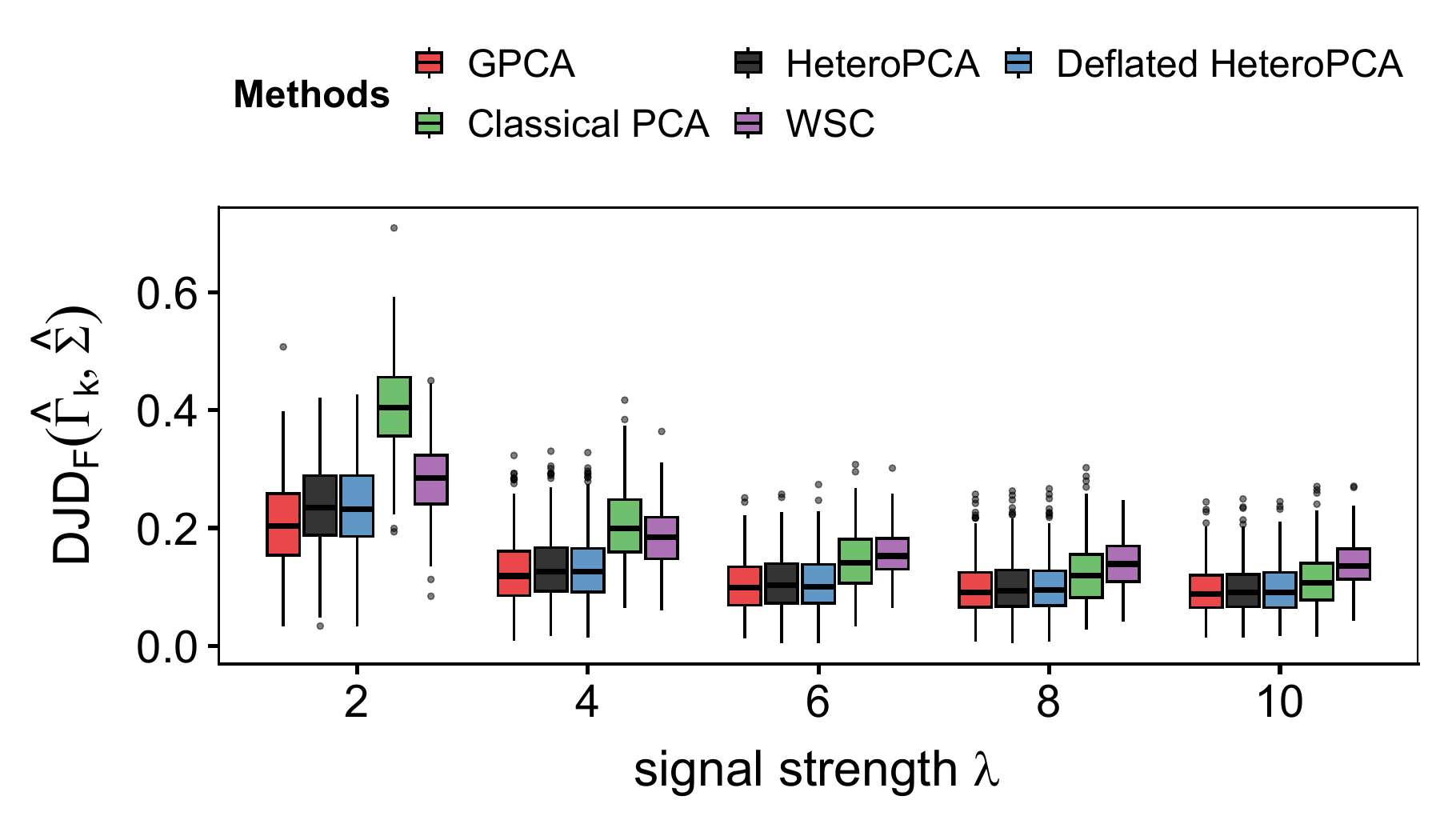}
	\end{subfigure}
	\hfill
	\begin{subfigure}[b]{0.49\textwidth}
		\centering
		\includegraphics[width=\linewidth]{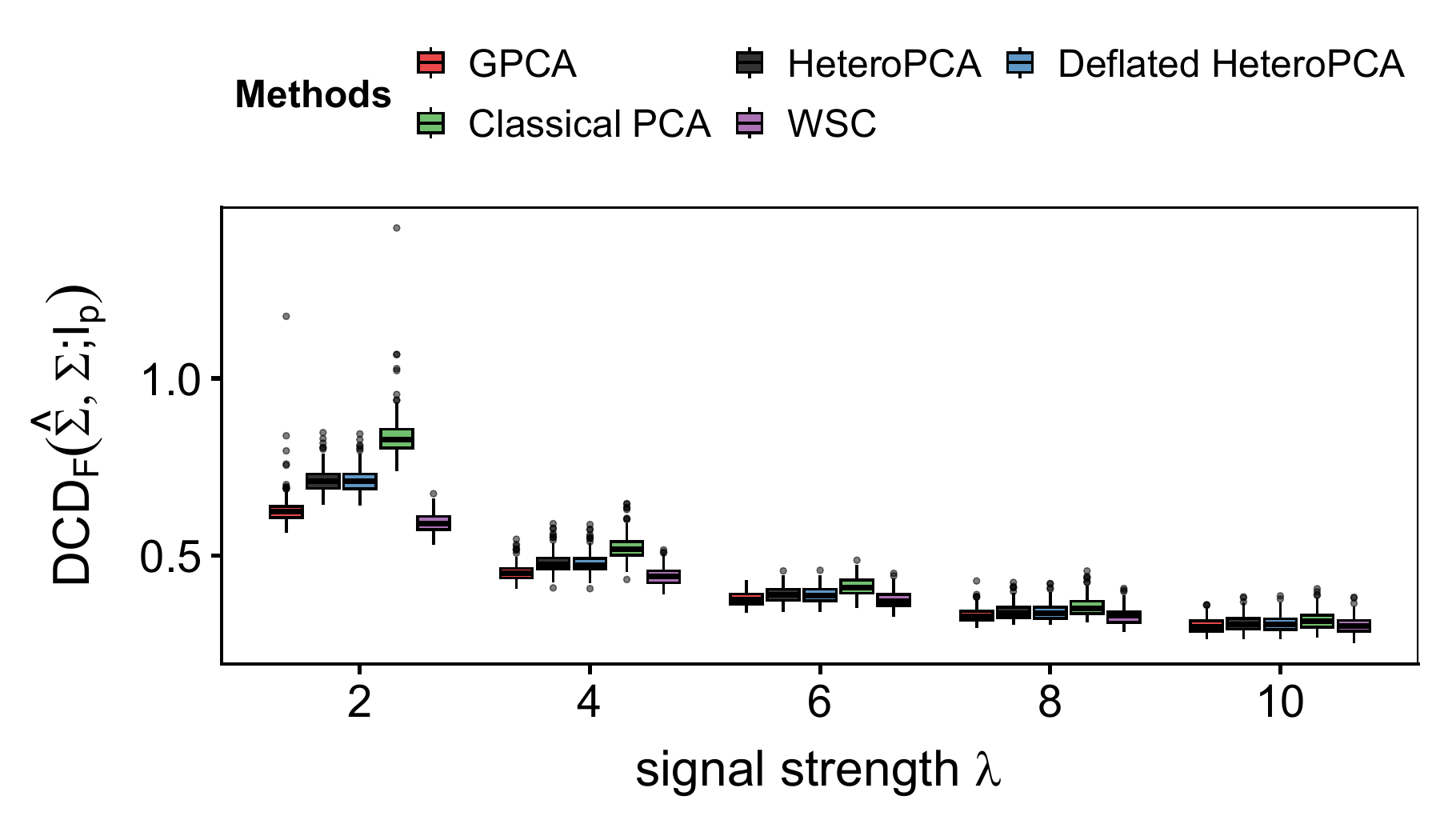}
	\end{subfigure}
	
	\caption{Effects of the signal strength $\lambda$ on estimation performance under Scenario 1 with Student's $t$-distributed data. The sample size is $n=200$, the dimension is $p=200$, the nonzero signal eigenvalues are \((1.8\lambda,1.2\lambda,\lambda)\), the noise variance is $\phi^2=0.5$, and the rank is $k=3$.}
	\label{fig:sim2_lambda_middle}
\end{figure}
\begin{figure}[htbp]
	\centering
	\begin{subfigure}[b]{0.49\textwidth}
		\centering
		\includegraphics[width=\linewidth]{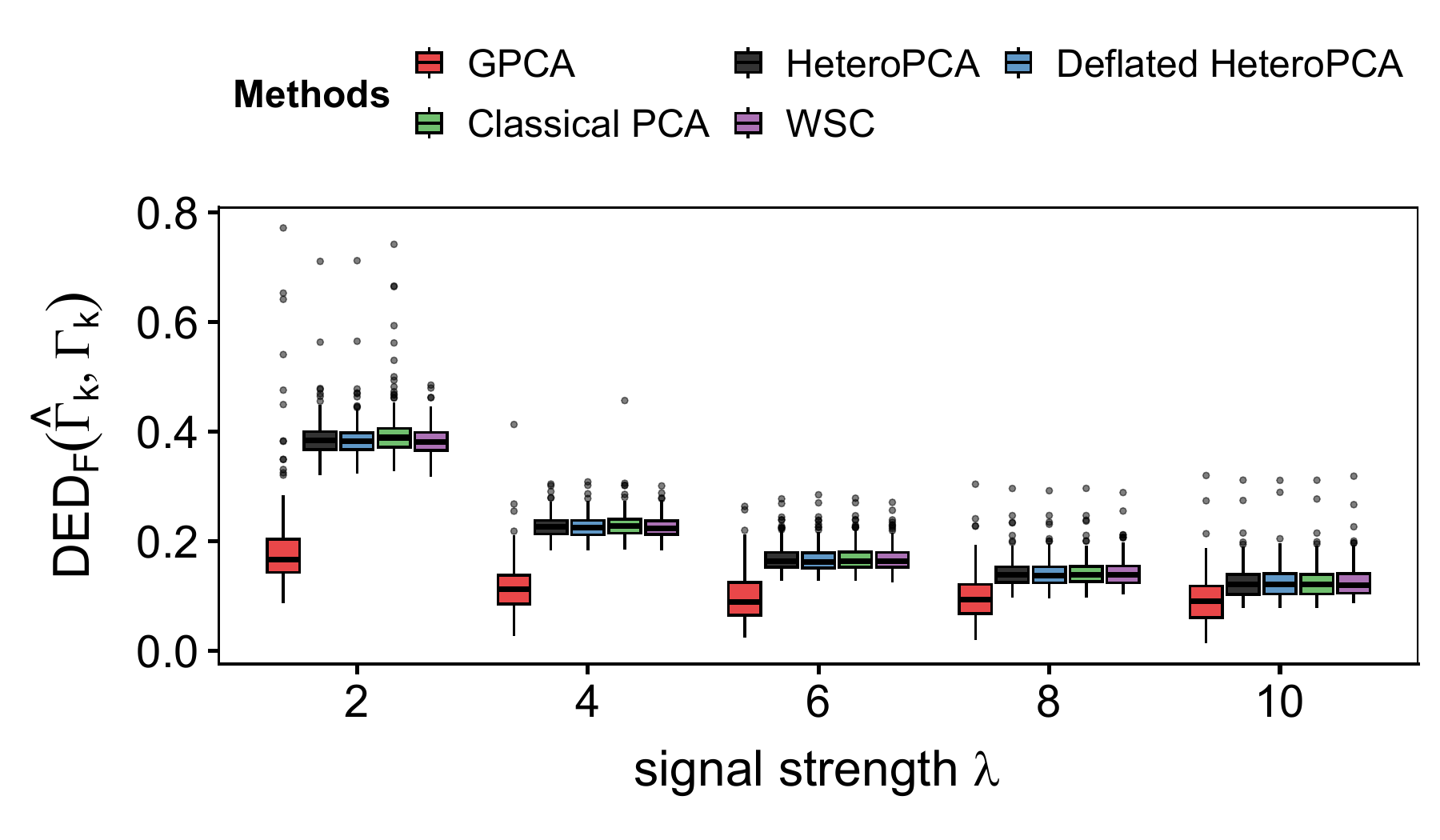}
	\end{subfigure}
	\hfill
	\begin{subfigure}[b]{0.49\textwidth}
		\centering
		\includegraphics[width=\linewidth]{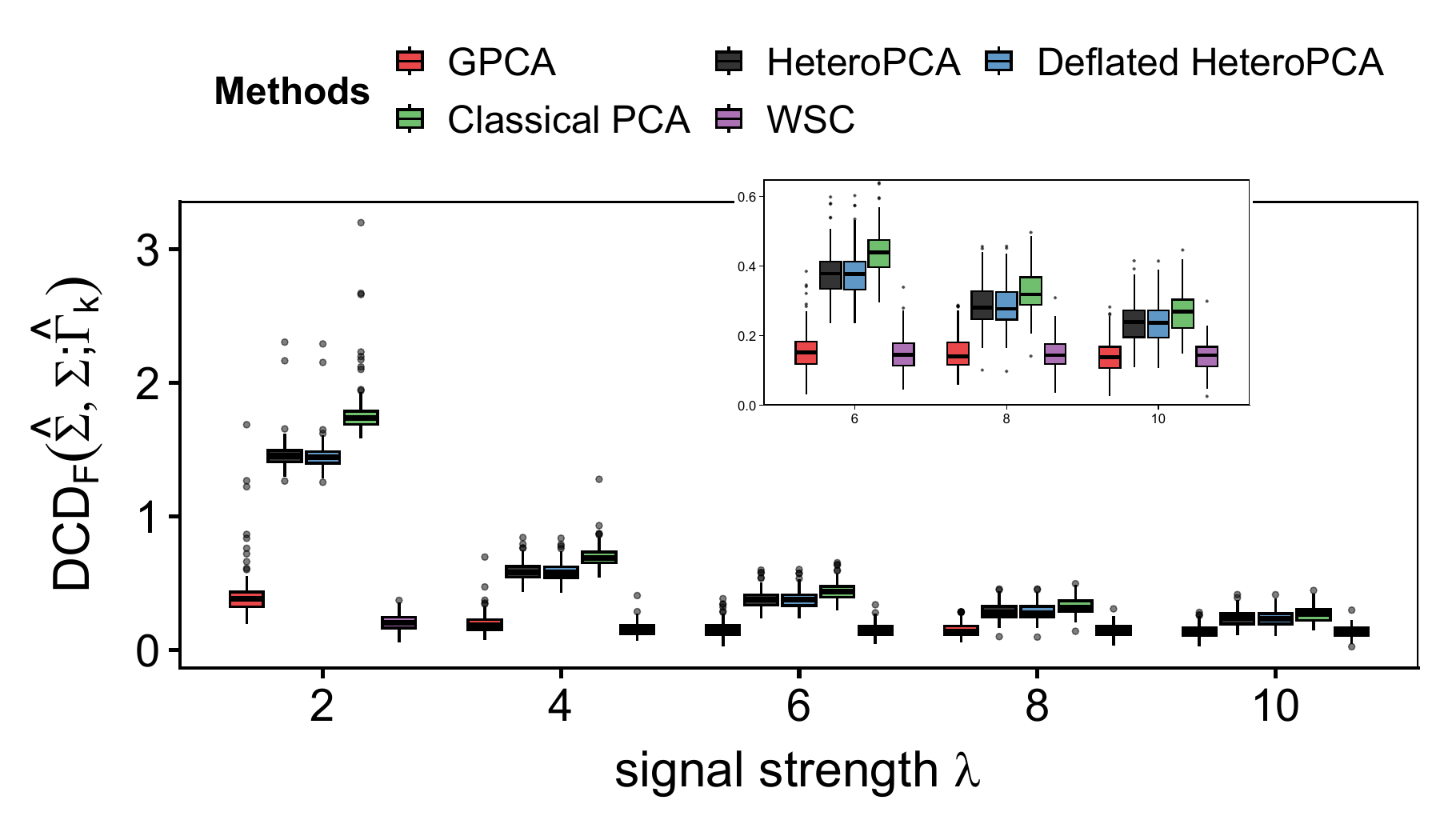}
	\end{subfigure}
	
	\begin{subfigure}[b]{0.49\textwidth}
		\centering
		\includegraphics[width=\linewidth]{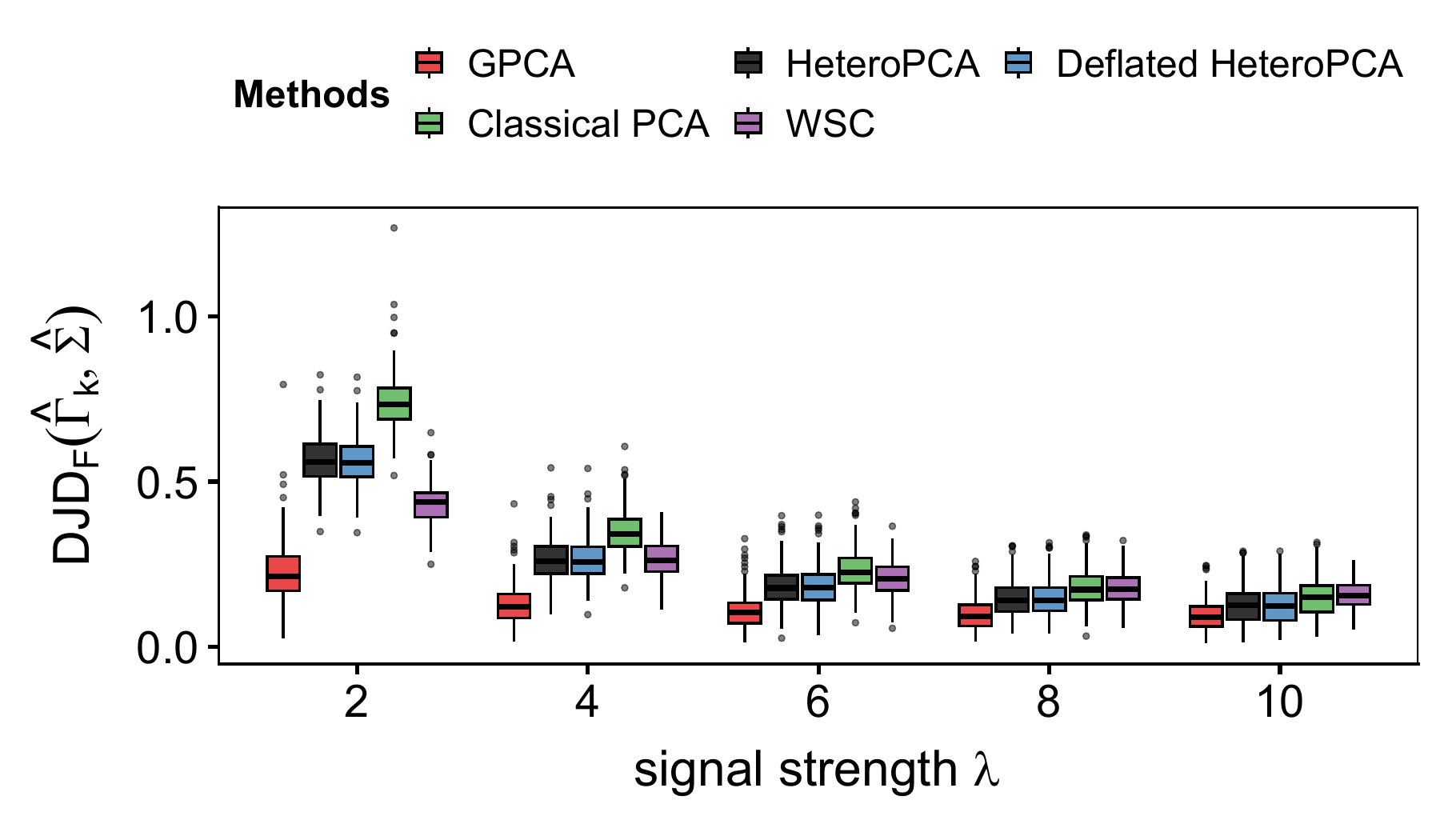}
	\end{subfigure}
	\hfill
	\begin{subfigure}[b]{0.49\textwidth}
		\centering
		\includegraphics[width=\linewidth]{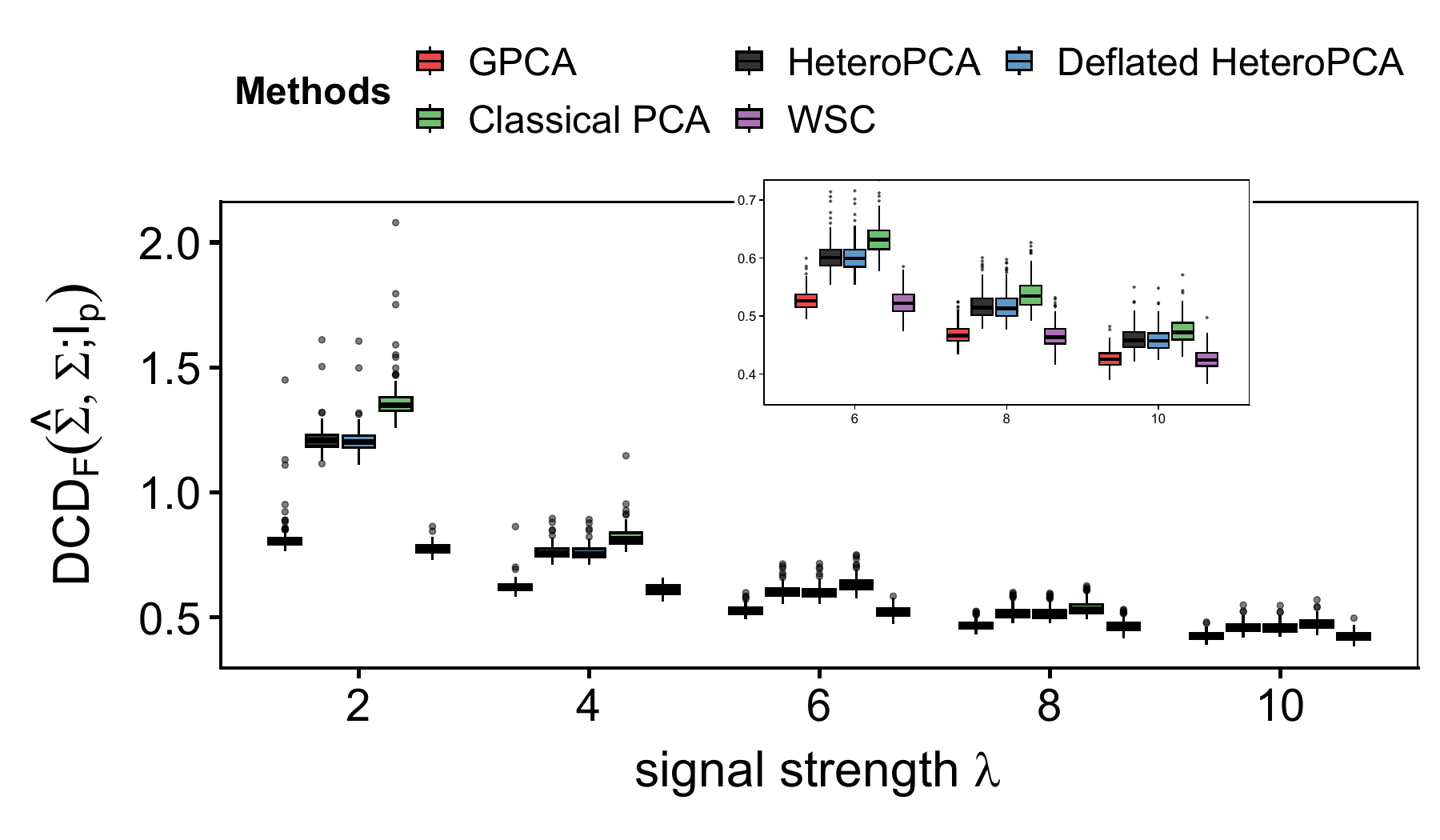}
	\end{subfigure}
	
	\caption{Effects of the signal strength $\lambda$ on estimation performance under Scenario 1 with Student's $t$-distributed data. The sample size is $n=200$, the dimension is $p=500$, the nonzero signal eigenvalues are \((1.8\lambda,1.2\lambda,\lambda)\), the noise variance is $\phi^2=0.5$, and the rank is $k=3$.}
	\label{fig:sim2_lambda_high}
\end{figure}
\begin{figure}[htbp]
	\centering
	\begin{subfigure}[b]{0.49\textwidth}
		\centering
		\includegraphics[width=\linewidth]{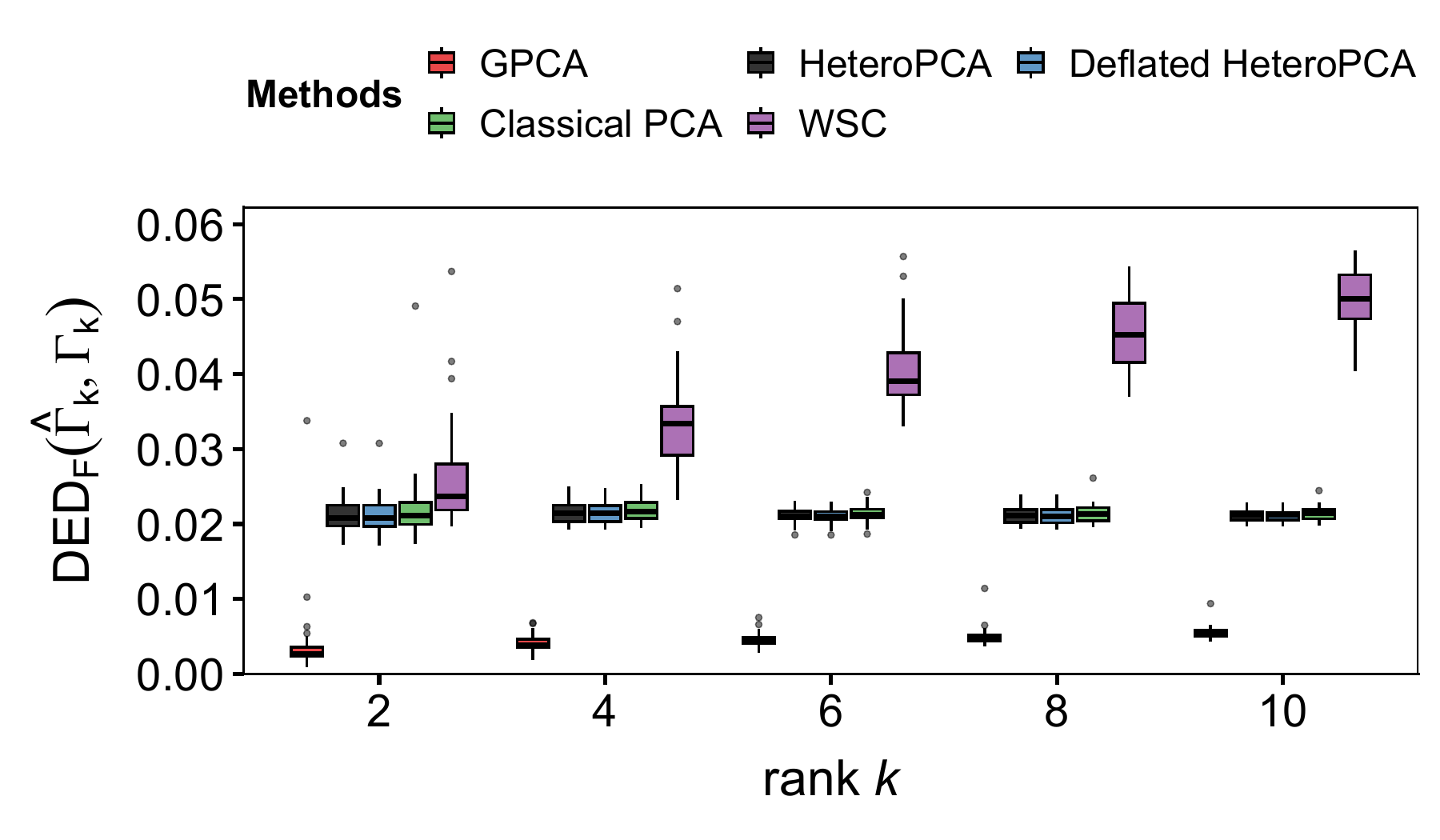}
	\end{subfigure}
	\hfill
	\begin{subfigure}[b]{0.49\textwidth}
		\centering
		\includegraphics[width=\linewidth]{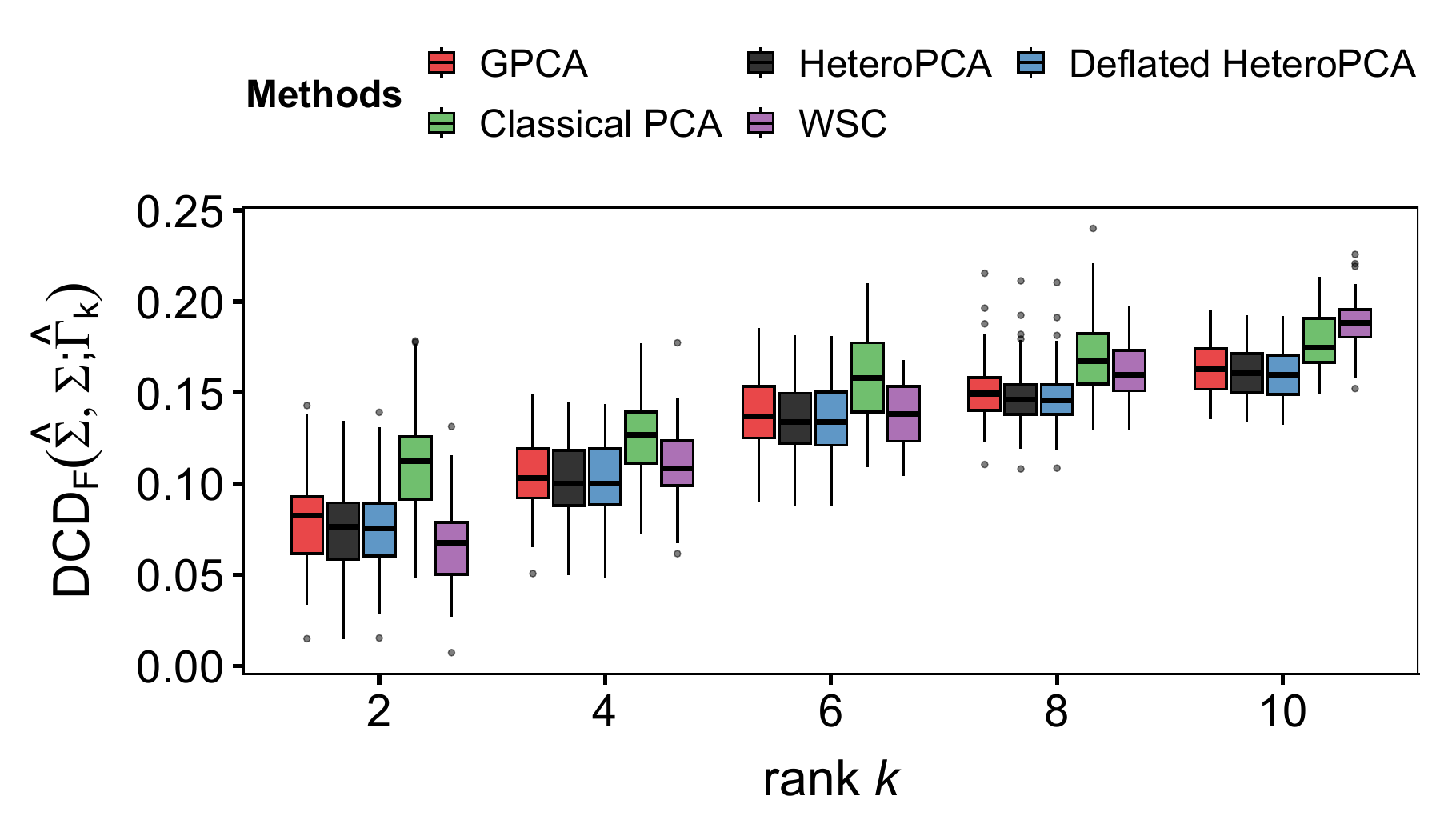}
	\end{subfigure}
	
	\begin{subfigure}[b]{0.49\textwidth}
		\centering
		\includegraphics[width=\linewidth]{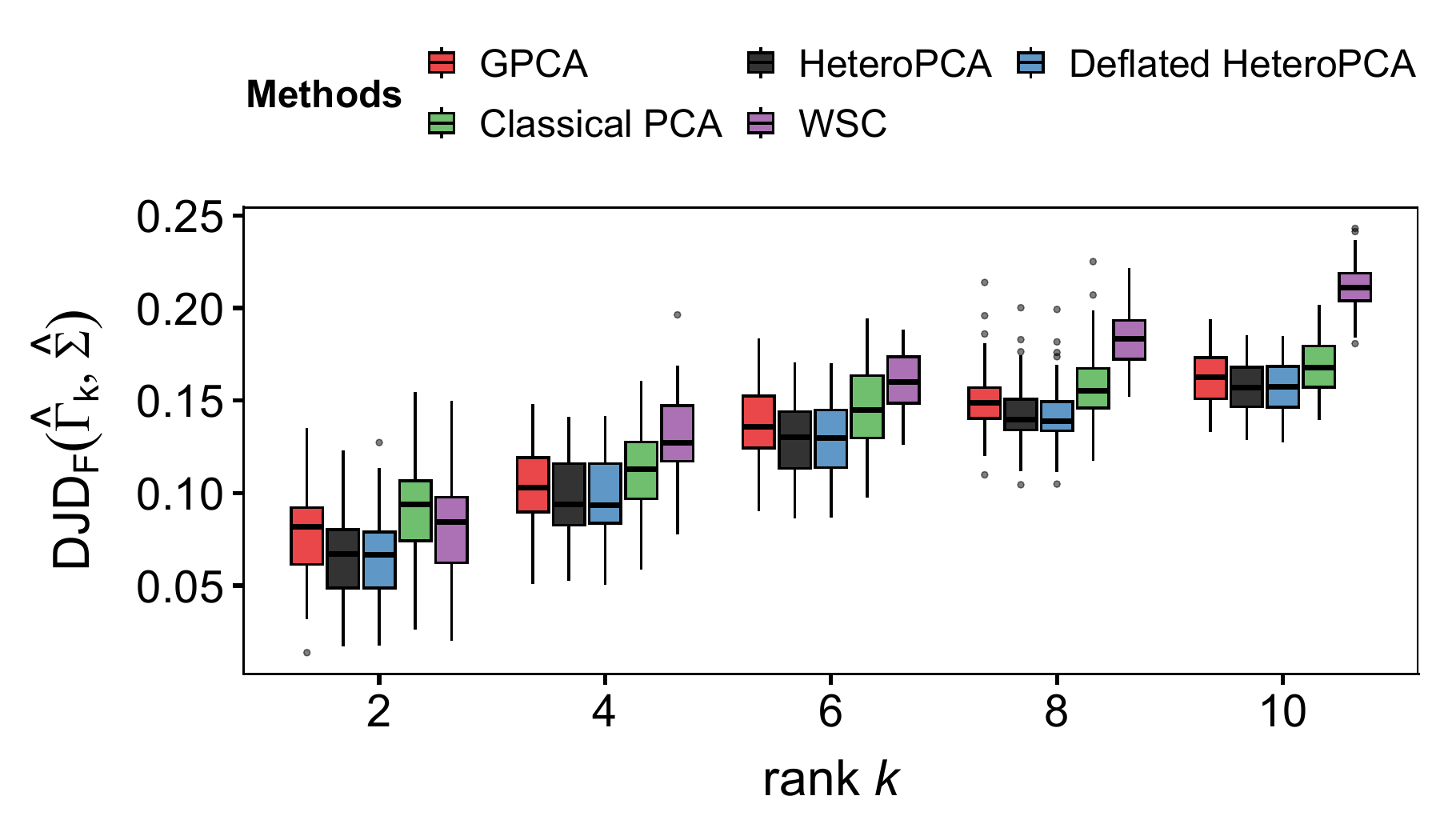}
	\end{subfigure}
	\hfill
	\begin{subfigure}[b]{0.49\textwidth}
		\centering
		\includegraphics[width=\linewidth]{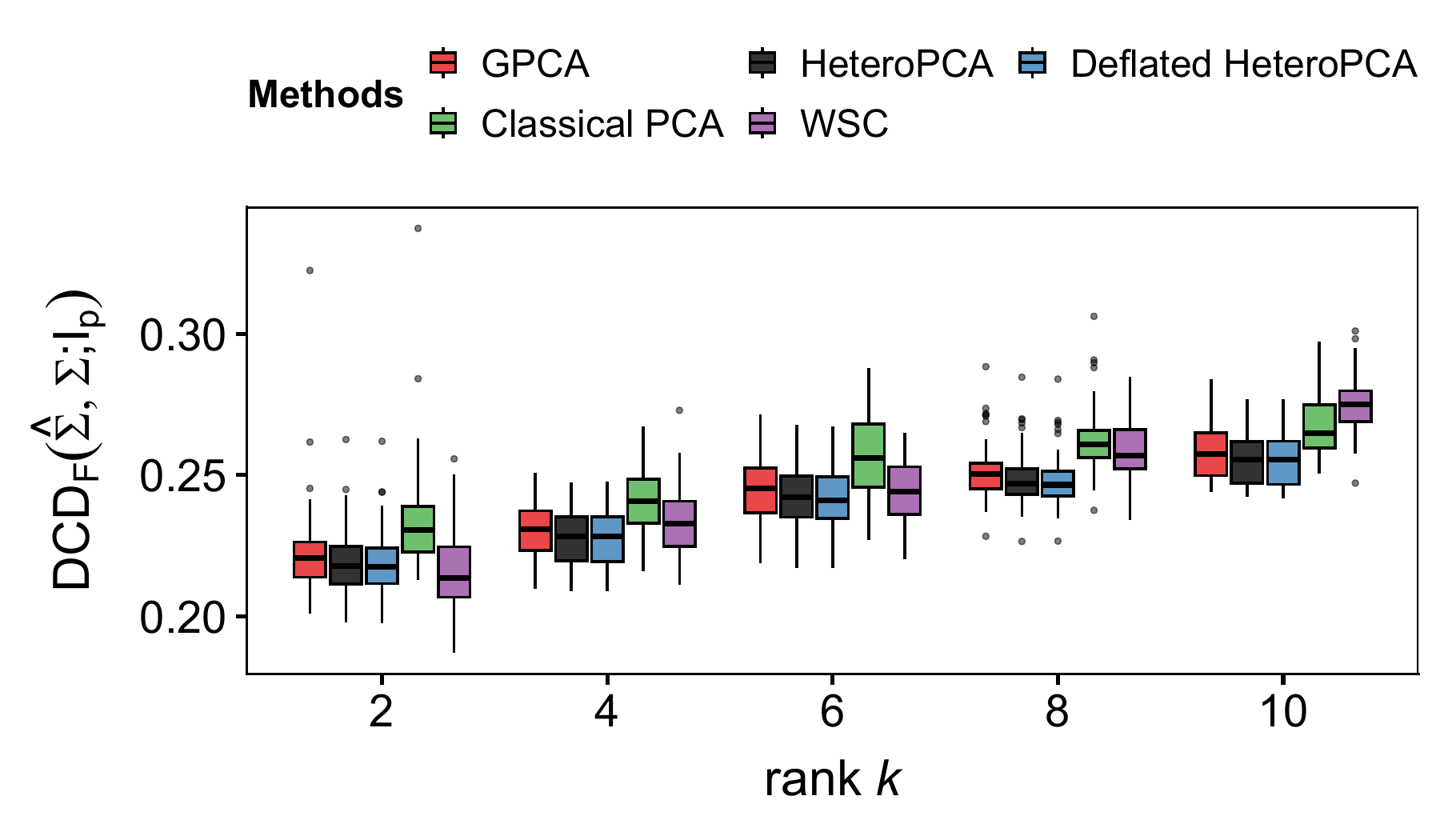}
	\end{subfigure}
	
	\caption{Effects of the rank $k$ on estimation performance under Scenario 1 with Student's $t$-distributed data. The sample size is $n=500$, the dimension is $p=200$, the nonzero signal eigenvalues are all equal to $10$, and the noise variance is $\phi^2=0.5$.}
	\label{fig:sim2_k_low}
\end{figure}
\begin{figure}[htbp]
	\centering
	\begin{subfigure}[b]{0.49\textwidth}
		\centering
		\includegraphics[width=\linewidth]{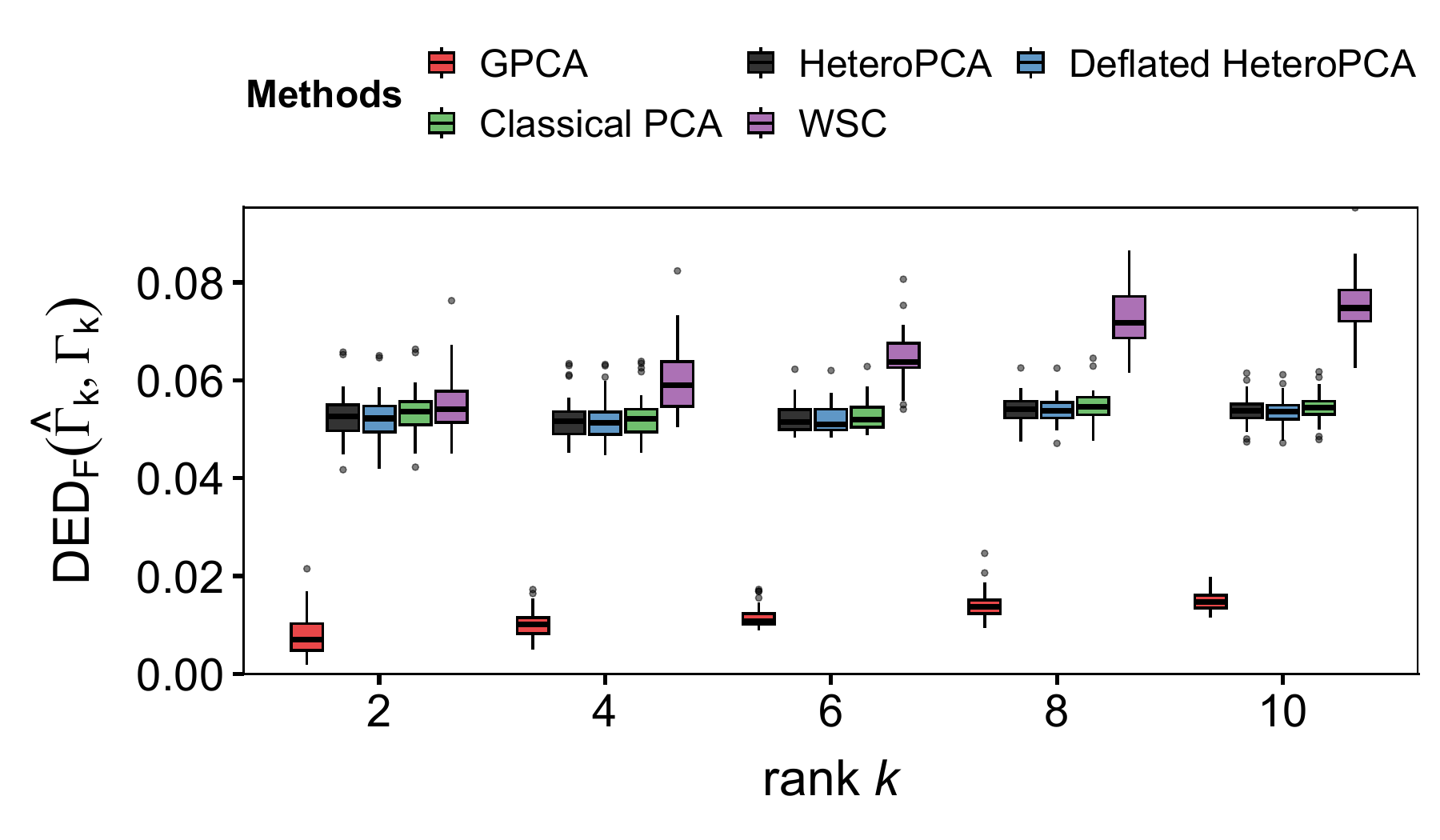}
	\end{subfigure}
	\hfill
	\begin{subfigure}[b]{0.49\textwidth}
		\centering
		\includegraphics[width=\linewidth]{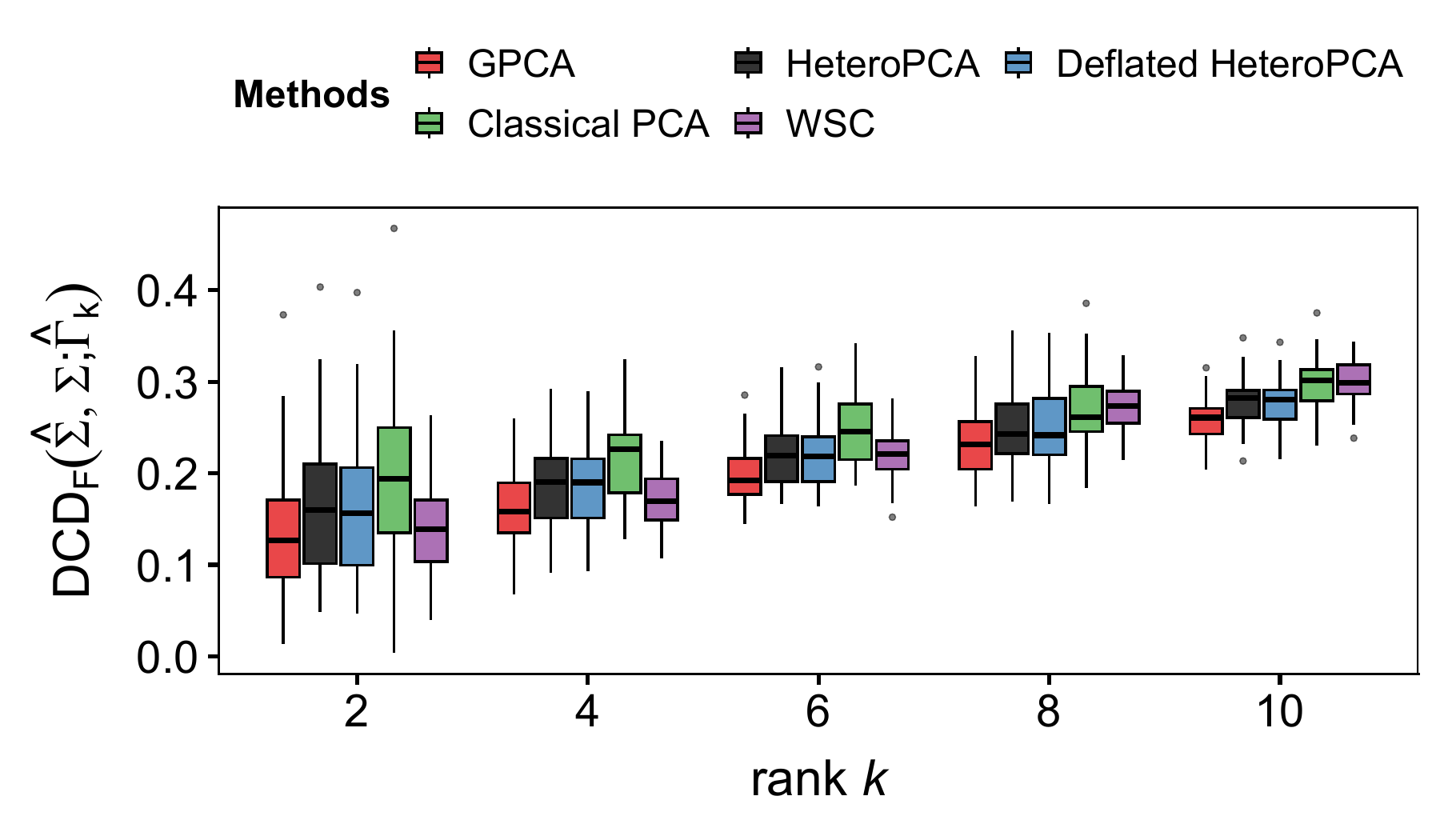}
	\end{subfigure}
	
	\begin{subfigure}[b]{0.49\textwidth}
		\centering
		\includegraphics[width=\linewidth]{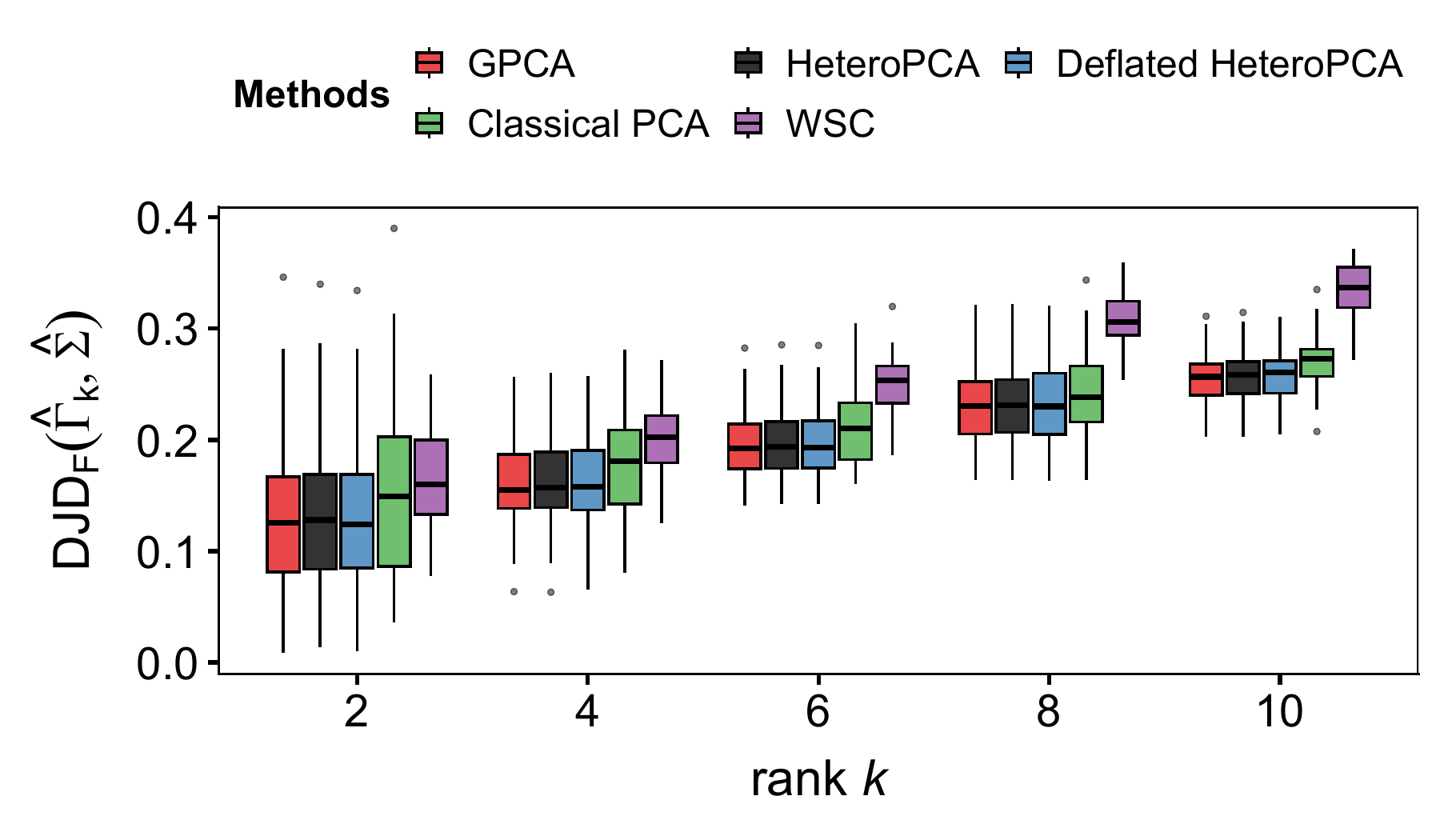}
	\end{subfigure}
	\hfill
	\begin{subfigure}[b]{0.49\textwidth}
		\centering
		\includegraphics[width=\linewidth]{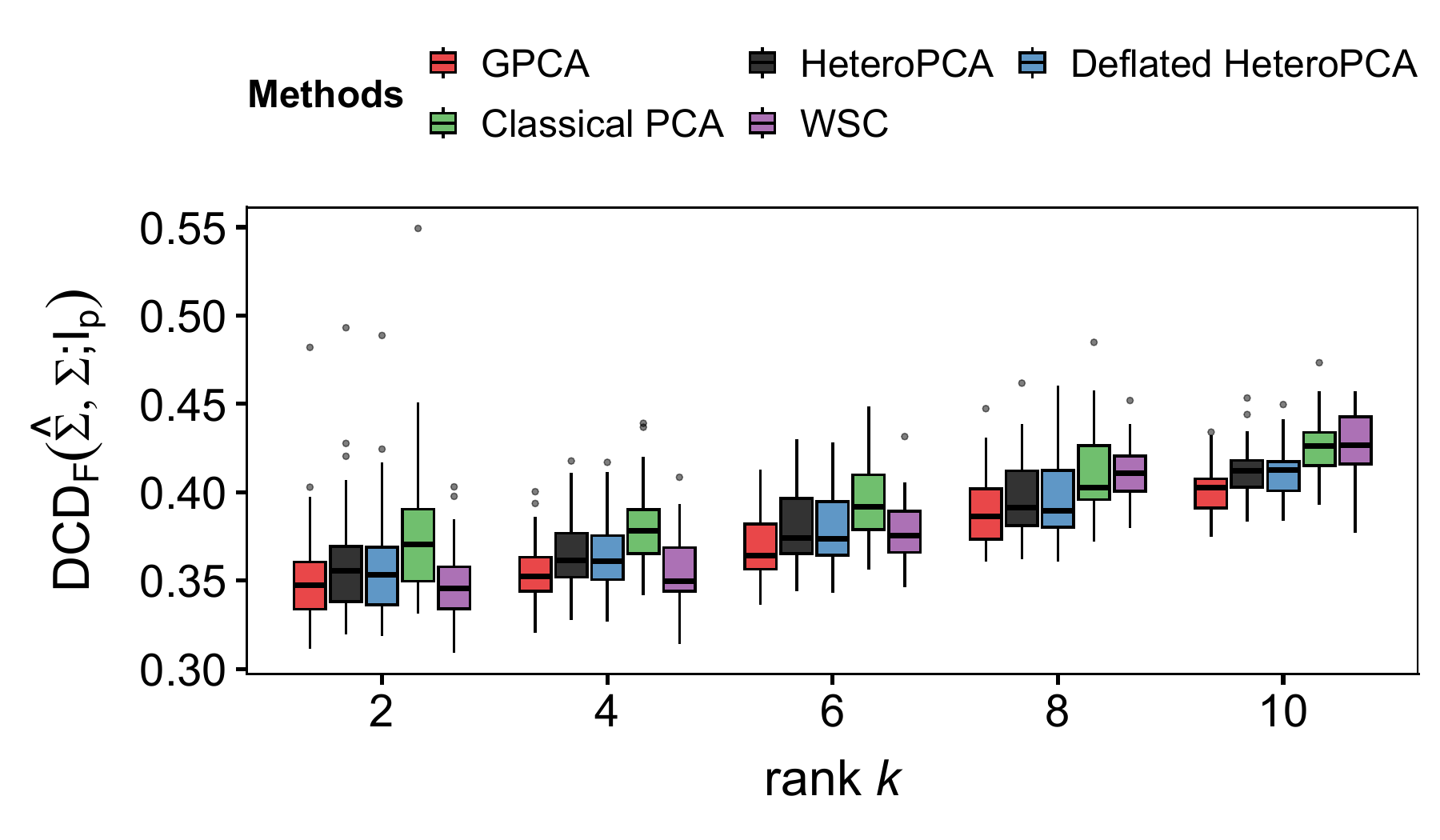}
	\end{subfigure}
	
	\caption{Effects of the rank $k$ on estimation performance under Scenario 1 with Student's $t$-distributed data. The sample size is $n=200$, the dimension is $p=200$, the nonzero signal eigenvalues are all equal to $10$, and the noise variance is $\phi^2=0.5$.}
	\label{fig:sim2_k_middle}
\end{figure}
\begin{figure}[htbp]
	\centering
	\begin{subfigure}[b]{0.49\textwidth}
		\centering
		\includegraphics[width=\linewidth]{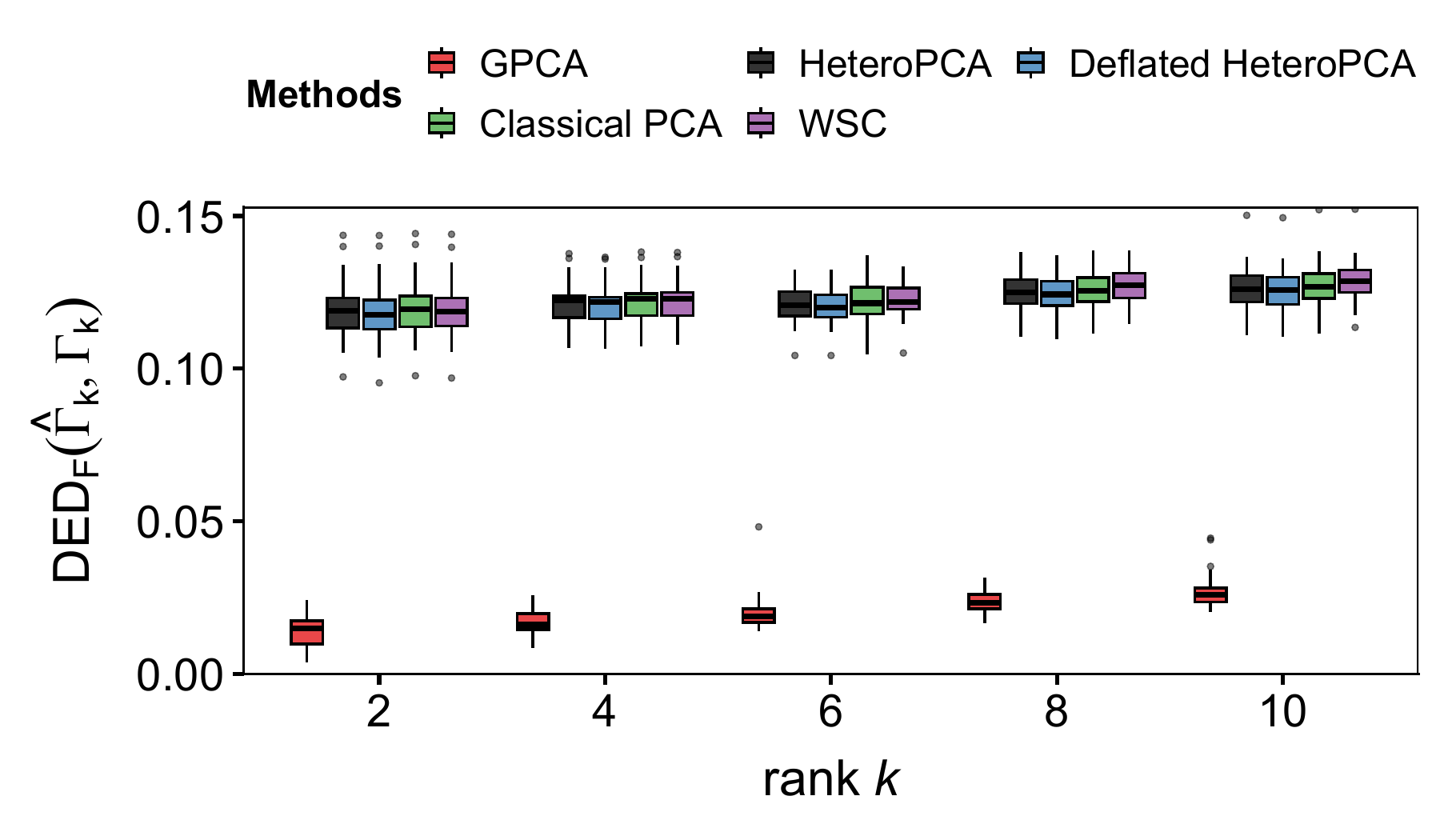}
	\end{subfigure}
	\hfill
	\begin{subfigure}[b]{0.49\textwidth}
		\centering
		\includegraphics[width=\linewidth]{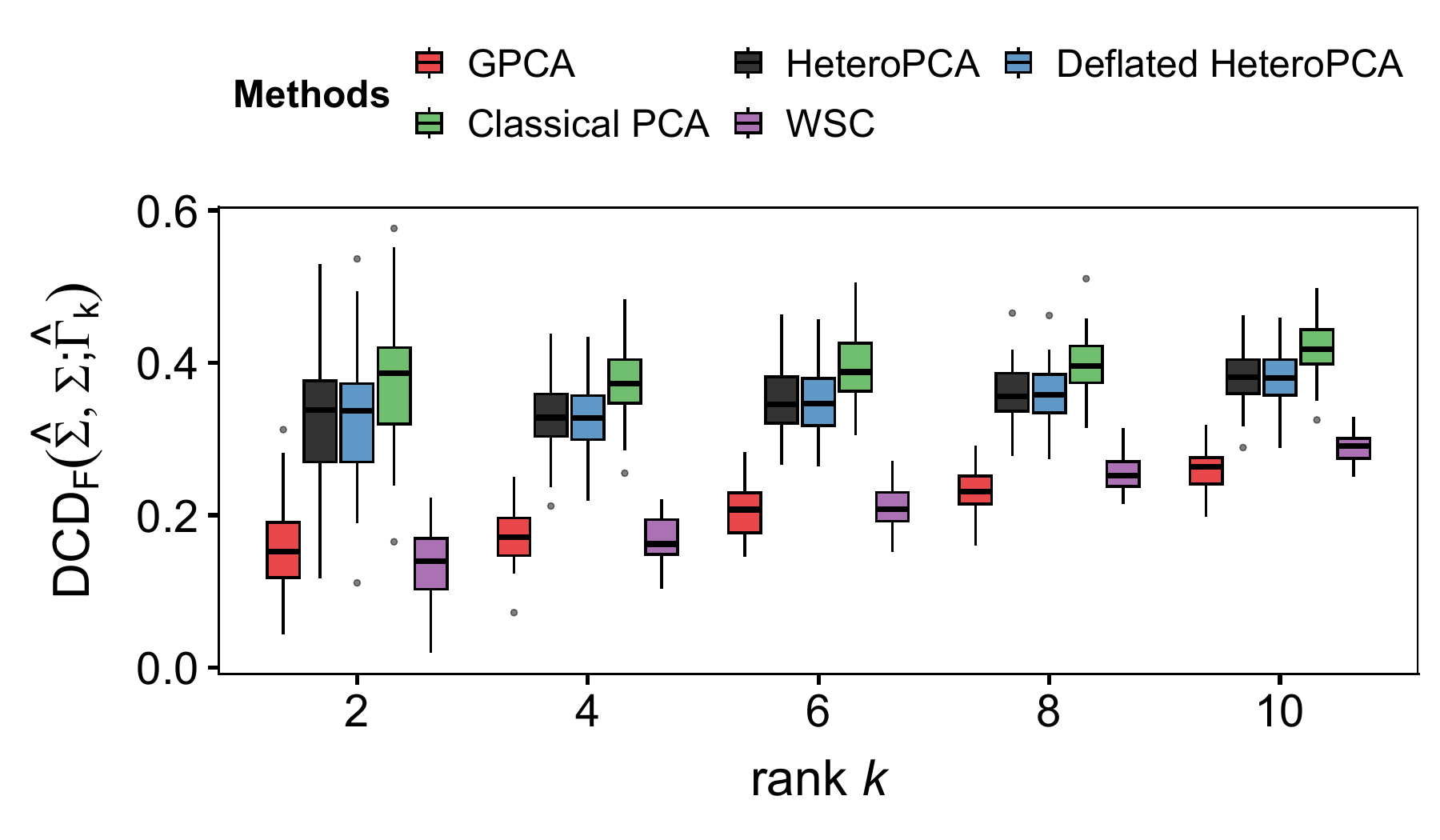}
	\end{subfigure}
	
	\begin{subfigure}[b]{0.49\textwidth}
		\centering
		\includegraphics[width=\linewidth]{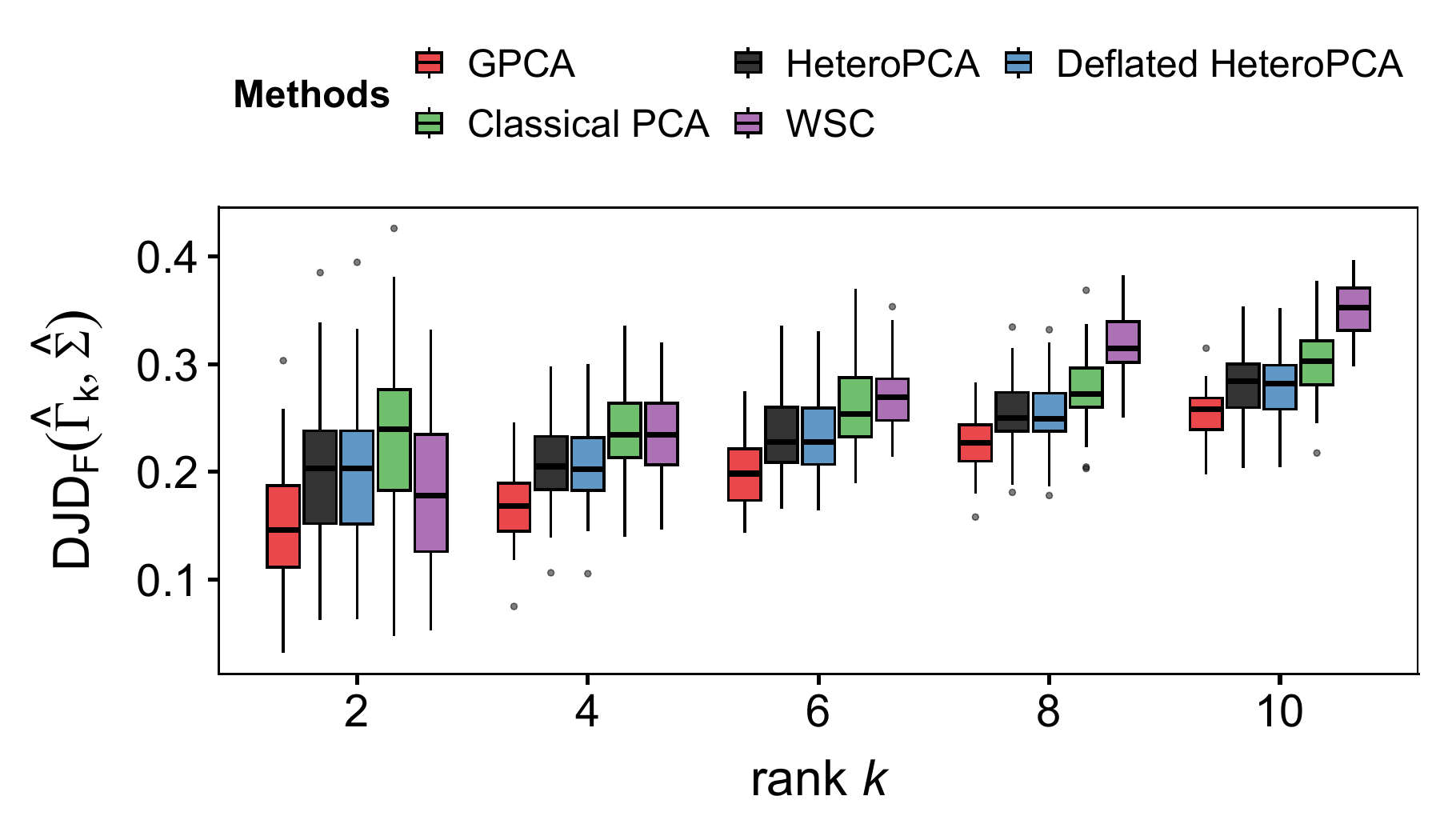}
	\end{subfigure}
	\hfill
	\begin{subfigure}[b]{0.49\textwidth}
		\centering
		\includegraphics[width=\linewidth]{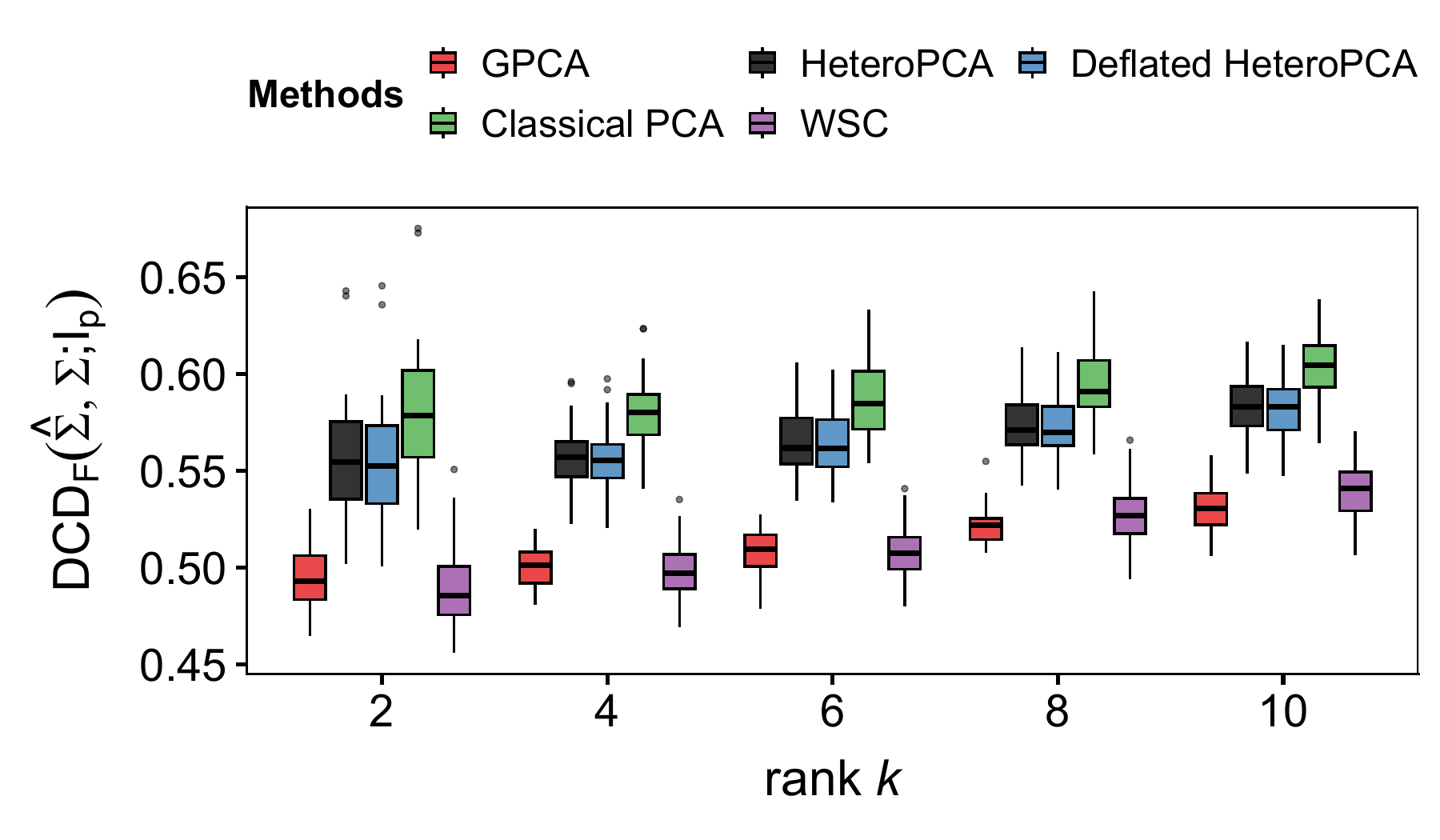}
	\end{subfigure}
	
	\caption{Effects of the rank $k$ on estimation performance under Scenario 1 with Student's $t$-distributed data. The sample size is $n=200$, the dimension is $p=500$, the nonzero signal eigenvalues are all equal to $10$, and the noise variance is $\phi^2=0.5$.}
	\label{fig:sim2_k_high}
\end{figure}

Please see Figures~\ref{fig:sim2_sample_size}--\ref{fig:sim2_k_high}.

\subsection{Simulation results for Simulation 3: Performance comparison of different methods under heteroskedastic noise with Gaussian-distributed data}
\label{subsec:add_sim3_heteroskedasticity}

\leavevmode\par
\begin{figure}[htbp]
	\centering
	\begin{subfigure}[b]{0.49\textwidth}
		\centering
		\includegraphics[width=\linewidth]{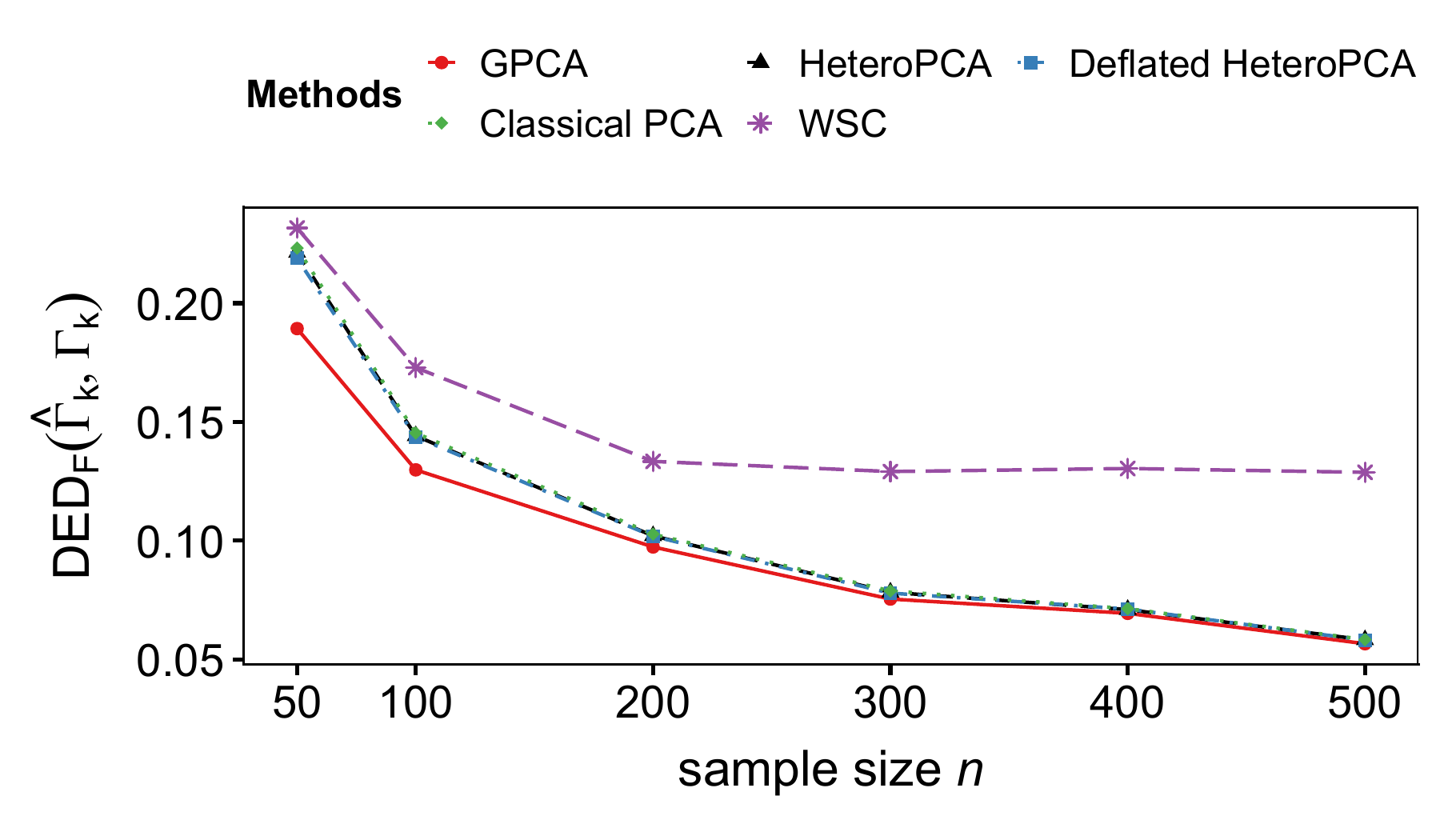}
	\end{subfigure}
	\hfill
	\begin{subfigure}[b]{0.49\textwidth}
		\centering
		\includegraphics[width=\linewidth]{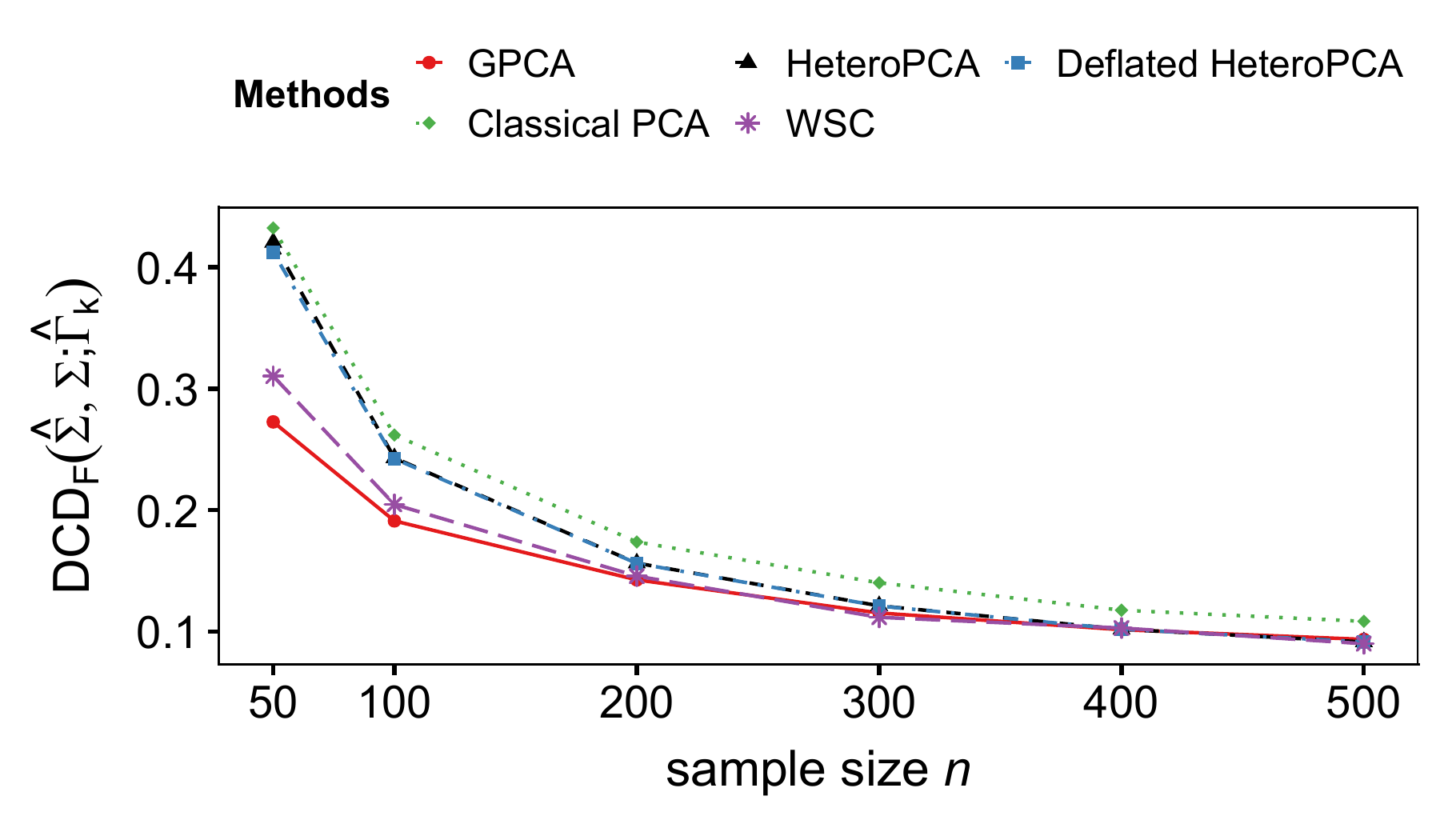}
	\end{subfigure}
	
	\begin{subfigure}[b]{0.49\textwidth}
		\centering
		\includegraphics[width=\linewidth]{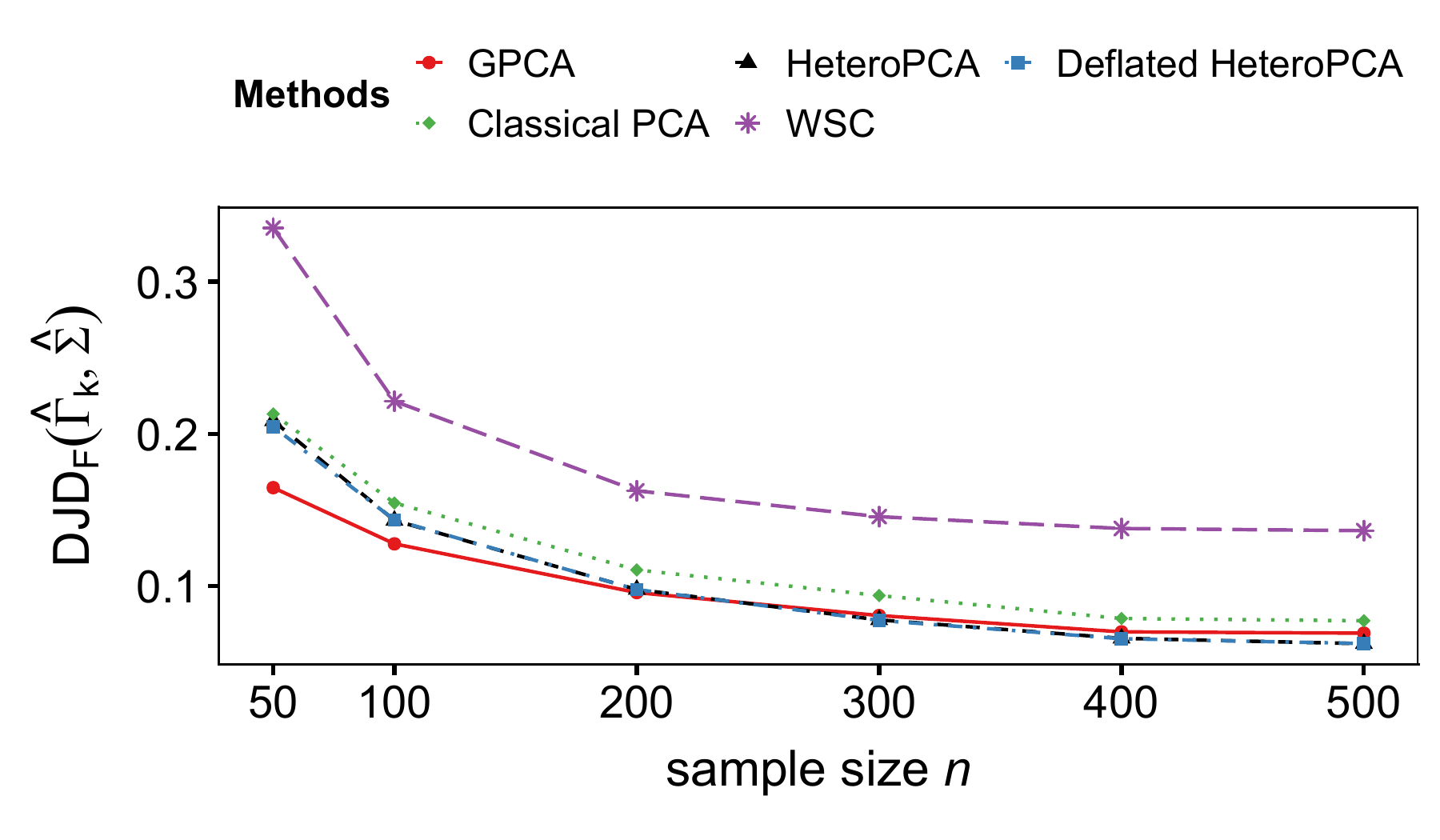}
	\end{subfigure}
	\hfill
	\begin{subfigure}[b]{0.49\textwidth}
		\centering
		\includegraphics[width=\linewidth]{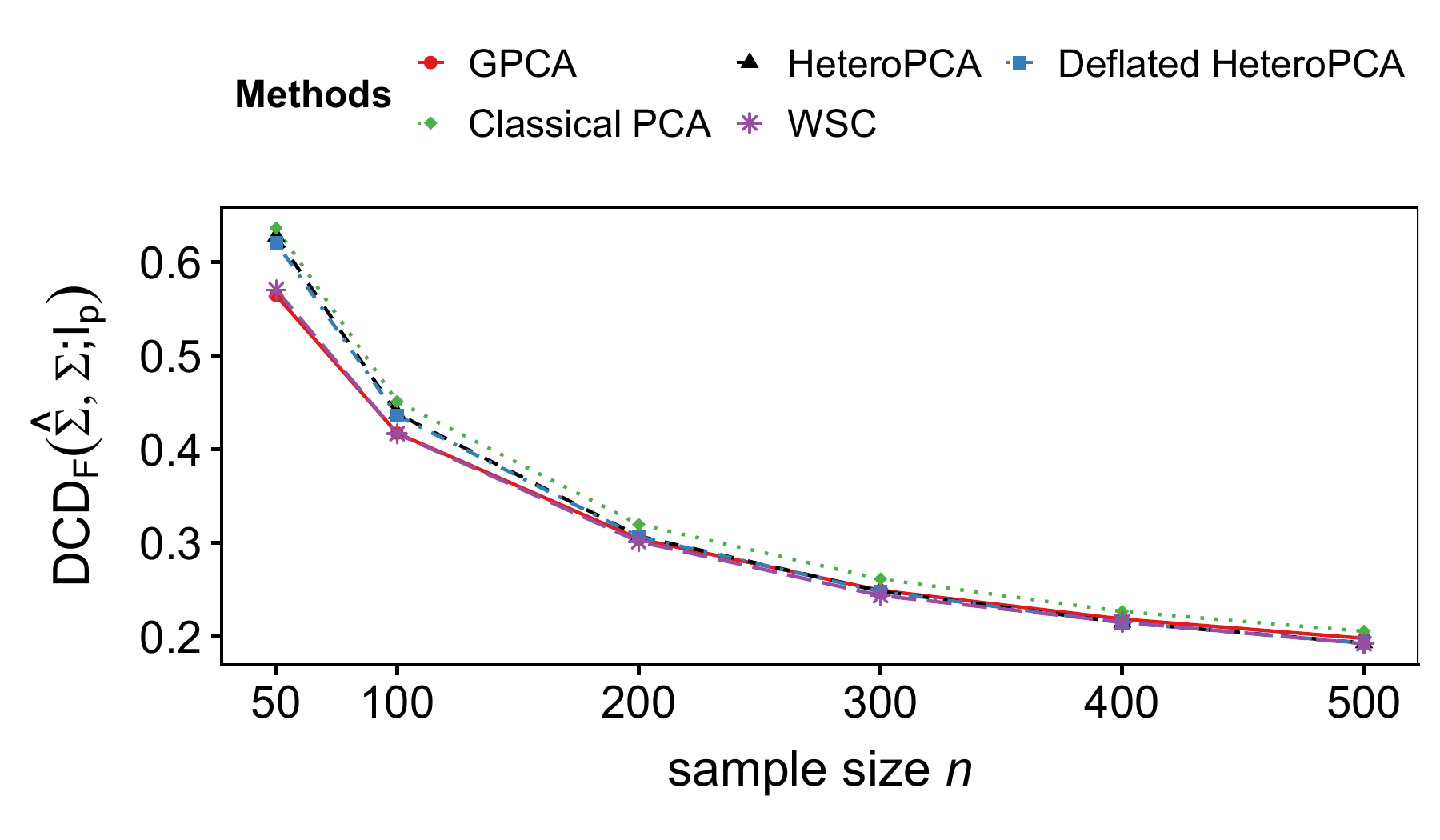}
	\end{subfigure}
	
	\caption{Effects of the sample size $n$ on estimation performance under Scenario 2 with Gaussian-distributed data. The dimension is $p=200$, the nonzero signal eigenvalues are $(9,6,5)$, and the rank is $k=3$.}
	\label{fig:sim3_sample_size}
\end{figure}
\begin{figure}[htbp]
	\centering
	\begin{subfigure}[b]{0.49\textwidth}
		\centering
		\includegraphics[width=\linewidth]{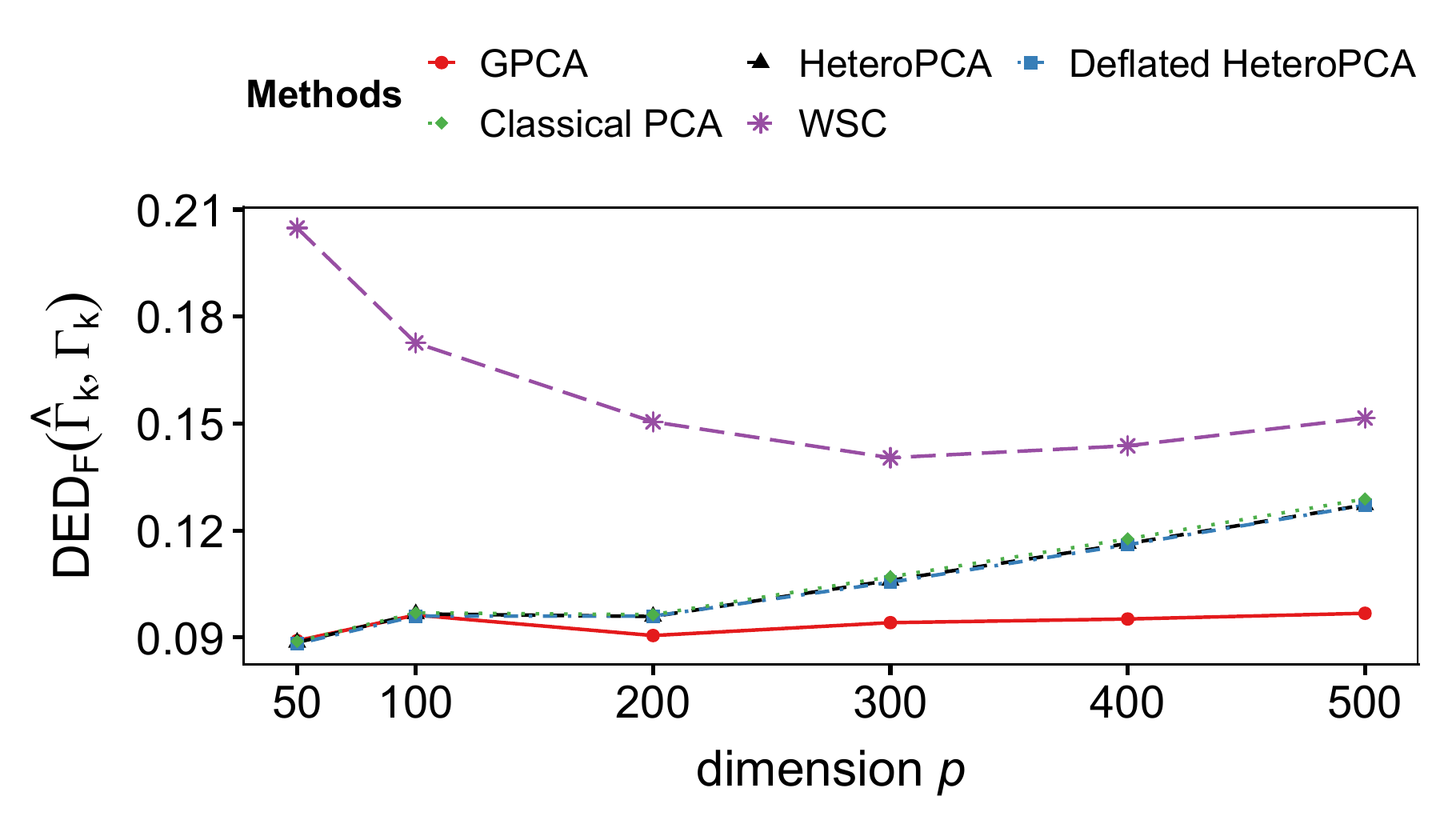}
	\end{subfigure}
	\hfill
	\begin{subfigure}[b]{0.49\textwidth}
		\centering
		\includegraphics[width=\linewidth]{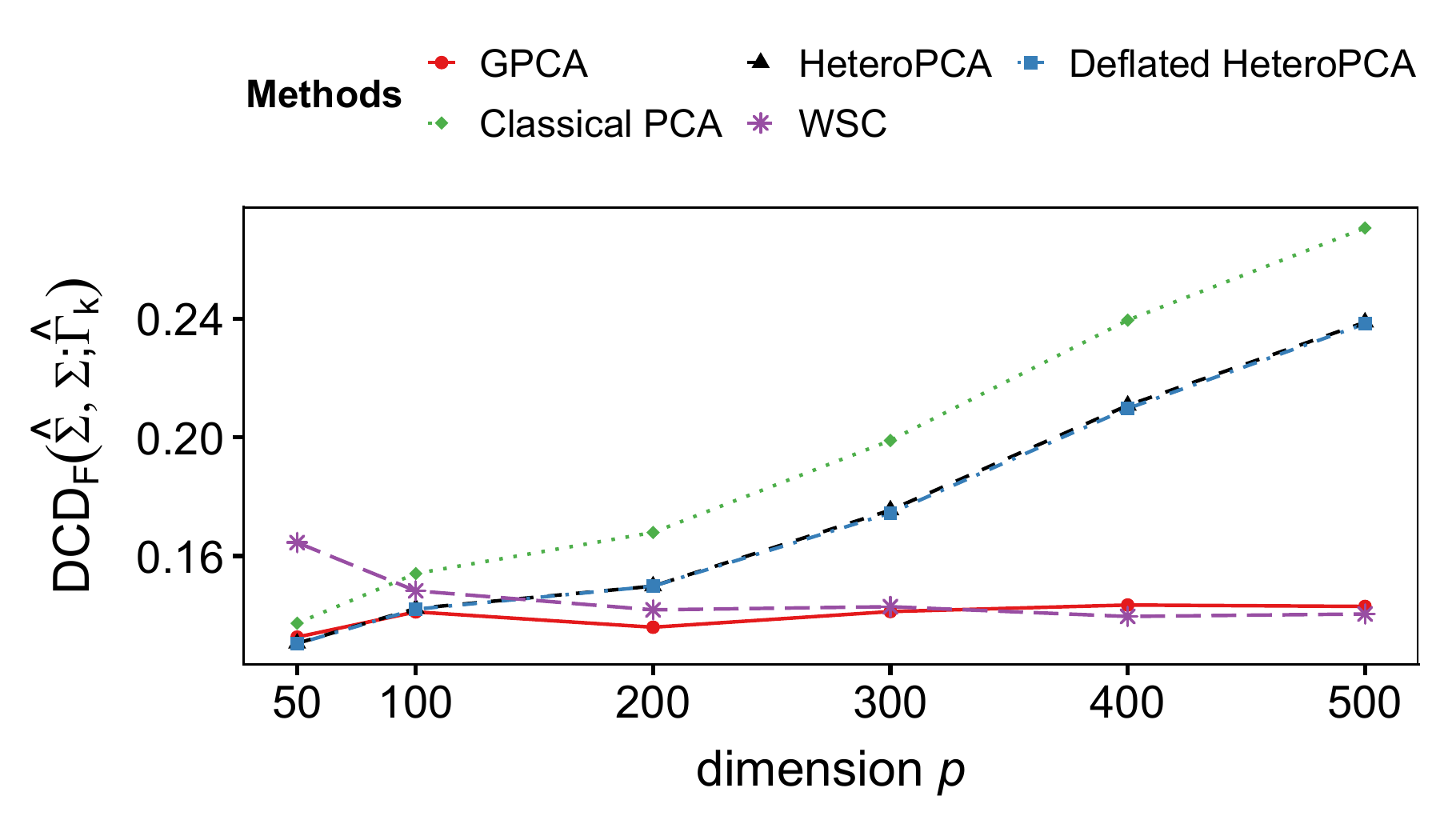}
	\end{subfigure}

	\begin{subfigure}[b]{0.49\textwidth}
		\centering
		\includegraphics[width=\linewidth]{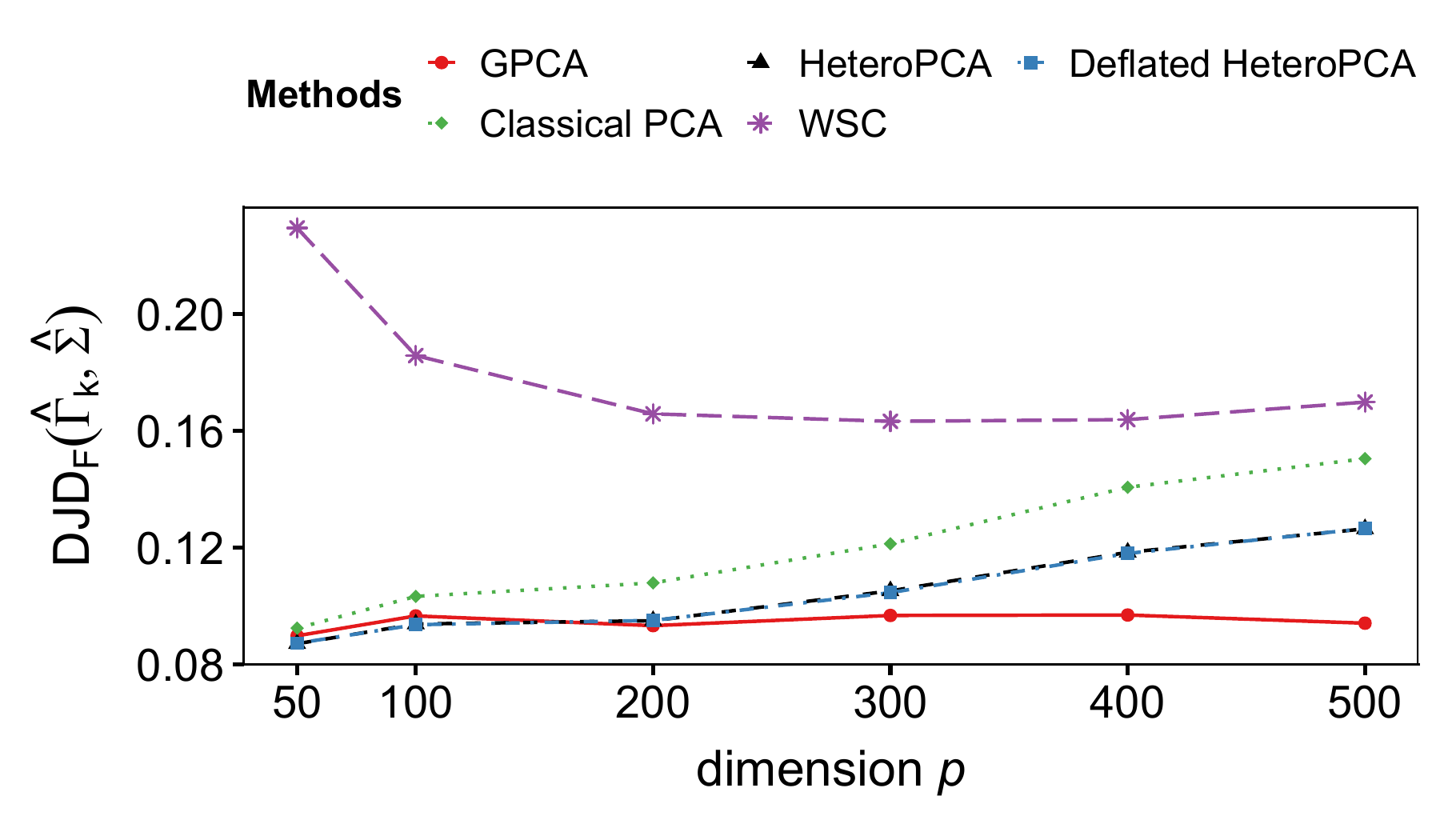}
	\end{subfigure}
	\hfill
	\begin{subfigure}[b]{0.49\textwidth}
		\centering
		\includegraphics[width=\linewidth]{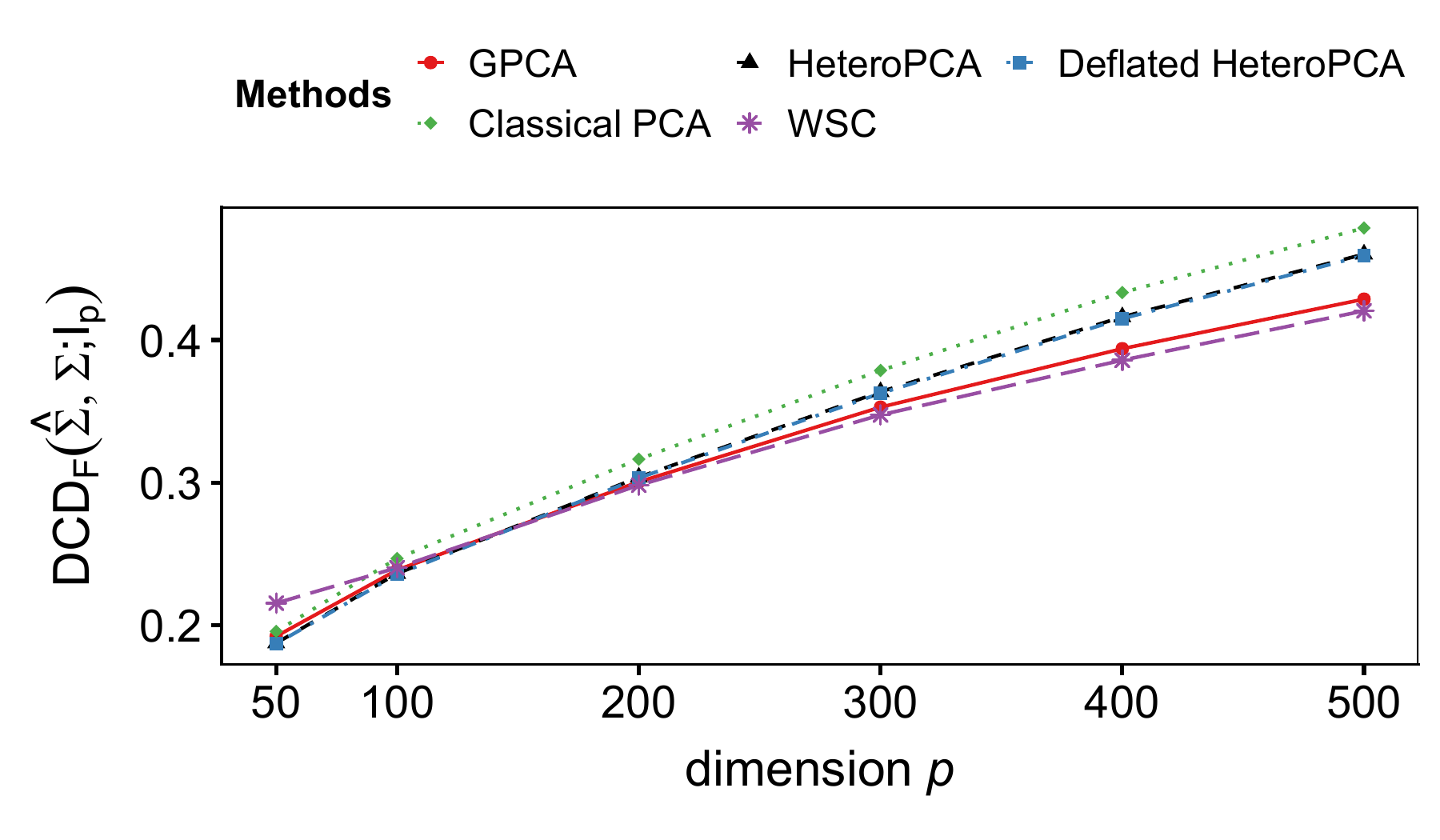}
	\end{subfigure}
	
	\caption{Effects of the dimension $p$ on estimation performance under Scenario 2 with Gaussian-distributed data. The sample size is $n=200$, the nonzero signal eigenvalues are $(9,6,5)$, and the rank is $k=3$.}
	\label{fig:sim3_dimension}
\end{figure}
\begin{figure}[htbp]
	\centering
	\begin{subfigure}[b]{0.49\textwidth}
		\centering
		\includegraphics[width=\linewidth]{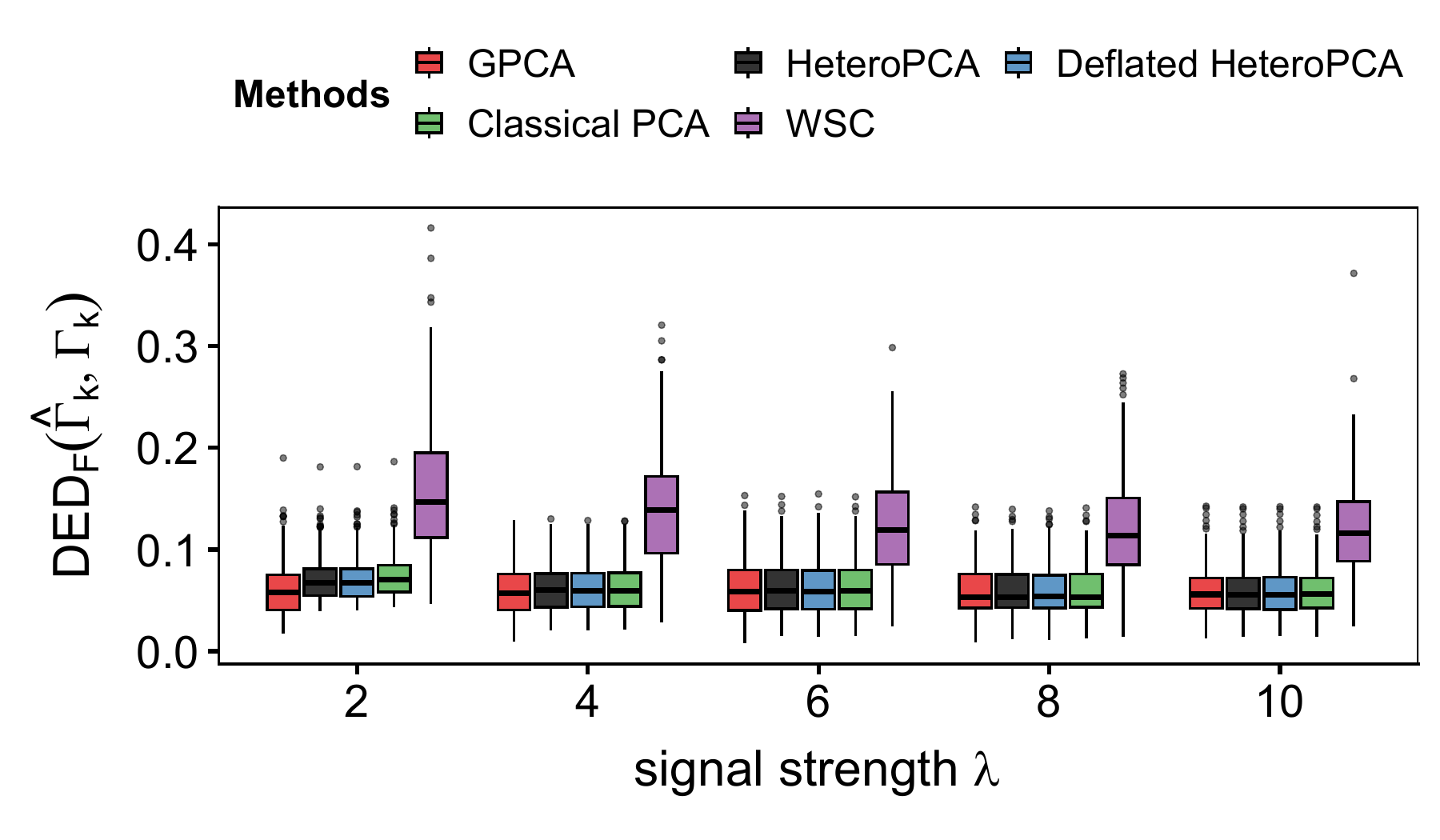}
	\end{subfigure}
	\hfill
	\begin{subfigure}[b]{0.49\textwidth}
		\centering
		\includegraphics[width=\linewidth]{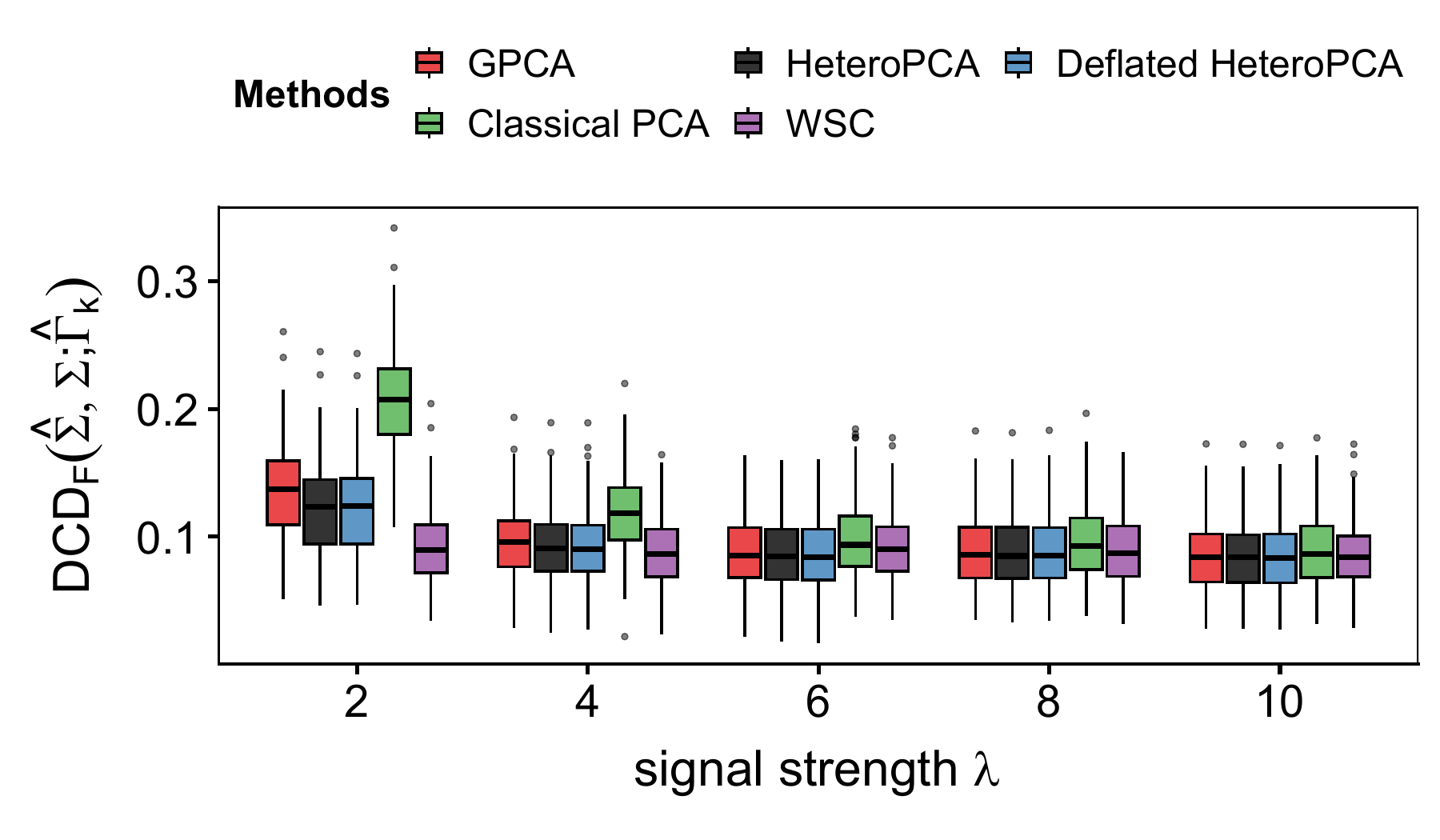}
	\end{subfigure}

	\begin{subfigure}[b]{0.49\textwidth}
		\centering
		\includegraphics[width=\linewidth]{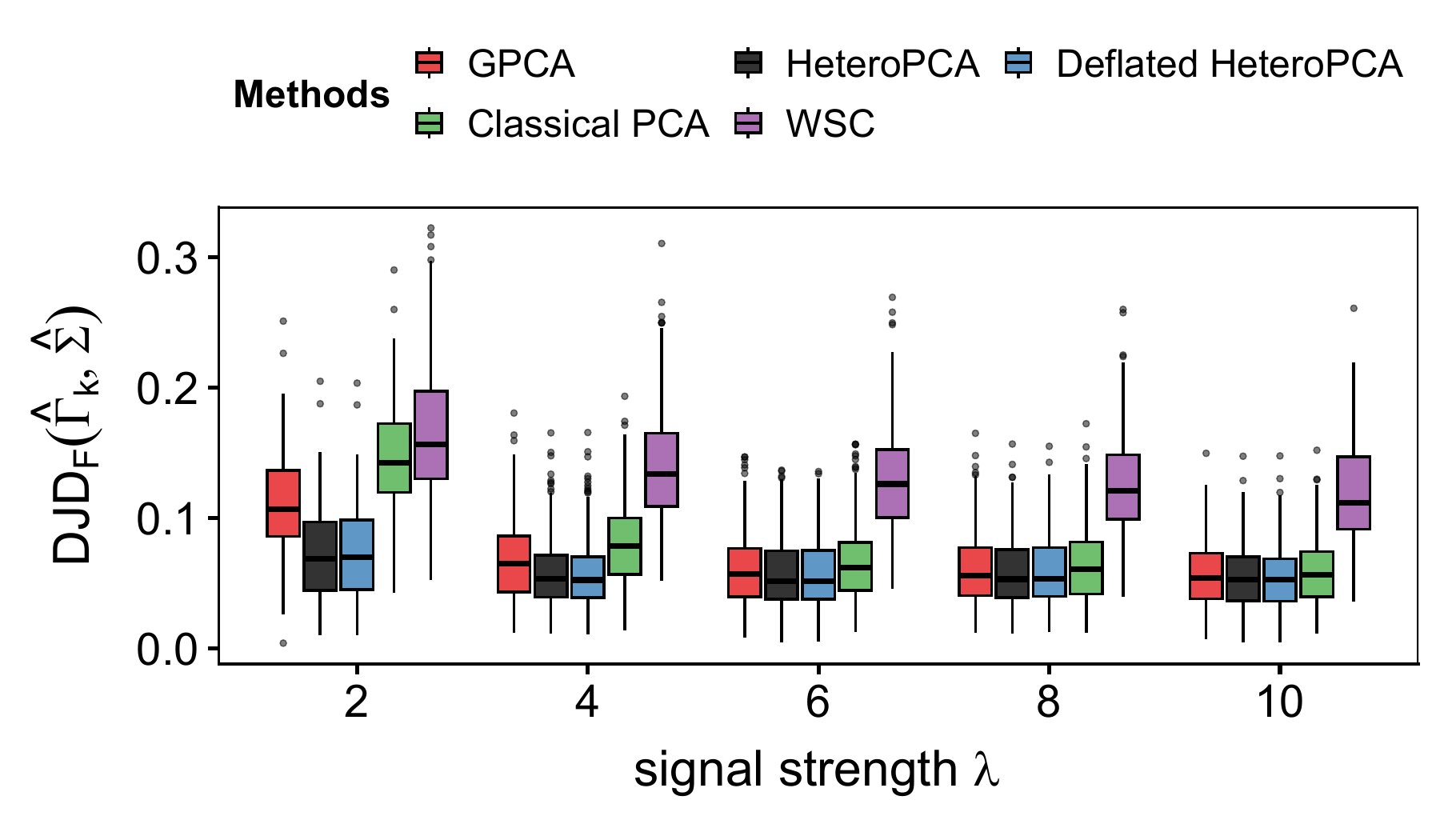}
	\end{subfigure}
	\hfill
	\begin{subfigure}[b]{0.49\textwidth}
		\centering
		\includegraphics[width=\linewidth]{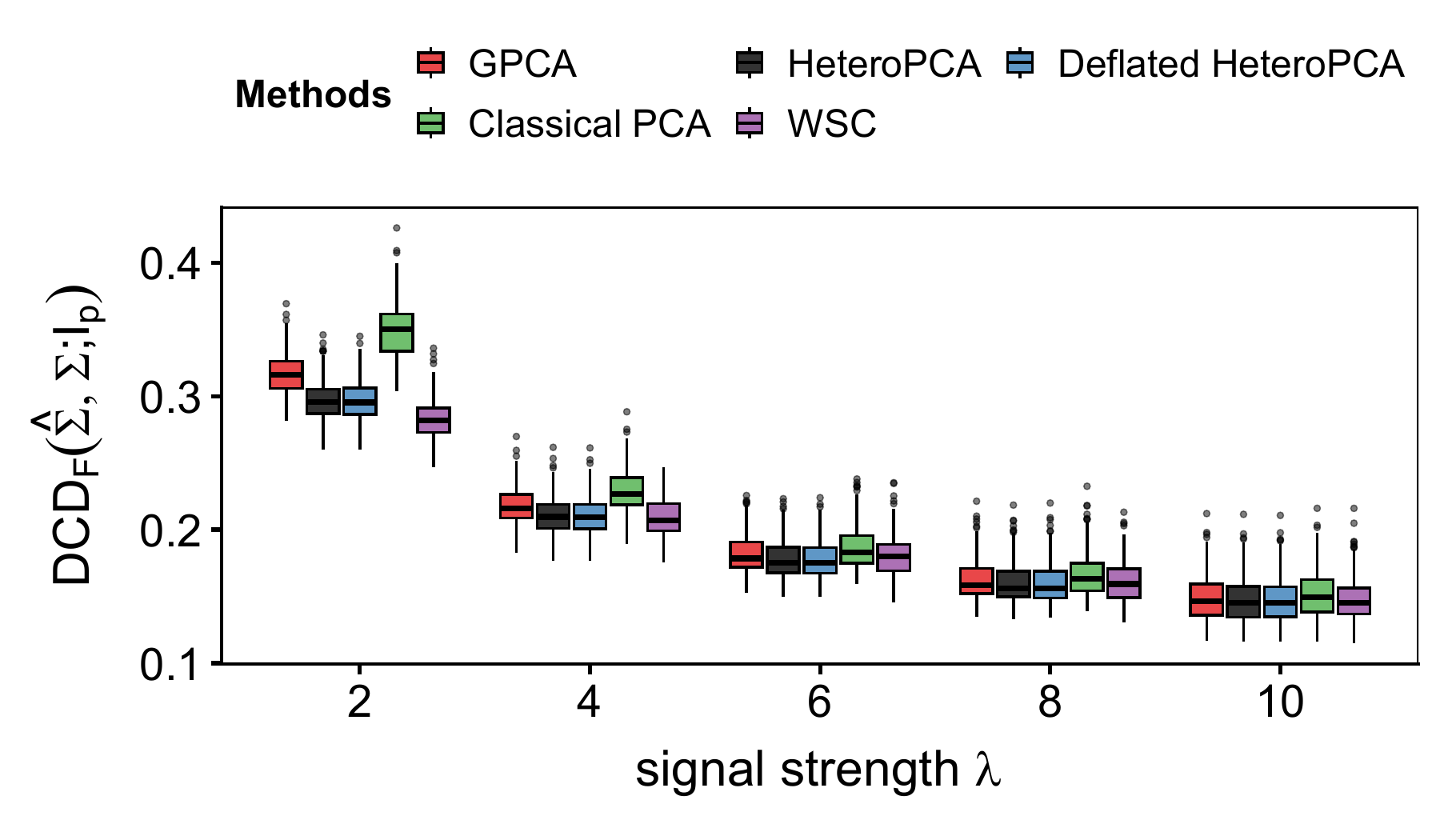}
	\end{subfigure}
	
	\caption{Effects of the signal strength $\lambda$ on estimation performance under Scenario 2 with Gaussian-distributed data. The sample size is $n=500$, the dimension is $p=200$, the nonzero signal eigenvalues are \((1.8\lambda,1.2\lambda,\lambda)\), and the rank is $k=3$.}
	\label{fig:sim3_lambda_low}
\end{figure}
\begin{figure}[htbp]
	\centering
	\begin{subfigure}[b]{0.49\textwidth}
		\centering
		\includegraphics[width=\linewidth]{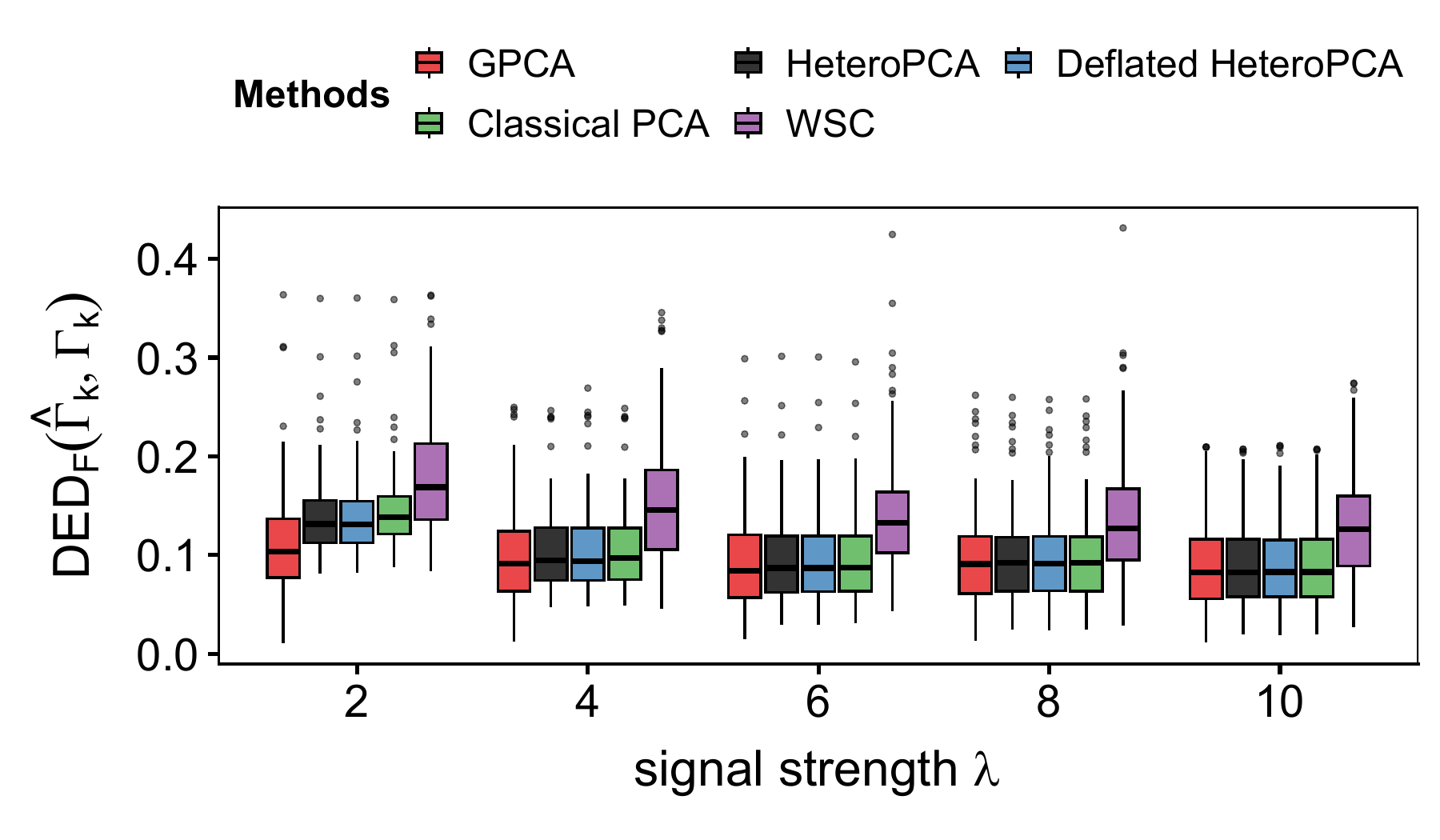}
	\end{subfigure}
	\hfill
	\begin{subfigure}[b]{0.49\textwidth}
		\centering
		\includegraphics[width=\linewidth]{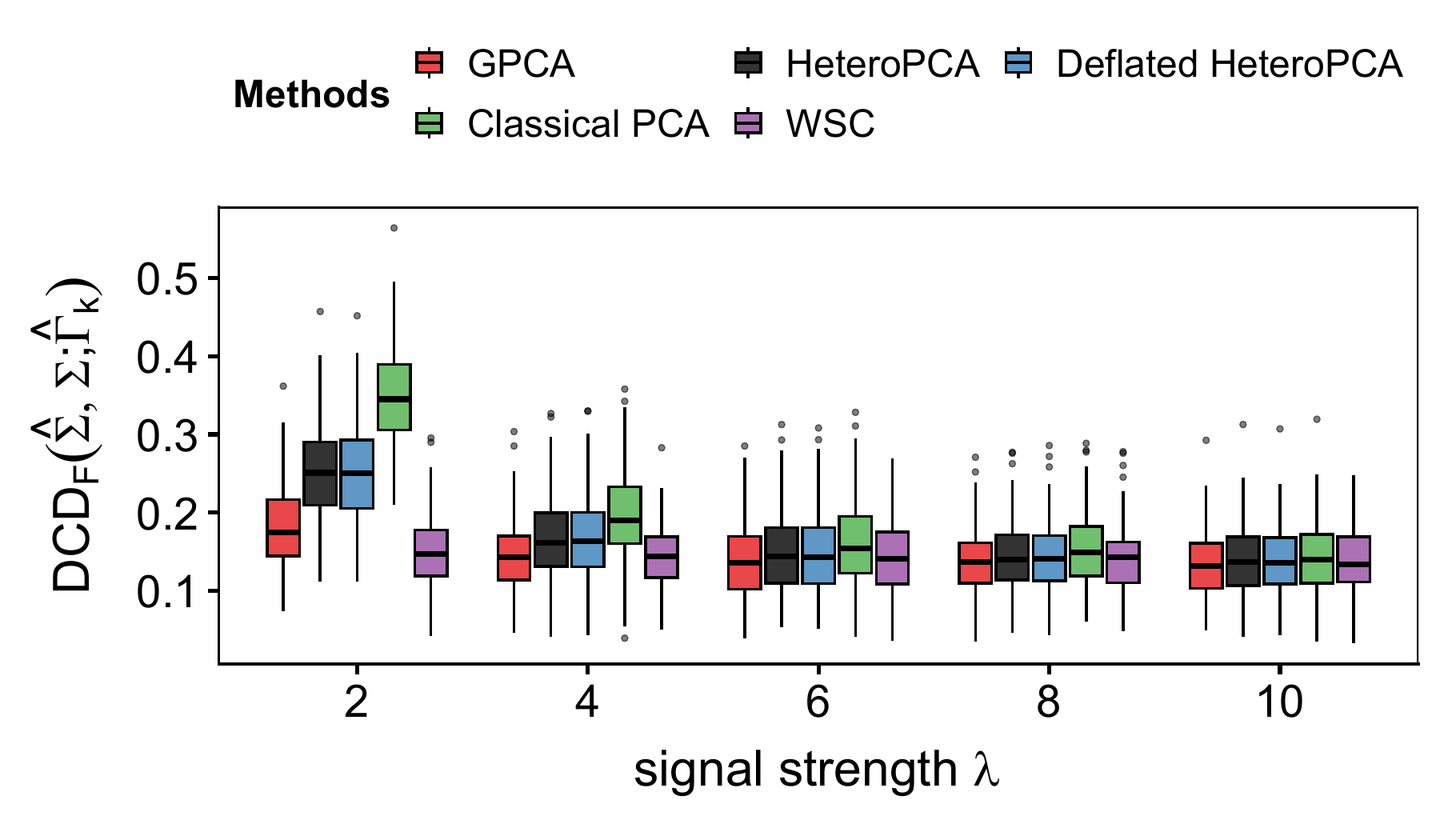}
	\end{subfigure}

	\begin{subfigure}[b]{0.49\textwidth}
		\centering
		\includegraphics[width=\linewidth]{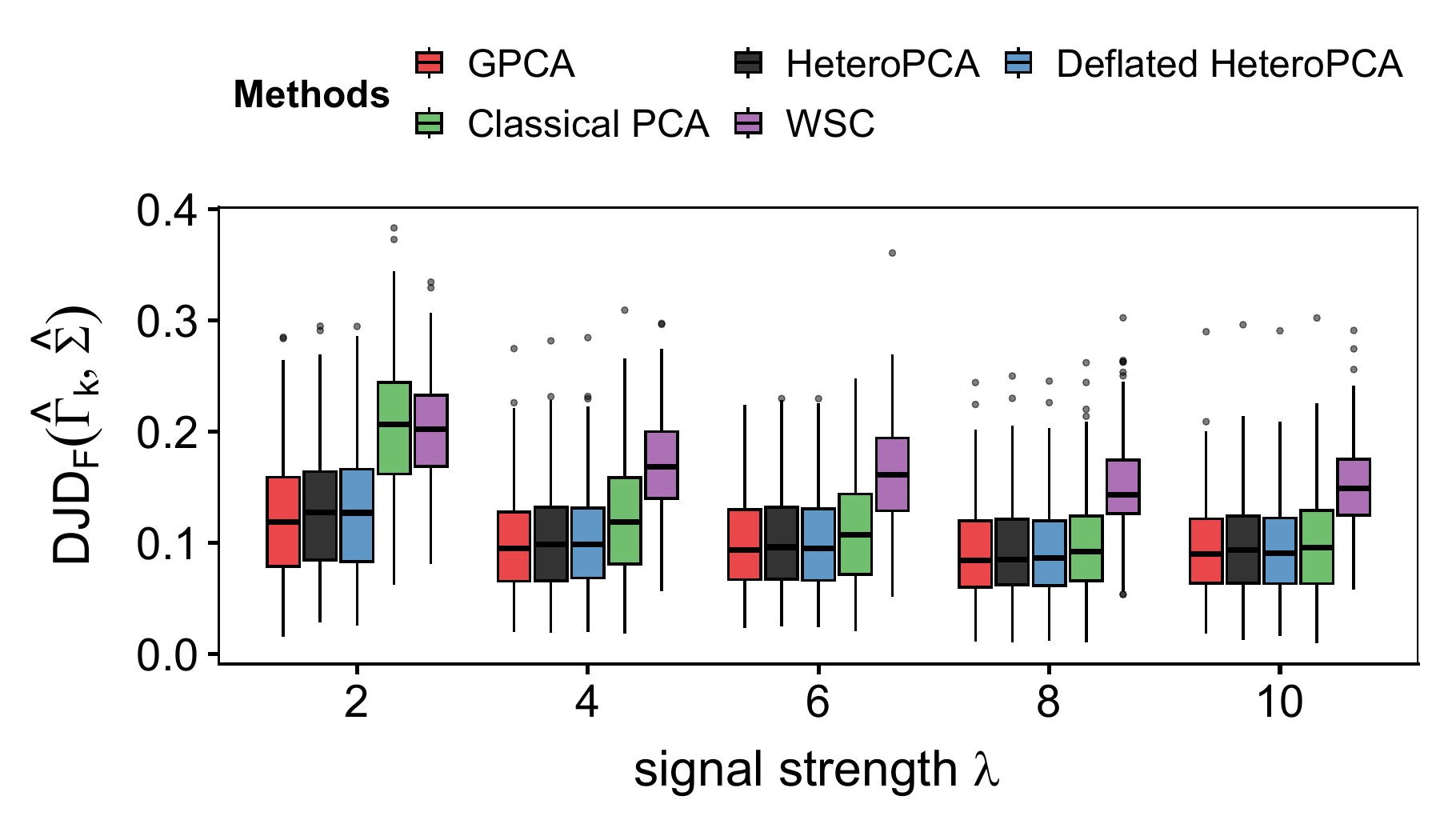}
	\end{subfigure}
	\hfill
	\begin{subfigure}[b]{0.49\textwidth}
		\centering
		\includegraphics[width=\linewidth]{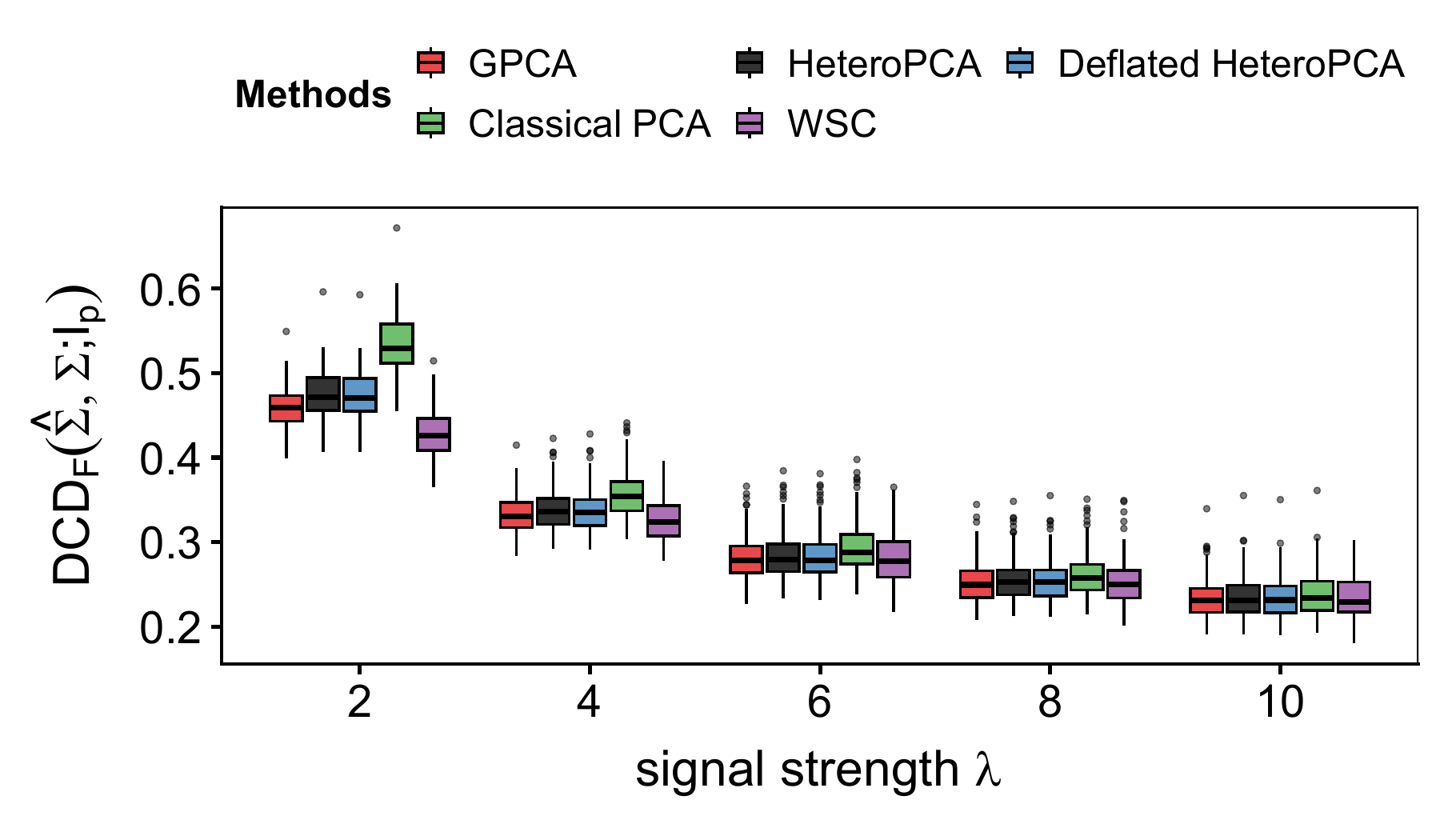}
	\end{subfigure}
	
	\caption{Effects of the signal strength $\lambda$ on estimation performance under Scenario 2 with Gaussian-distributed data. The sample size is $n=200$, the dimension is $p=200$, the nonzero signal eigenvalues are \((1.8\lambda,1.2\lambda,\lambda)\), and the rank is $k=3$.}
	\label{fig:sim3_lambda_middle}
\end{figure}
\begin{figure}[htbp]
	\centering
	\begin{subfigure}[b]{0.49\textwidth}
		\centering
		\includegraphics[width=\linewidth]{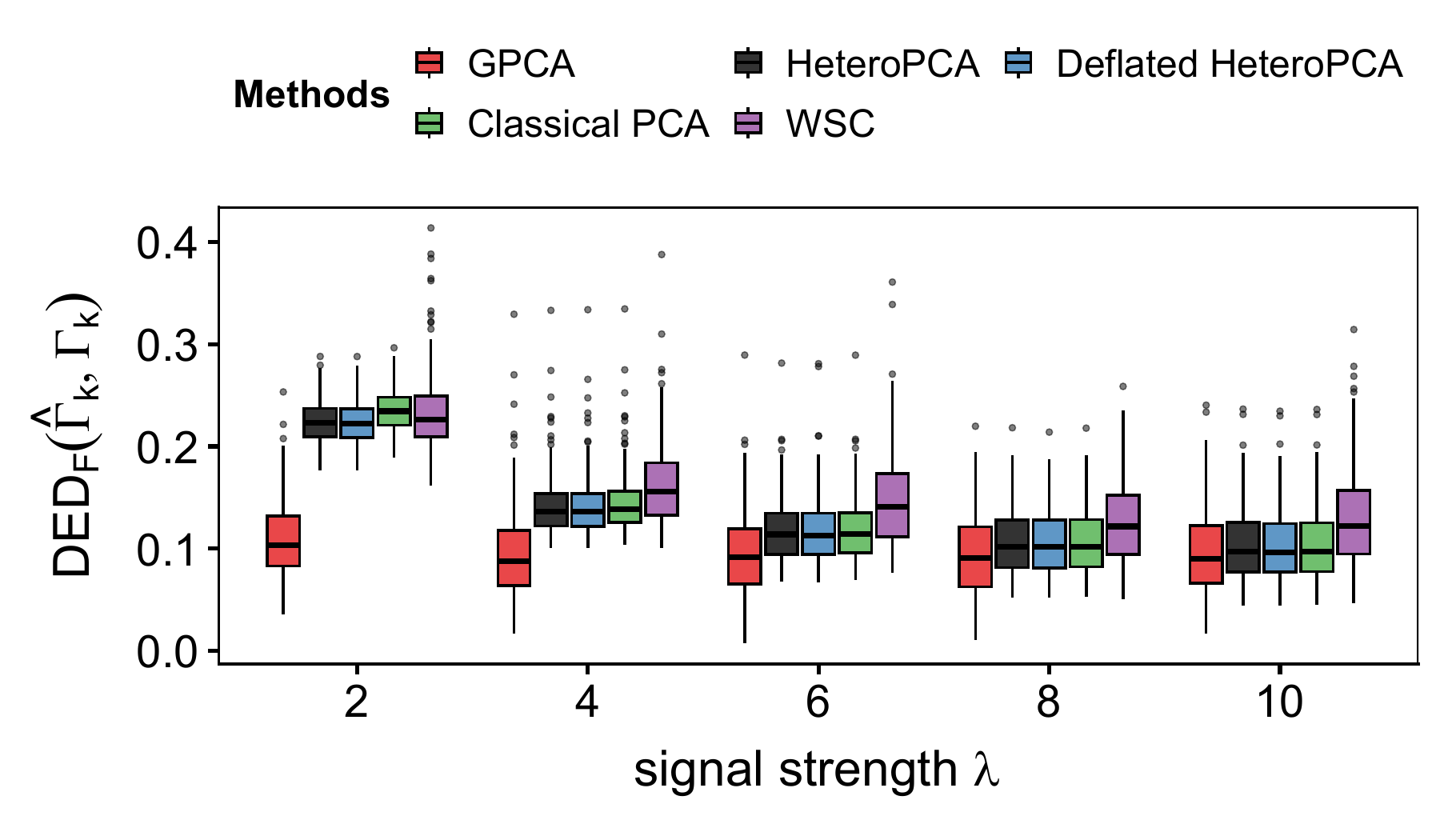}
	\end{subfigure}
	\hfill
	\begin{subfigure}[b]{0.49\textwidth}
		\centering
		\includegraphics[width=\linewidth]{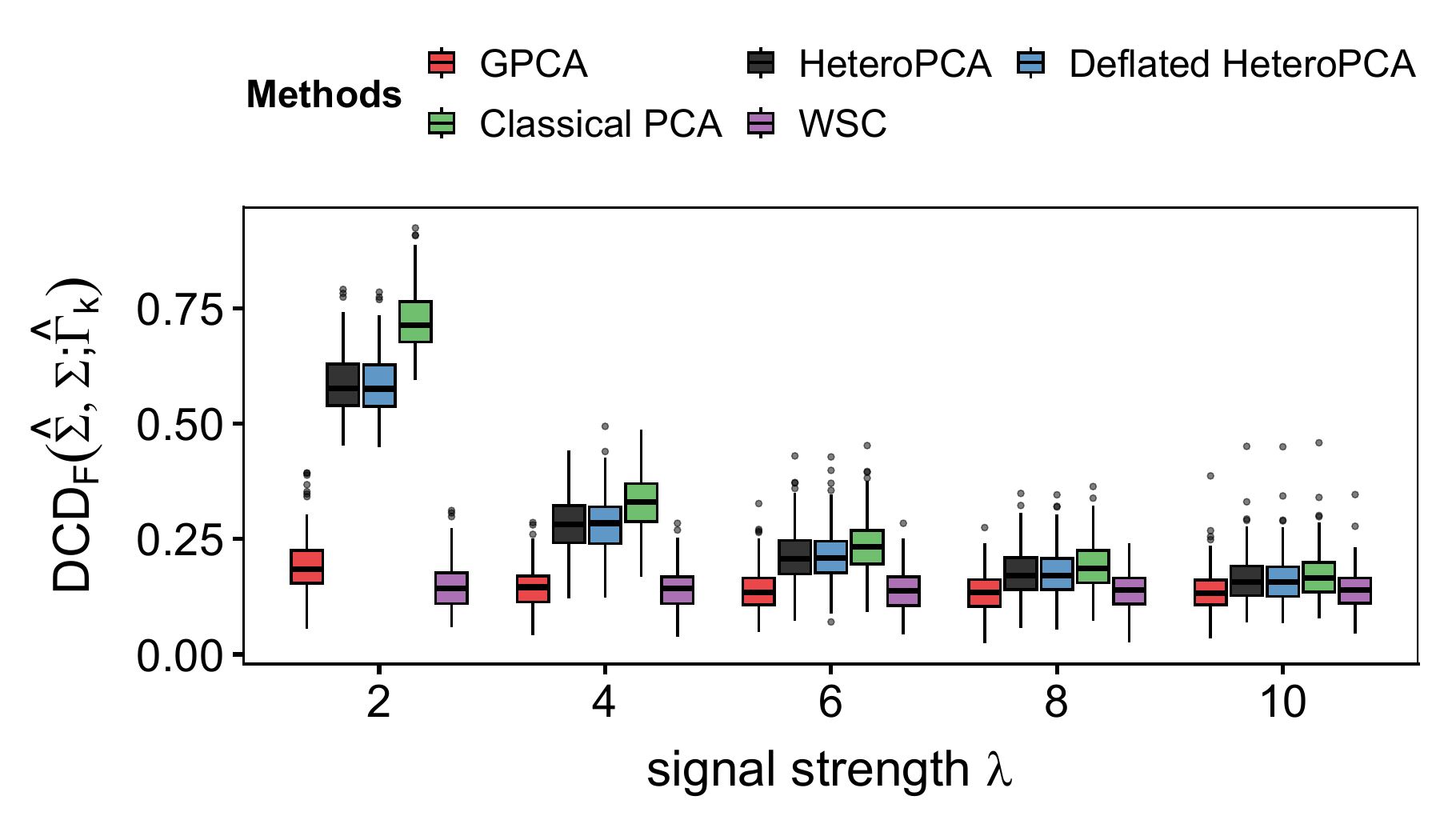}
	\end{subfigure}

	\begin{subfigure}[b]{0.49\textwidth}
		\centering
		\includegraphics[width=\linewidth]{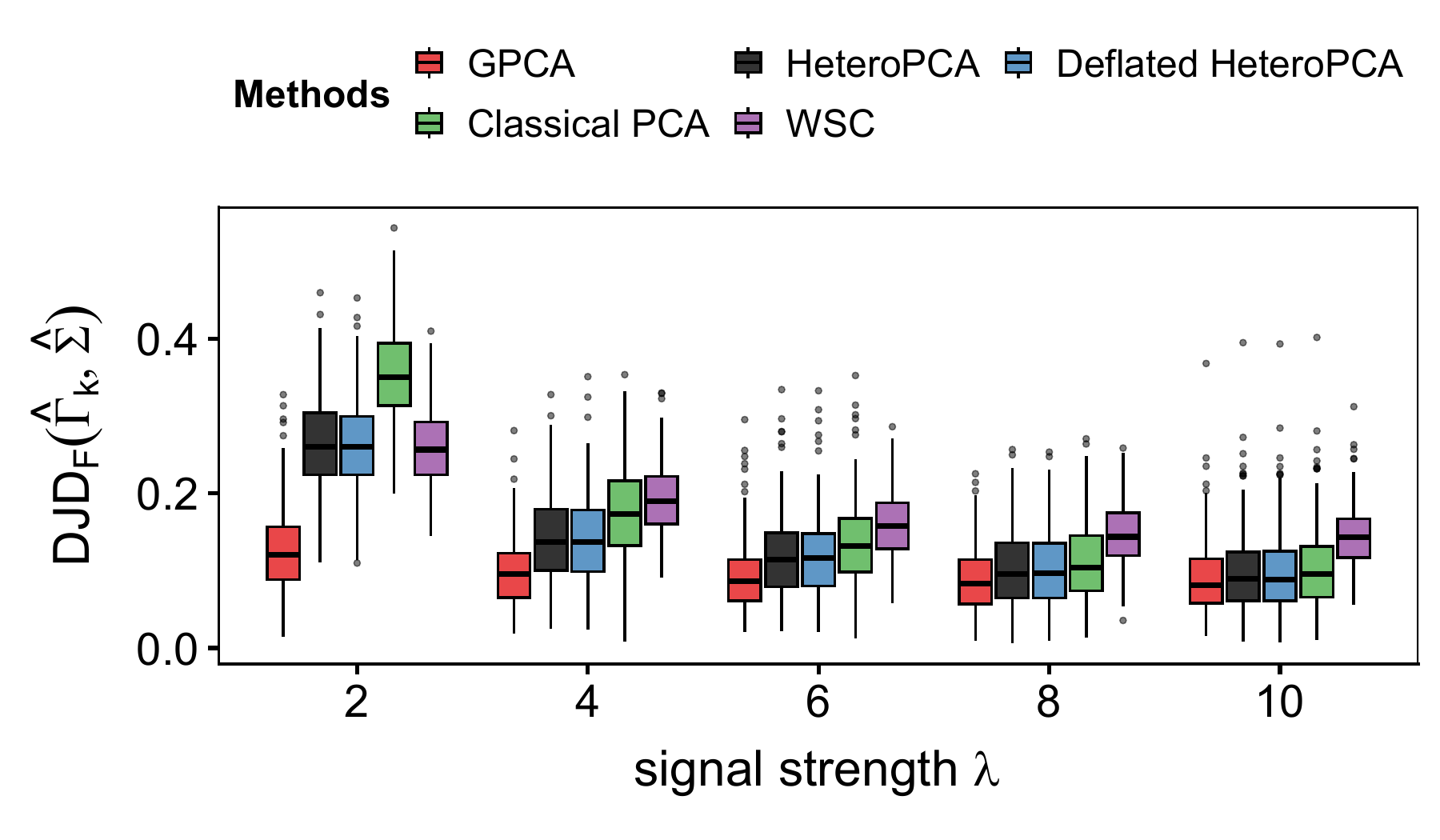}
	\end{subfigure}
	\hfill
	\begin{subfigure}[b]{0.49\textwidth}
		\centering
		\includegraphics[width=\linewidth]{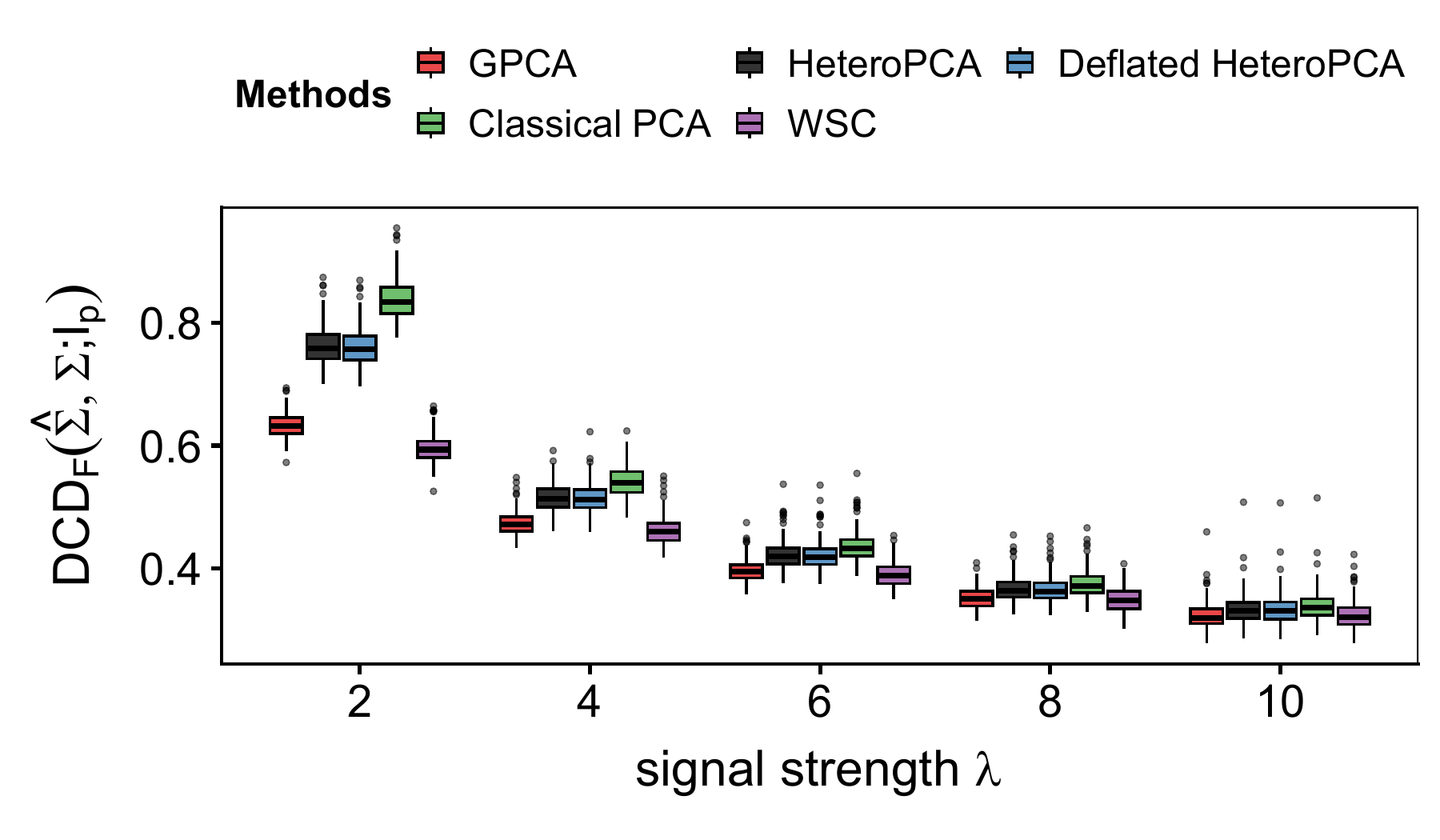}
	\end{subfigure}
	
	\caption{Effects of the signal strength $\lambda$ on estimation performance under Scenario 2 with Gaussian-distributed data. The sample size is $n=200$, the dimension is $p=500$, the nonzero signal eigenvalues are \((1.8\lambda,1.2\lambda,\lambda)\), and the rank is $k=3$.}
	\label{fig:sim3_lambda_high}
\end{figure}
\begin{figure}[htbp]
	\centering
	\begin{subfigure}[b]{0.49\textwidth}
		\centering
		\includegraphics[width=\linewidth]{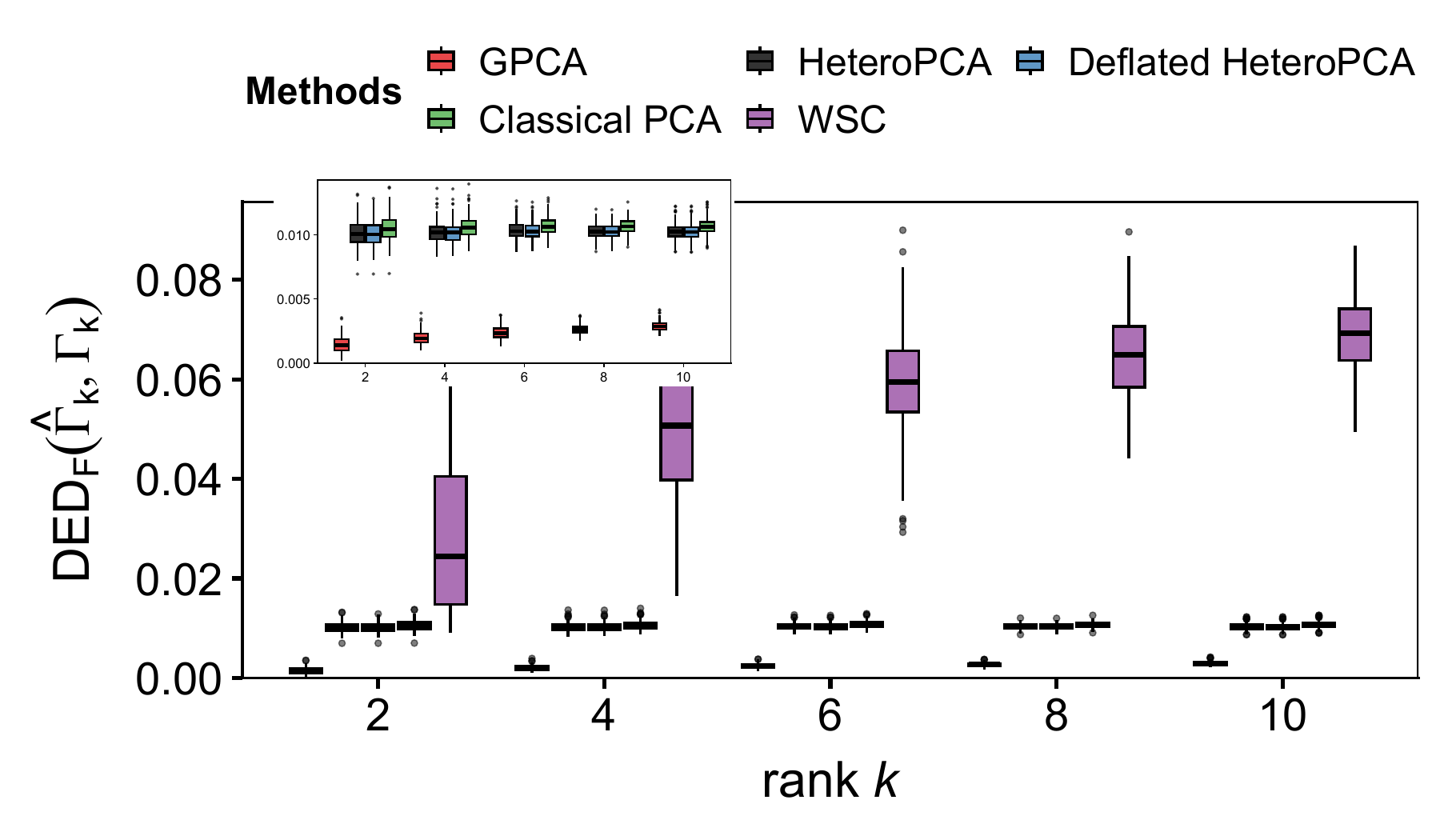}
	\end{subfigure}
	\hfill
	\begin{subfigure}[b]{0.49\textwidth}
		\centering
		\includegraphics[width=\linewidth]{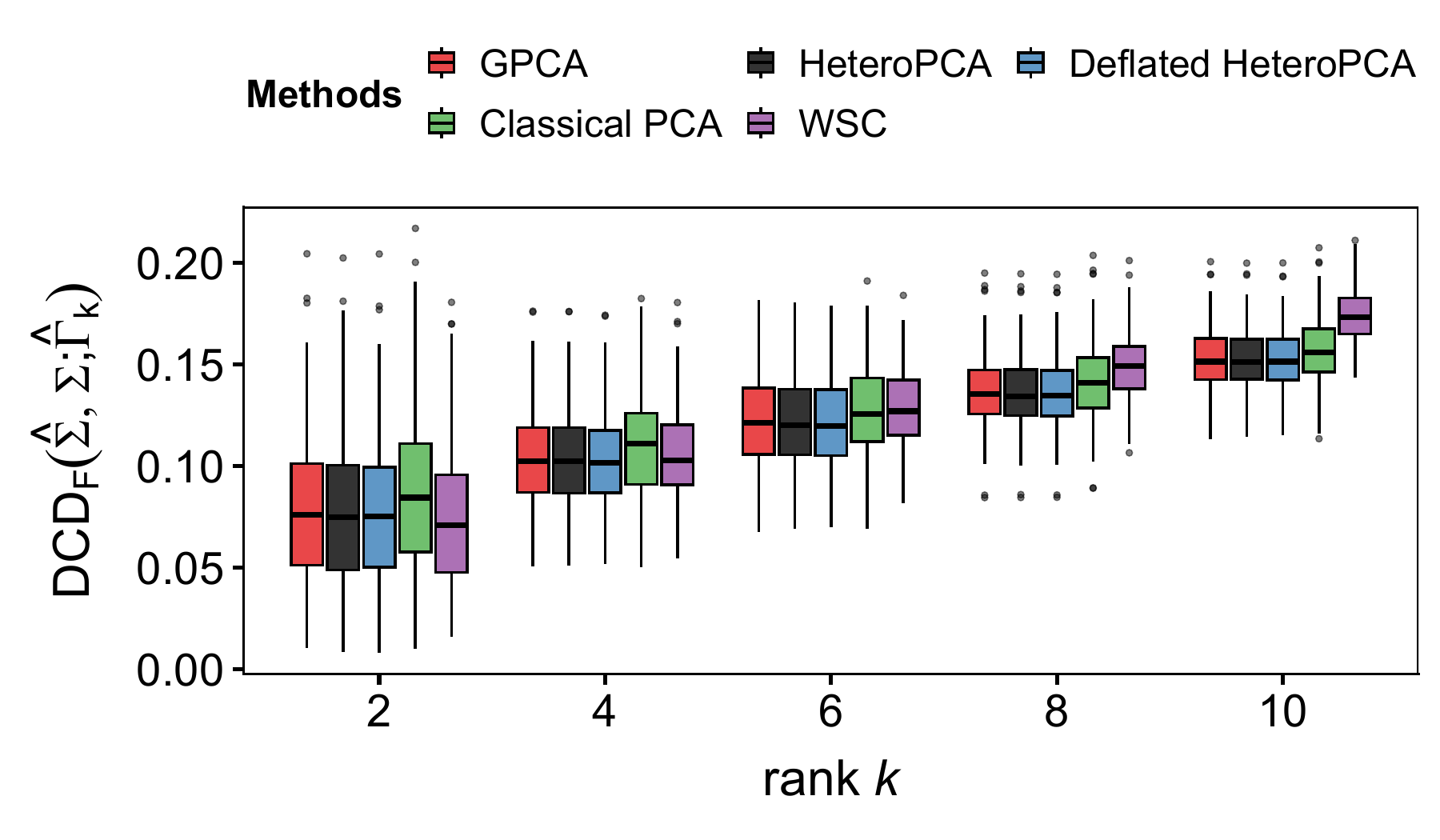}
	\end{subfigure}

	\begin{subfigure}[b]{0.49\textwidth}
		\centering
		\includegraphics[width=\linewidth]{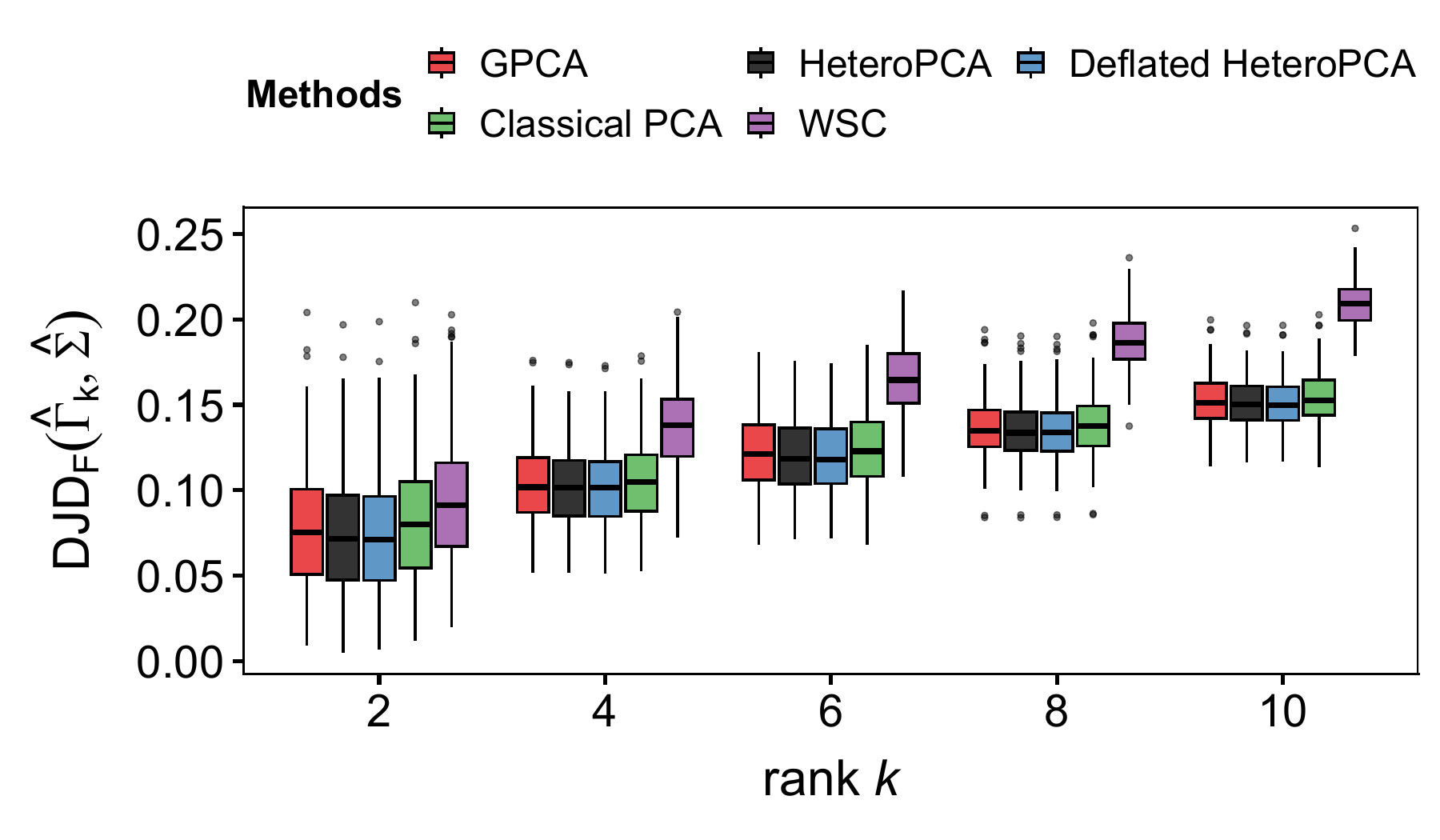}
	\end{subfigure}
	\hfill
	\begin{subfigure}[b]{0.49\textwidth}
		\centering
		\includegraphics[width=\linewidth]{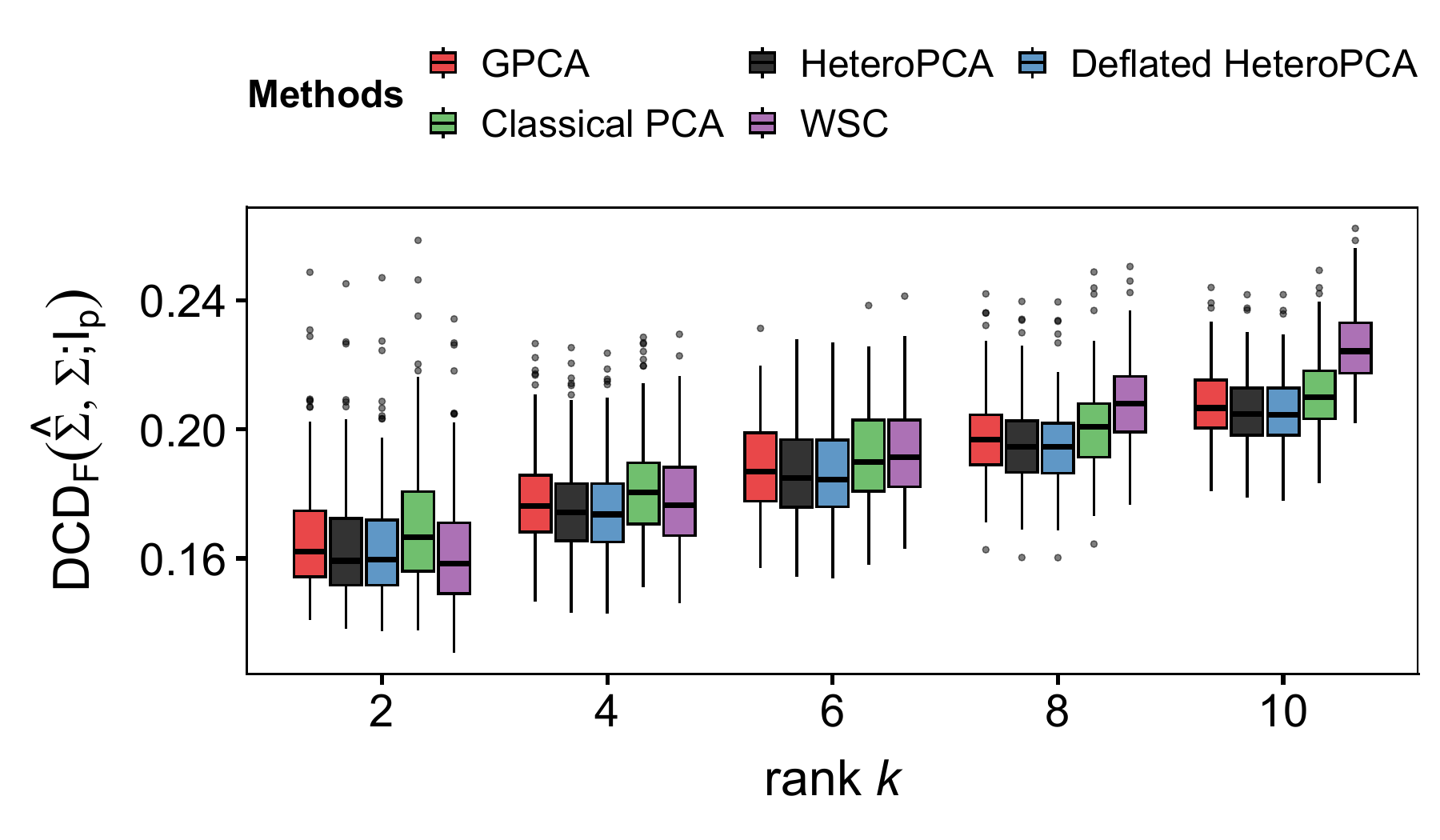}
	\end{subfigure}
	
	\caption{Effects of the rank $k$ on estimation performance under Scenario 2 with Gaussian-distributed data. The sample size is $n=500$, the dimension is $p=200$, the nonzero signal eigenvalues are all equal to $10$.}
	\label{fig:sim3_k_low}
\end{figure}
\begin{figure}[htbp]
	\centering
	\begin{subfigure}[b]{0.49\textwidth}
		\centering
		\includegraphics[width=\linewidth]{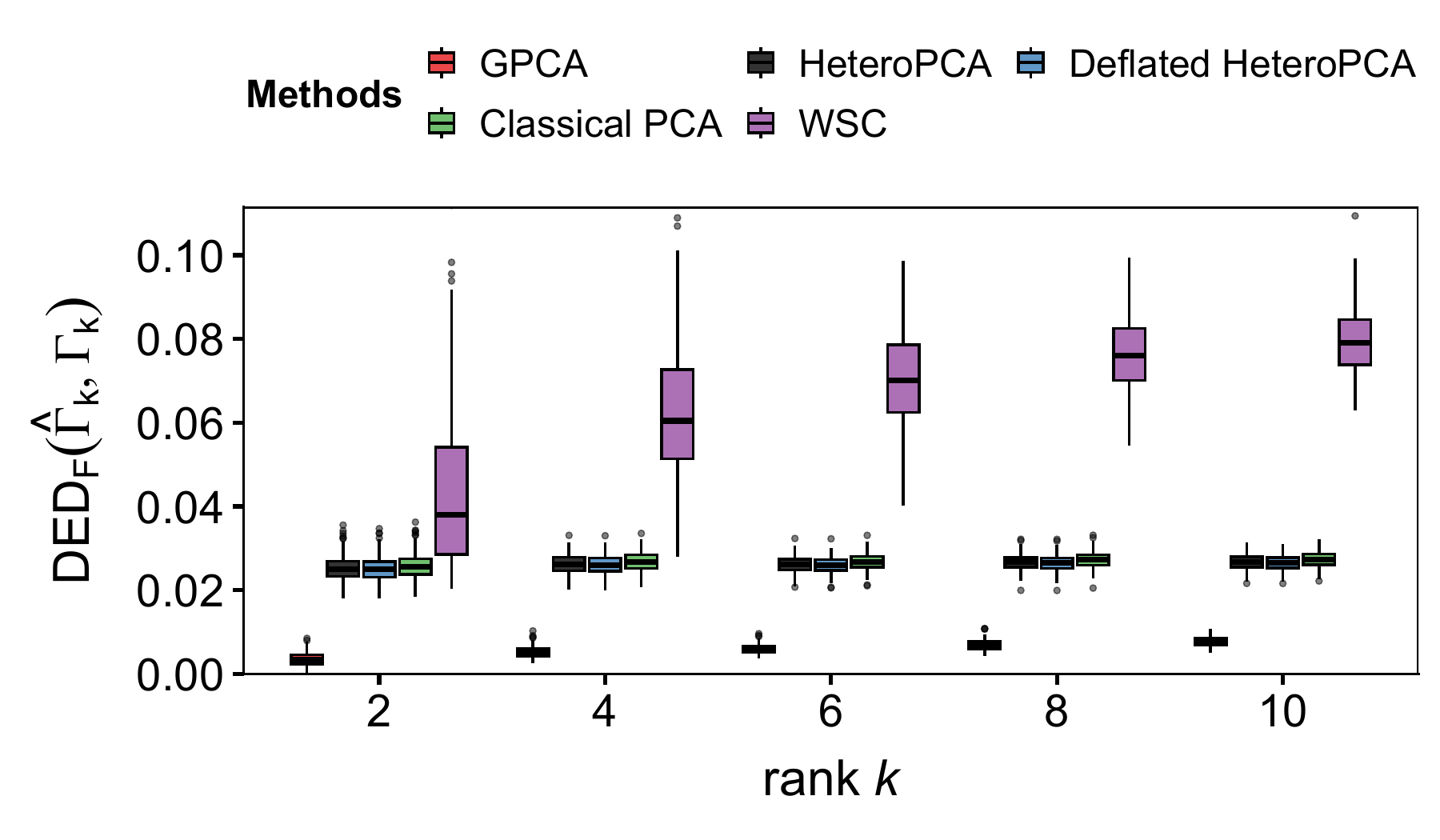}
	\end{subfigure}
	\hfill
	\begin{subfigure}[b]{0.49\textwidth}
		\centering
		\includegraphics[width=\linewidth]{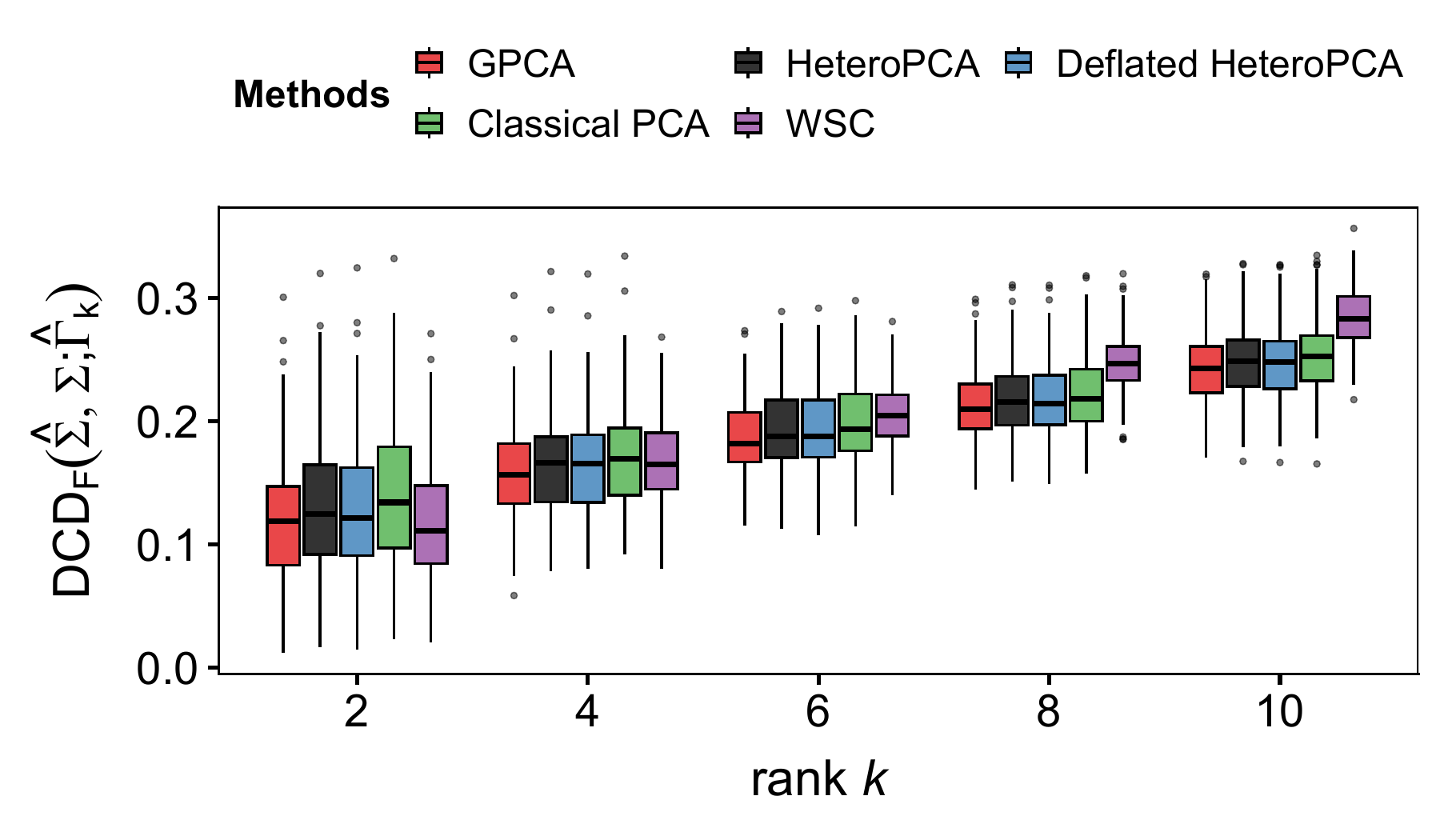}
	\end{subfigure}

	\begin{subfigure}[b]{0.49\textwidth}
		\centering
		\includegraphics[width=\linewidth]{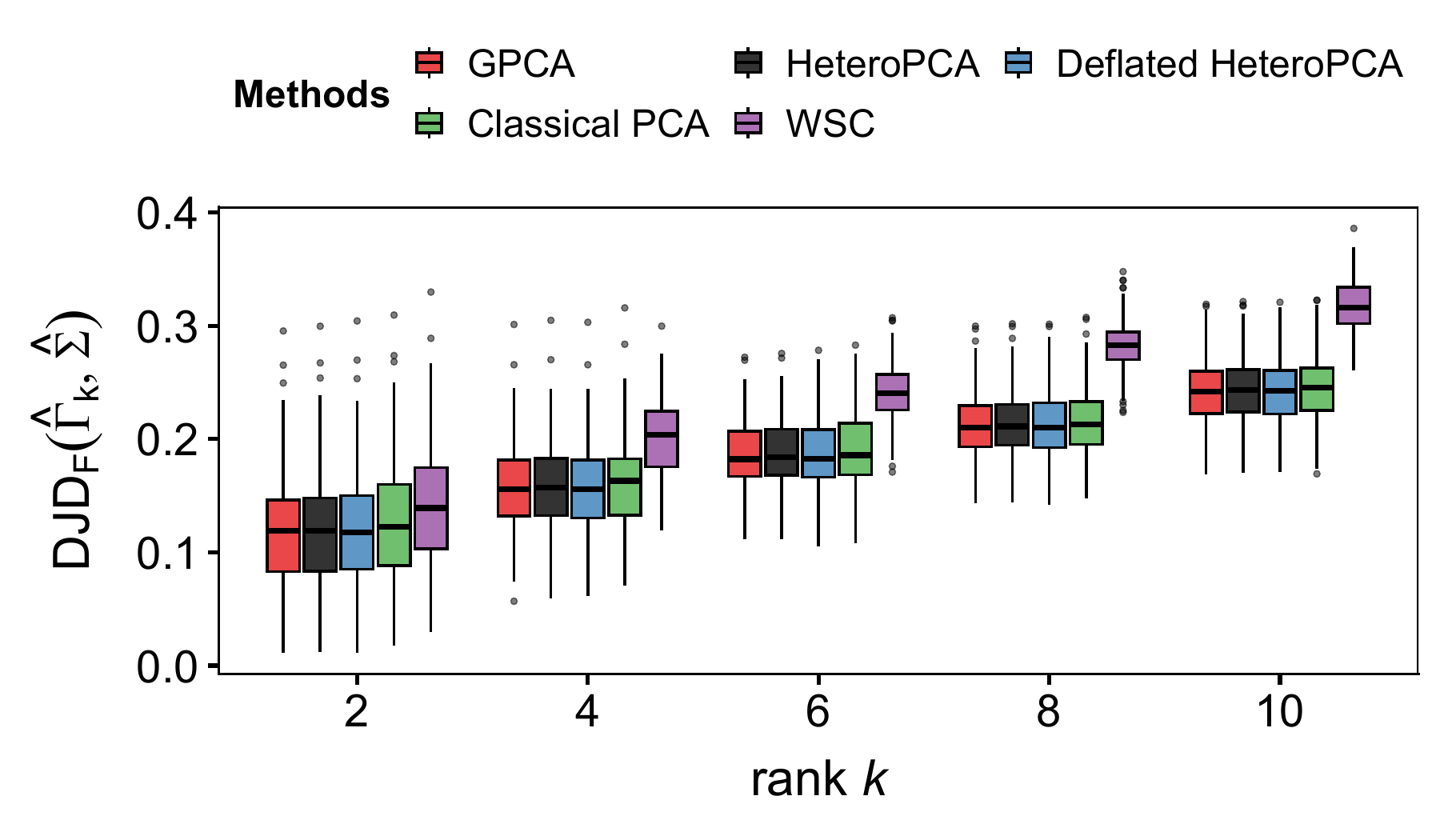}
	\end{subfigure}
	\hfill
	\begin{subfigure}[b]{0.49\textwidth}
		\centering
		\includegraphics[width=\linewidth]{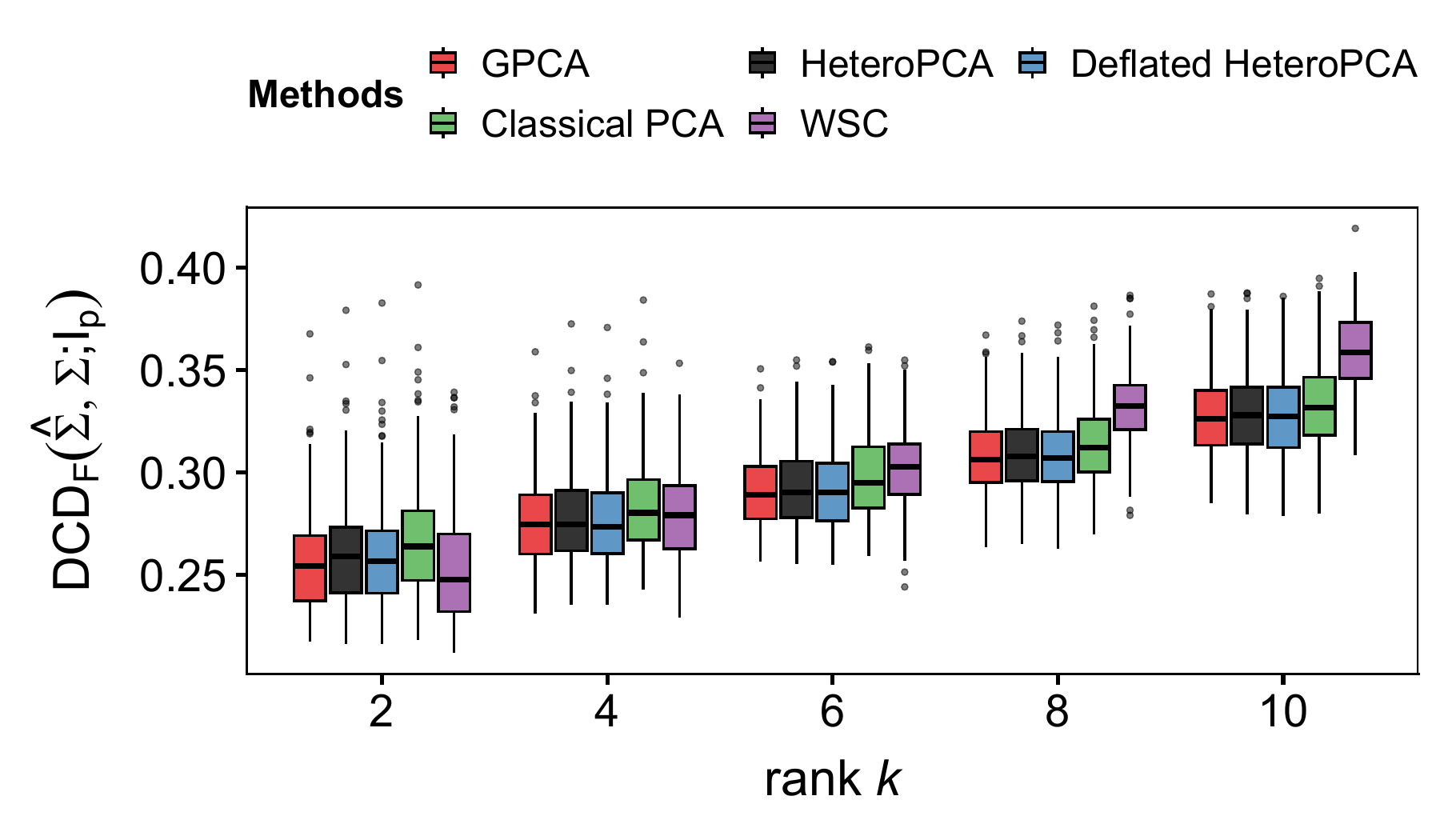}
	\end{subfigure}
	
	\caption{Effects of the rank $k$ on estimation performance under Scenario 2 with Gaussian-distributed data. The sample size is $n=200$, the dimension is $p=200$, the nonzero signal eigenvalues are all equal to $10$.}
	\label{fig:sim3_k_middle}
\end{figure}
\begin{figure}[htbp]
	\centering
	\begin{subfigure}[b]{0.49\textwidth}
		\centering
		\includegraphics[width=\linewidth]{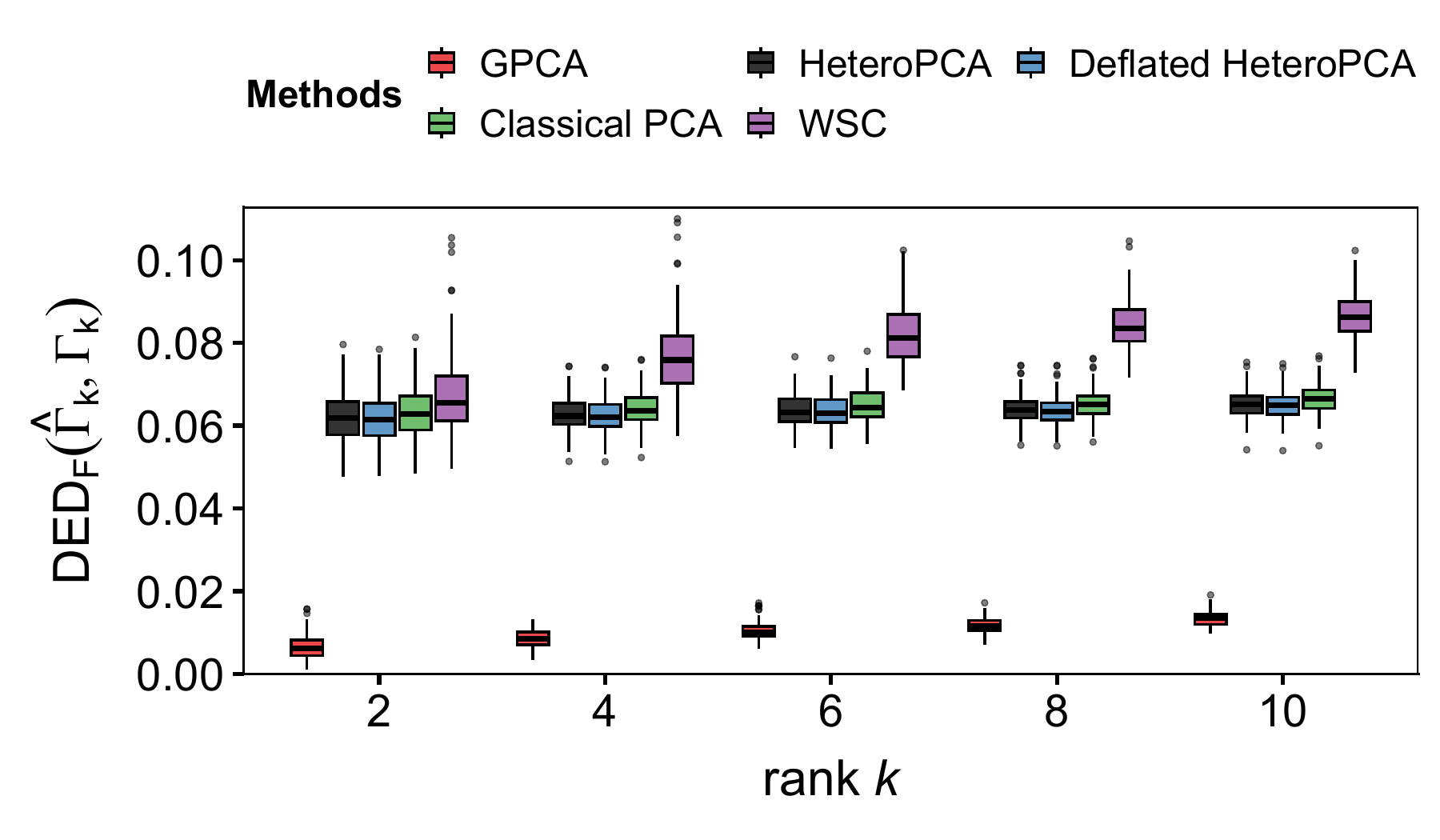}
	\end{subfigure}
	\hfill
	\begin{subfigure}[b]{0.49\textwidth}
		\centering
		\includegraphics[width=\linewidth]{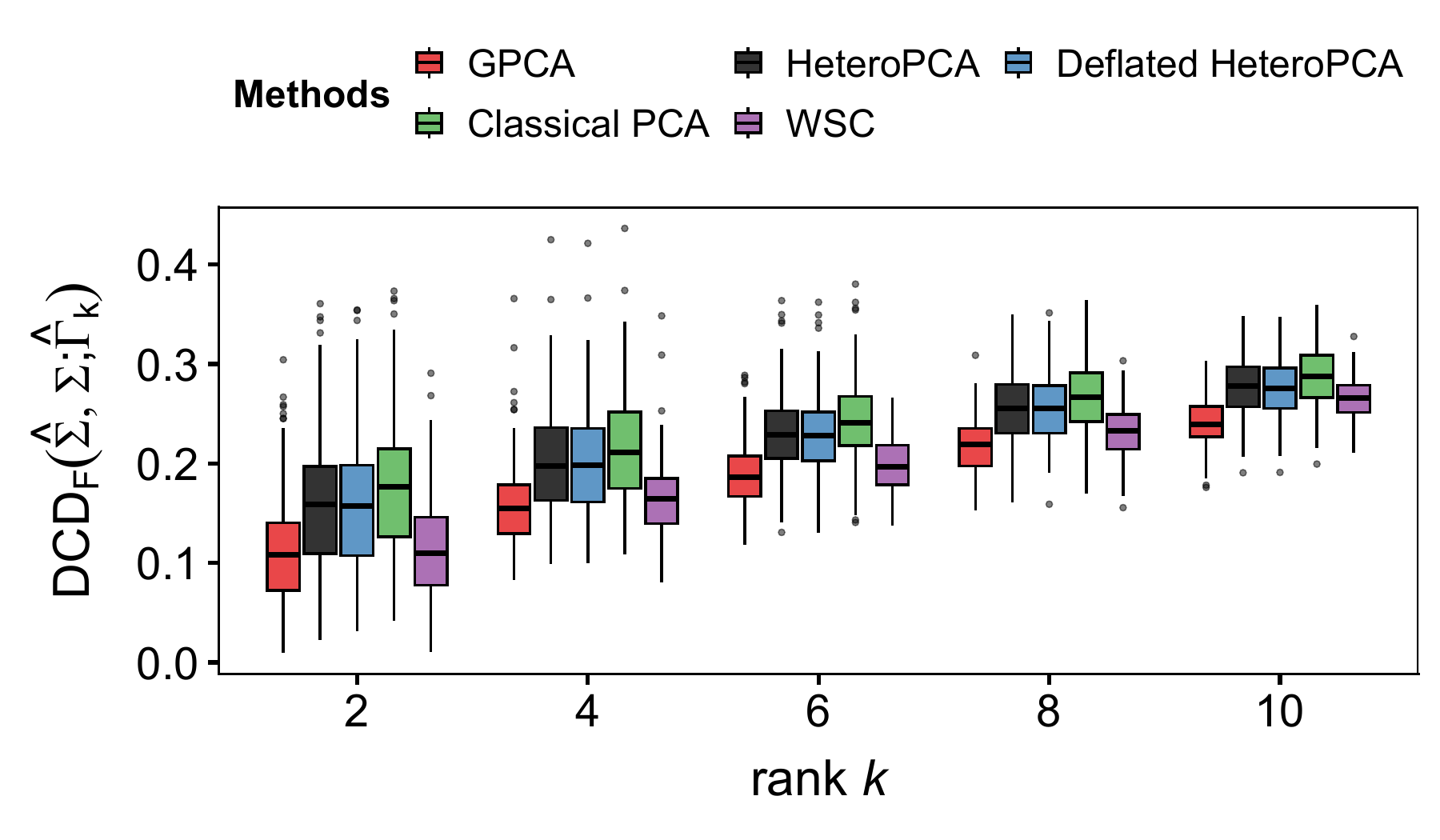}
	\end{subfigure}

	\begin{subfigure}[b]{0.49\textwidth}
		\centering
		\includegraphics[width=\linewidth]{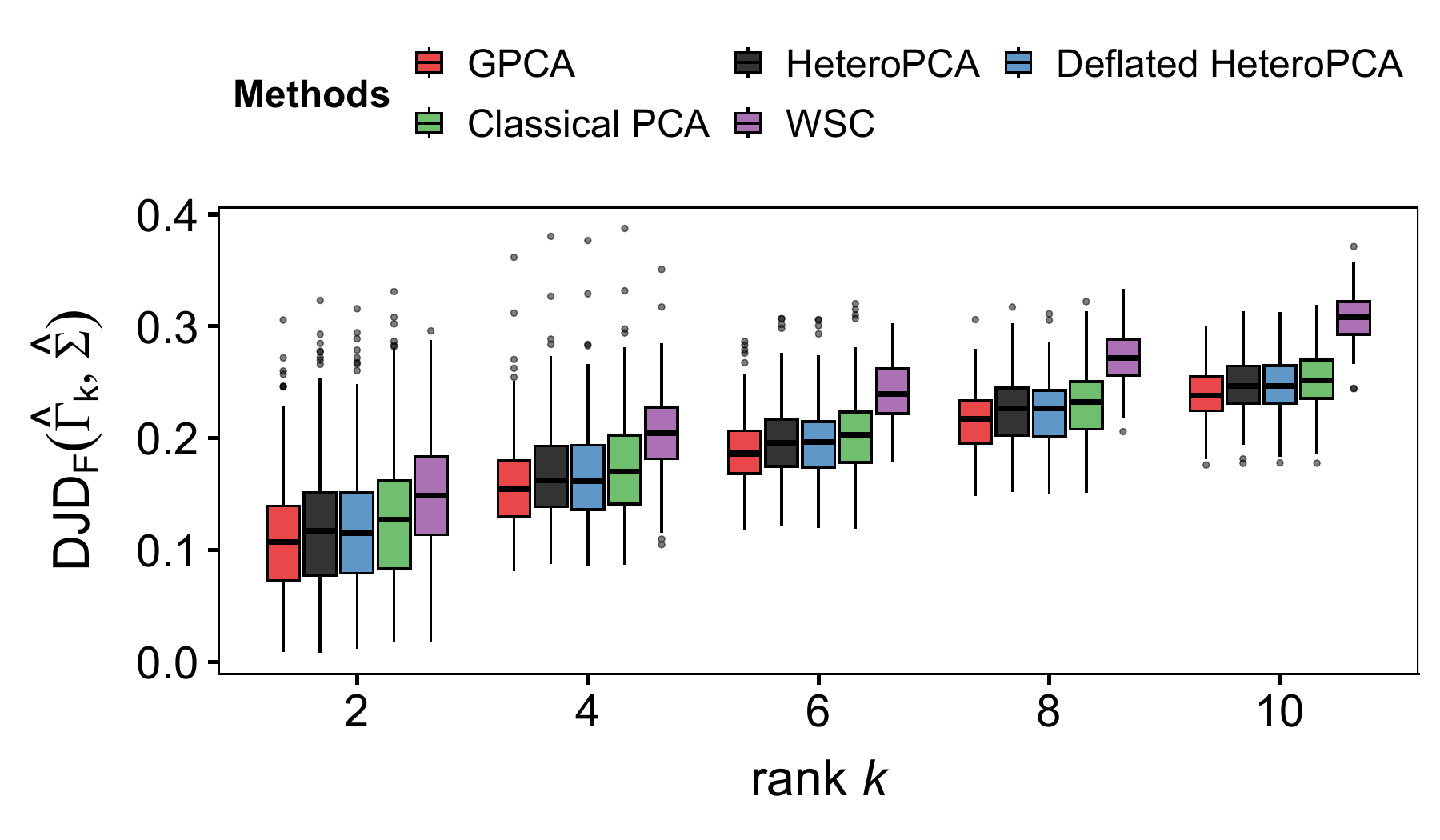}
	\end{subfigure}
	\hfill
	\begin{subfigure}[b]{0.49\textwidth}
		\centering
		\includegraphics[width=\linewidth]{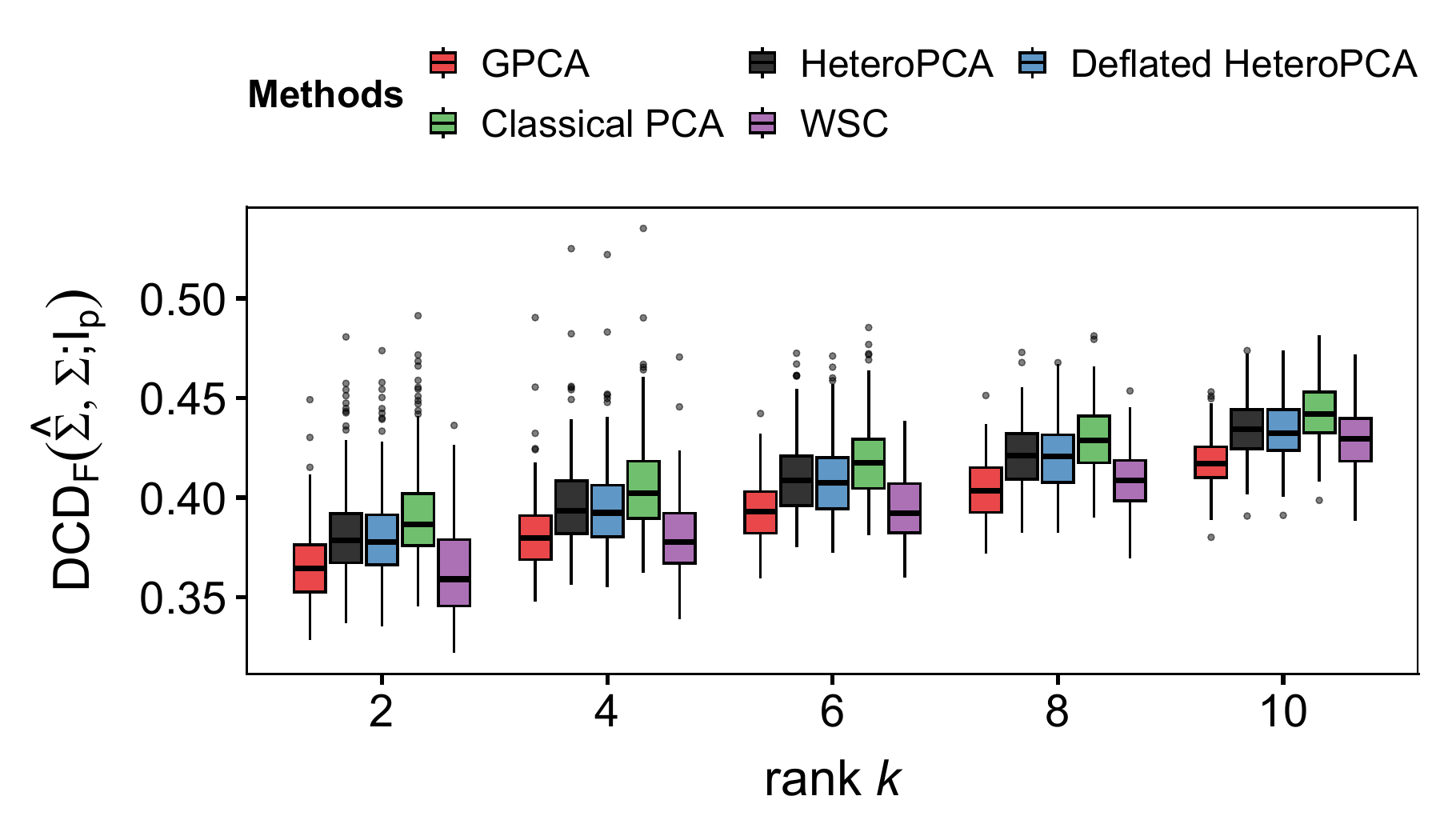}
	\end{subfigure}
	
	\caption{Effects of the rank $k$ on estimation performance under Scenario 2 with Gaussian-distributed data. The sample size is $n=200$, the dimension is $p=500$, the nonzero signal eigenvalues are all equal to $10$.}
	\label{fig:sim3_k_high}
\end{figure}
\begin{figure}[htbp]
	\centering
	\begin{subfigure}[b]{0.49\textwidth}
		\centering
		\includegraphics[width=\linewidth]{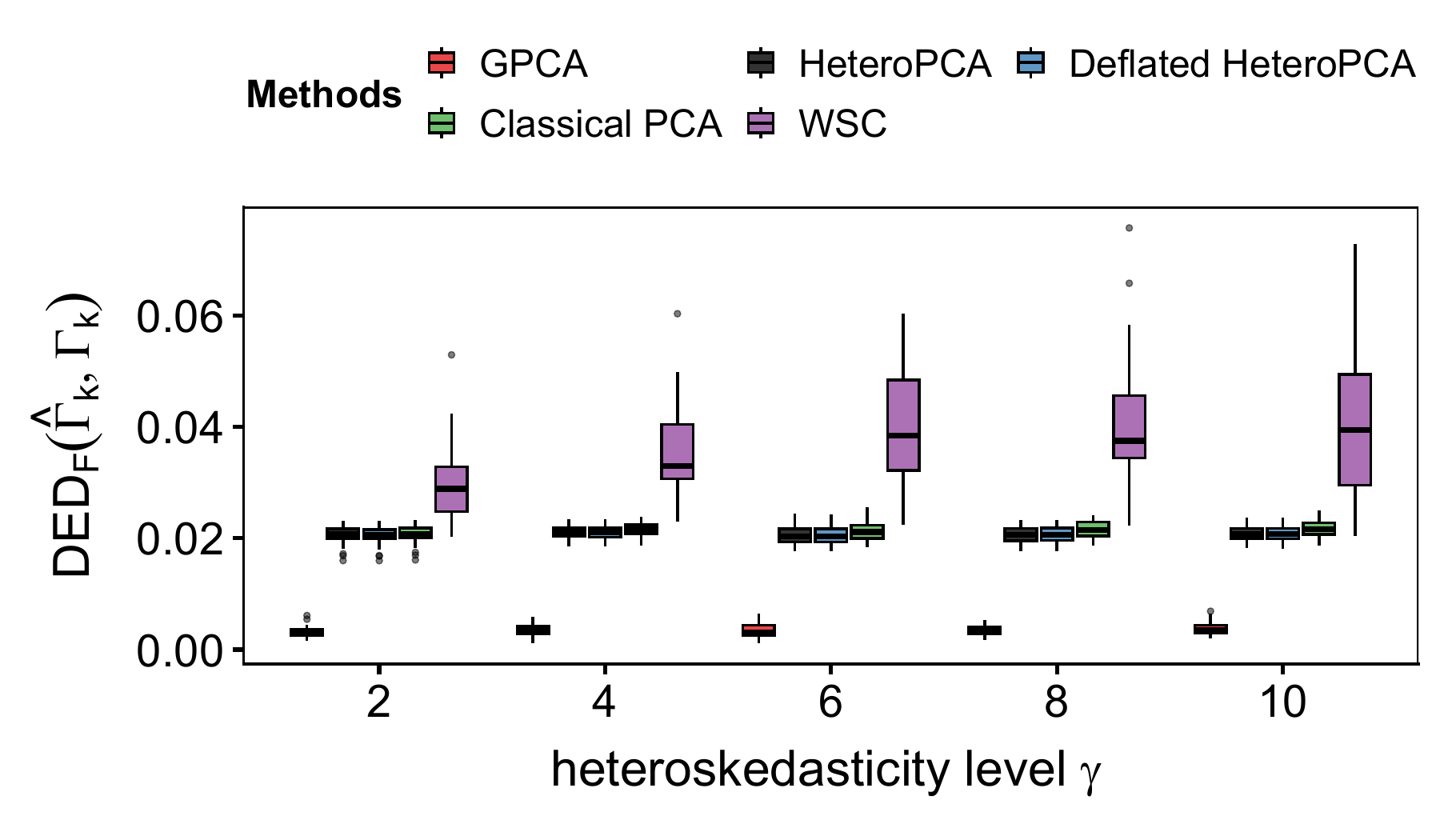}
	\end{subfigure}
	\hfill
	\begin{subfigure}[b]{0.49\textwidth}
		\centering
		\includegraphics[width=\linewidth]{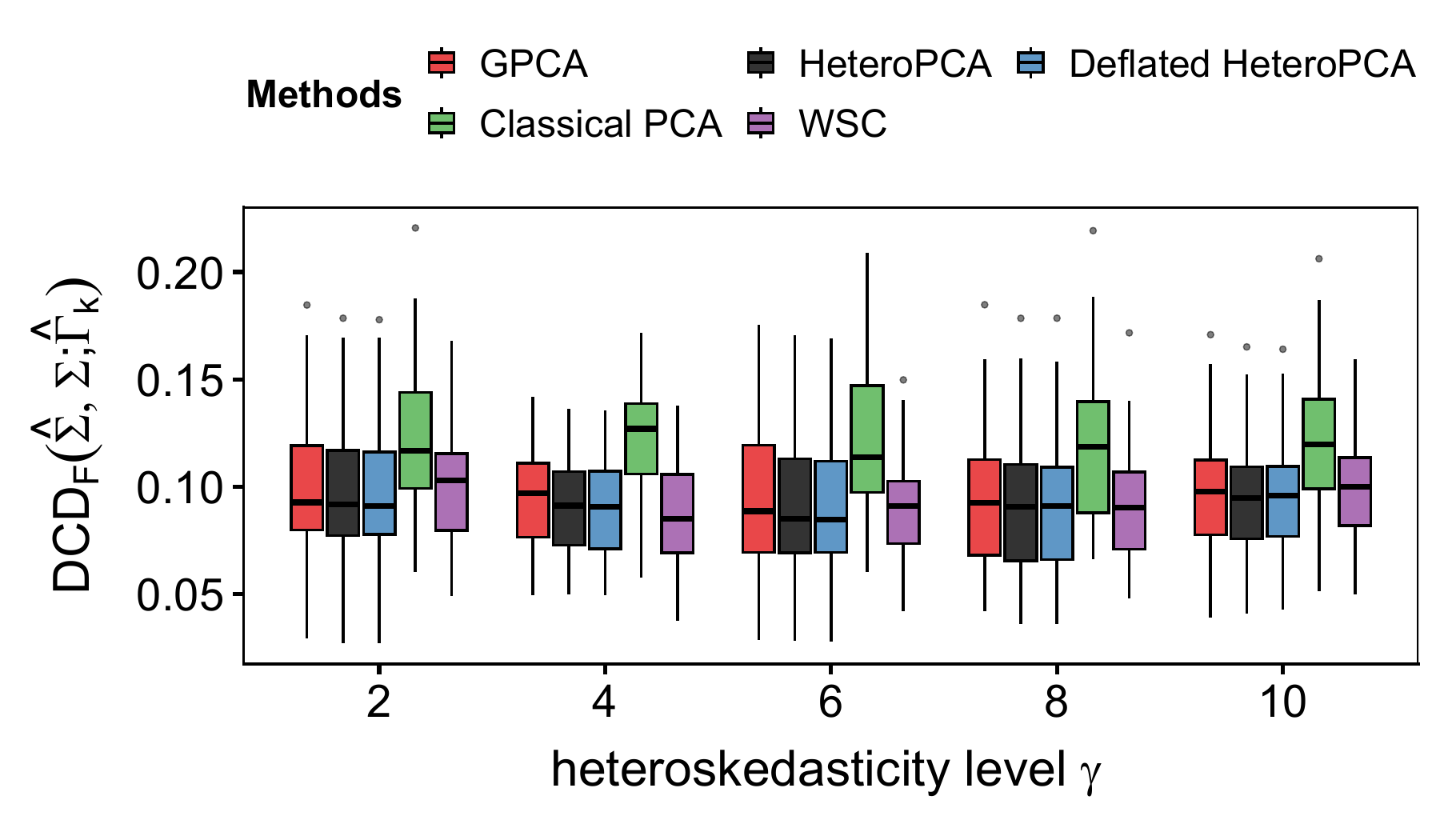}
	\end{subfigure}

	\begin{subfigure}[b]{0.49\textwidth}
		\centering
		\includegraphics[width=\linewidth]{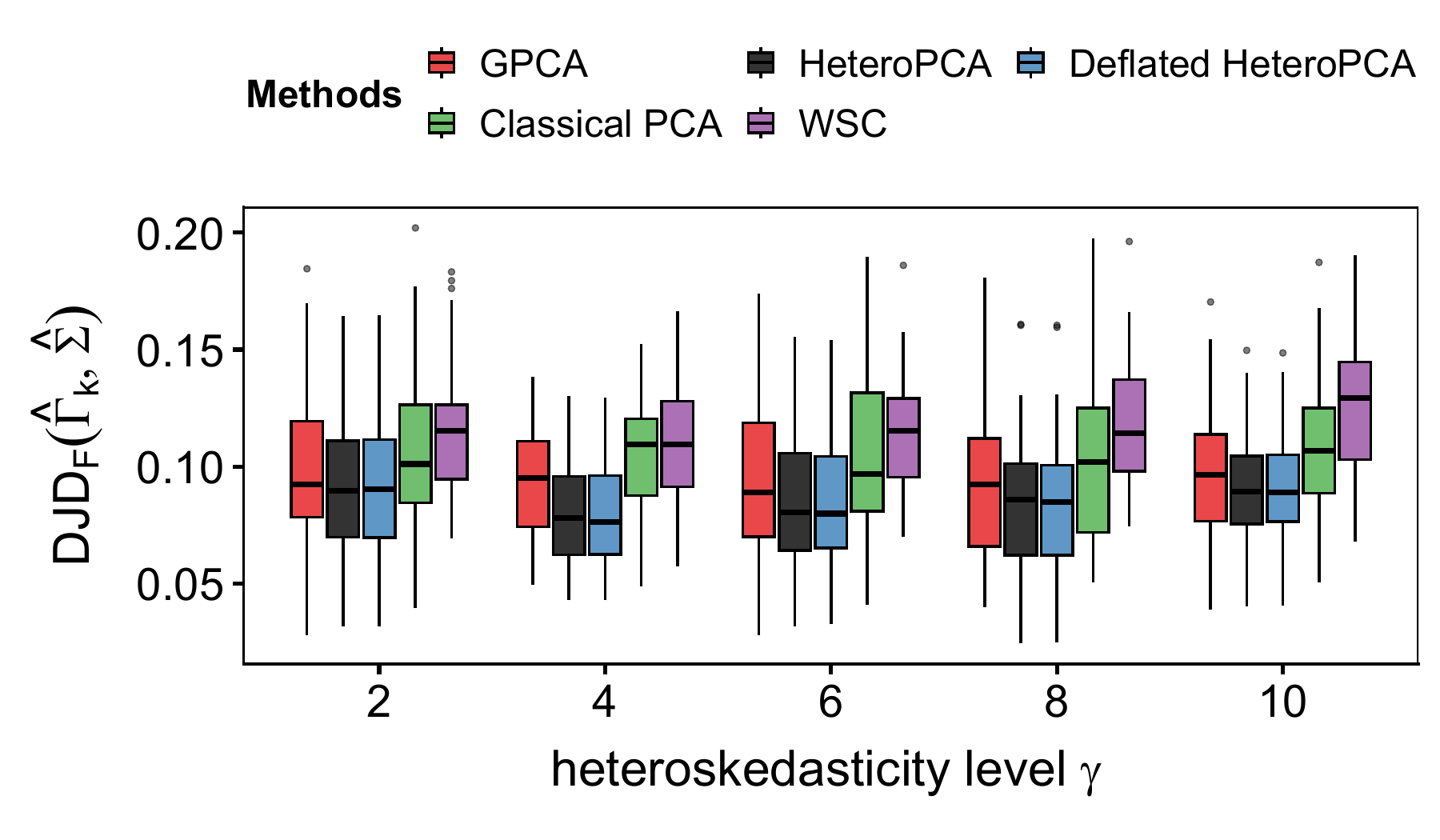}
	\end{subfigure}
	\hfill
	\begin{subfigure}[b]{0.49\textwidth}
		\centering
		\includegraphics[width=\linewidth]{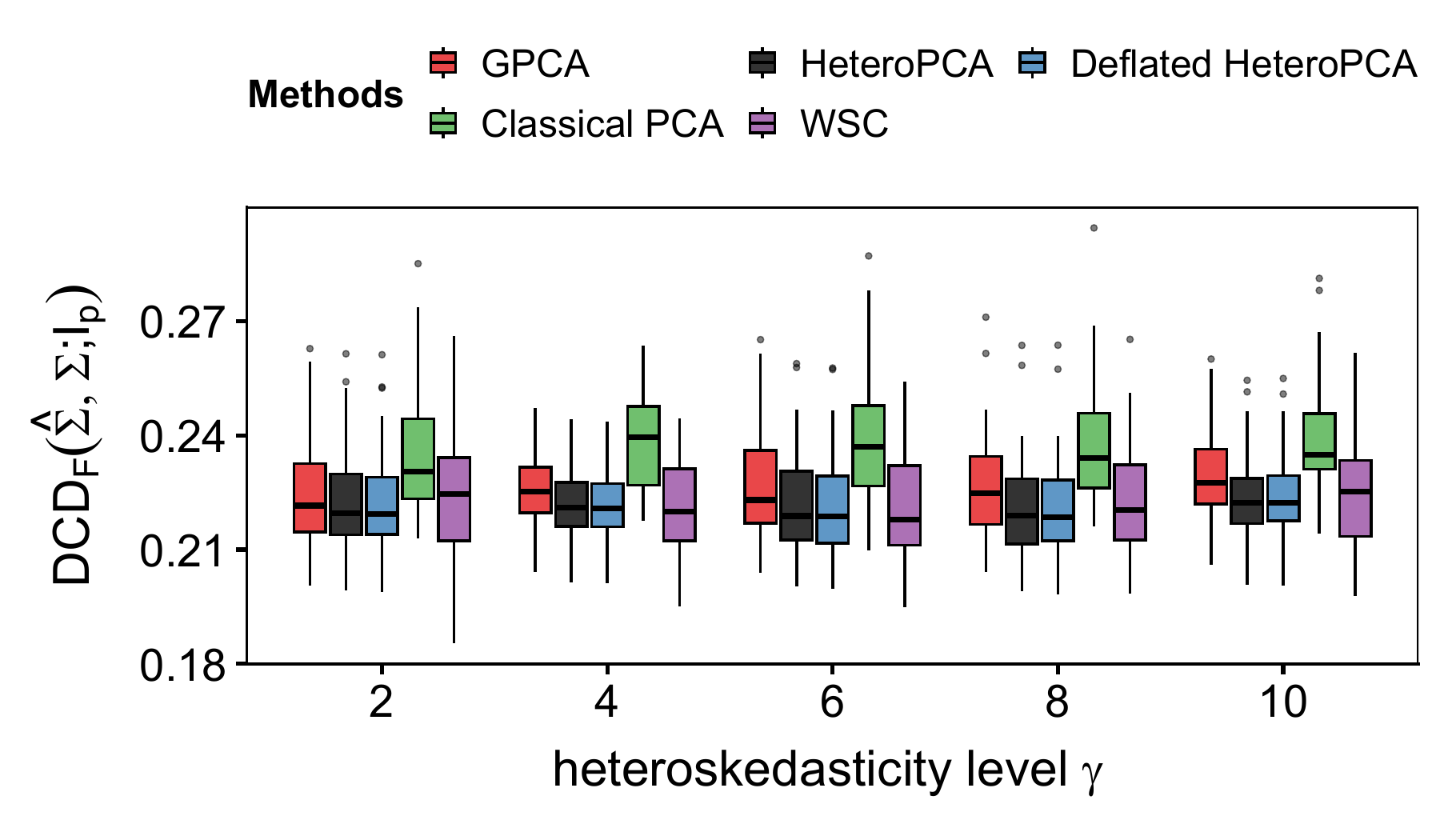}
	\end{subfigure}
	
	\caption{Effects of the heteroskedasticity level $\gamma$ on estimation performance under Scenario 3 with Gaussian-distributed data. The sample size is $n=500$ and the dimension is $p=200$. The nonzero signal eigenvalues are all equal to $10$ and the rank is $k=3$.}
	\label{fig:sim3_gamma_low}
\end{figure}
\begin{figure}[htbp]
	\centering
	\begin{subfigure}[b]{0.49\textwidth}
		\centering
		\includegraphics[width=\linewidth]{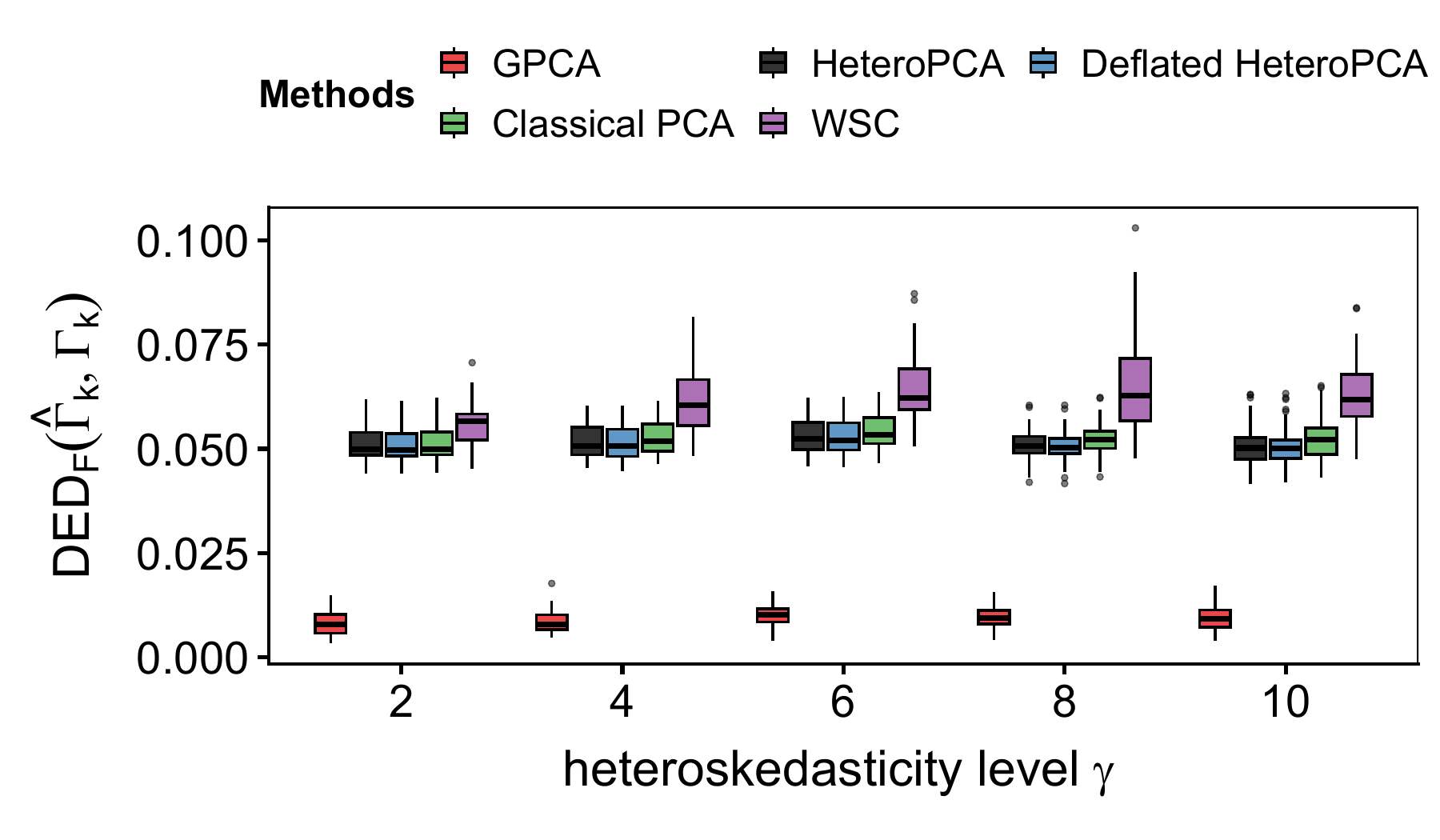}
	\end{subfigure}
	\hfill
	\begin{subfigure}[b]{0.49\textwidth}
		\centering
		\includegraphics[width=\linewidth]{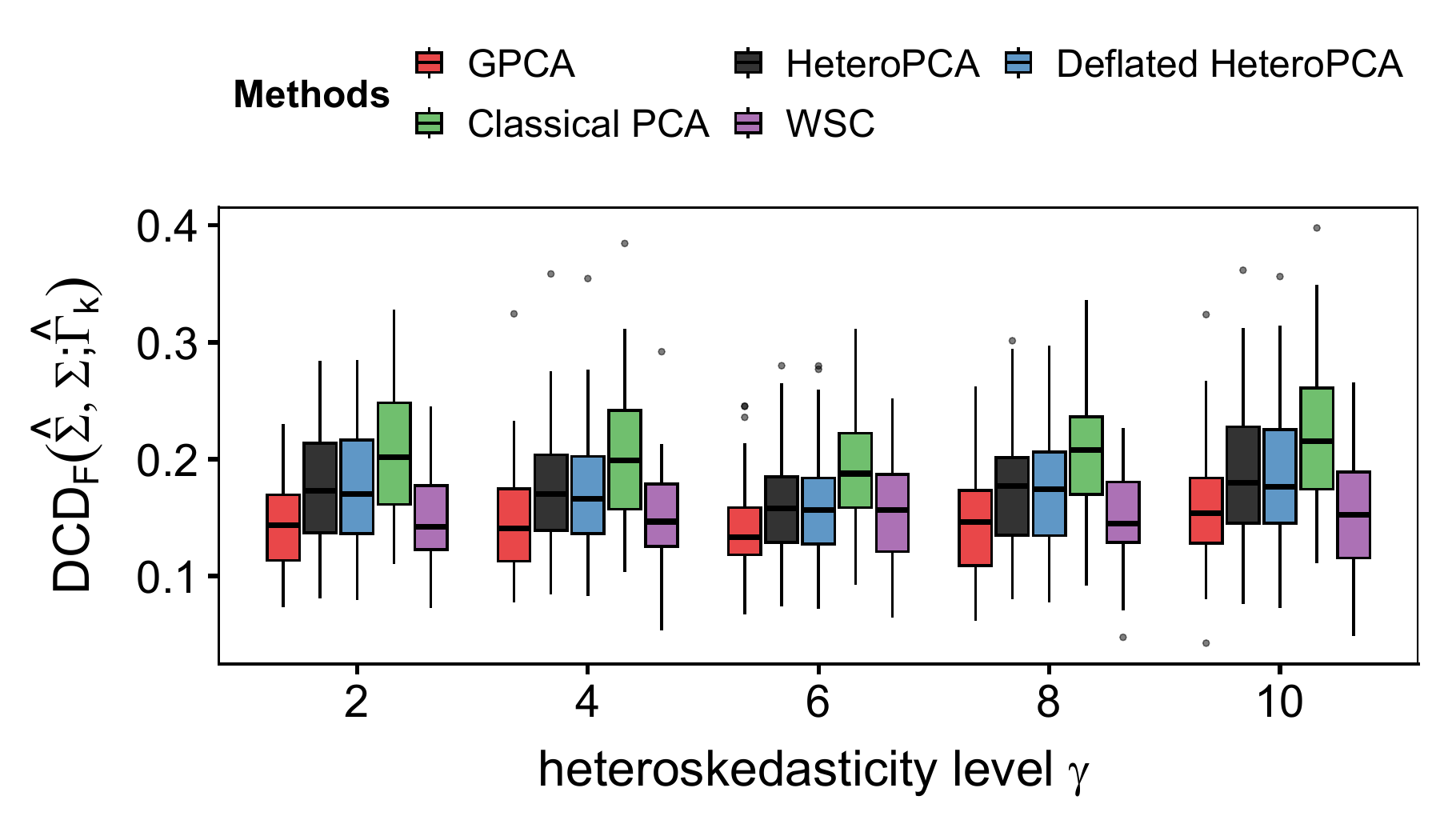}
	\end{subfigure}

	\begin{subfigure}[b]{0.49\textwidth}
		\centering
		\includegraphics[width=\linewidth]{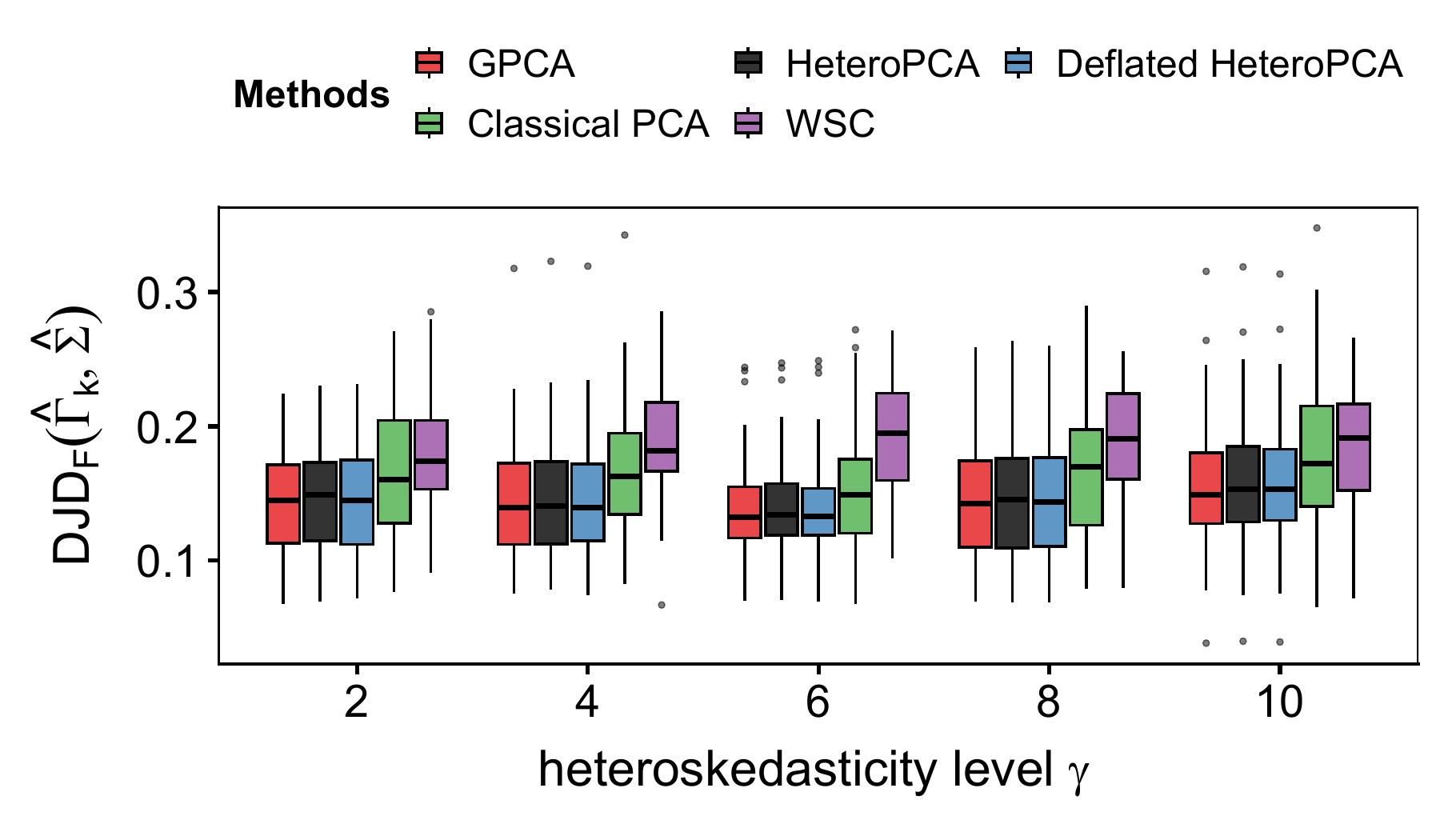}
	\end{subfigure}
	\hfill
	\begin{subfigure}[b]{0.49\textwidth}
		\centering
		\includegraphics[width=\linewidth]{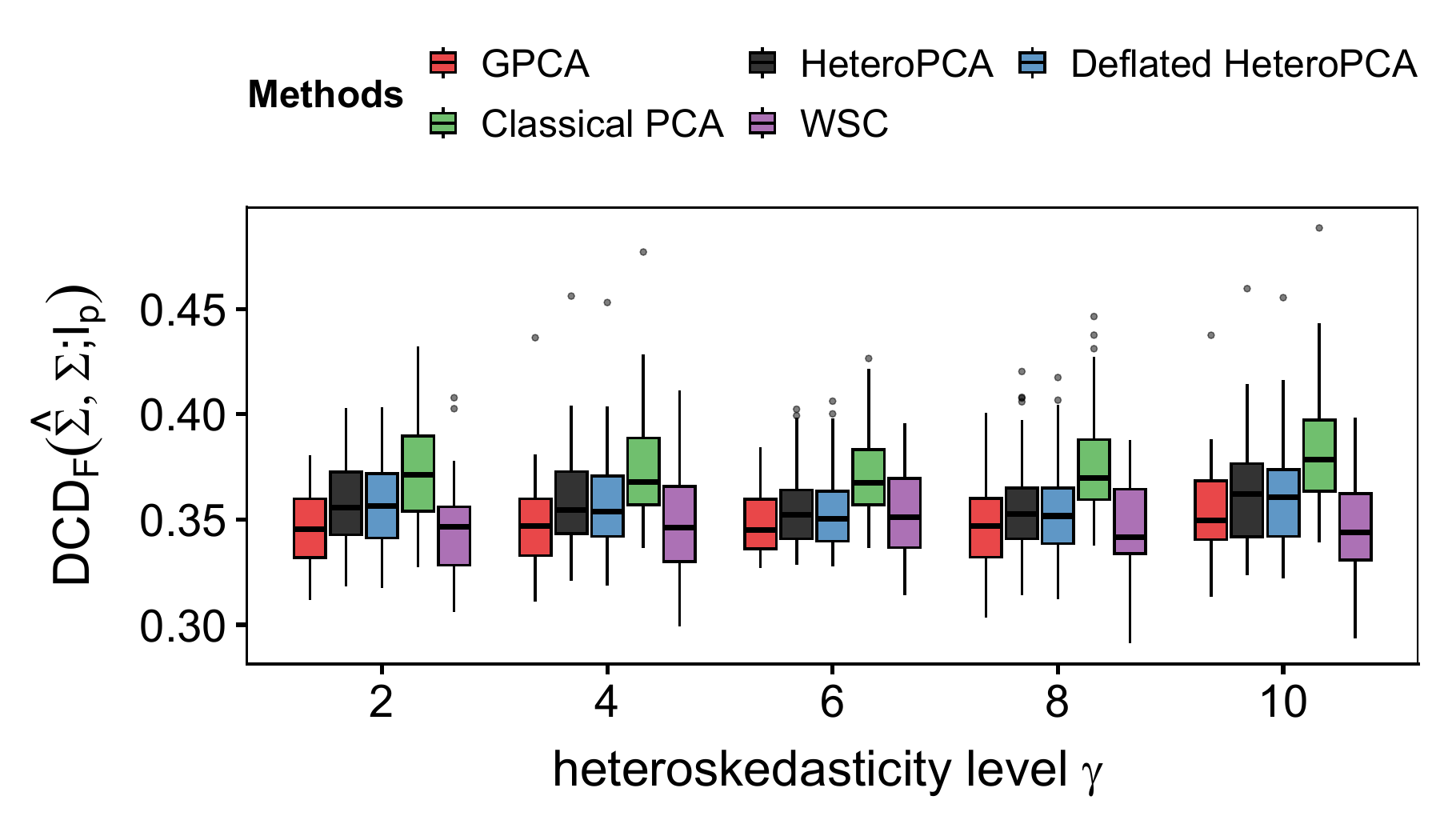}
	\end{subfigure}
	
	\caption{Effects of the heteroskedasticity level $\gamma$ on estimation performance under Scenario 3 with Gaussian-distributed data. The sample size is $n=200$ and the dimension is $p=200$. The nonzero signal eigenvalues are all equal to $10$ and the rank is $k=3$.}
	\label{fig:sim3_gamma_middle}
\end{figure}
\begin{figure}[htbp]
	\centering
	\begin{subfigure}[b]{0.49\textwidth}
		\centering
		\includegraphics[width=\linewidth]{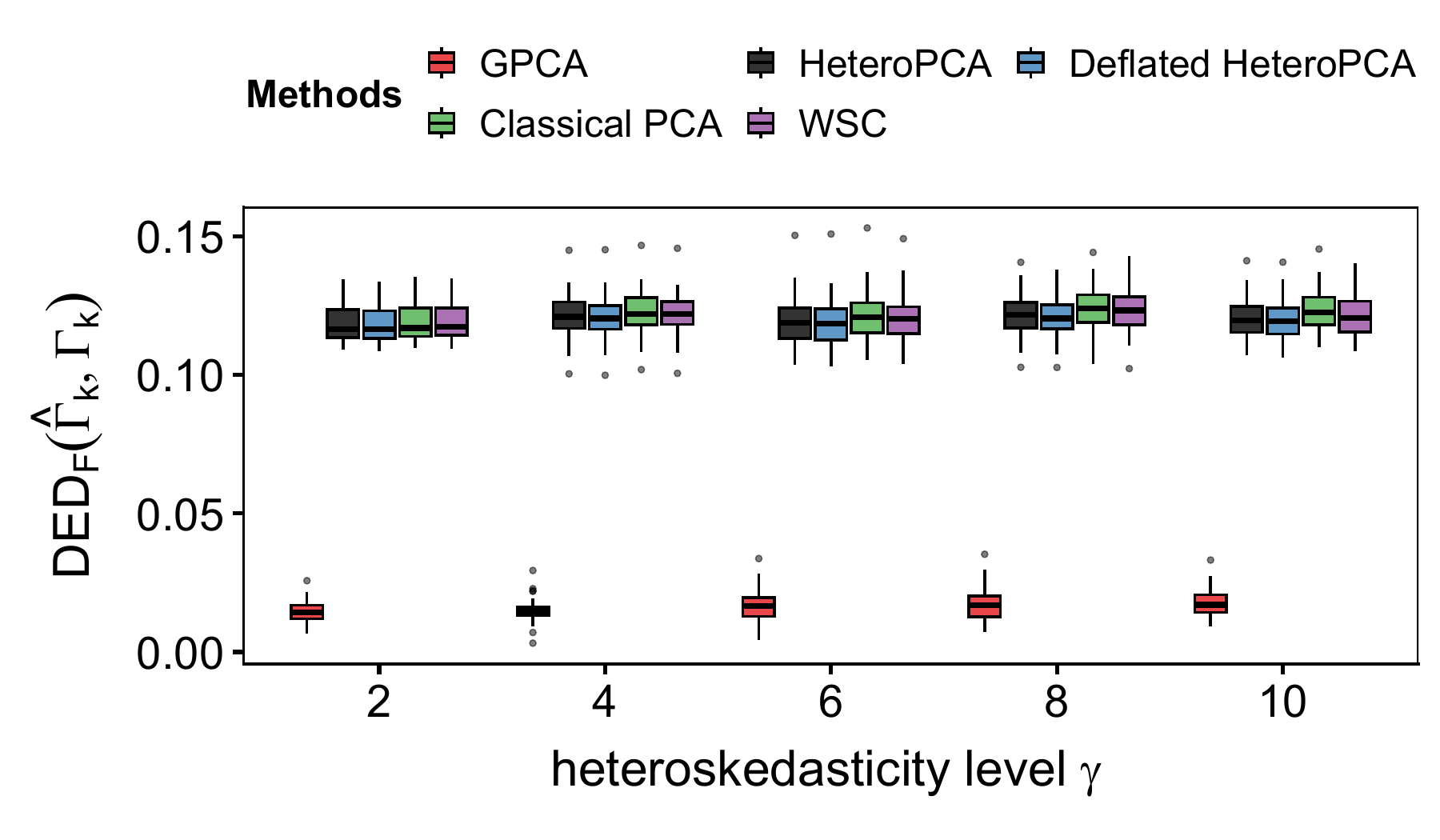}
	\end{subfigure}
	\hfill
	\begin{subfigure}[b]{0.49\textwidth}
		\centering
		\includegraphics[width=\linewidth]{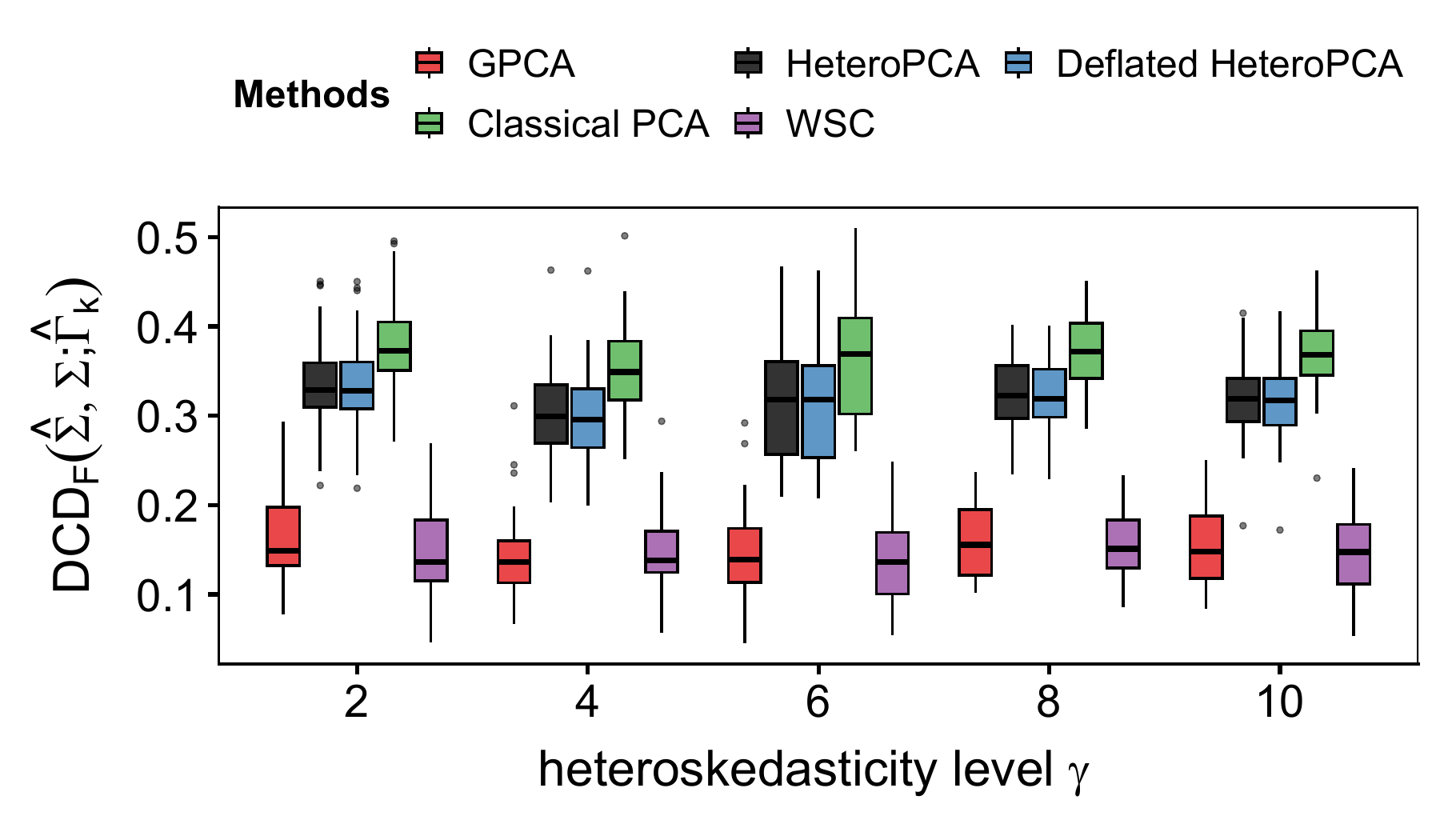}
	\end{subfigure}

	\begin{subfigure}[b]{0.49\textwidth}
		\centering
		\includegraphics[width=\linewidth]{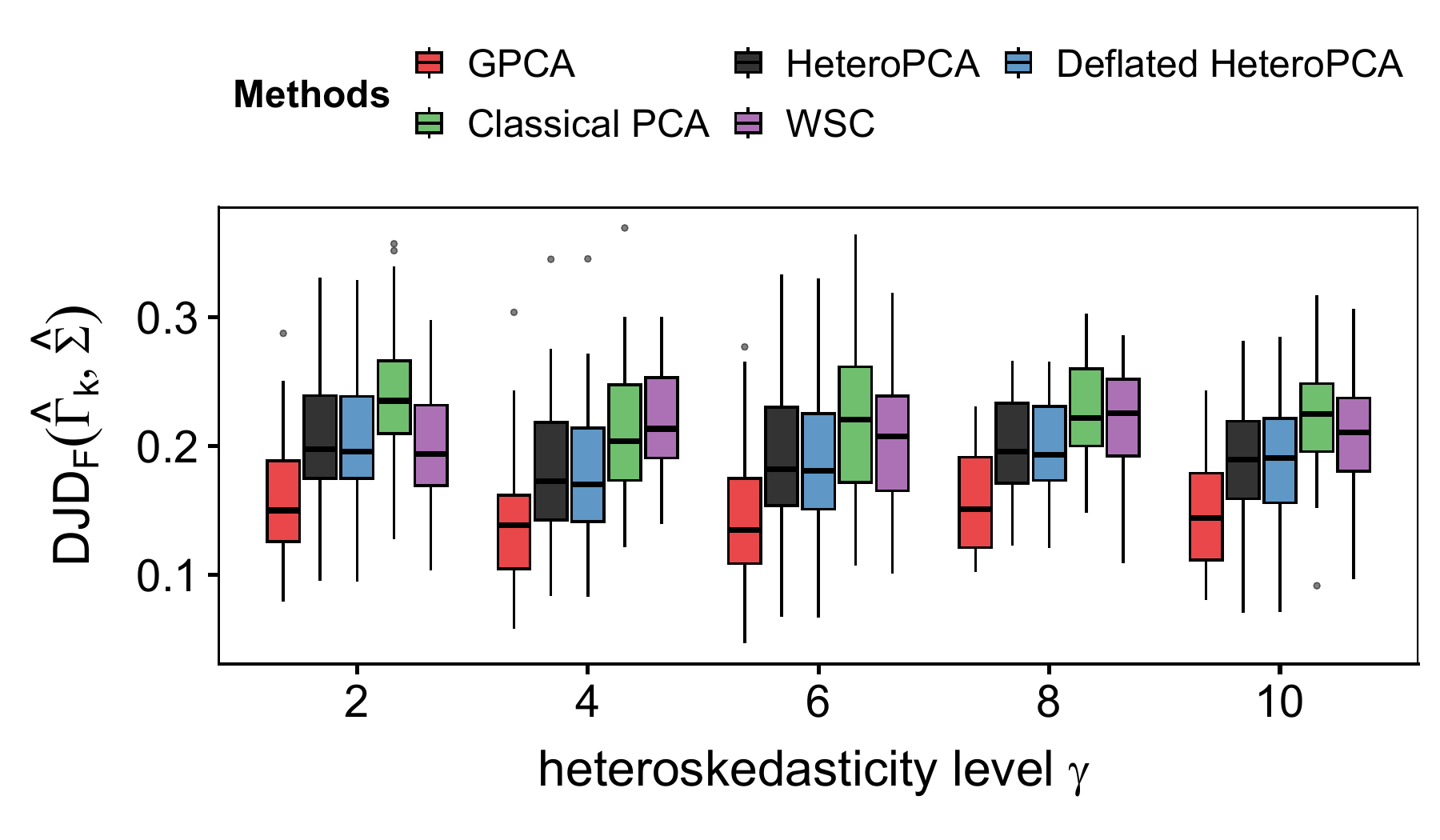}
	\end{subfigure}
	\hfill
	\begin{subfigure}[b]{0.49\textwidth}
		\centering
		\includegraphics[width=\linewidth]{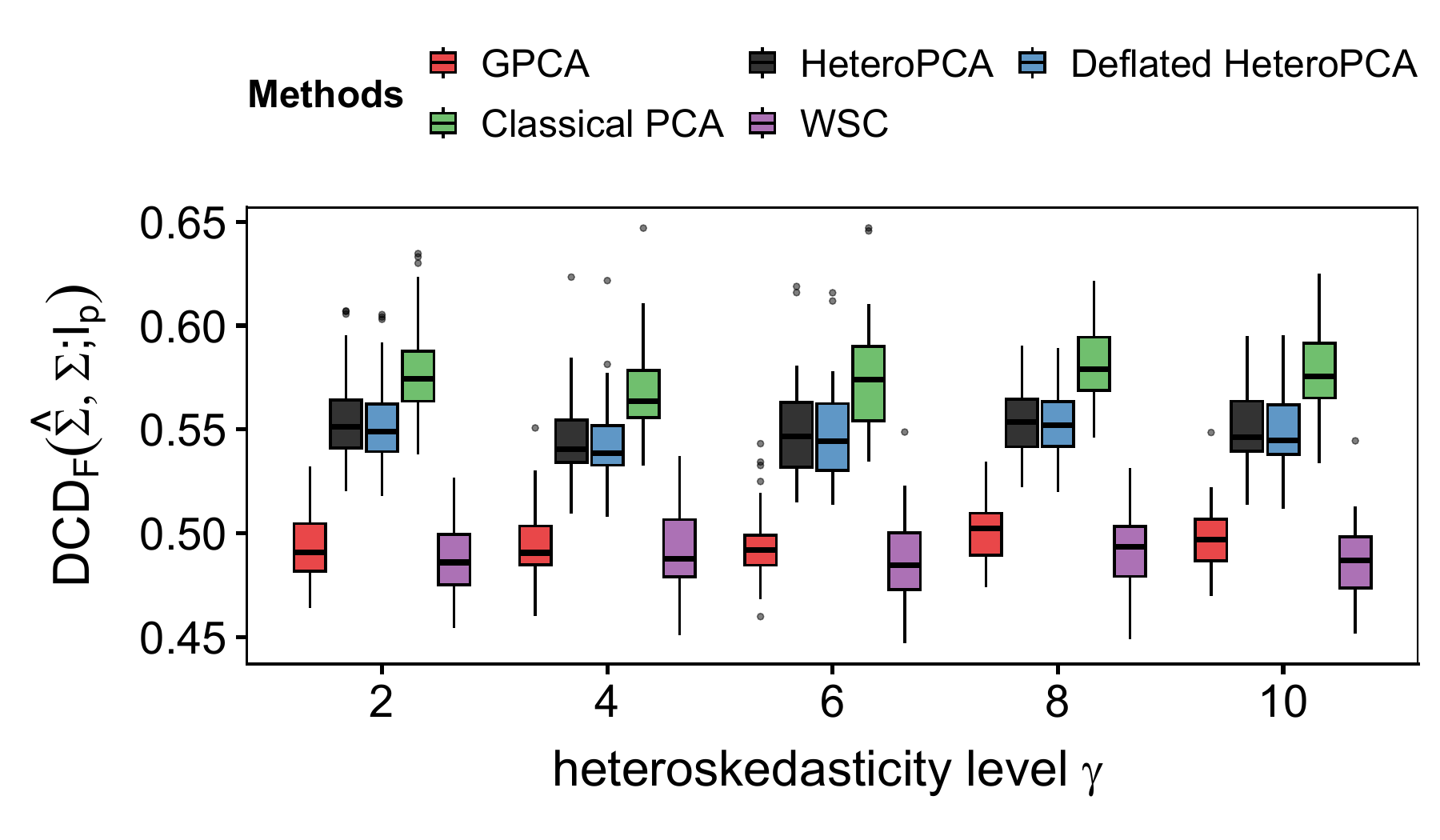}
	\end{subfigure}
	
	\caption{Effects of the heteroskedasticity level $\gamma$ on estimation performance under Scenario 3 with Gaussian-distributed data. The sample size is $n=200$ and the dimension is $p=500$. The nonzero signal eigenvalues are all equal to $10$ and the rank is $k=3$.}
	\label{fig:sim3_gamma_high}
\end{figure}

Please see Figures~\ref{fig:sim3_sample_size}--\ref{fig:sim3_gamma_high}.

\subsection{Simulation results for Simulation 4: Performance comparison of different methods under homoskedastic noise with Gaussian-distributed data}
\label{subsec:add_sim4_homoscedastic}

\leavevmode\par
\begin{figure}[htbp]
	\centering
	\begin{subfigure}[b]{0.49\textwidth}
		\centering
		\includegraphics[width=\linewidth]{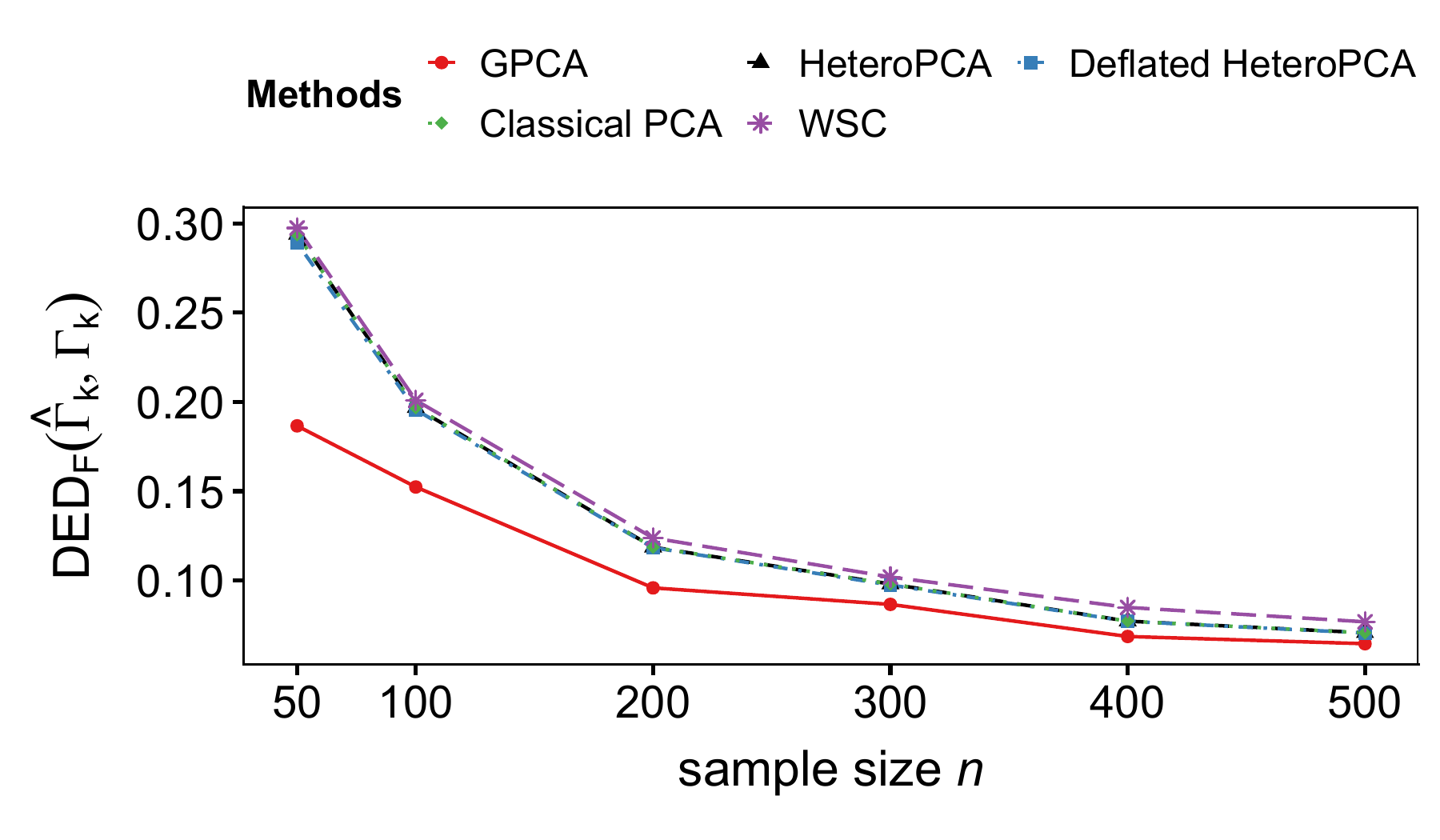}
	\end{subfigure}
	\hfill
	\begin{subfigure}[b]{0.49\textwidth}
		\centering
		\includegraphics[width=\linewidth]{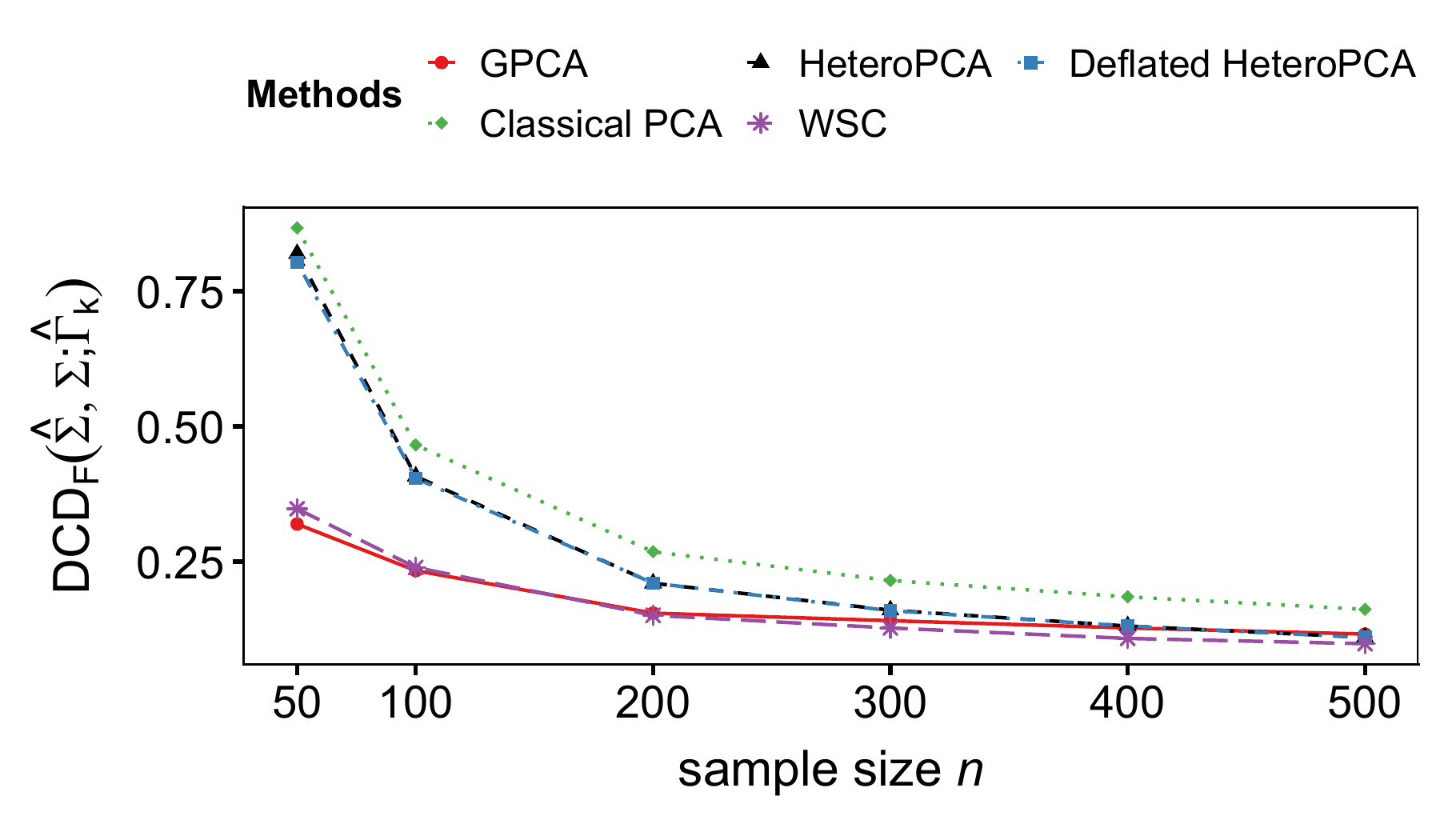}
	\end{subfigure}
	
	\begin{subfigure}[b]{0.49\textwidth}
		\centering
		\includegraphics[width=\linewidth]{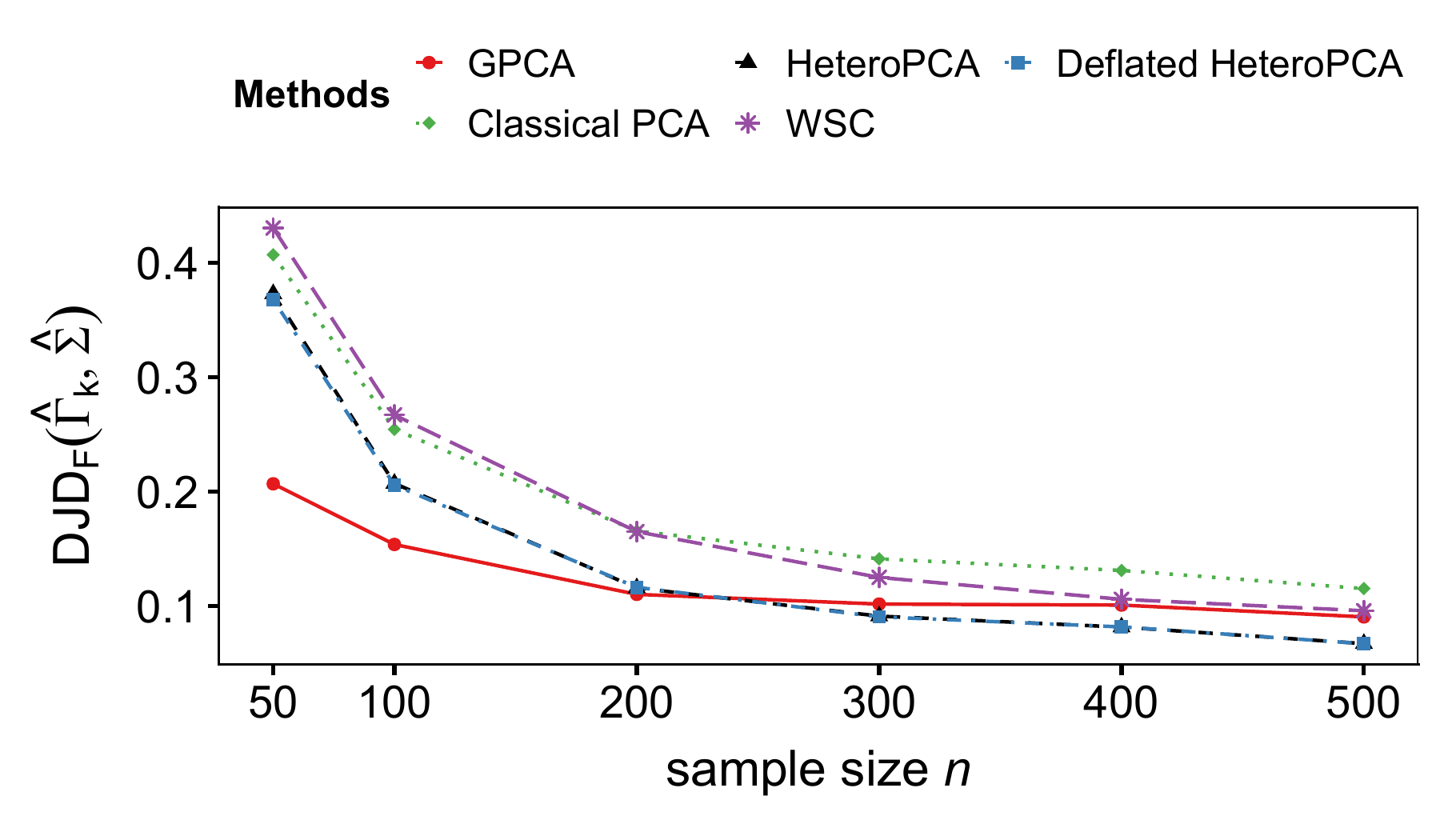}
	\end{subfigure}
	\hfill
	\begin{subfigure}[b]{0.49\textwidth}
		\centering
		\includegraphics[width=\linewidth]{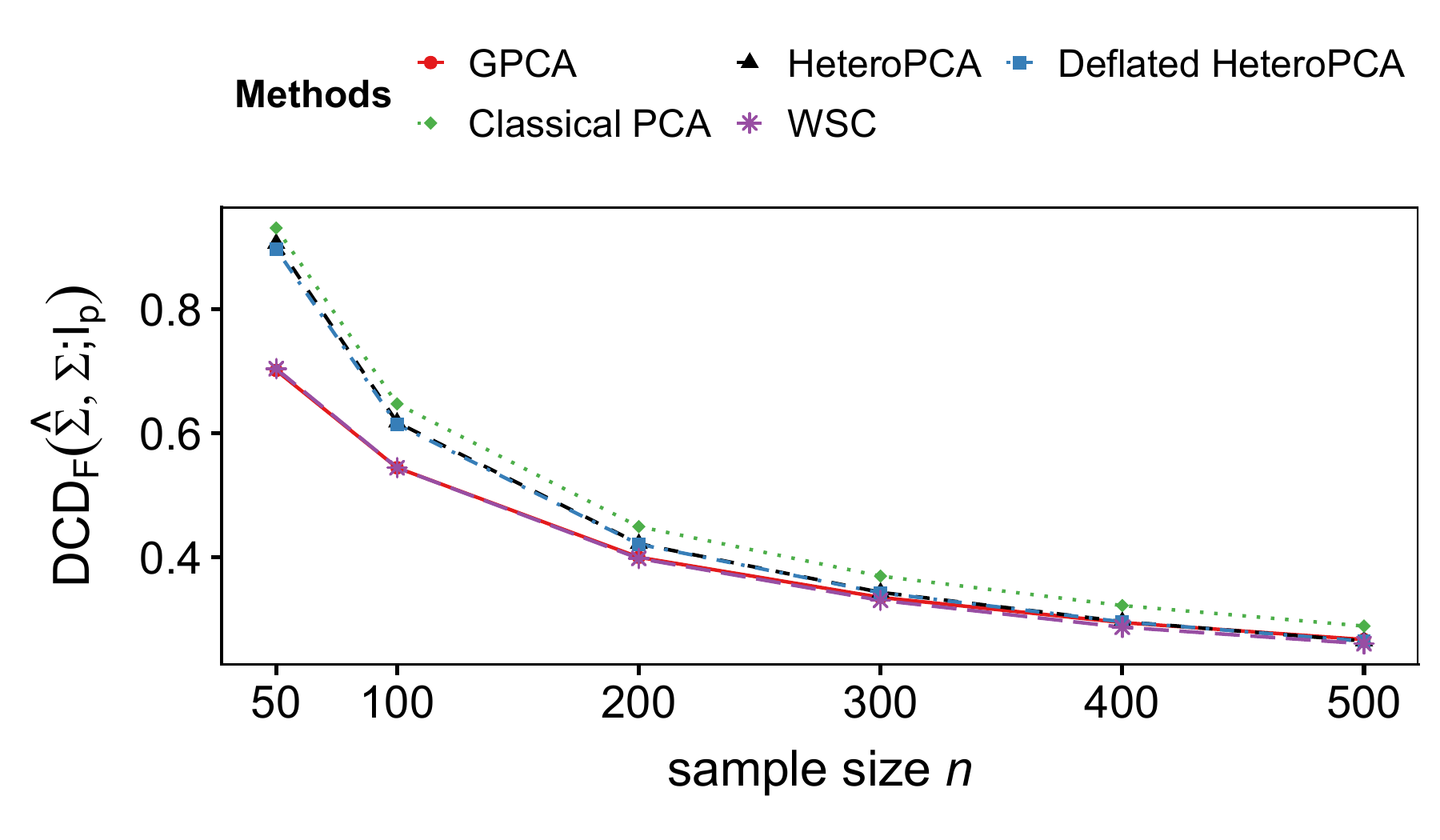}
	\end{subfigure}
	
	\caption{Effects of the sample size $n$ on estimation performance under Scenario 1 with Gaussian-distributed data. The four panels, from left to right and top to bottom, correspond to $\mathrm{DED}_F(\hat{\mathbf{\Gamma}}_k,\mathbf{\Gamma}_k)$, $\mathrm{DCD}_F(\hat{\mathbf{\Sigma}},\mathbf{\Sigma};\hat{\mathbf{\Gamma}}_k)$, $\mathrm{DJD}_F(\hat{\mathbf{\Gamma}}_k,\hat{\mathbf{\Sigma}})$, and $\mathrm{DCD}_F(\hat{\mathbf{\Sigma}},\mathbf{\Sigma};\mathbf{I}_p)$, respectively. The dimension is $p=200$, the nonzero signal eigenvalues are $(9,6,5)$, the noise variance is $\phi^2=0.5$, and the rank is $k=3$.}
	\label{fig:sim4_sample_size}
\end{figure}
\begin{figure}[htbp]
	\centering
	\begin{subfigure}[b]{0.49\textwidth}
		\centering
		\includegraphics[width=\linewidth]{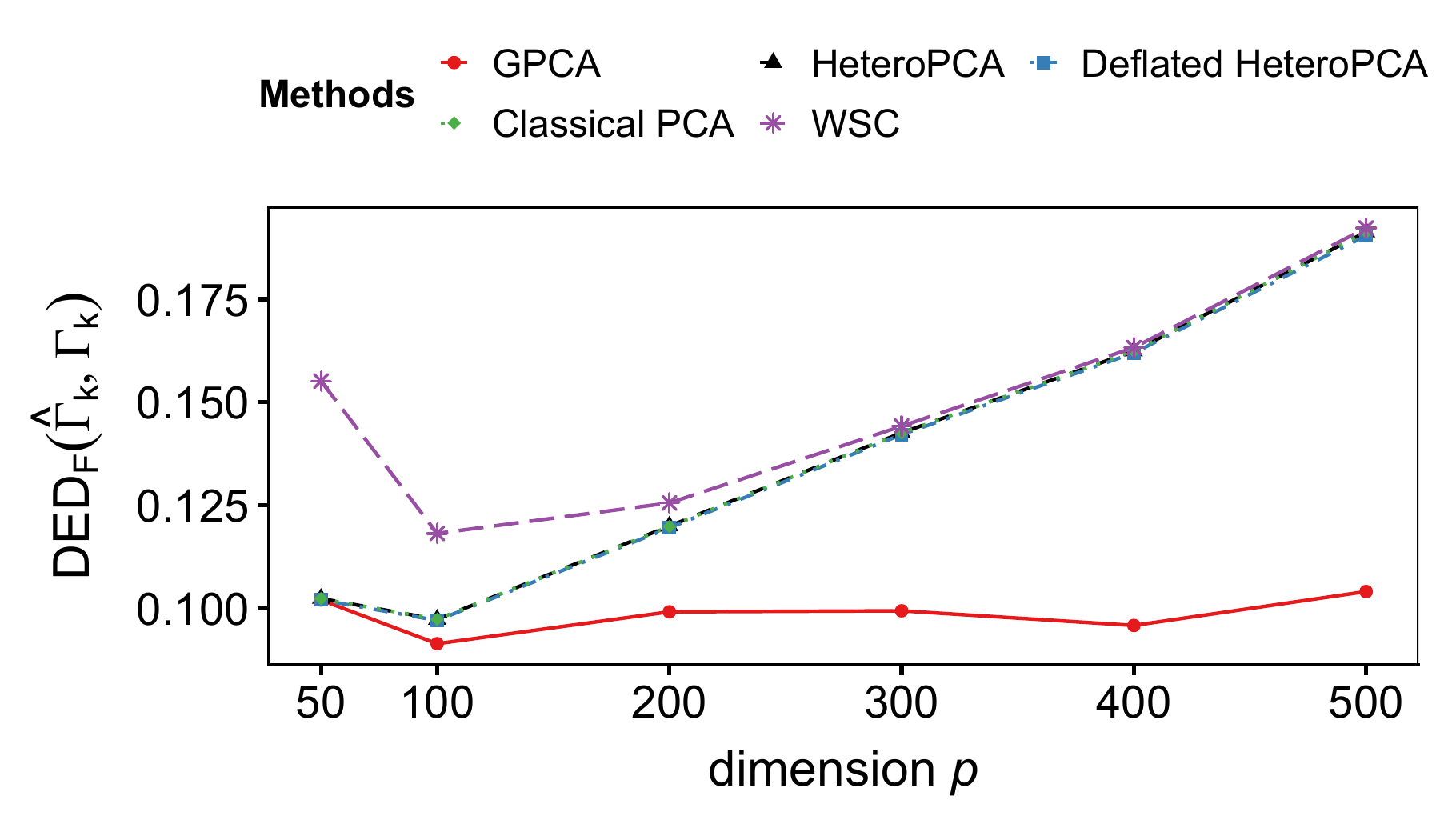}
	\end{subfigure}
	\hfill
	\begin{subfigure}[b]{0.49\textwidth}
		\centering
		\includegraphics[width=\linewidth]{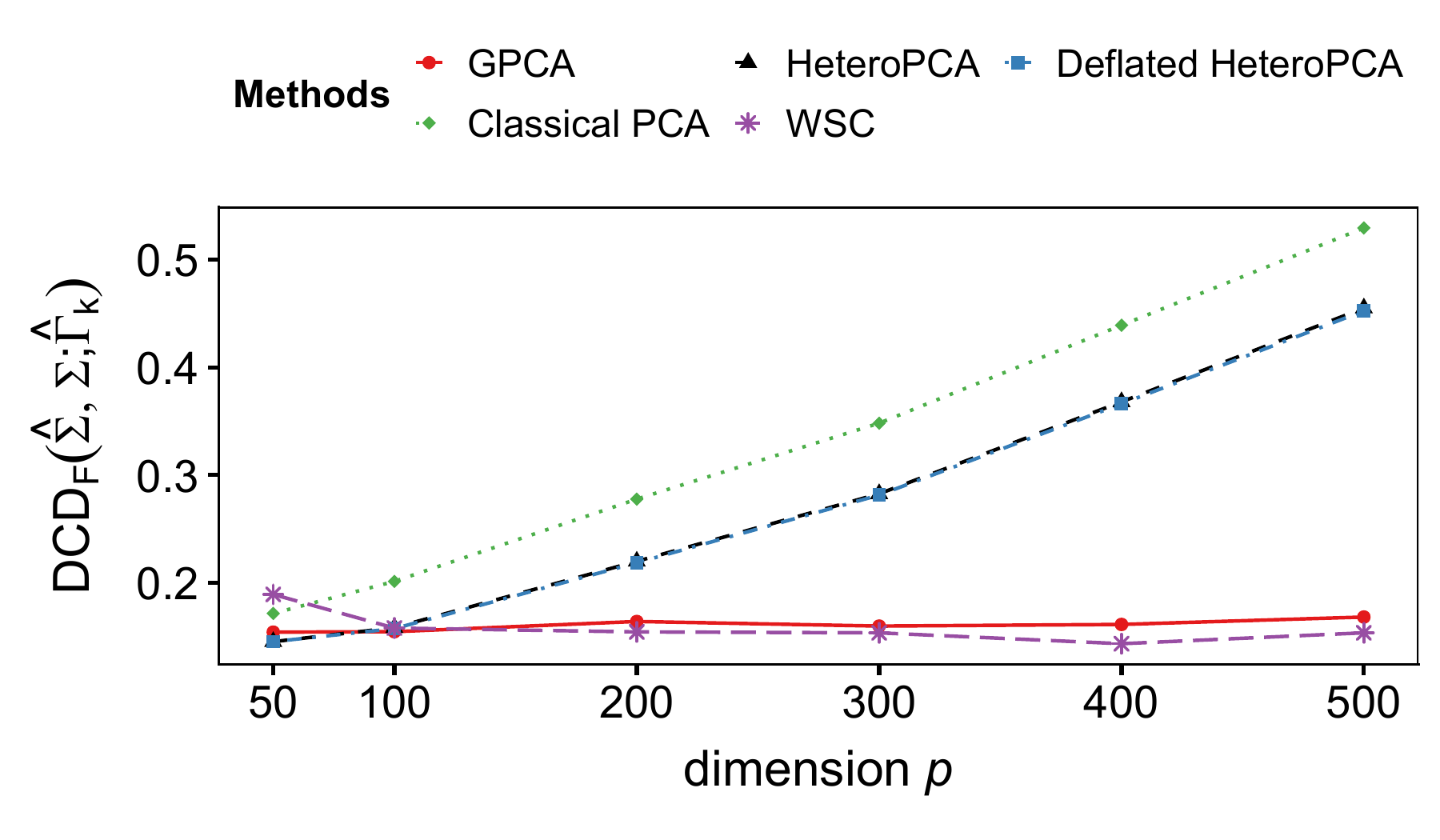}
	\end{subfigure}
	
	\begin{subfigure}[b]{0.49\textwidth}
		\centering
		\includegraphics[width=\linewidth]{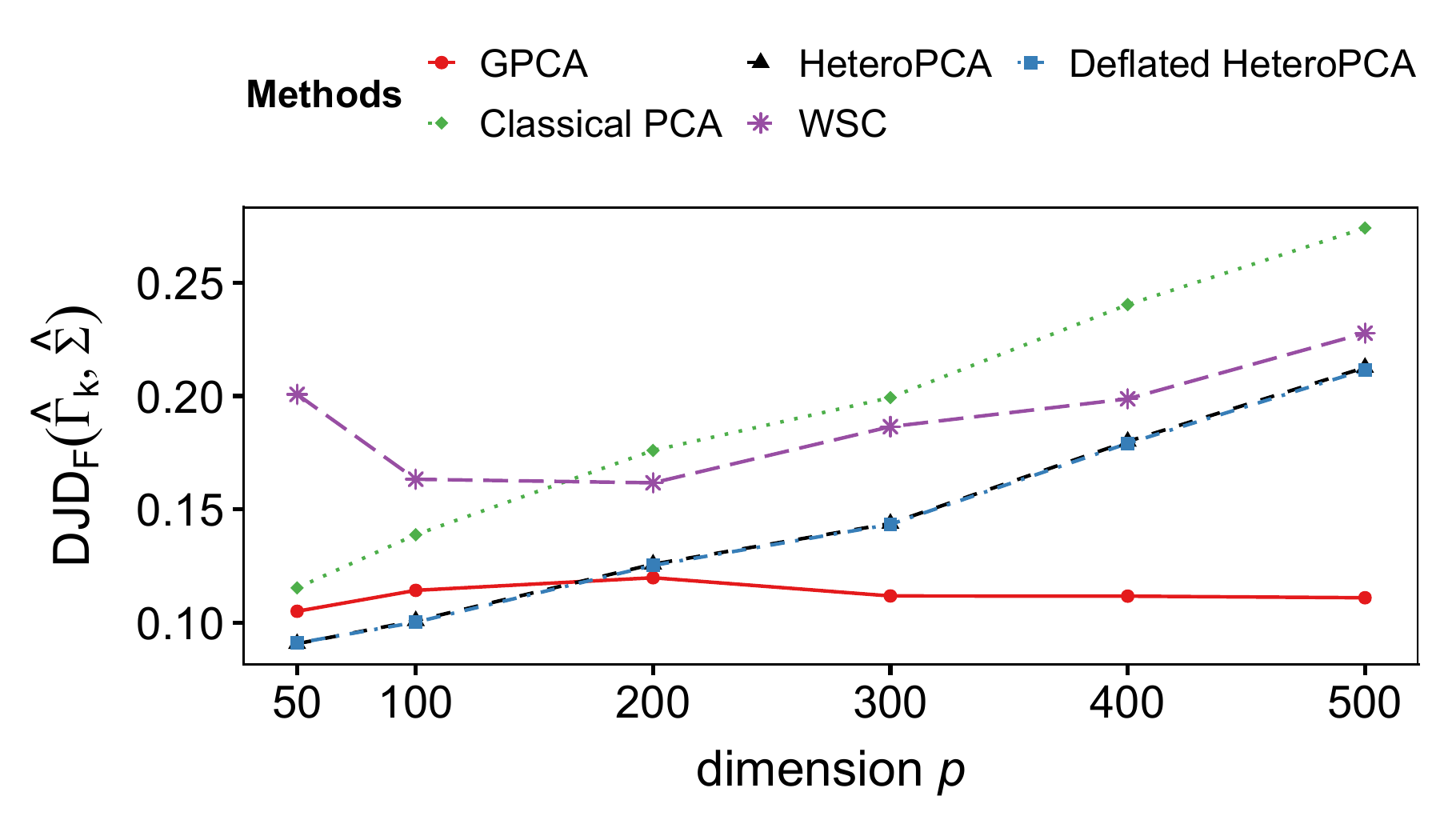}
	\end{subfigure}
	\hfill
	\begin{subfigure}[b]{0.49\textwidth}
		\centering
		\includegraphics[width=\linewidth]{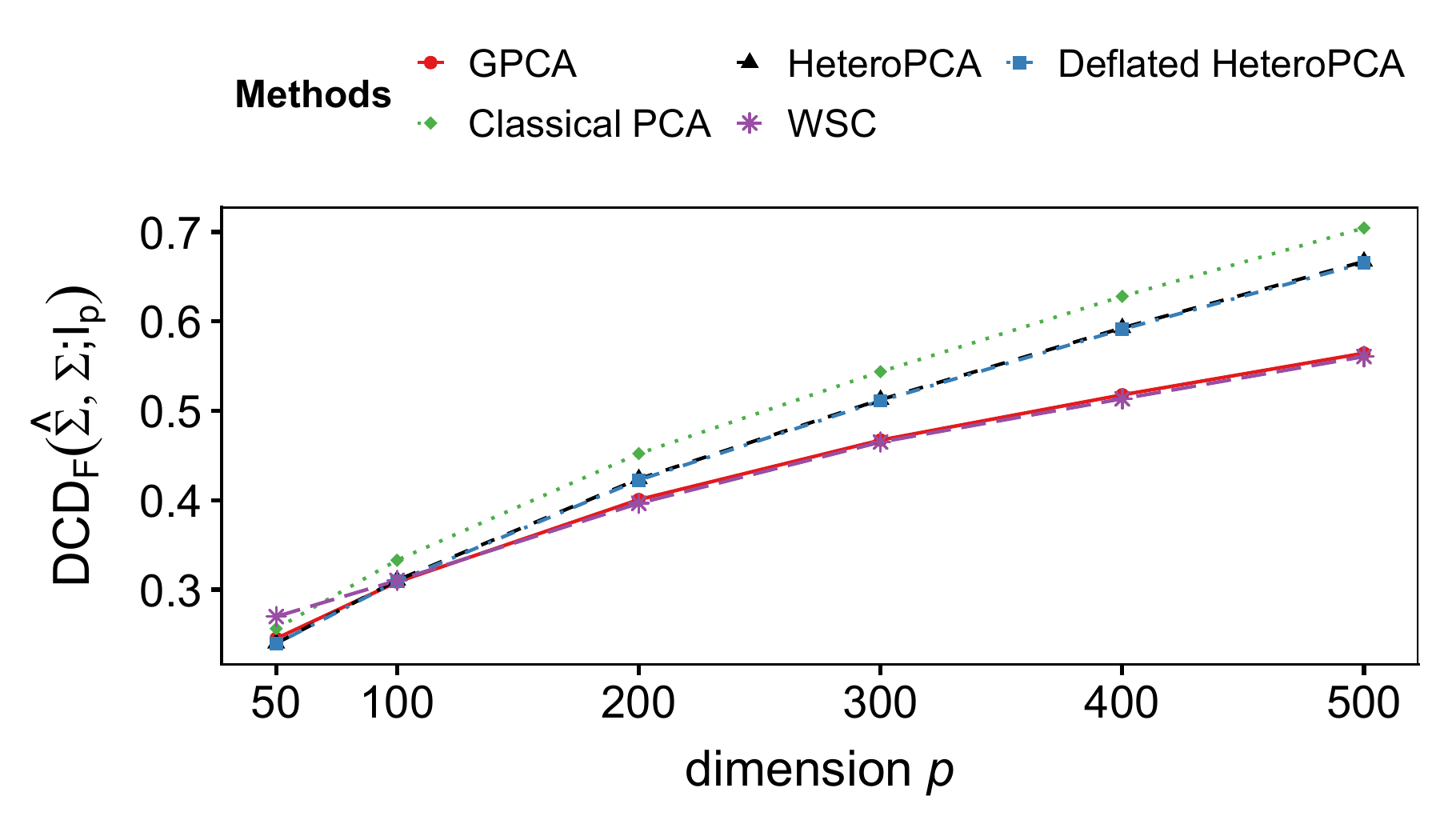}
	\end{subfigure}
	
	\caption{Effects of the dimension $p$ on estimation performance under Scenario 1 with Gaussian-distributed data. The sample size is $n=200$, the nonzero signal eigenvalues are $(9,6,5)$, the noise variance is $\phi^2=0.5$, and the rank is $k=3$.}
	\label{fig:sim4_dimension}
\end{figure}
\begin{figure}[htbp]
	\centering
	\begin{subfigure}[b]{0.49\textwidth}
		\centering
		\includegraphics[width=\linewidth]{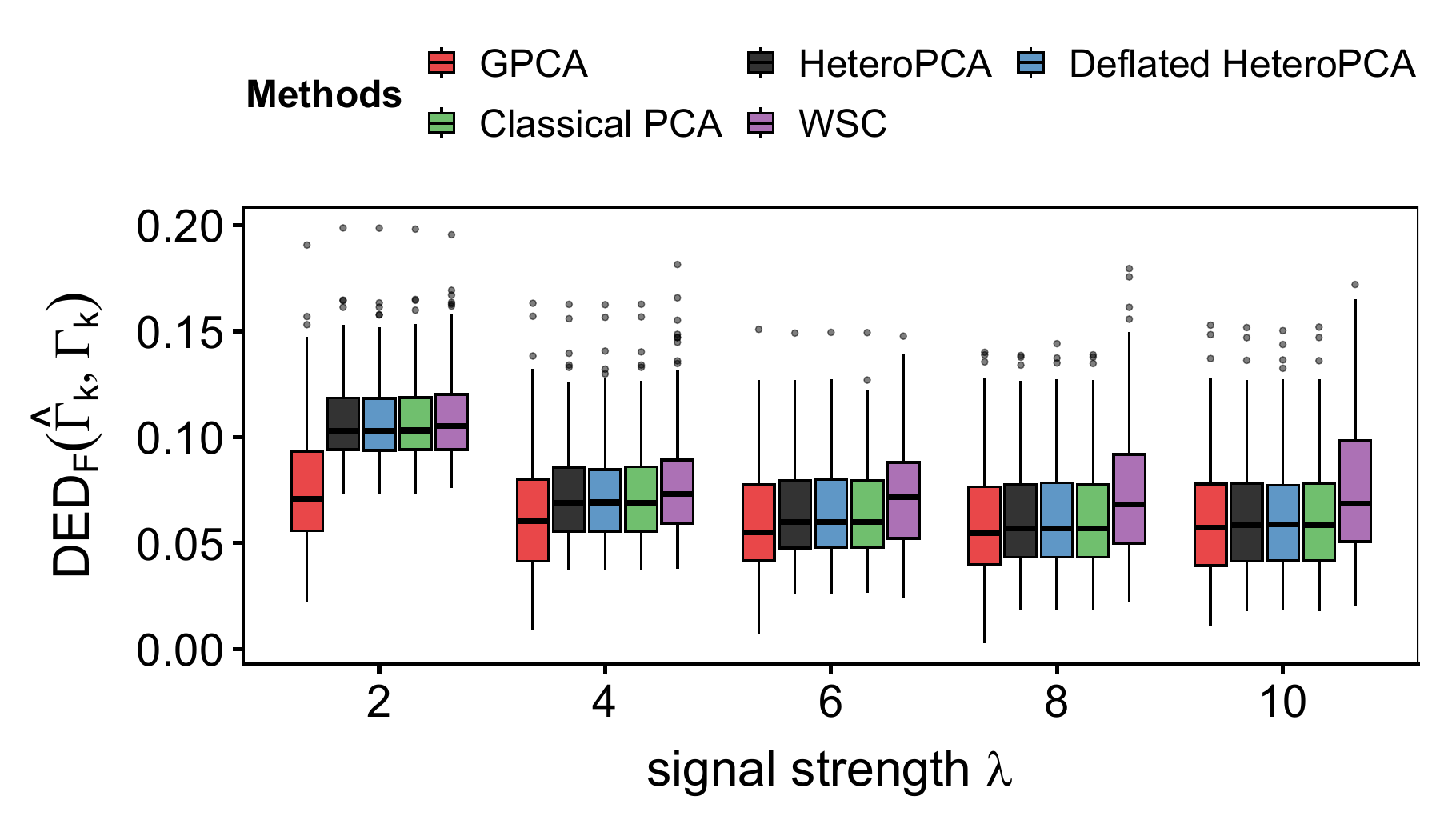}
	\end{subfigure}
	\hfill
	\begin{subfigure}[b]{0.49\textwidth}
		\centering
		\includegraphics[width=\linewidth]{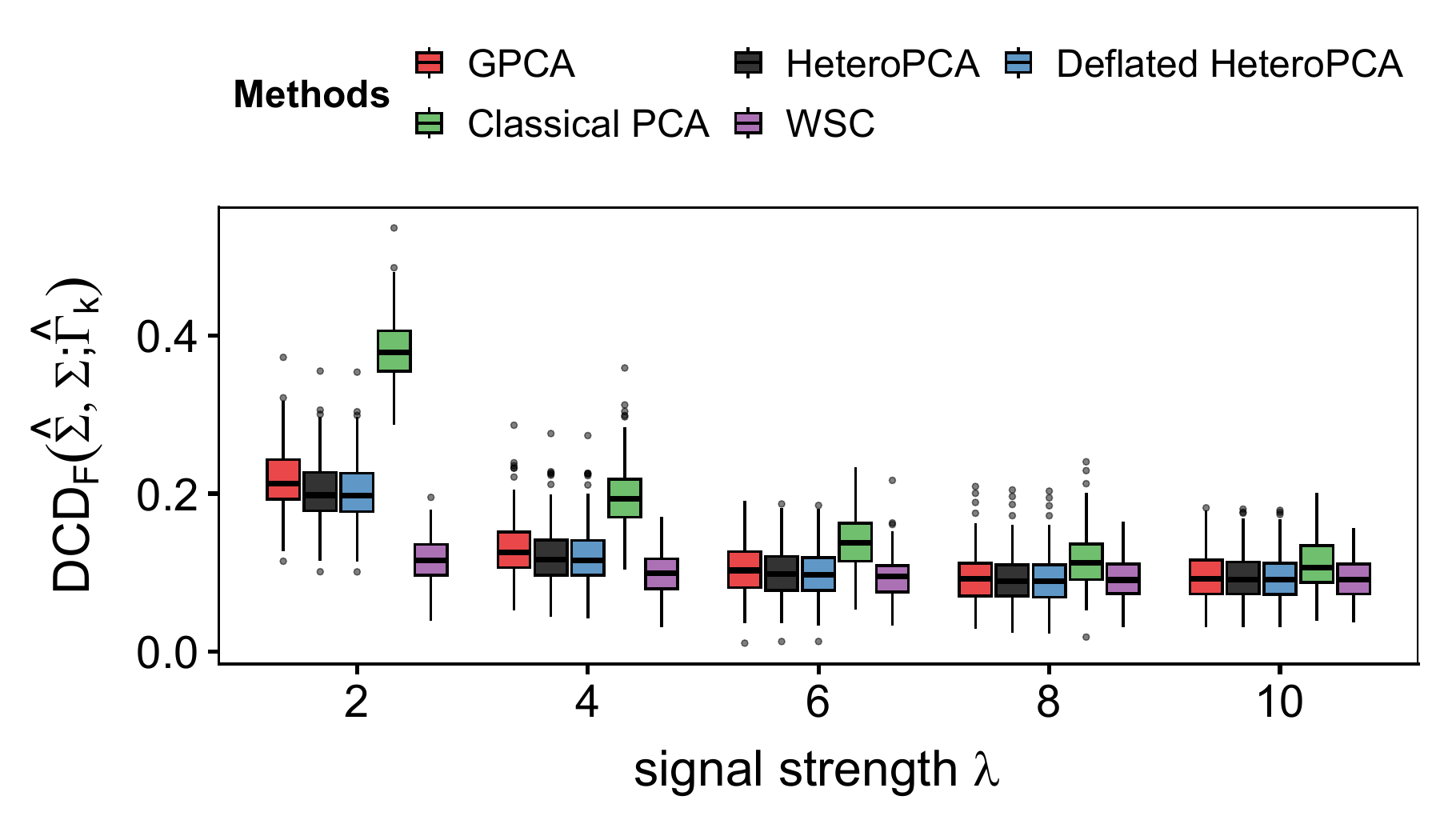}
	\end{subfigure}
	
	\begin{subfigure}[b]{0.49\textwidth}
		\centering
		\includegraphics[width=\linewidth]{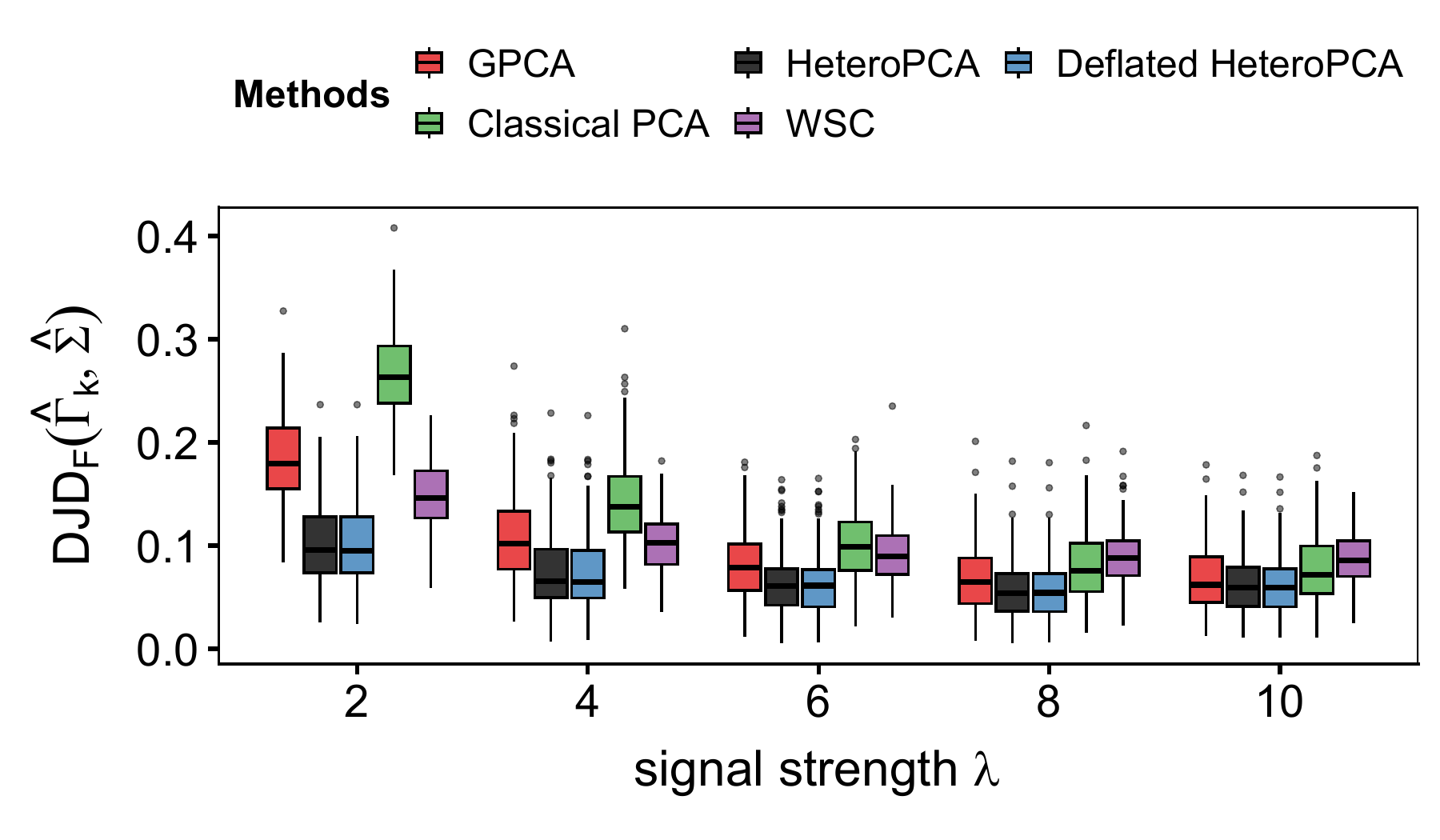}
	\end{subfigure}
	\hfill
	\begin{subfigure}[b]{0.49\textwidth}
		\centering
		\includegraphics[width=\linewidth]{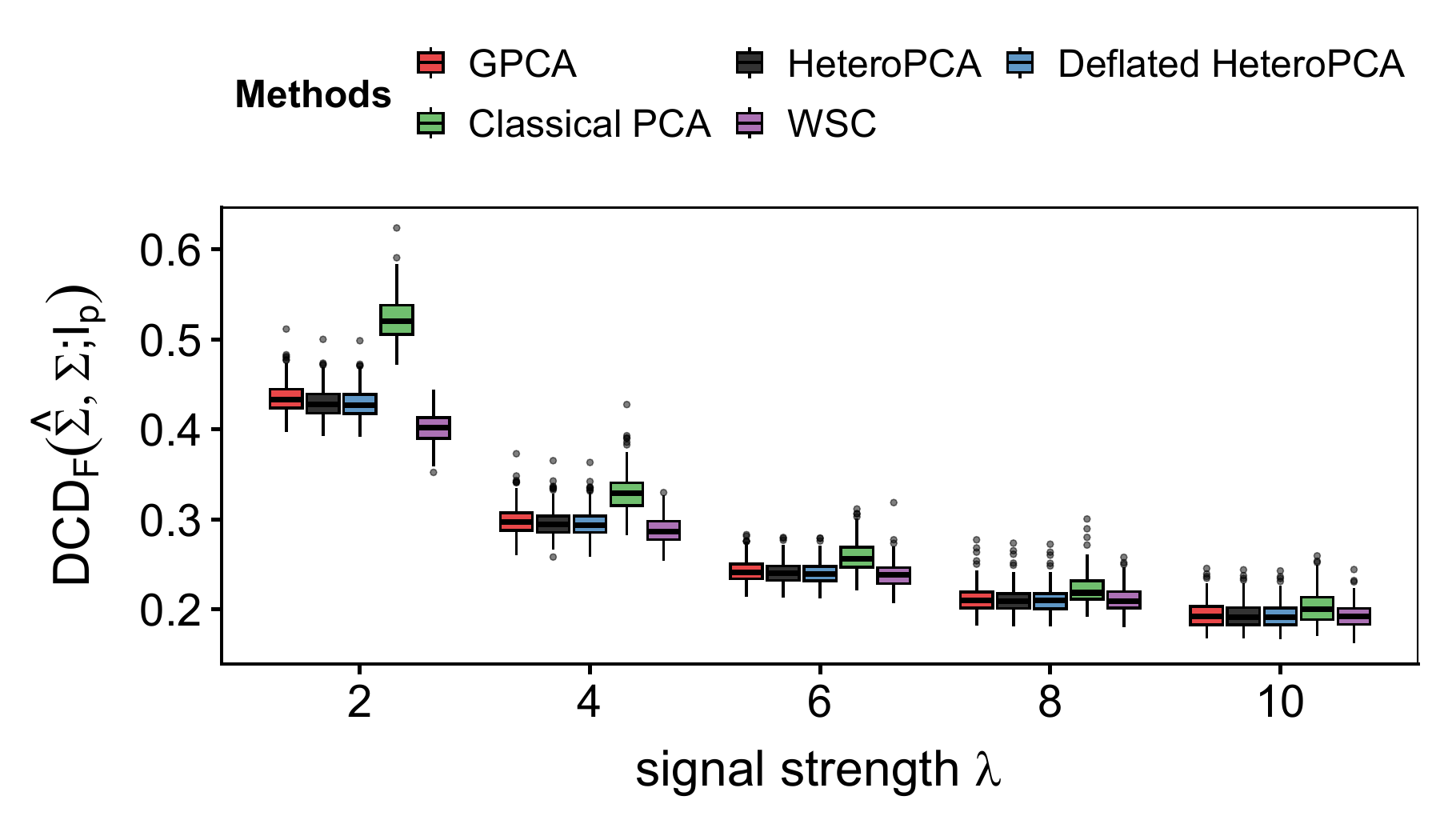}
	\end{subfigure}
	
	\caption{Effects of the signal strength $\lambda$ on estimation performance under Scenario 1 with Gaussian-distributed data. The sample size is $n=500$, the dimension is $p=200$, the nonzero signal eigenvalues are \((1.8\lambda,1.2\lambda,\lambda)\), the noise variance is $\phi^2=0.5$, and the rank is $k=3$.}
	\label{fig:sim4_lambda_low}
\end{figure}
\begin{figure}[htbp]
	\centering
	\begin{subfigure}[b]{0.49\textwidth}
		\centering
		\includegraphics[width=\linewidth]{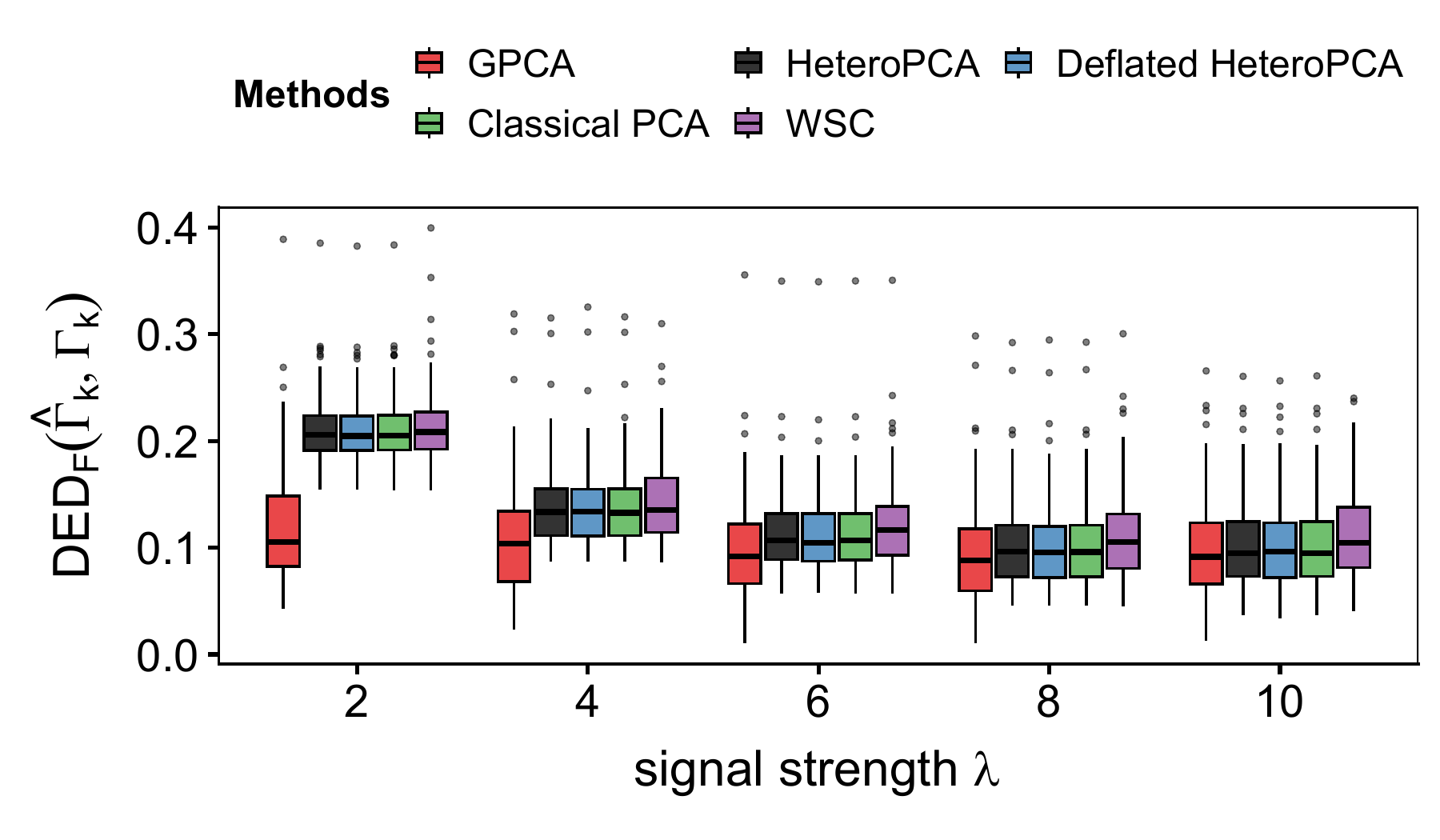}
	\end{subfigure}
	\hfill
	\begin{subfigure}[b]{0.49\textwidth}
		\centering
		\includegraphics[width=\linewidth]{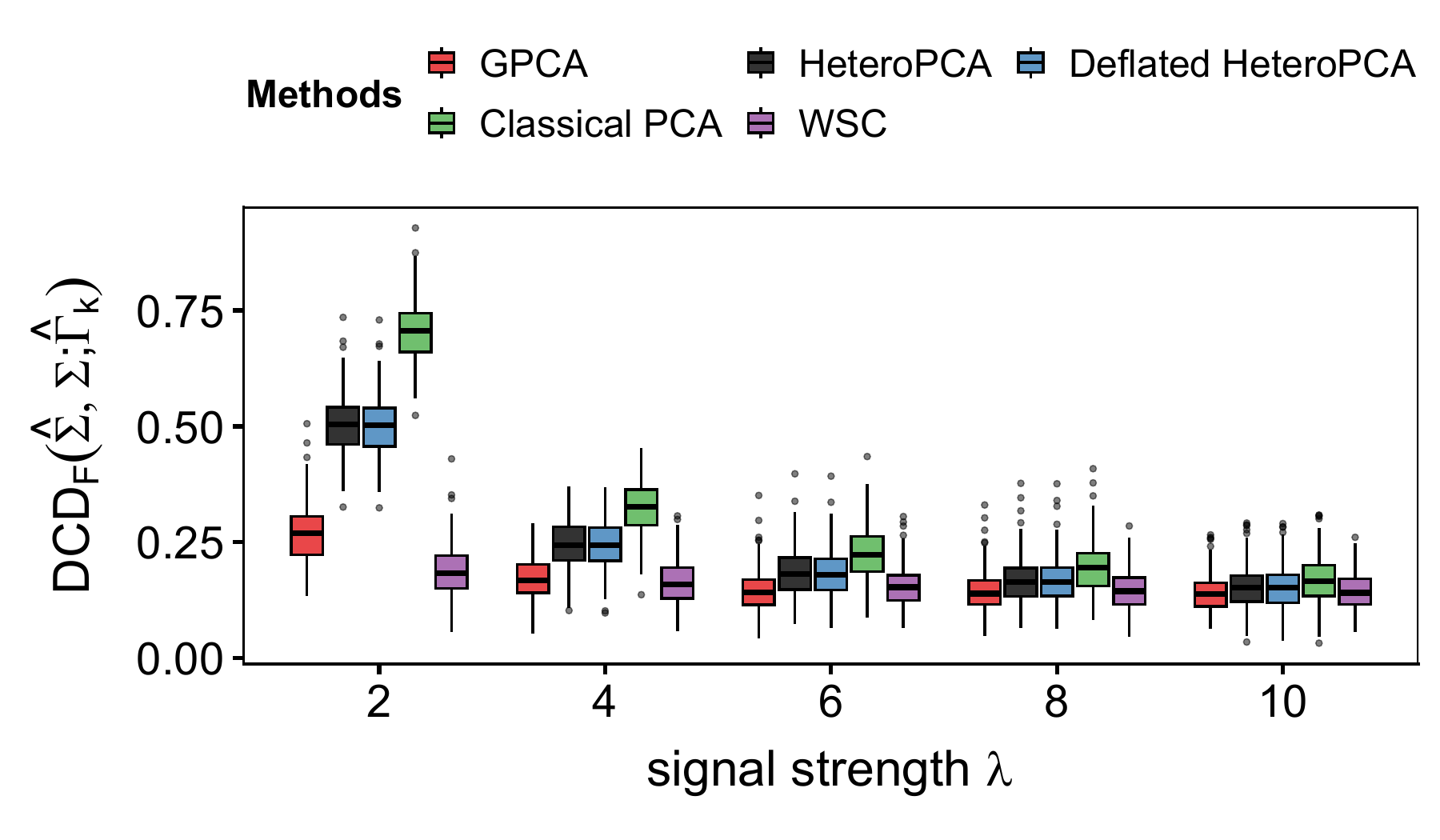}
	\end{subfigure}
	
	\begin{subfigure}[b]{0.49\textwidth}
		\centering
		\includegraphics[width=\linewidth]{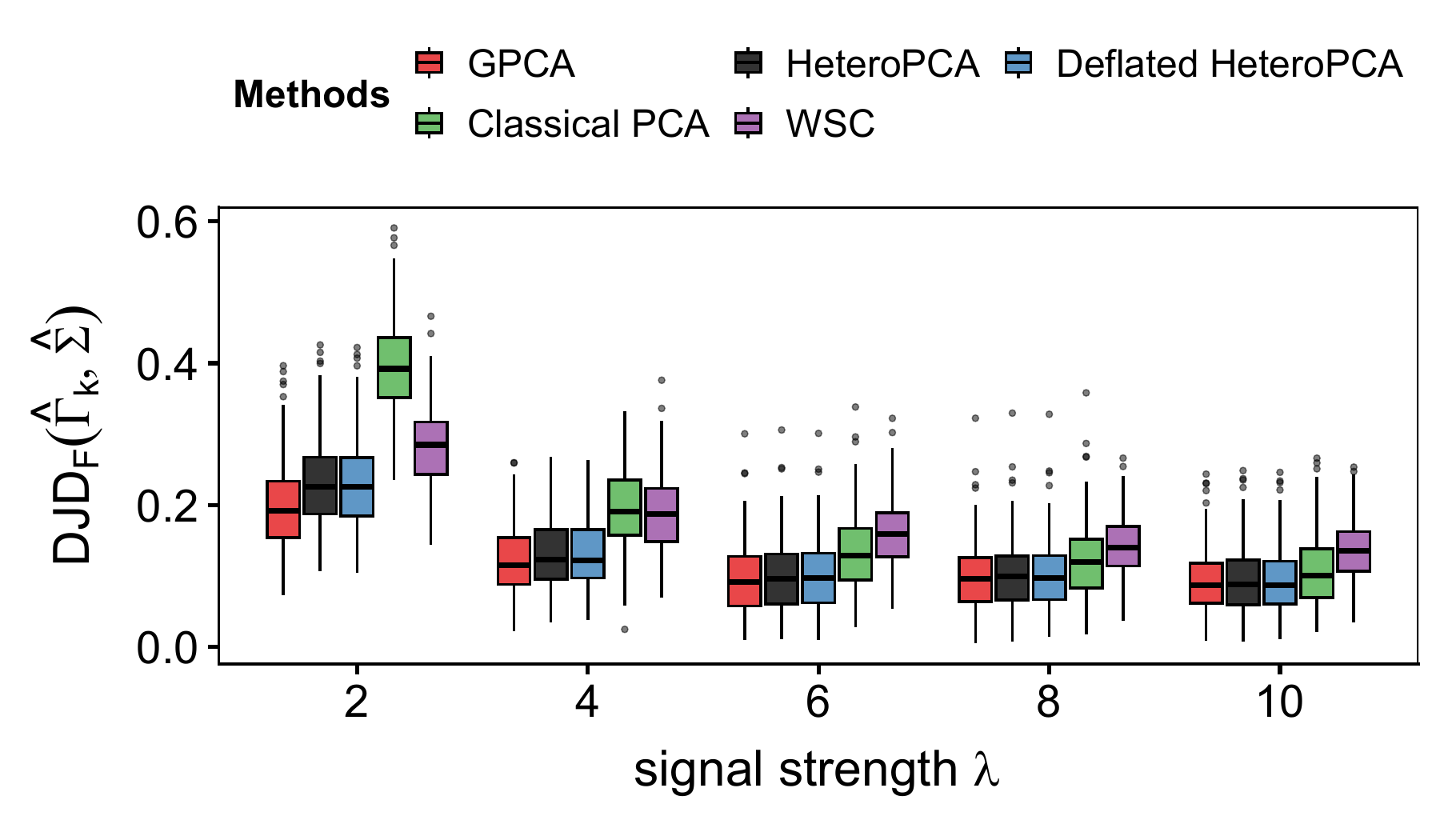}
	\end{subfigure}
	\hfill
	\begin{subfigure}[b]{0.49\textwidth}
		\centering
		\includegraphics[width=\linewidth]{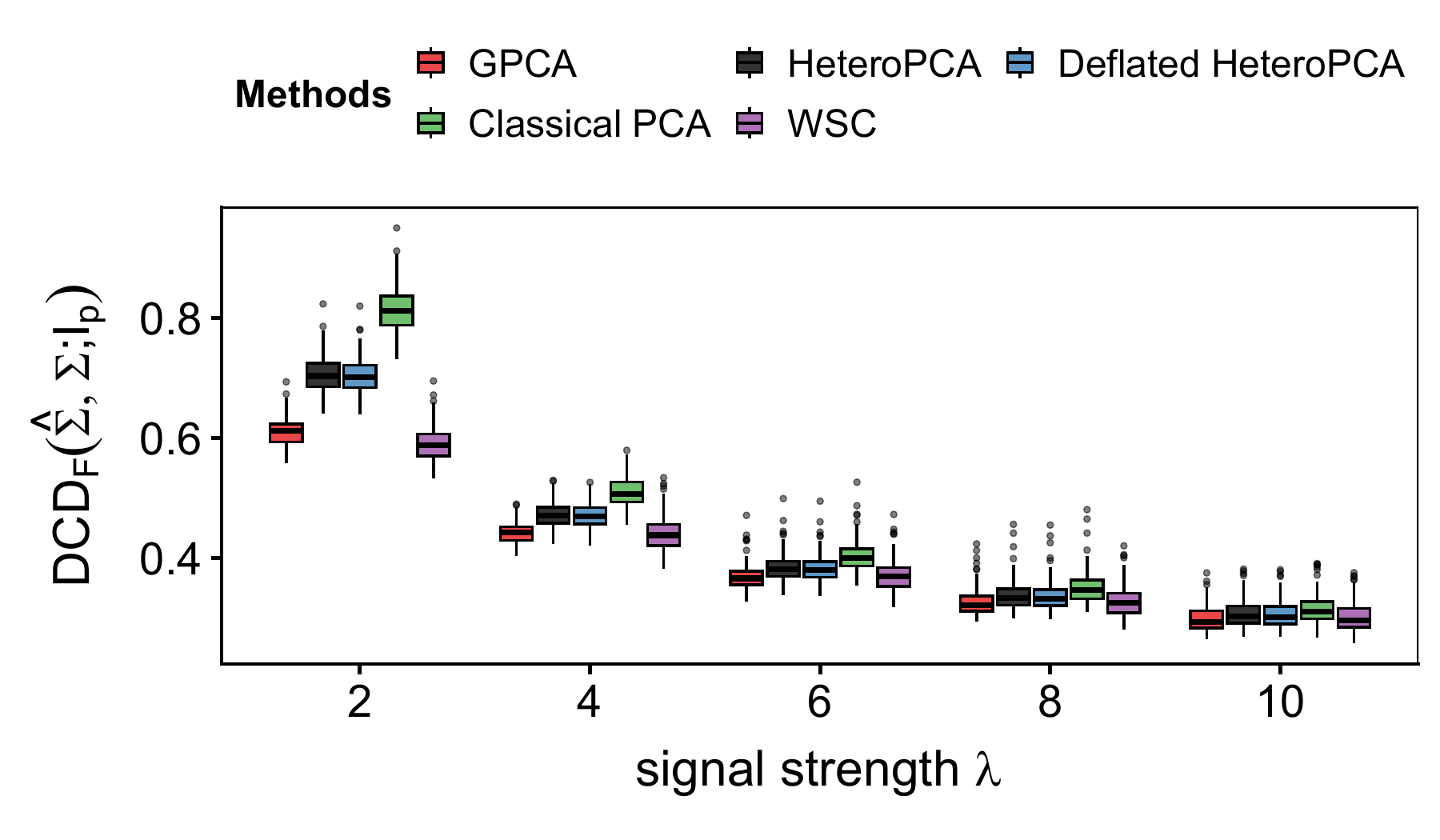}
	\end{subfigure}
	
	\caption{Effects of the signal strength $\lambda$ on estimation performance under Scenario 1 with Gaussian-distributed data. The sample size is $n=200$, the dimension is $p=200$, the nonzero signal eigenvalues are \((1.8\lambda,1.2\lambda,\lambda)\), the noise variance is $\phi^2=0.5$, and the rank is $k=3$.}
	\label{fig:sim4_lambda_middle}
\end{figure}
\begin{figure}[htbp]
	\centering
	\begin{subfigure}[b]{0.49\textwidth}
		\centering
		\includegraphics[width=\linewidth]{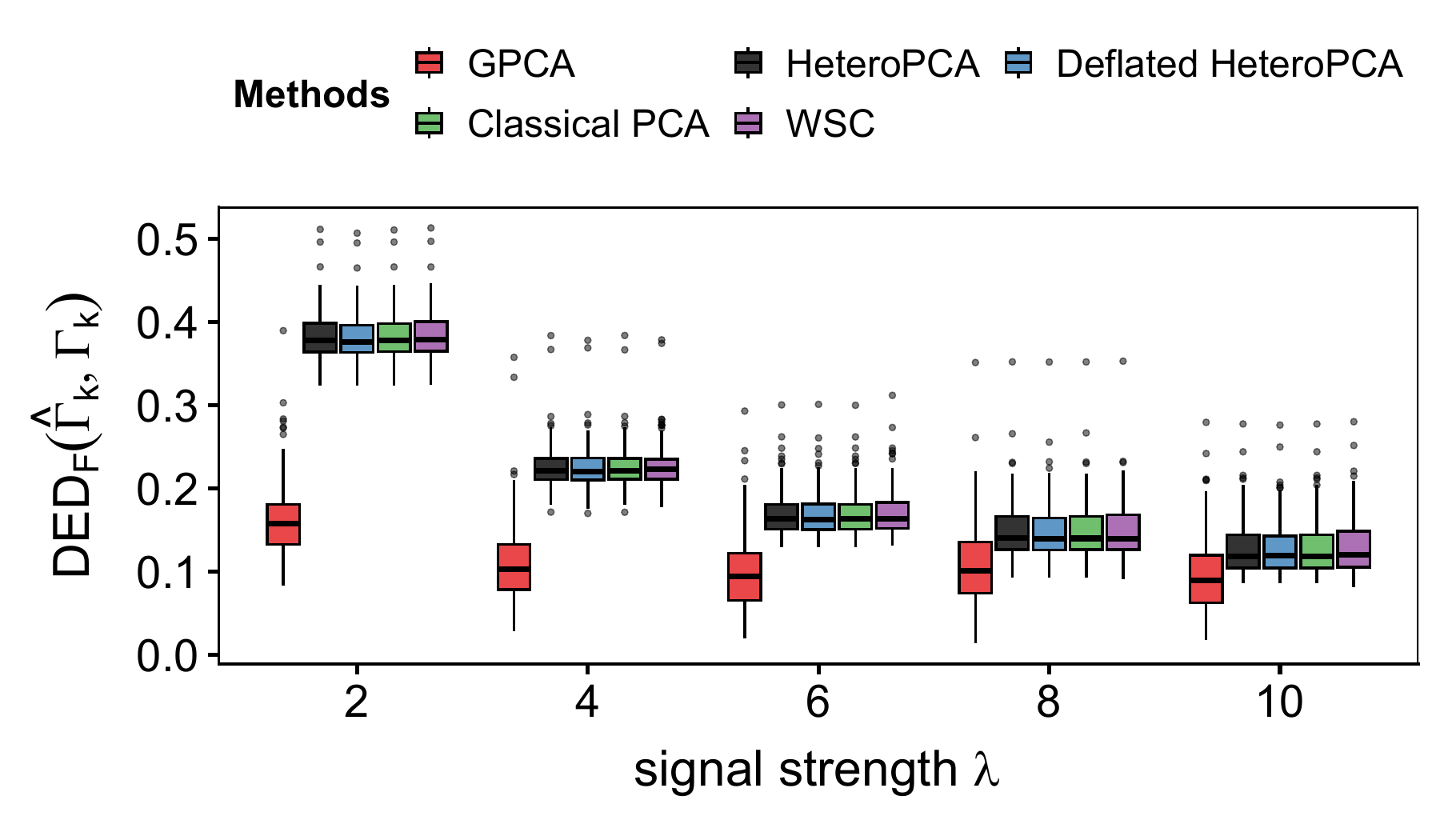}
	\end{subfigure}
	\hfill
	\begin{subfigure}[b]{0.49\textwidth}
		\centering
		\includegraphics[width=\linewidth]{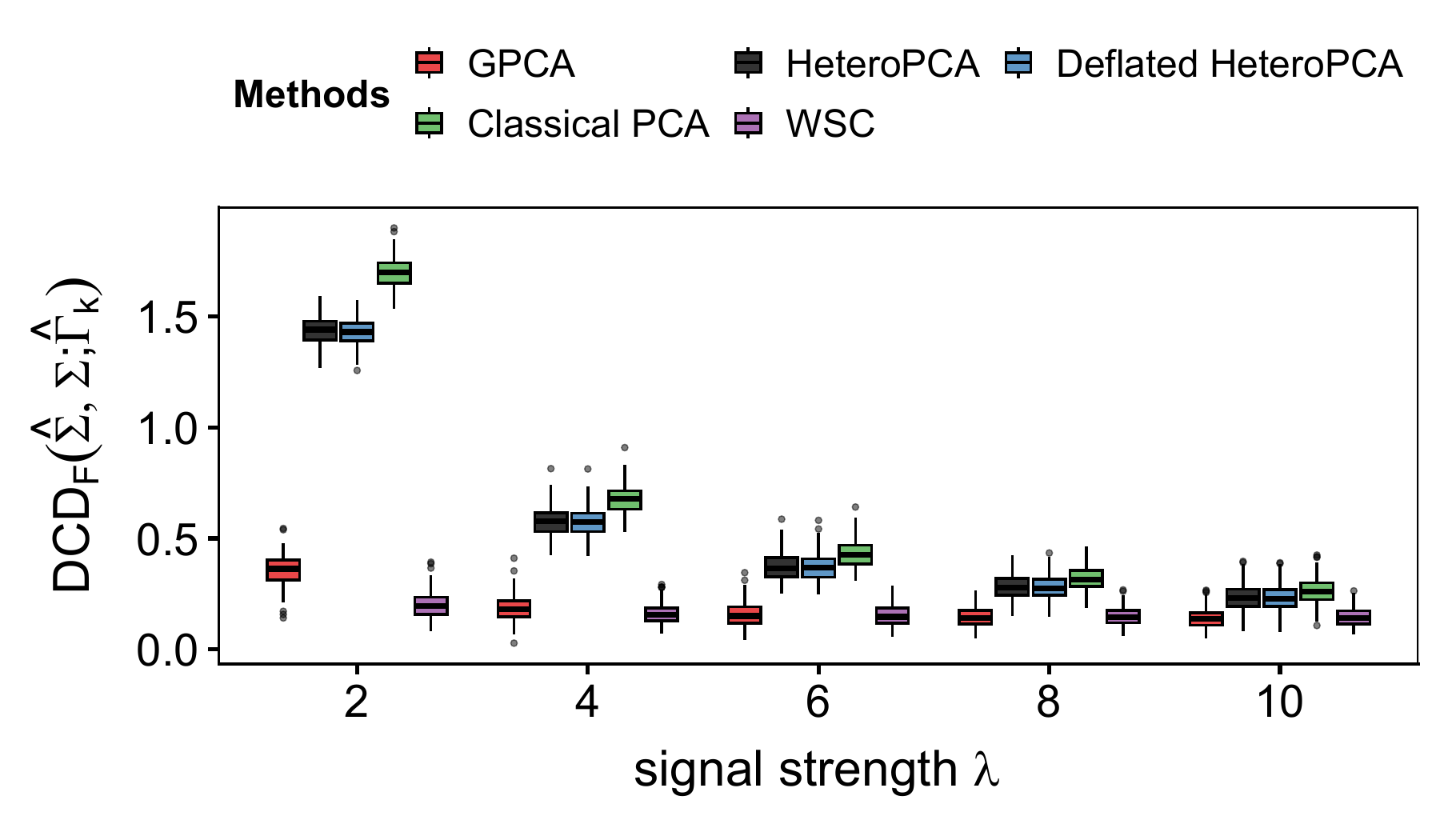}
	\end{subfigure}
	
	\begin{subfigure}[b]{0.49\textwidth}
		\centering
		\includegraphics[width=\linewidth]{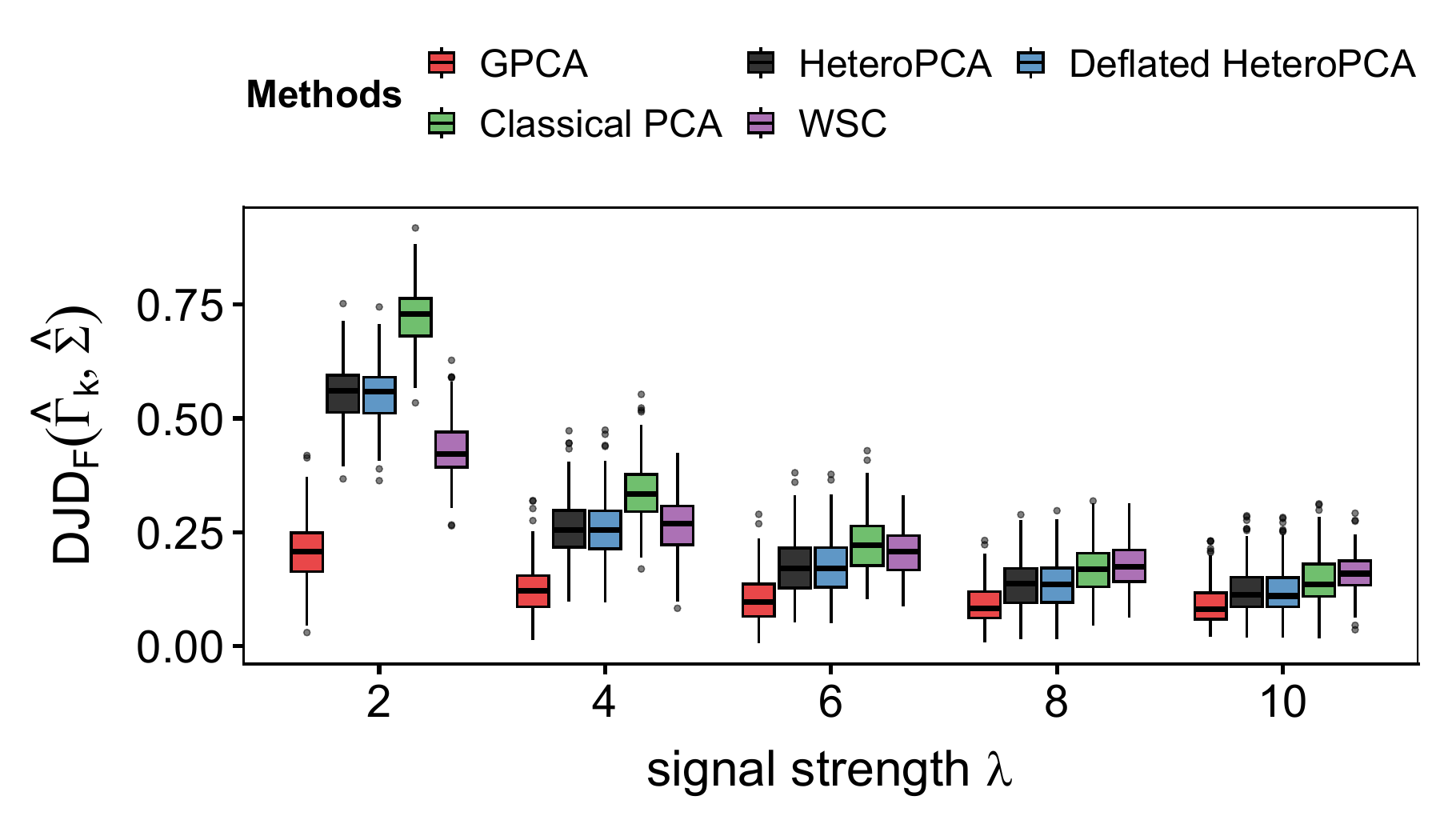}
	\end{subfigure}
	\hfill
	\begin{subfigure}[b]{0.49\textwidth}
		\centering
		\includegraphics[width=\linewidth]{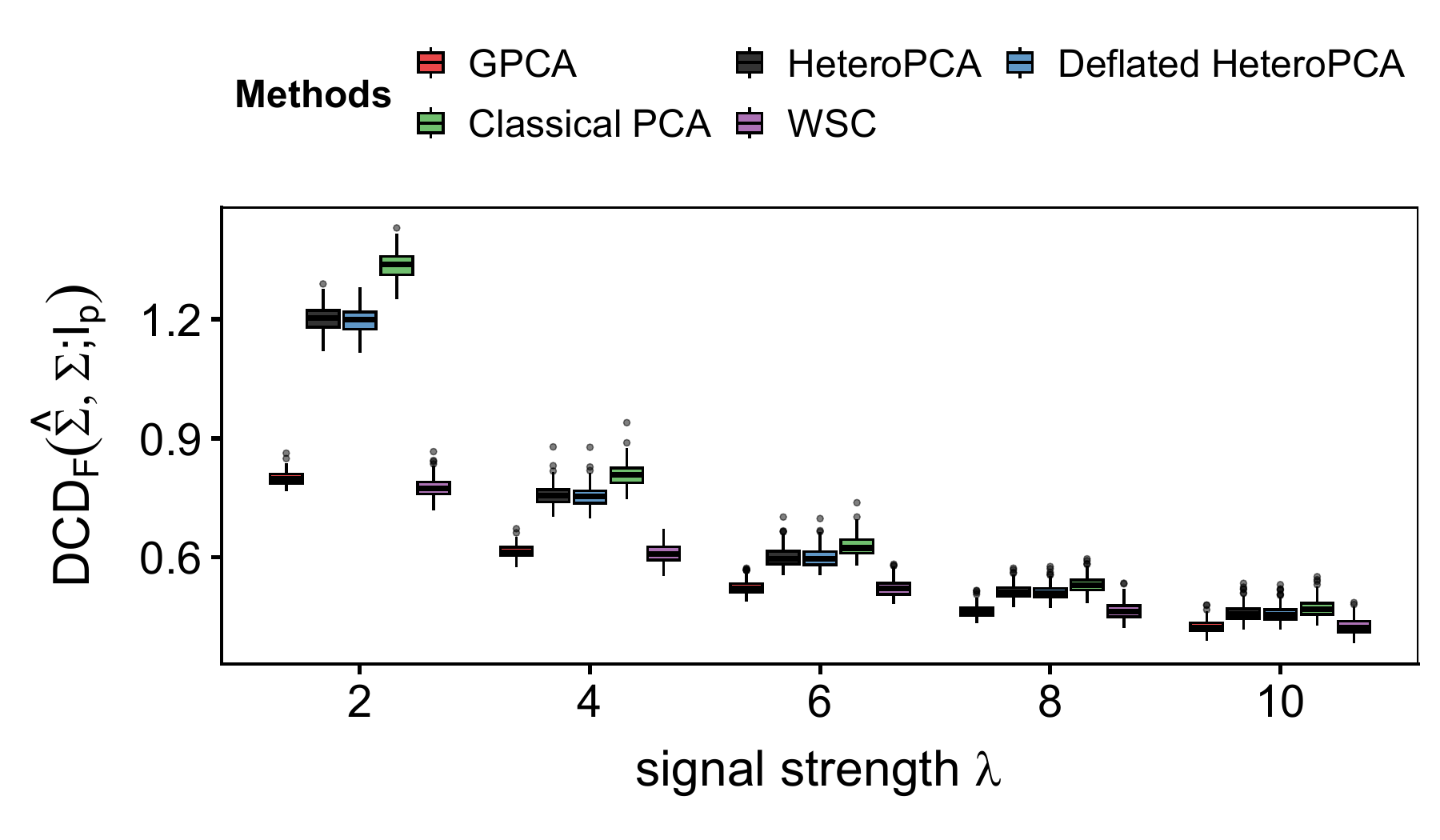}
	\end{subfigure}
	
	\caption{Effects of the signal strength $\lambda$ on estimation performance under Scenario 1 with Gaussian-distributed data. The sample size is $n=200$, the dimension is $p=500$, the nonzero signal eigenvalues are \((1.8\lambda,1.2\lambda,\lambda)\), the noise variance is $\phi^2=0.5$, and the rank is $k=3$.}
	\label{fig:sim4_lambda_high}
\end{figure}
\begin{figure}[htbp]
	\centering
	\begin{subfigure}[b]{0.49\textwidth}
		\centering
		\includegraphics[width=\linewidth]{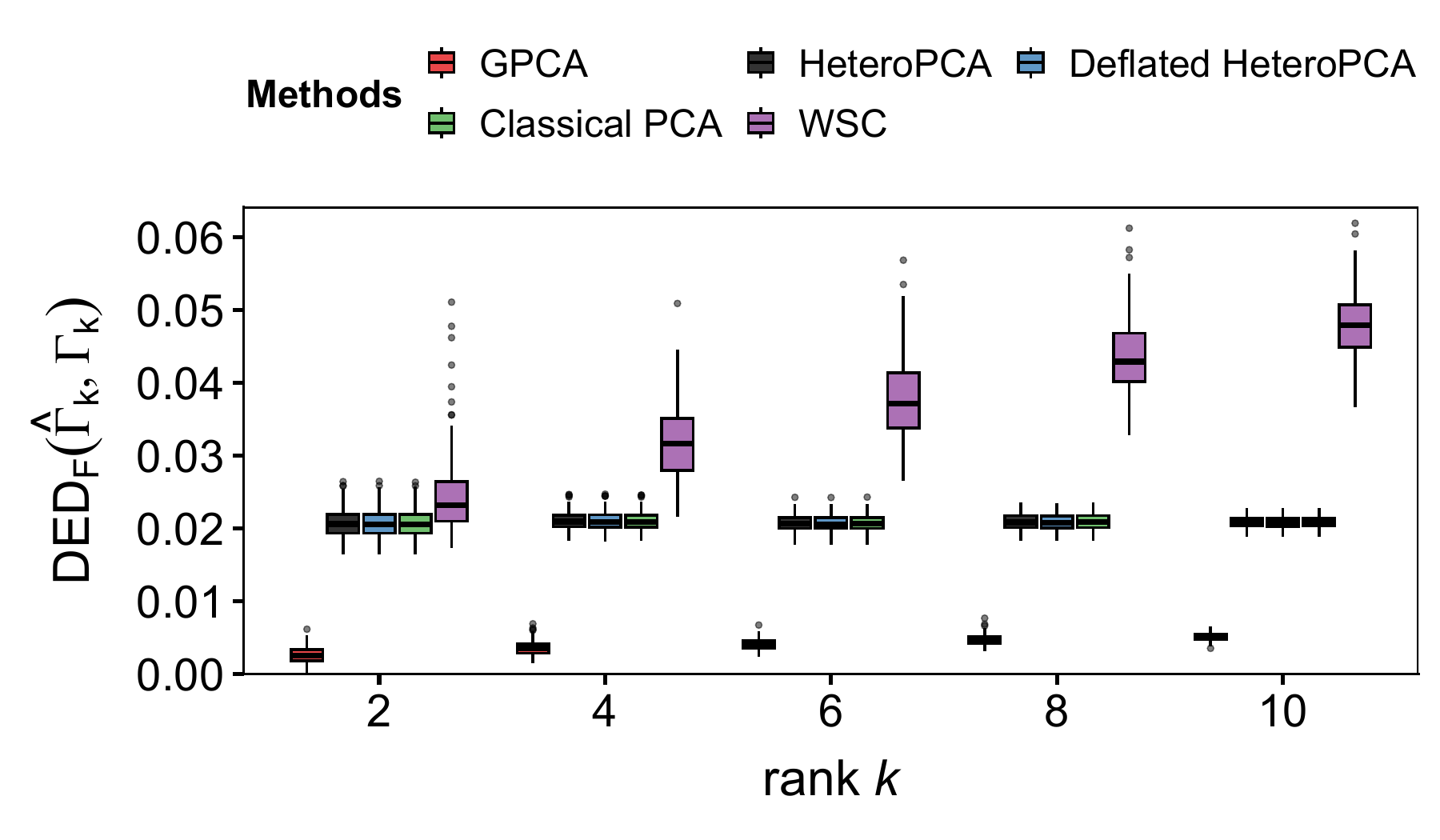}
	\end{subfigure}
	\hfill
	\begin{subfigure}[b]{0.49\textwidth}
		\centering
		\includegraphics[width=\linewidth]{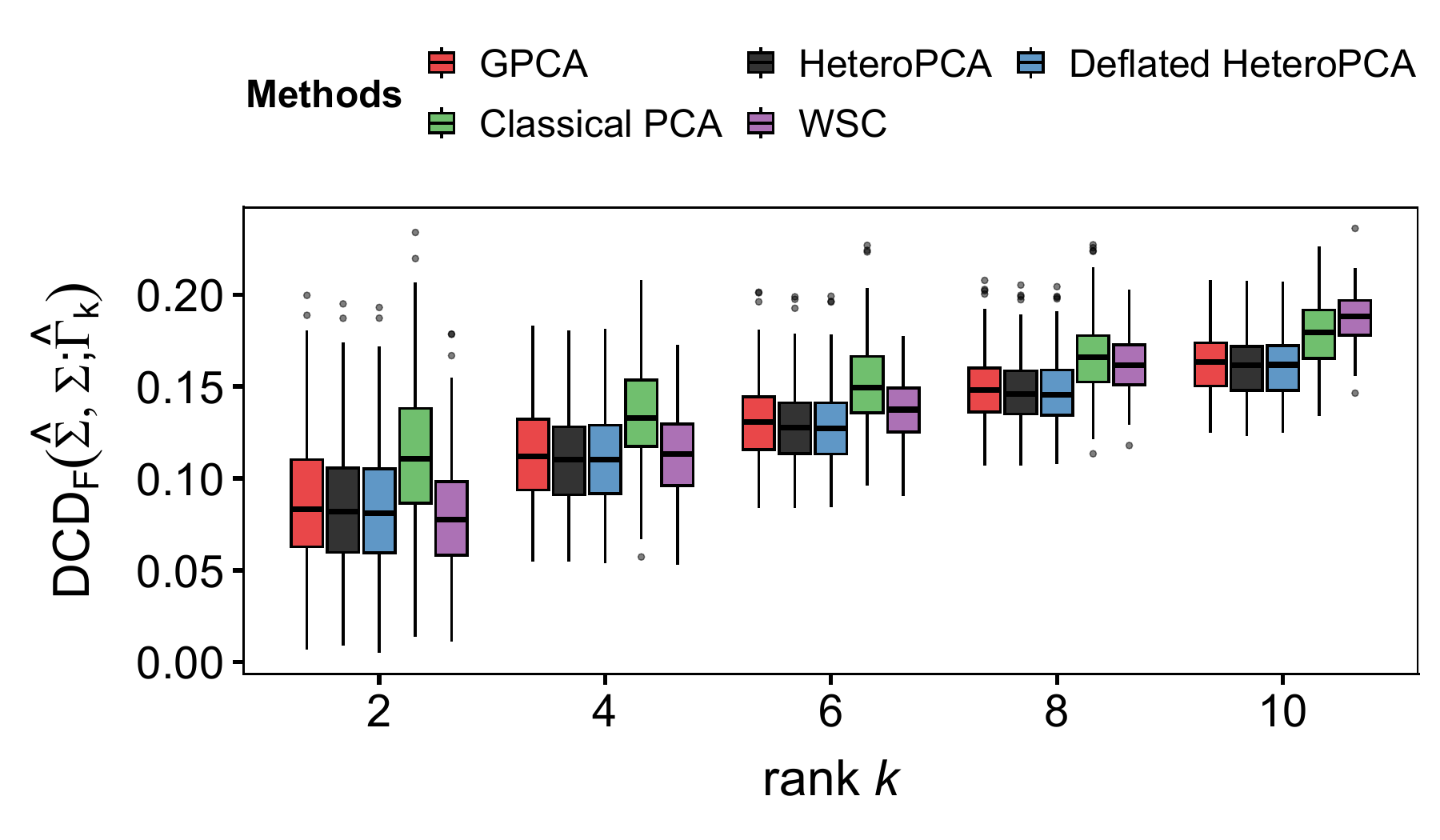}
	\end{subfigure}
	
	\begin{subfigure}[b]{0.49\textwidth}
		\centering
		\includegraphics[width=\linewidth]{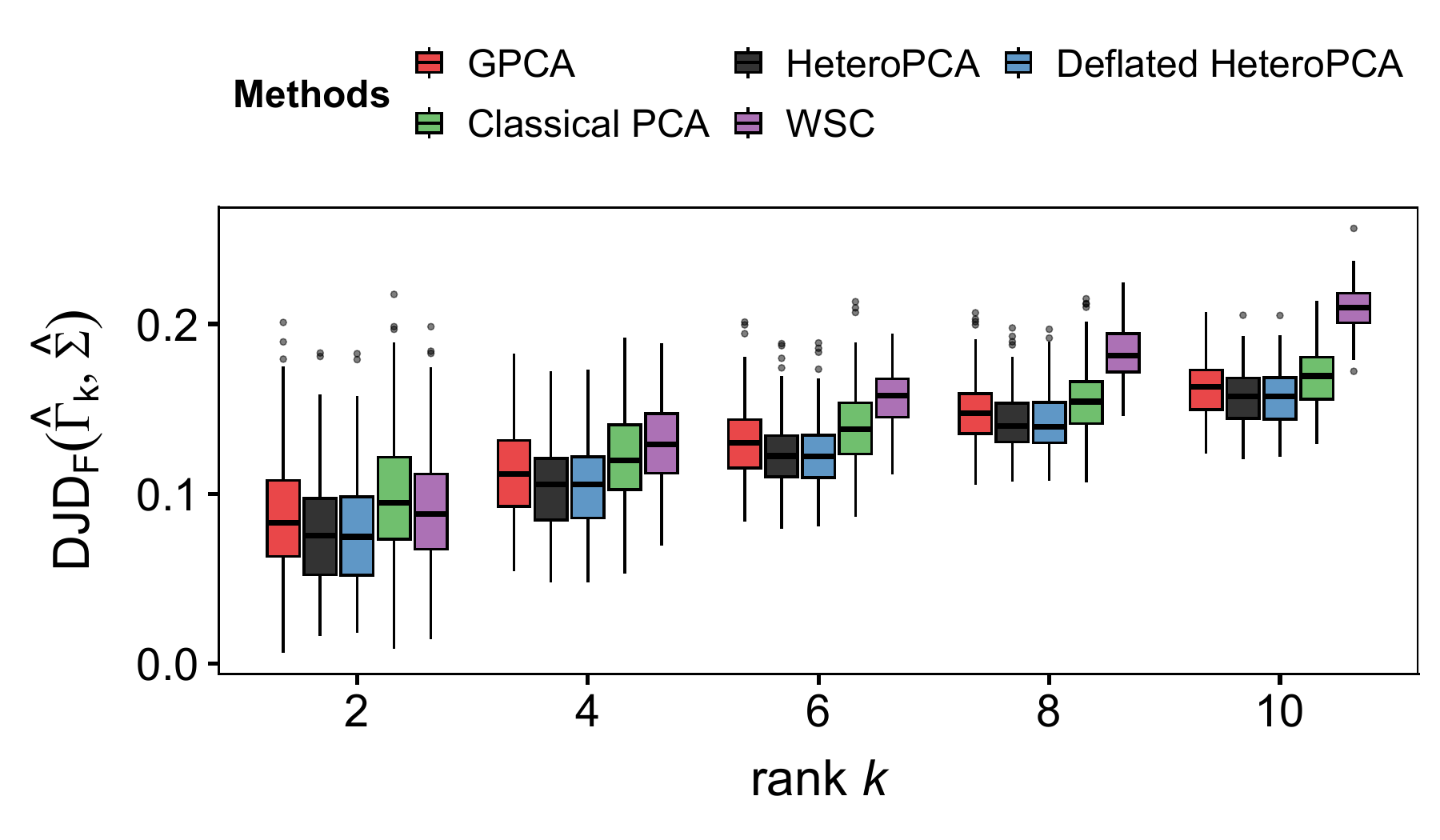}
	\end{subfigure}
	\hfill
	\begin{subfigure}[b]{0.49\textwidth}
		\centering
		\includegraphics[width=\linewidth]{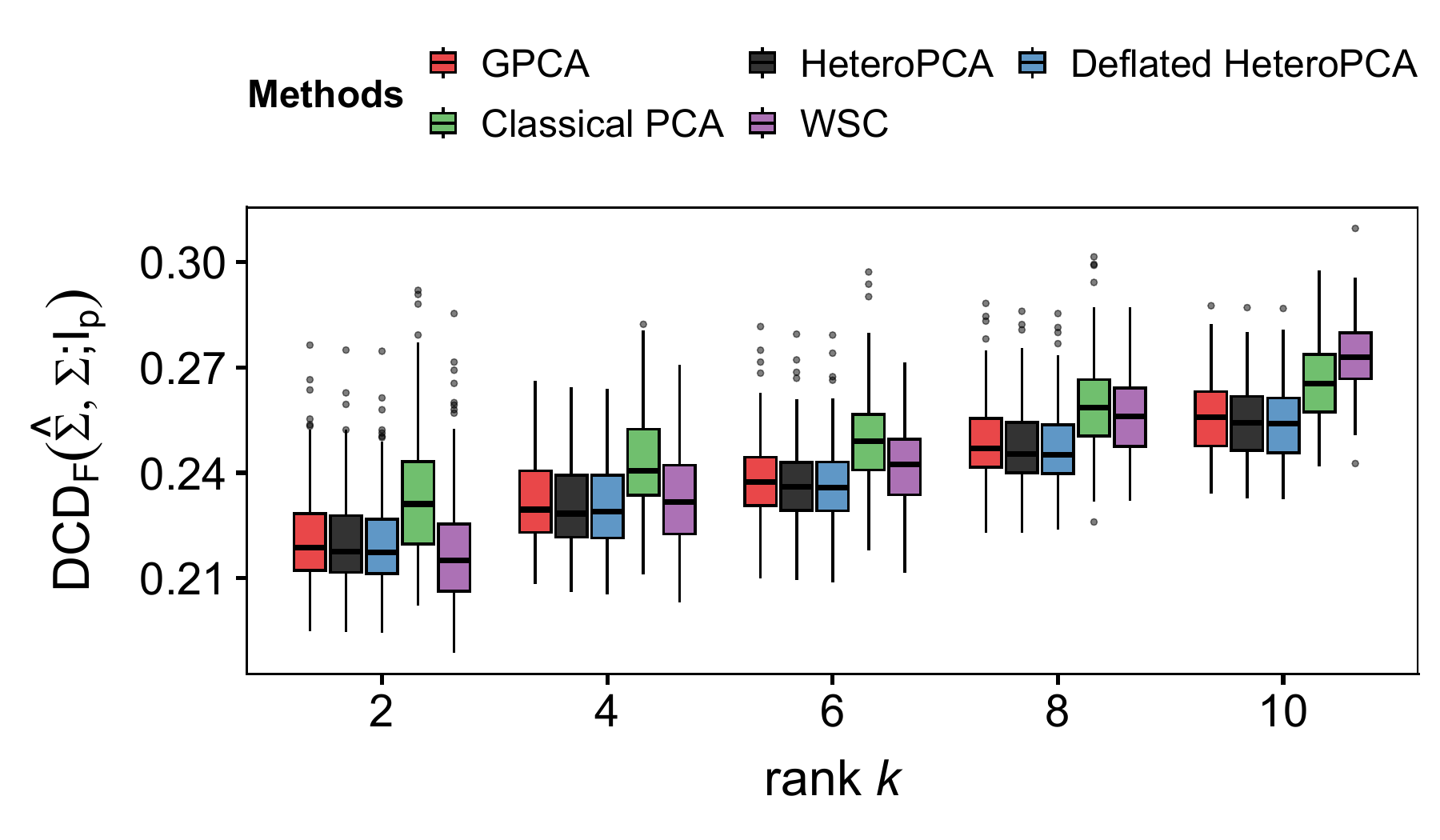}
	\end{subfigure}
	
	\caption{Effects of the rank $k$ on estimation performance under Scenario 1 with Gaussian-distributed data. The sample size is $n=500$, the dimension is $p=200$, the nonzero signal eigenvalues are all equal to $10$, and the noise variance is $\phi^2=0.5$.}
	\label{fig:sim4_k_low}
\end{figure}
\begin{figure}[htbp]
	\centering
	\begin{subfigure}[b]{0.49\textwidth}
		\centering
		\includegraphics[width=\linewidth]{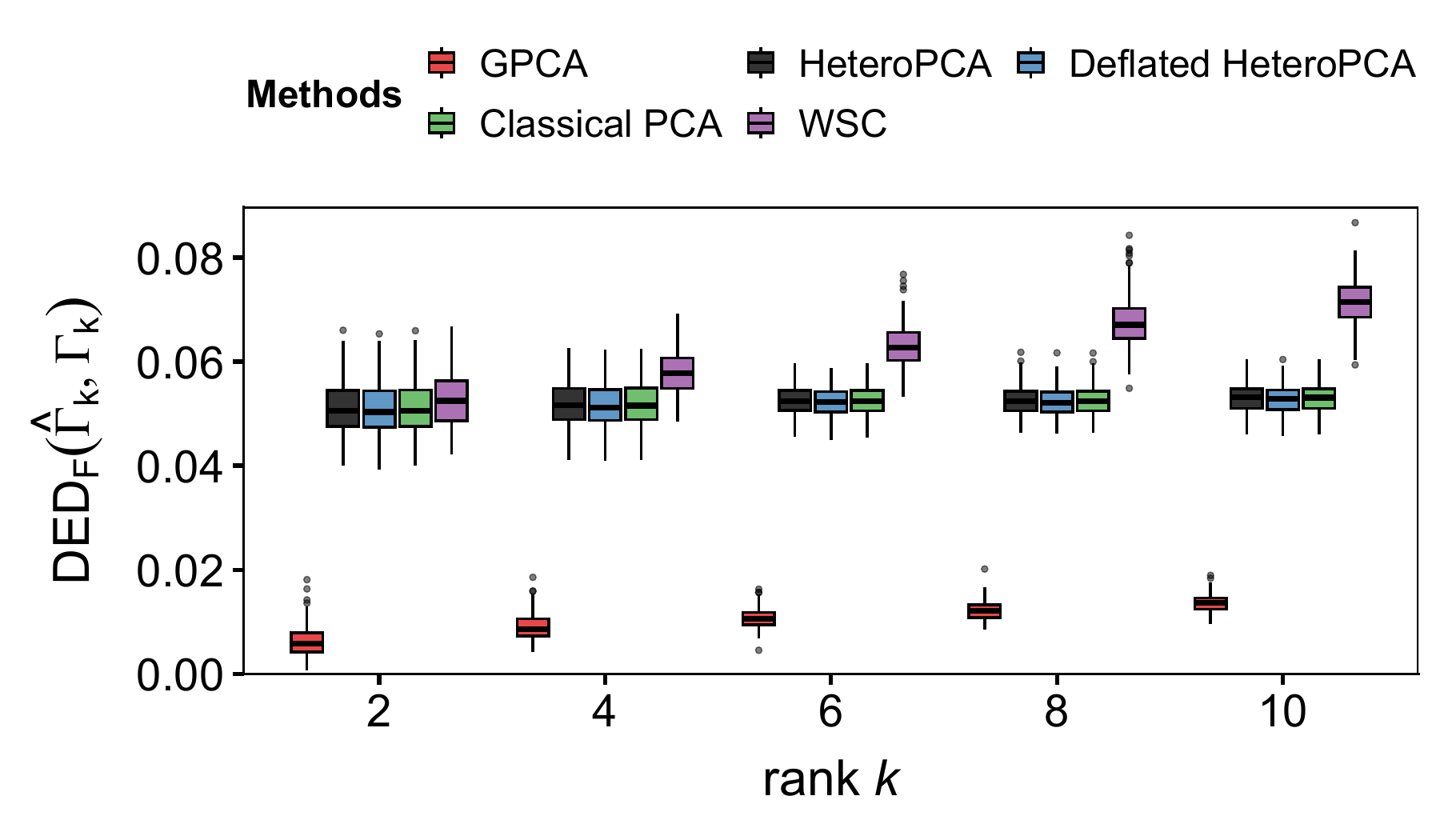}
	\end{subfigure}
	\hfill
	\begin{subfigure}[b]{0.49\textwidth}
		\centering
		\includegraphics[width=\linewidth]{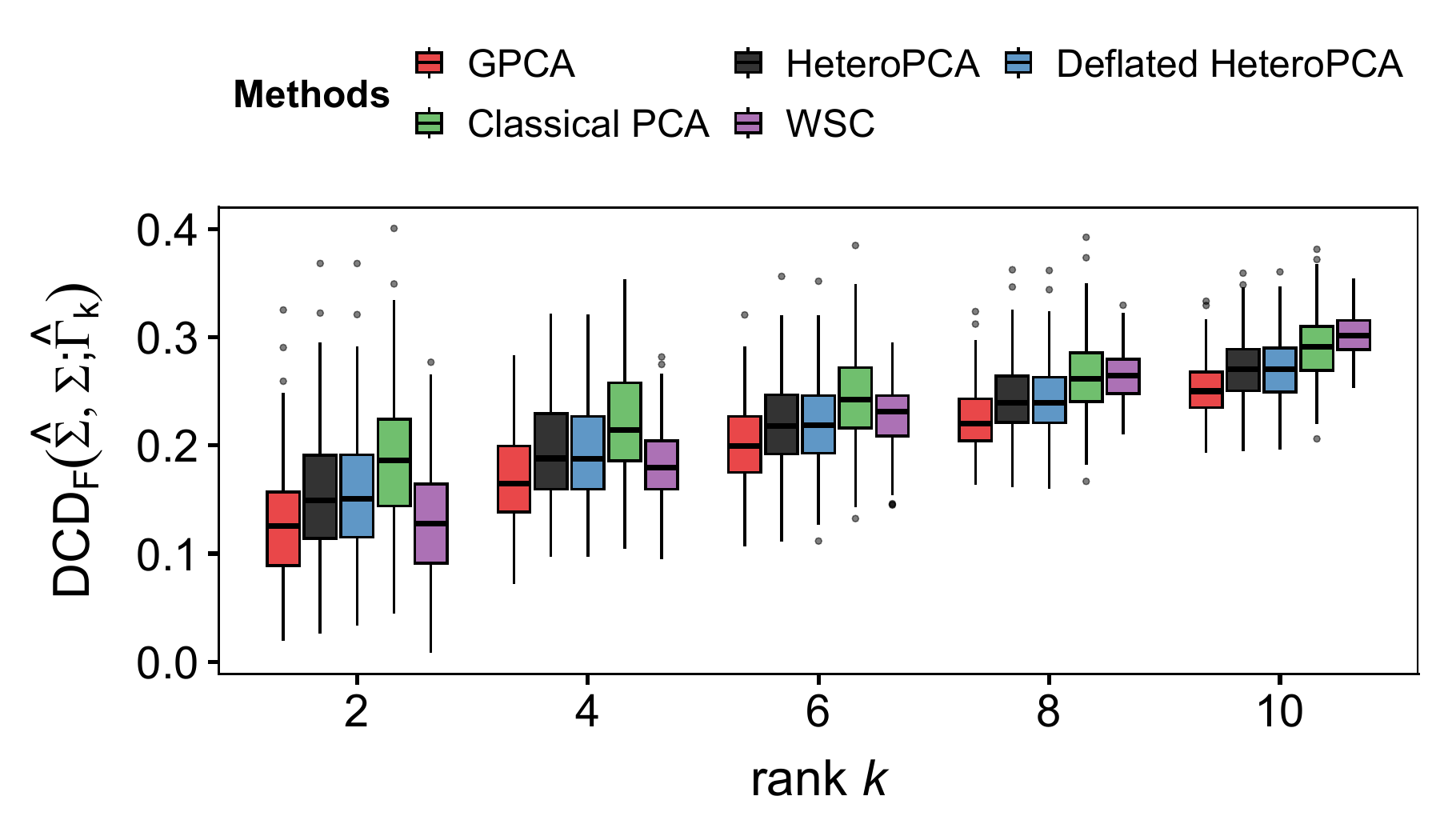}
	\end{subfigure}
	
	\begin{subfigure}[b]{0.49\textwidth}
		\centering
		\includegraphics[width=\linewidth]{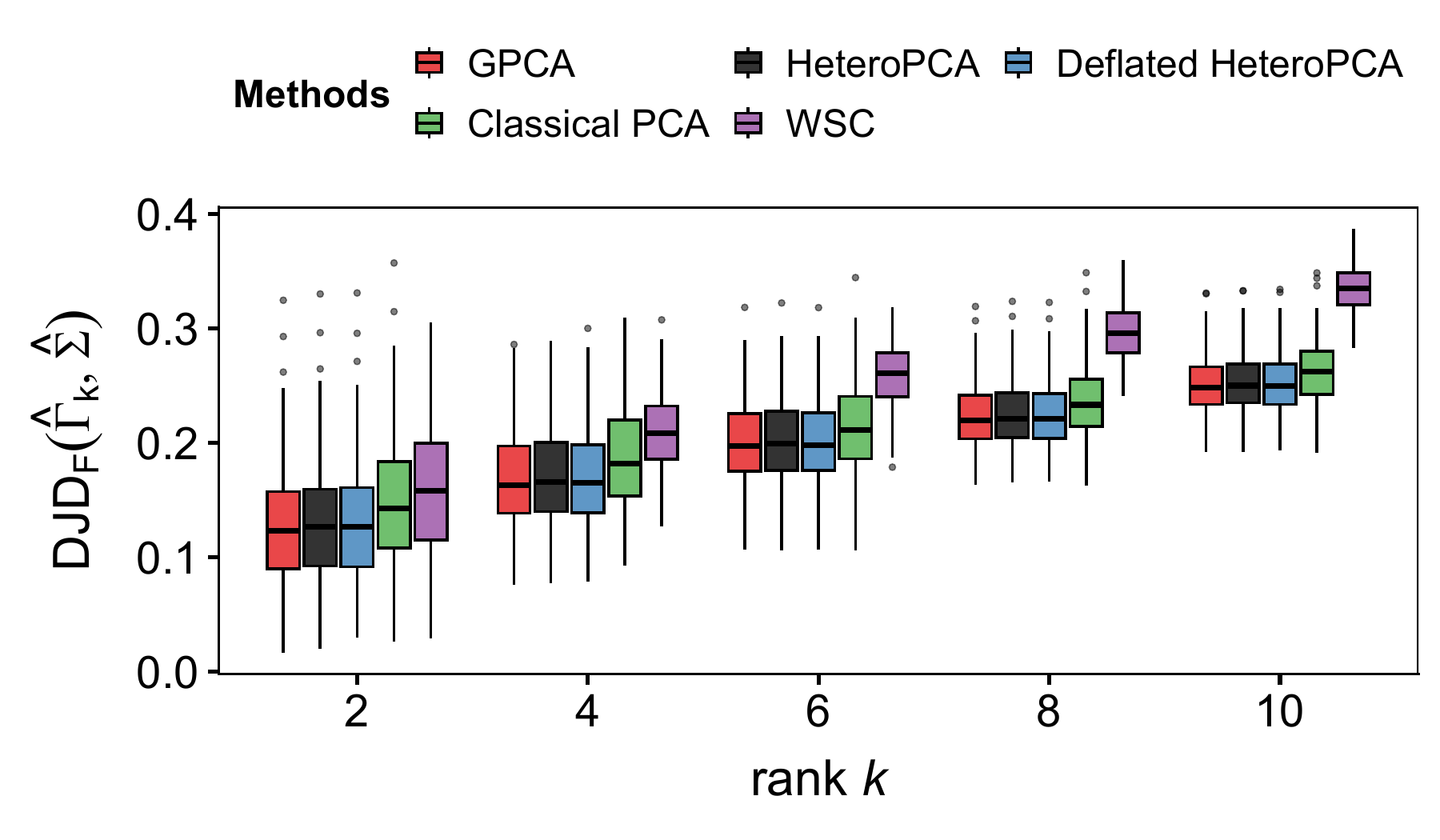}
	\end{subfigure}
	\hfill
	\begin{subfigure}[b]{0.49\textwidth}
		\centering
		\includegraphics[width=\linewidth]{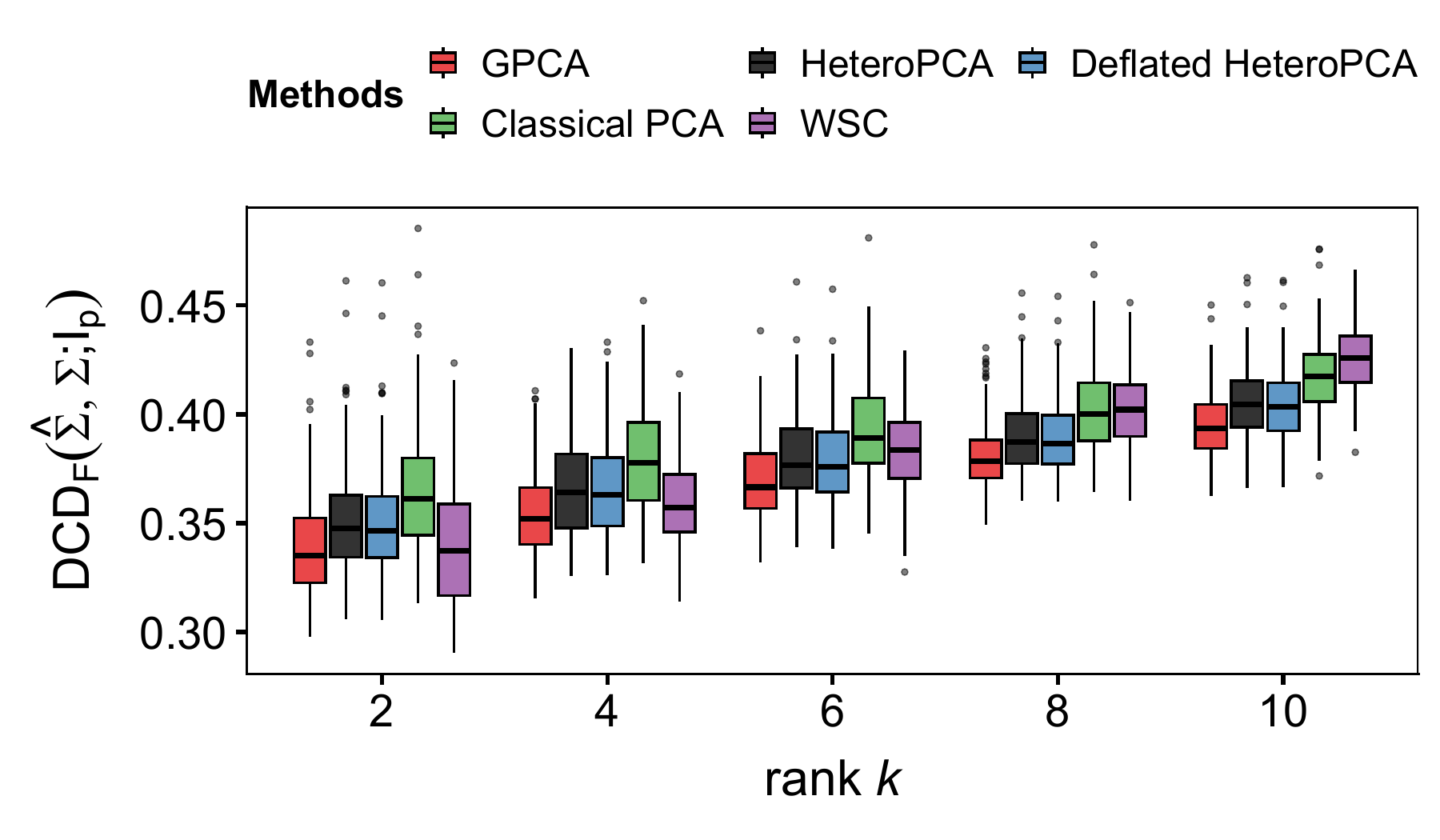}
	\end{subfigure}
	
	\caption{Effects of the rank $k$ on estimation performance under Scenario 1 with Gaussian-distributed data. The sample size is $n=200$, the dimension is $p=200$, the nonzero signal eigenvalues are all equal to $10$, and the noise variance is $\phi^2=0.5$.}
	\label{fig:sim4_k_middle}
\end{figure}
\begin{figure}[htbp]
	\centering
	\begin{subfigure}[b]{0.49\textwidth}
		\centering
		\includegraphics[width=\linewidth]{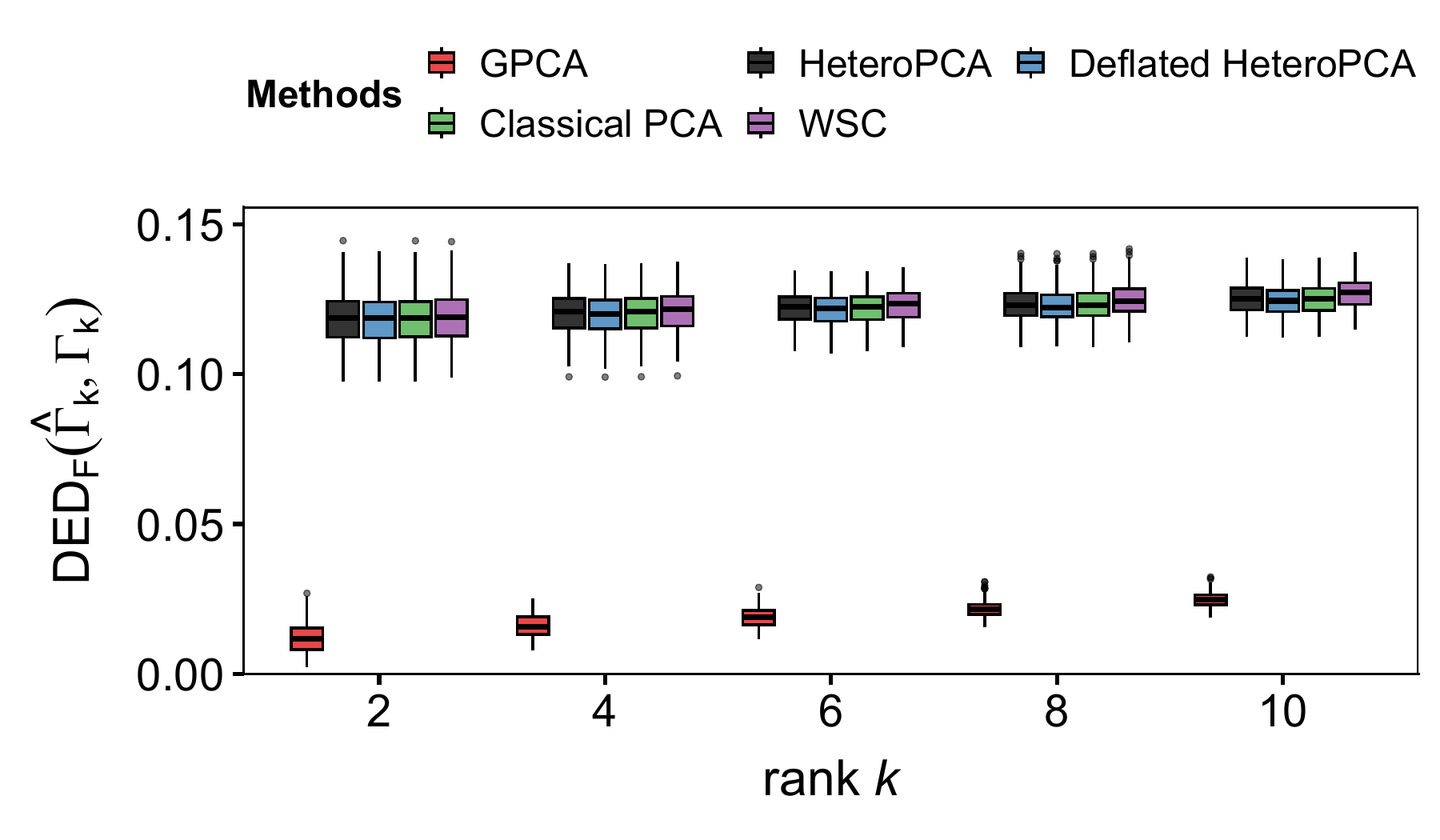}
	\end{subfigure}
	\hfill
	\begin{subfigure}[b]{0.49\textwidth}
		\centering
		\includegraphics[width=\linewidth]{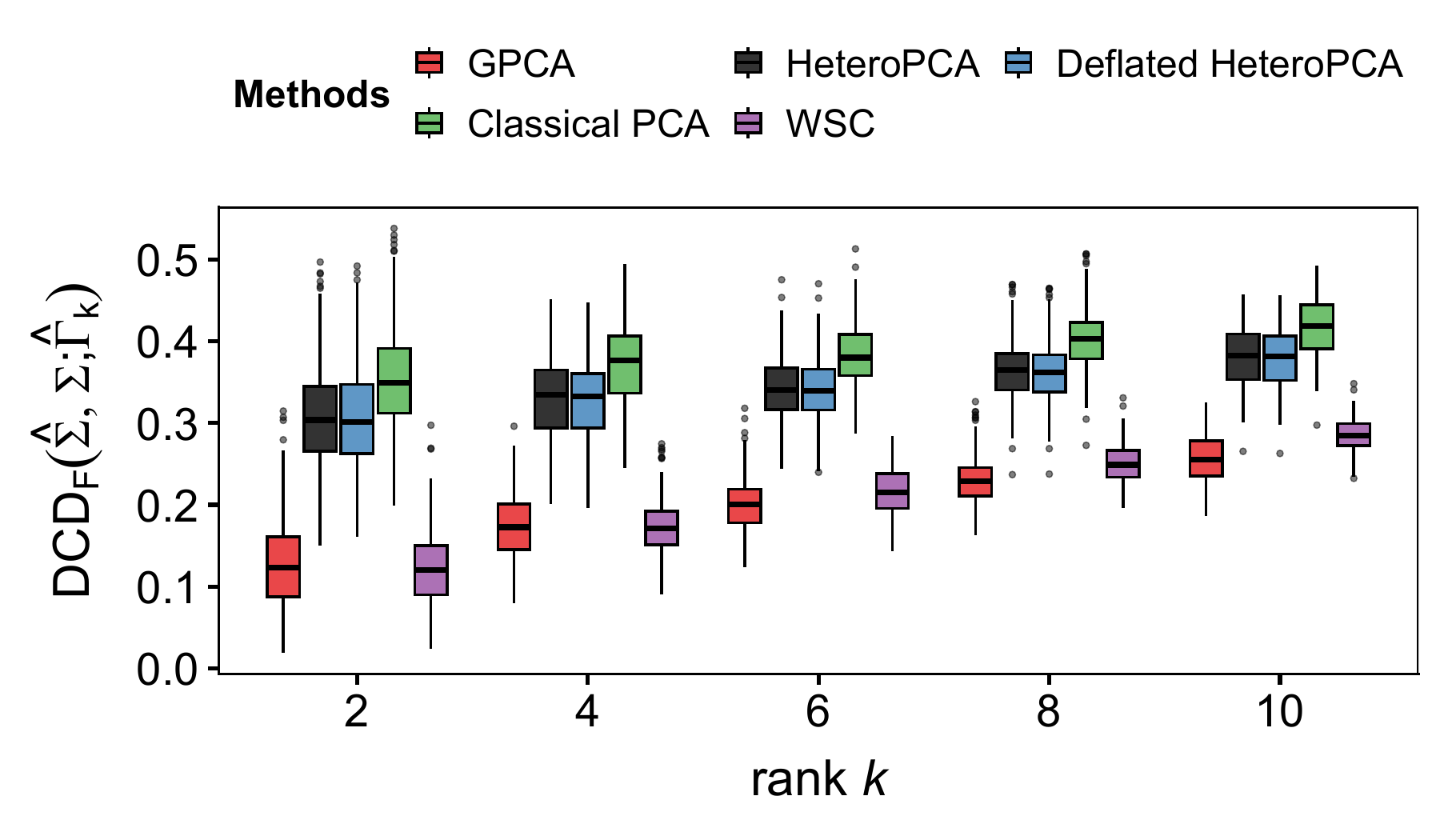}
	\end{subfigure}
	
	\begin{subfigure}[b]{0.49\textwidth}
		\centering
		\includegraphics[width=\linewidth]{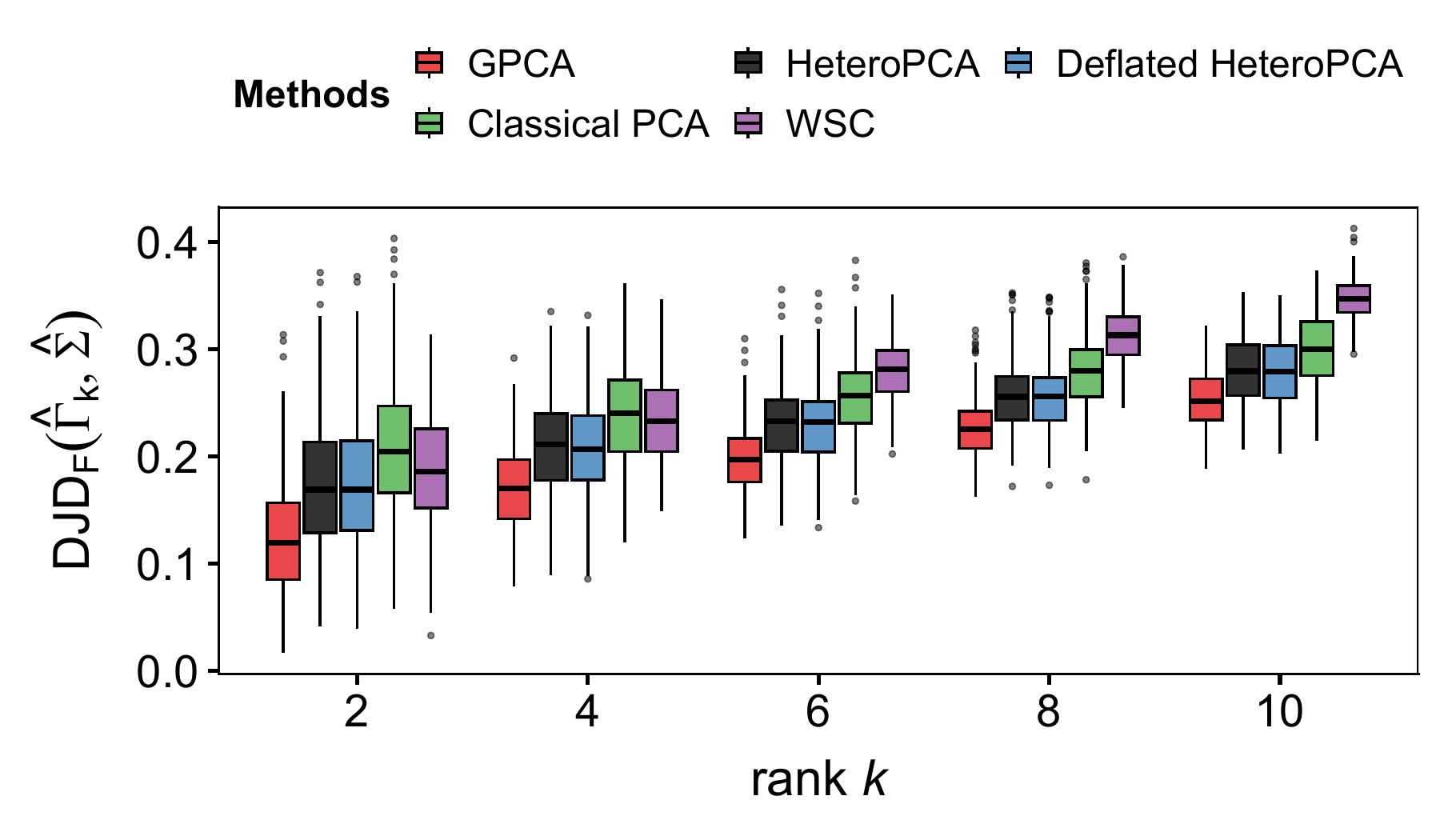}
	\end{subfigure}
	\hfill
	\begin{subfigure}[b]{0.49\textwidth}
		\centering
		\includegraphics[width=\linewidth]{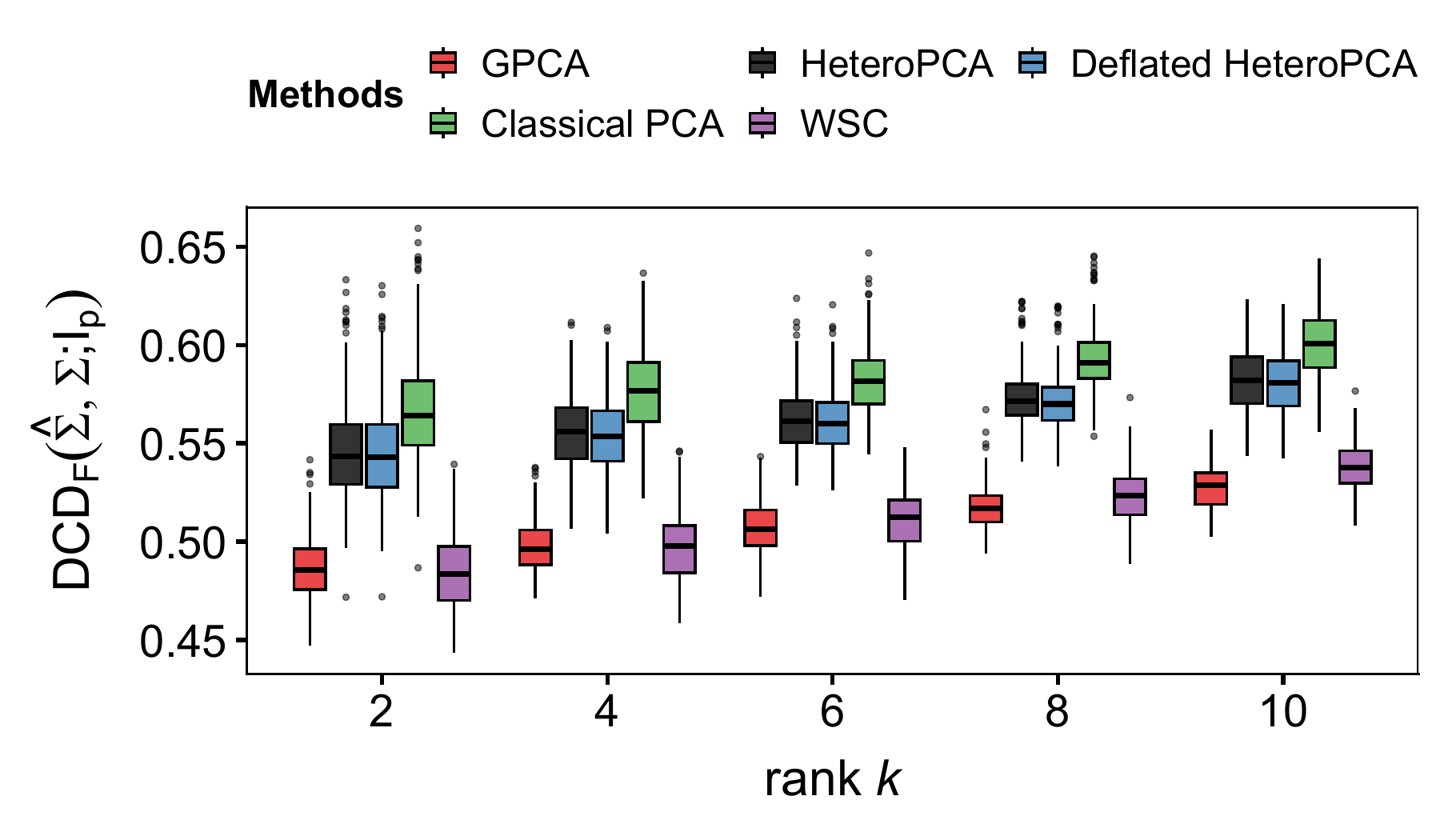}
	\end{subfigure}
	
	\caption{Effects of the rank $k$ on estimation performance under Scenario 1 with Gaussian-distributed data. The sample size is $n=200$, the dimension is $p=500$, the nonzero signal eigenvalues are all equal to $10$, and the noise variance is $\phi^2=0.5$.}
	\label{fig:sim4_k_high}
\end{figure}

Please see Figures~\ref{fig:sim4_sample_size}--\ref{fig:sim4_k_high}.

\end{document}